\documentclass[12pt,reqno]{amsart}
\usepackage[T1]{fontenc}
\usepackage[utf8]{inputenc}
\usepackage{lmodern}
\usepackage[a4paper,margin=27mm]{geometry}
\usepackage{amsmath,amssymb,amsthm,mathtools}
\usepackage{enumitem,booktabs,microtype}
\usepackage[colorlinks=true,linkcolor=blue,citecolor=blue,urlcolor=blue]{hyperref}
\hypersetup{pdftitle={Hitchin connections and quantization of observables},pdfsubject={Hitchin transport, Bohr--Sommerfeld quantization of curves and Toeplitz asymptotics},pdfauthor={J\o rgen Ellegaard Andersen}}
\newtheorem{maintheorem}{Theorem}

\newtheorem{theorem}{Theorem}[section]
\newtheorem{proposition}[theorem]{Proposition}
\newtheorem{lemma}[theorem]{Lemma}
\newtheorem{corollary}[theorem]{Corollary}
\theoremstyle{definition}

\newtheorem{hypothesis}[theorem]{Hypothesis}
\newtheorem{example}[theorem]{Example}
\theoremstyle{remark}
\newtheorem{remark}[theorem]{Remark}
\newcommand{\Tcal}{\mathcal T}
\newcommand{\Hcal}{H}
\newcommand{\Hambient}{\mathcal H}
\newcommand{\Scal}{\mathcal S}
\newcommand{\Acal}{\mathcal A}
\newcommand{\Ocal}{\mathcal O}
\newcommand{\Bcal}{\mathcal B}
\newcommand{\Rcal}{\mathcal R}
\newcommand{\Cbb}{\mathbb C}
\newcommand{\Nbb}{\mathbb N}
\newcommand{\Rbb}{\mathbb R}
\newcommand{\dbar}{\bar\partial}
\newcommand{\id}{\mathrm{Id}}
\newcommand{\End}{\operatorname{End}}
\newcommand{\Hom}{\operatorname{Hom}}
\newcommand{\tr}{\operatorname{tr}}
\newcommand{\Sym}{\operatorname{Sym}}
\newcommand{\op}{\mathrm{op}}
\newcommand{\rank}{\operatorname{rank}}
\newcommand{\h}{h}
\newcommand{\Dc}{\Delta_{\!c}}

\newcommand{\divg}{\delta}
\numberwithin{equation}{section}
\title[Hitchin connections and quantization of observables]{Hitchin connections\\ and\\ quantization of observables}
\author{J\o rgen Ellegaard Andersen}
\date{}
\begin{document}
\thanks{This work is supported by the "ReNewQuantum" ERC Synergy grant agreement No. 810573 and the
Simons Foundation collaboration grant on New Structures in Low-Dimensional Topology.}

\begin{abstract}
We study connections and observables preserving holomorphic quantum
spaces as K\"ahler polarizations vary. A covariant-symbol Dolbeault
complex gives finite-order obstructions to preserving holomorphic
germs and criteria for uniqueness and projective flatness.
Normalized homotopy yields formal solutions, and coefficientwise
projection gives complete Toeplitz symbols. We give realizations
under explicit summability or truncation hypotheses. Only global
arguments use compactness.

On universal curves, an absolutely convergent infinite-order action
gives quantum transport along real paths. A nonzero degree-four
characteristic class on the base obstructs projectively flat
descent.

We treat compact, parabolic, and singular moduli spaces. In the
smooth compact case, Hitchin transport gives exactly parallel
holonomy operators with corrected symbols. We derive an equivariance
equation and first-order correction. At fixed determinant,
covariance for projective characters descends through central
twists. General labels require stabilizer invariance. Weak mixing
restricts \(L^2\)-bounded linear quantizations that are parallel and
equivariant.

In rank two with fixed determinant of degree one and \(g\ge3\), we
quantize the holonomy angle of an essential simple closed curve in a
fixed pointed isotopy class by multiplication on half-form corrected
Bohr--Sommerfeld tori. Degenerating theta sections identify the
holomorphic lines. Under the Andersen--Ueno isomorphism, character
evaluation gives curve operators in all colours. We derive the Dehn
twist identity and first Toeplitz correction. For fixed colour, the
complete symbol and its normalized differential lift converge near
\(1/k=0\) uniformly on compact subsets of Teichm\"uller space. On
each such set, truncation at order proportional to \(k\) gives
exponential accuracy and Borel--Laplace summation is exact above a
common level.
\end{abstract}
\maketitle
\begingroup
\fontsize{11}{12}\selectfont
\tableofcontents
\endgroup

\section{Introduction}
\label{sec:introduction}

In Hitchin's quantization of the moduli space of flat connections on
a surface, the choice of a complex structure on the surface determines
a K\"ahler polarization of the moduli space.  Varying this choice
leaves the symplectic form fixed but changes the space of holomorphic
sections.  Parallel transport for Hitchin's projectively flat connection
over Teichm\"uller space identifies these quantum spaces up to scalars
\cite{Hitchin,ADW}.  We recall the generalised formulation of this
problem in~\cite{Andersen,AndersenBlaavand2011}.

Let \((M,\omega)\) be a connected symplectic manifold and fix a
Hermitian line bundle \((\mathcal{L},h^{\mathcal{L}})\) with a unitary
connection \(\nabla^{\mathcal{L}}\) of curvature
\(F_{\nabla^{\mathcal{L}}}=-i\omega\)
\cite{Kostant,Souriau,Woodhouse}.  Let \(\Tcal\) be a finite-dimensional
smooth manifold parametrizing a smooth family \(I\) of K\"ahler
structures on \((M,\omega)\).  We write \(M_\sigma=(M,I_\sigma)\),
\(T_\sigma=T^{1,0}M_\sigma\) and \(\bar T_\sigma=T^{0,1}M_\sigma\).
At level \(k\geq 1\), let \(\nabla\) denote the induced connection on
the \(k\)-th tensor power of the prequantum line bundle
\(\mathcal{L}\).  Since \(\omega\)
has type \((1,1)\) for every \(\sigma\), the operator
\(\nabla^{0,1}_\sigma\) defines a holomorphic structure on
\(\mathcal{L}^k\).  Thus the quantum spaces
\[
 \Hcal^{(k)}_\sigma=H^0(M_\sigma,\mathcal{L}^k)
   =\{s\in C^\infty(M,\mathcal{L}^k)\mid\nabla^{0,1}_\sigma s=0\}
\]
are subspaces of a single vector space.  Whenever we use the quantum
bundle \(\Hcal^{(k)}\), we assume that these spaces form a smooth
subbundle
\[
 \Hcal^{(k)}\subset\Hambient^{(k)}
       =\Tcal\times C^\infty(M,\mathcal{L}^k).
\]

The trivial connection \(\nabla^t_Vs=V[s]\) in \(\Hambient^{(k)}\)
need not preserve \(\Hcal^{(k)}\), since the operator defining
holomorphicity varies with \(\sigma\).  A \emph{Hitchin connection}
is a connection in \(\Hambient^{(k)}\) of the form
\[
 \widehat\nabla_V=\nabla^t_V+u(V),\qquad
 u\in\Omega^1\bigl(\Tcal,D(M,\mathcal{L}^k)\bigr),
\]
which preserves \(\Hcal^{(k)}\).  Here \(D(M,\mathcal{L}^k)\)
denotes the space of differential operators on sections of
\(\mathcal{L}^k\).  We use the sign convention of
\cite[Definition~2.4 and Lemma~2.5]{AndersenBlaavand2011}.

For a real vector field \(V\) on \(\Tcal\), differentiating \(I^2=-1\)
shows that \(V[I]\) interchanges \(T_\sigma\) and \(\bar T_\sigma\).
Compatibility with \(\omega\) gives a symmetric bivector
\(\widetilde G(V)\) determined by
\[
 V[I]=\widetilde G(V)\cdot\omega,\qquad
 \widetilde G(V)=G(V)+\overline{G(V)},\qquad
 G(V)\in C^\infty(M,S^2T_\sigma).
\]
Write \(V[I]'\) for the component mapping \(\bar T_\sigma\) to
\(T_\sigma\) and \(V[I]''\) for its conjugate.  For a smooth section
\(s\) of \(\Hcal^{(k)}\), differentiating
\(\nabla^{0,1}_\sigma s_\sigma
=\tfrac12(\nabla s_\sigma+i\nabla s_\sigma\circ I_\sigma)=0\)
along \(V\) gives
\[
 \nabla_Z(\nabla^t_Vs)=-\nabla_{\mu(V)Z}s,\qquad
 \mu(V)=\frac i2 V[I]'=\frac i2 G(V)\cdot\omega,
 \qquad Z\in\bar T_\sigma.
\]
Thus \(\widehat\nabla\) preserves \(\Hcal^{(k)}\) precisely when
\[
 \nabla_Z\bigl(u(V)s\bigr)=\nabla_{\mu(V)Z}s.
\]

When \(\Tcal\) is complex, the family is called \emph{holomorphic}
if \(V'[I]=V[I]'\) and \(V''[I]=V[I]''\), where \(V'\) and \(V''\)
are the two type components of \(V\).  It is called \emph{rigid} if
\(\dbar_\sigma G(V)=0\) for all \(V\) and \(\sigma\).
Suppose \(M\) is compact, \(H^1(M,\Rbb)=0\) and
\(c_1(M,\omega)=\lambda[\omega/(2\pi)]\) for some
\(\lambda\in\mathbb Z\).  For a rigid holomorphic family and
\(2k+\lambda\ne0\), the construction of \cite{Andersen} gives a
correction of order at most two with second-order symbol
\(G(V)/(4k+2\lambda)\) in the conventions of
\cite[Theorem~4.2]{AGcurvature}.  We recall the full formula in
\eqref{eq:Andersenconnection}.

Let \(F_\sigma\) be the Ricci potential of mean zero with respect to
the symplectic volume, so that the Ricci form of \(M_\sigma\) is
\(\rho_\sigma=\lambda\omega+2i\partial_\sigma\dbar_\sigma F_\sigma\).
Then the Hitchin connection is given by
\[
 \widehat\nabla_V=\nabla^t_V+
 \frac{1}
      {4k+2\lambda}\left(\Delta_{G(V)}+2\nabla_{G(V)\cdot dF}+4kV'[F]\right).
\]
Here \(\Delta_{G(V)}=\nabla^2_{G(V)}+\nabla_{\delta G(V)}\), where
\(\delta\) denotes divergence with respect to the K\"ahler metric.
The derivative \(V'[F]\) of the Ricci potential acts by multiplication.

To see the role of rigidity, require the preservation equation to
hold for every local holomorphic germ.  If \(u(V)\) has order two
with principal symbol \(S_2\), the coefficient of the second
derivatives of \(s\) on the left is \((\dbar_\sigma S_2)(Z)\).  The
right hand side has order one, so \(S_2\) must be holomorphic.
When \(G(V)\) fails to be holomorphic, can one solve the equation
by choosing a different symbol or by allowing higher order?

The difference of two solutions for the same \(V\) preserves
holomorphic sections.  This homogeneous equation arises independently
in the quantization of observables.  Indeed, for \(f\in C^\infty(M)\)
and \(s\) holomorphic we have \(\nabla_Z(fs)=Z[f]s\).  Can we add
terms of positive order to multiplication by \(f\) so that the
resulting operator \(Q_f\) satisfies \(\nabla_Z(Q_fs)=0\)?
In both problems we must compute
\(\nabla_Z(As)\) for a differential operator \(A\) of arbitrary order
acting on holomorphic germs.

We first study finite-order solutions, then construct formal solutions
in \(k^{-1}\) and use directional Borel--Laplace summation from
resurgence theory to study their realization at fixed levels.
We also ask when the resulting observables are parallel for
the induced connection on \(\End(\Hcal^{(k)})\).  The local analysis
requires no compactness assumption.  We specify the compactness,
smoothness and domain hypotheses where the global arguments and
\(L^2\) realizations require them.

\subsection{A common equation for connections and observables}
Fix \(\sigma\in\Tcal\) and write \(T=T_\sigma\).
Following Andersen--Gammelgaard~\cite[Section~2, (1)--(2)]{AGcurvature},
we use the connection on \(\mathcal{L}^k\) and the K\"ahler connection
on \(T\) to define higher covariant derivatives.  Put
\(\nabla^0_f s=fs\) and \(\nabla^1_Xs=\nabla_Xs\).  For \(r\ge2\),
let \(X\) be a vector field of type \((1,0)\) and \(H\) a section
of \(T^{\otimes(r-1)}\).  We set
\[
 \nabla^r_{X\otimes H}s
   =\nabla_X\bigl(\nabla^{r-1}_H s\bigr)
      -\nabla^{r-1}_{\nabla_X H}s.
\]
The second term cancels the derivatives of the tensor factors of
\(H\), making the expression tensorial in \(X\) and \(H\).
For a symmetric tensor \(S_r\) we write \(\nabla^r_{S_r}s\) for the
contraction of the resulting covariant tensor \(\nabla^r s\) with \(S_r\).
For example,
\(\nabla^2_{X\otimes Y}s=\nabla_X\nabla_Ys-\nabla_{\nabla_XY}s\).

Let \(J^n\mathcal{L}^k\) denote the holomorphic \(n\)-jet bundle of
\(\mathcal{L}^k\) and put
\[
 E_{n,k}=\Hom_{\Ocal_M}(J^n\mathcal{L}^k,\mathcal{L}^k).
\]
For \(S=(S_0,\ldots,S_n)\) and a local holomorphic section \(s\),
the value of \(\sum_{r=0}^n\nabla^r_{S_r}s\) at \(x\) depends only
on \(j_x^n s\) and \(S(x)\).  Since the principal symbol of
\(\nabla^r_{S_r}\) is \(S_r\), we obtain a smooth bundle isomorphism
\[
 \mathcal D_k:\bigoplus_{r=0}^n S^rT\xrightarrow{\ \sim\ } E_{n,k},
 \qquad
 \mathcal D_k(S)(j_x^n s)=\sum_{r=0}^n(\nabla^r_{S_r}s)(x).
\]
Extending \(\mathcal D_k\) to bundle-valued \((0,q)\)-forms, we
transport the Dolbeault operator of \(E_{n,k}\) to the symbol bundles
by setting
\[
 D_{n,k}=\mathcal D_k^{-1}\dbar_{E_{n,k}}\mathcal D_k.
\]
Theorem~\ref{thm:commutation} computes this differential in every
tensor rank, including all covariant derivatives of curvature.
For \(n\ge1\), the \((0,1)\)-form \(\eta_V=(0,\mu(V),0,\ldots)\)
is \(D_{n,k}\)-closed by \eqref{eq:Dsource}.
The equation for a connection correction \(u(V)=\mathcal D_k(S(V))\) is
\[
 D_{n,k}S(V)=\eta_V.
\]
For an observable \(Q_f=\mathcal D_k(S)\) the equation is
\[
 D_{n,k}S=0,\qquad S_0=f.
\]
Both equations test preservation on all local holomorphic germs.
At a fixed level the global quantum sections may fail to generate
the jets needed for these tests.

\begin{maintheorem}[Finite-order obstruction]
\label{intro:finite}
Fix \(n\ge1\), a parameter and a tangent direction.  A locally
preserving connection correction of order at most \(n\) exists
if and only if
\[
 [\eta_V]=0\quad\hbox{in }H^1(E_{n,k}).
\]
When nonempty, its solution space is affine over \(H^0(E_{n,k})\).
An order-zero correction exists precisely when \(\mu(V)=0\),
in which case the corrections are holomorphic multiplications.
\end{maintheorem}

On compact \(M\), exact smooth sources admit smooth local choices
linear in the parameter direction when the zero-form kernel has
locally constant dimension; a smooth right inverse on the sources
gives the same conclusion without compactness.

Theorem~\ref{thm:finite} proves Theorem~\ref{intro:finite} for
\(n\ge1\) and gives the smooth dependence just described.
The order-zero case follows from the argument immediately after
its proof.

To see how the principal symbol constrains a solution, consider
the homogeneous equation \(D_{r,k}S=0\) for \(r\ge1\).  Its two
highest components give
\[
 \dbar S_r=0,\qquad \dbar S_{r-1}=B_1^r(S_r).
\]
Thus the first obstruction to completing a holomorphic symbol \(S_r\)
is the Dolbeault class of \(B_1^r(S_r)\).  This form is closed by
\(D_{r,k}^2=0\).  Write \(\rho=\rho_\sigma=i\tr R^T\) for the Ricci form
and \(\delta S_r=\tr(\nabla S_r)\) for the divergence.  For a
\((1,1)\)-form \(\alpha\) we use the convention
\[
 \bigl((\iota\alpha)\lrcorner S_r\bigr)(Z)
     =(\iota_Z\alpha)\lrcorner S_r,\qquad Z\in\bar T,
\]
where the covector \(\alpha(Z,\cdot)\) contracts a single slot of
\(S_r\).  By \eqref{eq:Bcohom}, for holomorphic \(S_r\) we have
\[
 B_1^r(S_r)=\frac r2\dbar(\delta S_r)
       +ir\bigl(k\iota\omega+\tfrac12\iota\rho\bigr)\lrcorner S_r.
\]
Only the second term contributes to the cohomology class.

\begin{maintheorem}[Uniqueness, projective flatness and rigidity]
\label{intro:rigidity}
For \(r\ge1\), let \(\Theta_{r,k}\) be the first lower-symbol
obstruction
\[
 \begin{aligned}
 \Theta_{r,k}:H^0(S^rT)&\longrightarrow H^1(S^{r-1}T),\\
 S_r&\longmapsto [B_1^r(S_r)]
     =ir\bigl[(k\iota\omega+\tfrac12\iota\rho)\lrcorner S_r\bigr].
 \end{aligned}
\]
If \(H^0(M,\mathcal O)=\Cbb\) and these
maps are injective through degree \(N\), then
\(H^0(E_{N,k})=\Cbb\).  For the following assertions about a
connection, impose these hypotheses fiberwise throughout the family.
Among locally preserving Hitchin connections of order at most \(n\),
injectivity through \(n\) gives uniqueness modulo scalar one-forms,
and injectivity through \(2n-1\) gives projective flatness.
If injectivity holds in every degree \(r\ge3\), every finite-order
locally preserving connection has order at most two.
\end{maintheorem}

Proposition~\ref{prop:unique} proves Theorem~\ref{intro:rigidity}
using the obstruction maps \eqref{eq:Theta}.  The point is that many holomorphic symbols need
not produce many holomorphic differential operators: the first
lower-symbol obstruction can detect every positive-degree symbol.
Conversely, vanishing of all positive-degree holomorphic symbols gives
strong existence obstructions for varying polarizations.  Hartogs
extension preserves the finite-order operators and their identities on
the normal spaces covered by Subsection~\ref{subsec:singular-extension};
it does not replace the analytic estimates required near singular strata.

\subsection{Formal construction, projection, and analytic realization}
\label{v26:formal-intro}
Passing to \(\h=k^{-1}\) as a formal parameter removes the
finite-order obstruction.  At each power of \(\h\) only finitely many
tensor ranks occur.  The prequantum-curvature contraction has an
explicit contracting homotopy, which gives a normalized recursion
for both problems.

The differentials \(D_{n,k}\) agree as the rank cutoff \(n\) increases.
Writing \(k=\h^{-1}\), we separate their level dependence as
\[
 D_\h=-i\h^{-1}\Omega+K,\qquad
 \Omega S_r=r(\iota\omega)\lrcorner S_r\quad(r\ge1),\qquad
 \Omega S_0=0,
\]
where \(K\) is independent of \(\h\).  For \(X\in T\) and \(Z\in\bar T\),
\[
 K=\dbar-\Rcal,\qquad
 (\Rcal X^{\otimes r})(Z)
 =\sum_{j=1}^{r-1}\binom{r}{j+1}
   \bigl((\nabla^{j-1}_{X^{\otimes(j-1)}}R^T)(Z,X)X\bigr)
   \odot X^{\otimes(r-j-1)} .
\]
Here \(\odot\) is the averaged symmetric product.  The sum is empty
for \(r=0,1\) and determines \(\Rcal\) by polarization in \(X\)
(Lemma~\ref{lem:binomial}).

Fix \(\sigma\in\Tcal\) and put
\[
 \Scal^0=\left(\bigoplus_{r\ge0} C^\infty(M,S^rT_\sigma)\right)[[\h]].
\]
We seek a solution \(S=\sum_{p\ge0}\h^p S^{[p]}\) of \(D_\h S=\eta\)
with either prescribed scalar component \(S_0=a=\sum_{p\ge0}\h^p a_p\)
or prescribed projected symbol \(\mathcal P S=b\), where
\[
 \mathcal P S=\sum_{r\ge0}(-1)^r\delta^r S_r .
\]
The sum is finite at each power of \(\h\).  The two problems have
the following data and solution spaces.
\[
\begin{aligned}
\textbf{Observables}\quad &\eta=0,\quad
 a,b\in C^\infty(M,\Cbb)[[\h]],\quad S\in\Scal^0,\\
 \textbf{Connections}\quad &\eta(V)=\eta_V,\quad
 a,b\in T_\sigma^*\Tcal\otimes C^\infty(M,\Cbb)[[\h]],\quad
 S\in T_\sigma^*\Tcal\otimes\Scal^0 .
\end{aligned}
\]
Write \(S_c\) for the observable solution with scalar component
\(c\), extending the notation to one-forms by evaluation on \(V\).
Write \(S^\eta\) for the solution with source \(\eta\) and zero
scalar component.  Put
\[
 E(\h)c=\mathcal P S_c,\qquad b^\eta=\mathcal P S^\eta .
\]
For two formal Hitchin corrections \(S,\widetilde S\) with the same
source, let \(c=\widetilde S_0-S_0\).

For the projection and transport statements, let
\(\pi^{(k)}_\sigma\) be the orthogonal projection onto the
space of \(L^2\) holomorphic sections.  The Toeplitz operator
with symbol \(f\) and, for a smooth quantum subbundle, the Berry
connection are given by
\[
 T^{(k)}_{\sigma,f}s=\pi^{(k)}_\sigma(fs),\qquad
 \nabla^B_Vs=\pi^{(k)}_\sigma\nabla^t_Vs.
\]
For the \(L^2\) interpretation of \(\mathcal P\), assume \(M\) is
compact or work on a quantum domain where all operators and pairings
are defined and successive integrations by parts have no boundary
terms at infinity.

We write \(A_{\sigma,k}\sim T^{(k)}_{\sigma,b}\) if
\(b=\sum_{j\ge0}\h^j b_j\) is its complete Toeplitz symbol, that is,
for every \(N\ge1\),
\[
 \left\|A_{\sigma,k}-\sum_{j=0}^{N-1}k^{-j}T^{(k)}_{\sigma,b_j}\right\|_{\op}
       =O_N(k^{-N})
\]
locally uniformly in \(\sigma\).  A family of Hitchin connections
\(\widehat\nabla^{(k)}\) induces a formal Hitchin connection \(D\)
on scalar symbols when its endomorphism connections satisfy
\[
 \widehat\nabla^{e,k}_V T^{(k)}_{\sigma,f}
   \sim T^{(k)}_{\sigma,D_V f},\qquad
 D_V f=V[f]+\sum_{j\ge0}\h^j A_j(V)f
\]
for parameter-dependent \(f\), with differential operators \(A_j(V)\).
Here \(\widehat\nabla^{e,k}_V A=[\widehat\nabla^{(k)}_V,A]\).
For the rigid case see Andersen~\cite[Theorem~1.8]{Andersen} and
Andersen--Gammelgaard~\cite[Section~4]{AG}, with the expansion
here written in powers of \(\h=k^{-1}\).
For this assertion we assume the expansion holds with the
derivatives in use and that
\(\|T^{(k)}_{\sigma,f}\|_{\op}\to\|f\|_\infty\) on the symbol class,
so its coefficients are unique.

When \(D\) exists, the change of symbol \(f\mapsto Ef\) gives a
connection \(D^{\rm rec}\) on scalar inputs.  For the transport
assertion assume that \(D=d_\Tcal+O(\h)\) is flat on a contractible
parameter neighbourhood, and let \(U_{\sigma,\tau}\) denote its
parallel transport.  Using the formal inverse of \(E\) asserted
below, put
\[
 D^{\rm rec}_V f=E^{-1}D_V(Ef),\qquad
 R_{\sigma,\tau}=E_\sigma^{-1}U_{\sigma,\tau}E_\tau .
\]
Here \(V\) differentiates both \(E\) and \(f\).

\begin{maintheorem}[Normalized formal quantization and prescribed symbols]
\label{intro:formal}
The equation 
$$D_\h S=\eta$$
 has a unique solution for either
prescription \(S_0=a\) or \(\mathcal P S=b\).  With \(S_0=a\),
we have \(S^{[0]}=a_0\) and, for \(p\ge1\),
\[
 \begin{aligned}
 S^{[p]}&\in\bigoplus_{r=0}^{p} C^\infty(M,S^rT_\sigma)
                                  &&\text{for observables},\\
 S^{[p]}(V)&\in\bigoplus_{r=0}^{p+1} C^\infty(M,S^rT_\sigma)
                                  &&\text{for connections}.
 \end{aligned}
\]
The coefficients are intrinsic finite differential expressions
natural under prequantum K\"ahler isomorphisms.  The differential
operator \(E\) is formally invertible, with
\[
 E(\h)=\operatorname{id}+\frac{\h}{2}\Delta+O(\h^2),\qquad
 \mathcal P S=b\ \Longrightarrow\ S=S^\eta+S_{E^{-1}(b-b^\eta)} .
\]
On the stated quantum domain \(\mathcal P\) gives the exact Toeplitz
projection of finite tuples.  For connections, \(b=0\) gives the
formal ambient representative of the Berry connection.

Formal Hitchin corrections for the same source differ by quantized
observables,
\[
 \widetilde S-S=S_c,\qquad \mathcal P\widetilde S-\mathcal P S=Ec .
\]
Normalized quantization intertwines the induced connections,
\[
 D_V(\mathcal P S_f)=\mathcal P S_{D^{\rm rec}_V f}.
\]
In the flat case the unique parallel symbol with initial value
\(E_\tau f\) is \(\mathcal P S_{R_{\sigma,\tau}f}=U_{\sigma,\tau}E_\tau f\).
\end{maintheorem}

Theorem~\ref{thm:formal}, Lemma~\ref{lem:ibp} and
Proposition~\ref{prop:prescribedprojected} give the formal construction
and projection in Theorem~\ref{intro:formal}.  The compatibility
statement follows from Proposition~\ref{prop:induced},
\eqref{eq:transportE} and Theorem~\ref{s4p:formal-correction}.
If the quantum connections are projectively flat and the expansion
allows two successive covariant derivatives with controlled
remainders, then \(D\) is flat.

Formal preservation alone does not imply projective flatness or
convergence of the differential series.  For analytic data,
Theorem~\ref{thm:curvedGevrey} controls all tensor ranks and all
curvature derivatives in a mixed Gevrey estimate.  Uniform analytic
projection estimates give factorial bounds on the complete projected
symbols.  On a compact positive phase space, optimal truncation then
produces quantum operators and connections well defined modulo
exponentially small errors (Theorem~\ref{thm:truncated}).

When do the formal solutions of Theorem~\ref{intro:formal} give
exact operators?  For a series \(A=\sum_{p\ge0}\h^p A^{[p]}\) use
the Borel transform and directional Laplace sum
\[
 B_A(\zeta)=\sum_{p\ge0}\frac{\zeta^p}{p!}A^{[p]},\qquad
 A^\theta(1/k)=k\int_0^{e^{i\theta}\infty}
                      e^{-k\zeta}B_A(\zeta)\,d\zeta .
\]
The \emph{directional continuation condition} requires holomorphic
continuation from a disk about zero to an unbounded sector about
\(e^{i\theta}\Rbb_+\), with \(\|B(\zeta)\|\le C e^{\tau|\zeta|}\)
on each smaller closed sector, locally uniformly in the parameters
and for the derivatives in use.  We take positive integer levels
\(k\) with \(k\cos\theta>\tau\), where \(\tau\ge0\) is a common
growth bound on the ray for the transforms being summed.

\emph{Summation of the full tuple.}
Let \(B_S\) be the Borel transform of the solution \(S\) in
Theorem~\ref{intro:formal}.  Since \(K\) and \(\Omega\) in \(D_\h\)
act coefficientwise, the coefficients of \(\zeta^p/p!\) in
\(B_S\), \(KB_S\) and \(\Omega\partial_\zeta B_S\) are respectively
\(S^{[p]}\), \(K S^{[p]}\) and \(\Omega S^{[p+1]}\).
Assume that these three series satisfy
the directional continuation condition on a common sector with a
common growth bound in Banach spaces of analytic tensors weighted
by rank.  Assume \(\Omega\) and \(K\) act continuously between these
spaces after shrinking the analytic domains.  Write \(S^\theta_k\)
for the sum of \(S\) and \(S^\theta_{f,k}\) for that of \(S_f\).
The observable and connection actions are respectively
\[
 Q^\theta_{f,k}s=\sum_{r\ge0}\nabla^r_{(S^\theta_{f,k})_r}s,\qquad
 \widehat\nabla^\theta_{k,V}s=\nabla^t_Vs+
             \sum_{r\ge0}\nabla^r_{(S^\theta_k(V))_r}s .
\]
A domain of holomorphic sections or families is \emph{admissible}
if the series, all terms obtained by commuting
\(\nabla^{0,1}_\sigma\) through them (including the double sum over
ranks), and the parameter derivatives in use converge absolutely
and locally uniformly on each input.

\emph{Summation of the projected symbols.}
Independently, on a smooth \(L^2\) quantum subbundle with smooth
projections, assume the directional continuation condition in the
global sup norm for the Borel transforms of \(b_f=\mathcal P S_f\)
and \(b_u(V)=\mathcal P S(V)\).  The corresponding Toeplitz formulas are
\[
 Q^\theta_{f,k}=T^{(k)}_{\sigma,b_f^\theta(1/k)},\qquad
 \widehat\nabla^\theta_{k,V}=\nabla^B_V+
       T^{(k)}_{\sigma,b_u^\theta(V;1/k)} .
\]

\emph{Comparison.}
On a common admissible quantum domain assume that \(\mathcal P\) is a bounded,
convergent rank sum on the continuation spaces, integration by parts
holds for finite sums, and the actions and multipliers converge on
each section in \(L^2\) with the required derivatives.

\begin{maintheorem}[Exact realization by Borel--Laplace summation]
\label{intro:resummation}
At every allowed level the full Borel--Laplace sum solves
\[
 (-ik\Omega+K)S^\theta_k=\eta .
\]
The differential actions preserve holomorphicity on every admissible
domain, in particular on all local germs if admissible there.
The projected sums alone give a global quantum operator and a
connection.  Under the comparison hypotheses they agree with the
differential actions.
\end{maintheorem}

Theorems~\ref{thm:Borel} and~\ref{thm:realization} prove the
summation and preservation assertions.  The identity
\(\Omega\partial_\zeta B_S=-iKB_S+i\eta\) continues from the origin
along the ray.  Integration by parts gives the exact equation since
\(\Omega B_S(0)=0\).  The projected construction is
\eqref{eq:projectedrealization}.  The general spectral criteria
and the exact flat inverse distinguish a positive-ray realization
from summability on an unbounded sector.  The flat-torus examples
show why analyticity alone does not imply continuation and why
summability of the projected scalar symbol need not give summability
of the full tuple in a factorially weighted norm.

\subsection{Geometric examples and moduli-space applications}
We organize the geometric examples by phase space.  They include
explicit projective matrix operators, moment-map
observables on Grassmannians, and the quadratic heat connection on
flat polarized tori in every dimension.  Products with a fixed curved
factor give nonflat varying families with an exact projectively flat
connection and exactly parallel observables.  A concrete quartic K3
family exhibits the opposite finite-order obstruction.

When the phase space is a curve of genus at least two,
nonzero Kodaira--Spencer classes obstruct every finite-order local
connection correction; explicit jet bounds give the corresponding
bounded-order obstruction on global quantum sections at large levels.
Nevertheless, on the global pluricanonical quantum spaces an explicit
infinite-order action realizes Berry transport along real hyperbolic
parameter paths (Theorem~\ref{s4:universal-path-connection}).  Its
absolute convergence uses the growth of global automorphic sections.
This pathwise result does not assert projective flatness over a
multi-parameter base.  Projectively flat descent of the universal-curve
quantum bundle requires the characteristic-class identity
\eqref{eq:curvetest} in the cohomology of the chosen base.  Its
failure, in particular in the stable range on moduli space, obstructs
such descent.

The final section uses moduli spaces of bundles or connections as the
phase spaces.  Hitchin's construction and the geometric framework of
\cite{Andersen,AR,ADW,Hitchin} provide the compact connection examples.
The independent work of Biswas--Mukhopadhyay--Wentworth constructs
parabolic Hitchin connections \cite{BMWParabolic}, identifies them
projectively with TUY/WZW connections, realizes the genus-zero KZ
connection on tensor-product invariants \cite{BMWGeometrization},
and describes the parabolic Atiyah class
\cite{BMWAtiyah}; see also Ouaras's fixed-determinant construction
\cite{Ouaras}.  The compact and parabolic symbol algebras have generators
in specified degrees but contain nonzero symbols in arbitrarily high
degrees.  Their polarization obstruction is nevertheless injective in
every positive degree.  For locally preserving connections this
gives scalar finite-order ambiguity, projective flatness, and the
order-two bound.  The singular examples
retain the separate codimension and descent hypotheses needed for
Hartogs extension.

Let \(\Sigma\) be a closed oriented
surface of genus at least two and let \(\Tcal(\Sigma)\) be its
Teichm\"uller space of marked hyperbolic structures.  Let \(M\)
be a smooth compact symplectic moduli space of flat or projectively
flat connections on \(\Sigma\), with fixed prequantum data.
A point \(\sigma\in\Tcal(\Sigma)\) determines a complex structure on
\(\Sigma\) and hence a K\"ahler polarization \(M_\sigma\) of \(M\).
Assume that the quantum spaces
\[
 H^{(k)}_\sigma=H^0(M_\sigma,\mathcal{L}^k)
\]
form smooth bundles with projectively flat Hitchin connections over
\(\Tcal(\Sigma)\).  If \(P^{(k)}_{\sigma,\tau}\) denotes quantum
parallel transport along a path from \(\tau\) to \(\sigma\), then
the induced transport of \(B\in\End(H^{(k)}_\tau)\) is
\[
 \mathcal T^{(k)}_{\sigma,\tau}B
   =P^{(k)}_{\sigma,\tau} B (P^{(k)}_{\sigma,\tau})^{-1}
   \in\End(H^{(k)}_\sigma).
\]
The induced connection \(\widehat\nabla^{e,k}\) is flat since its
curvature acts by commutator with \(F_{\widehat\nabla^{(k)}}\),
a scalar two-form.  Since \(\Tcal(\Sigma)\) is contractible,
\(\mathcal T^{(k)}_{\sigma,\tau}\) is independent of the path.

A basic holonomy label \(\lambda\) specifies a closed curve
\(\gamma\) and a finite-dimensional unitary representation \(R\)
of the structure group.  Its character defines the observable
\[
 f_\lambda([A])=\tr R\bigl(\operatorname{Hol}_\gamma(A)\bigr).
\]
For projective holonomy the character must descend to the projective
group unless the label includes a lift.  These characters are
real analytic on the smooth compact moduli spaces.  At an initial
point \(\tau\), the normalized quantization has complete symbol
\(E_\tau f_\lambda\), with factorial remainders under the uniform
analytic hypotheses.  Transport of the initial operator gives an
exactly parallel family.  In the rigid analytic case with uniform
analytic kernel estimates, we may truncate \(E_\tau f_\lambda\)
optimally and transport its Toeplitz operator, or first transport
the formal symbol and then truncate.  The resulting operators differ
locally by \(O(e^{-ck})\) for some \(c>0\).

Let a group \(\Gamma\) act on markings of the closed surface and
on unpointed curves through a homomorphism
\(p:\Gamma\to\operatorname{Mod}(\Sigma)\) to the mapping-class
group.  For pointed labels we use the pointed
action, transporting the determinant data and the specified lifts.
Assume \(g\in\Gamma\) acts by
a K\"ahler isomorphism \(\Phi_g:M_\sigma\to M_{g\sigma}\) with a
unitary lift preserving the prequantum connection.  The induced maps
\(\rho_g(\sigma):H^{(k)}_\sigma\to H^{(k)}_{g\sigma}\) may compose
up to scalars.  Assume their conjugations preserve
\(\widehat\nabla^{e,k}\).  With \(\alpha_g f=f\circ\Phi_g^{-1}\),
unitarity and holomorphicity give
\[
 \rho_g(\sigma)T^{(k)}_{\sigma,f}\rho_g(\sigma)^{-1}
     =T^{(k)}_{g\sigma,\alpha_g f}.
\]
One can take the mapping-class group or a subgroup preserving the
data.  For example, in genus at least three consider projectively
flat unitary connections of rank \(\ell\ge2\) with fixed determinant
of degree one.  In this model we allow an extension of the
mapping-class subgroup by \(H=H^1(\Sigma,\mathbb Z/\ell)\).
These central twists fix
Teichm\"uller space and multiply lifted \(\mathrm{SU}(\ell)\)
holonomies by central elements, leaving their
\(\mathrm{PSU}(\ell)\) images unchanged.

Take \(M=\mathcal N\) of rank two with fixed determinant of degree
one and \(g\ge3\).  Fix \(o\in\Tcal(\Sigma)\) and an essential simple
closed curve \(\gamma\) disjoint from the marked point.  We fix its
pointed isotopy class, its lifted holonomy and the annular lift of
its Dehn twist \(t_\gamma\)
as in Subsection~\ref{probe:section}.  Put \(K=2k\), \(k\ge1\),
and \(\kappa=K+2\).  For \(0\le j\le K\) let \(\chi_j\) be the
character of the lifted holonomy in \(\Sym^j\Cbb^2\).

We obtain the curve operators in all colours by quantizing the
holonomy angle once.  Complete \(\gamma\) to a pants decomposition \(P\) and use the
Goldman real polarization with prequantum line
\(\mathcal L^{k+1}\) and the half-form induced by
\(K_M^{1/2}\simeq\mathcal L^{-1}\).  On the corrected
Bohr--Sommerfeld line of a regular torus with normalized angles
\(x\), let \(\Theta^P_{\gamma,k}\) act by \(\pi x_\gamma\).
The holonomy calculation in \eqref{real:holonomies} gives
\(\pi x_\gamma=(m_\gamma+1)\pi/\kappa\).
The degeneration of theta sections in
\eqref{real:jet}--\eqref{real:lines} specifies the image of
each line in \(H_o^{(k)}\).  Write \(\Phi_{P,o}\) for the sum
of any nonzero maps onto those lines.  Put
\[
 \begin{aligned}
 \widehat\Theta_{\gamma,k}(\sigma)
    &=\mathcal T^{(k)}_{\sigma,o}
       \big(\Phi_{P,o}\Theta^P_{\gamma,k}\Phi_{P,o}^{-1}\big),\\
 \mathcal Q^{\mathrm{geom}}_{\gamma,j,k}(\sigma)
    &=\frac{\sin((j+1)\widehat\Theta_{\gamma,k}(\sigma))}
            {\sin\widehat\Theta_{\gamma,k}(\sigma)},\qquad
 \delta_j^{\mathrm{geom}}
    =\mathcal Q^{\mathrm{geom}}_{\gamma,j,k}(o)-T^{(k)}_{o,\chi_j} .
 \end{aligned}
\]
The single-cuff formula \eqref{real:one-cuff} computes the
angle without choosing the individual line maps.  The same
change of polarization serves for every character.

The Andersen--Ueno comparison uses the determinant lines
and the modular functor of conformal blocks constructed in
\cite{AU1,AU2}, the reconstruction from genus-zero data
in \cite{AU3} and the isomorphism of modular functors
\(I_{2,K}\) of \cite[Theorem~1.1]{AU4}.  With colour \(K\)
at the marked point, evaluation at \(\sigma\) followed by the
inverse of the Beauville--Laszlo identification
\cite[Theorem~9.4]{BLtheta} gives the map
\[
 J_\sigma=b_\sigma^{-1}\operatorname{ev}_\sigma I_{2,K}
     :\mathbb V_K\longrightarrow H^{(k)}_\sigma
\]
of \eqref{probe:iso}.  Here \(\mathbb V_K\) is the pointed
Witten--Reshetikhin--Turaev space.  Conjugation cancels the
choice of a scalar trivialization of the anomaly line.

For the analytic statement, let \(q=q_{\gamma,j,\sigma}\)
be the complete Toeplitz symbol with leading term \(\chi_j\),
and let \(S=S_{E_\sigma^{-1}q}\) be the normalized observable
of Theorem~\ref{intro:formal}.  With \(o=\sigma\), equation
\eqref{v26:row-function} gives an independent prescription
\(q(\h)=\mathfrak R_j(\h)1\) by transport of linear forms.
Write \(B_q,B_S\) for the Borel transforms of
Subsection~\ref{v26:formal-intro}.  On a compact set
\(\mathcal K\subset\Tcal(\Sigma)\) use the spatial analytic
norms on the finite cover of Lemma~\ref{real:analytic-frames}
and take operator norms in each quantum fibre.

Write \(Z(\gamma,j)\) for the curve operator and
\(Z(t_\gamma)\) for the vacuum-normalized twist.
Andersen and Ueno express this twist as a linear combination
of the curve operators on \(\gamma\), with coefficients independent
of the surface and the curve \cite[Propositions~5.1 and~5.2]{AU3}.
With \(\alpha=\pi/\kappa\) and twist convention
\(\varepsilon=\pm1\), set
\(u_m=e^{-\varepsilon i\alpha m^2/2}\) and
\(\mathfrak g=\sum_{m=0}^{2\kappa-1}u_m\).
The coefficients in \eqref{au:numbers} are
\[
 c_j=\eta\sqrt{\frac{2}{\kappa}}\,\sin((j+1)\alpha)\,u_{j+1},
 \qquad
 \eta=\left(-\varepsilon i\,e^{\varepsilon i\alpha}
                  \frac{\mathfrak g}{\sqrt{2\kappa}}\right)^{-1}.
\]

\begin{maintheorem}[Andersen--Ueno comparison]
\label{intro:au-comparison}
The angle and curve operators are independent of the auxiliary
choices, exactly Hitchin-parallel and equivariant for the pointed
mapping class group with the central action \eqref{real:central}.
At every level \(K=2k\) and every \(\sigma\) one has
\[
 \begin{aligned}
 \mathcal Q^{\mathrm{geom}}_{\gamma,j,k}(\sigma)
    &=J_\sigma Z(\gamma,j)J_\sigma^{-1}
                            &&(0\le j\le K),\\
 \sum_{j=0}^{K} c_j\mathcal Q^{\mathrm{geom}}_{\gamma,j,k}(\sigma)
    &=J_\sigma Z(t_\gamma)J_\sigma^{-1}.
 \end{aligned}
\]
Fix \(j\) and a compact set \(\mathcal K\subset\Tcal(\Sigma)\).
Uniformly for \(\sigma\in\mathcal K\), the series \(q\) and
\(S\) converge on a common disc about \(\h=0\) for each
fixed rank weight in \eqref{v26:geometric}.  They are
Gevrey-one there, with
\[
 q=\chi_j+\h\bigl(\tfrac14\Delta_\sigma\chi_j
                   -C_{1,\sigma}(F_\sigma,\chi_j)\bigr)+O(\h^2).
\]
There is a \(k_*=k_*(\mathcal K,\gamma,j)\) such that for
every \(k\ge k_*\) the Borel--Laplace integrals converge
uniformly on \(\mathcal K\) and give
\[
 \mathcal Q^{\mathrm{geom}}_{\gamma,j,k}(\sigma)
   =\mathcal D_k\bigl((\mathcal L_0 B_S)(1/k)\bigr)\big|_{H^{(k)}_\sigma}
   =k\int_0^\infty e^{-k\zeta}T^{(k)}_{\sigma,B_q(\zeta)}\,d\zeta .
\]
Truncating either the normalized differential action or the
Toeplitz expansion through degree \(\lfloor\epsilon k\rfloor\)
for fixed \(\epsilon>0\) gives an error of \(O(e^{-ck})\)
in operator norm uniformly on \(\mathcal K\), for some
\(c>0\), with target \(L^2\) before projection.
\end{maintheorem}

With our convention for the Laplacian,
the coefficient of \(\h\) in Theorem~\ref{intro:au-comparison}
is precisely the first-order correction obtained by Andersen and Gammelgaard in
\cite[Section~4, (22) and Proposition~3]{AG} applied to \(\chi_j\).

Theorem~\ref{probe:exact} identifies the angle spaces under
\(J_o\), including when twist phases coincide.
The angle and character operators are exactly parallel by
construction.
Proposition~\ref{real:mcg} gives exact pointed mapping class
equivariance and the central sign governing descent of the conjugation
action to \(\operatorname{Mod}(\Sigma)\).  Equation~\eqref{real:twist} gives the twist.
For the full expansion we test multiplication on the real lines
by sewing at the original marking and continuing one variable
along the curve.  At the collision we use both allowed
weights \(K,K-2\) to determine the residue of the Ward equation
on all first jets.  Only the \(K\) channel is used as a test
of the curve operator.  Its Gram operator has a uniformly
bounded inverse.
Theorem~\ref{probe:expansion} and Corollary~\ref{probe:rate}
give the expansion and the norm bound after parallel transport.
At \(\sigma\) the complete symbol is
\[
 \sum_{r\ge0}\h^r q_{\gamma,j,r}(\sigma)
    =U_{\sigma,o}\left(\chi_j+
          \sum_{r\ge1}\h^r a_{\gamma,j,r}\right).
\]
Theorem~\ref{probe:first} computes the first coefficient.
To establish exact summation we move the derivatives in the
equation for the test onto an arbitrary analytic multiplier.
This gives the exact product identity \eqref{v26:right}.
Transposition recovers all covariant derivatives in the normalized
observable and verifies the hypotheses of
Theorem~\ref{intro:resummation} on global quantum sections.
For uniformity, Lemma~\ref{real:analytic-frames} controls the
Ward equation at the collision by Cauchy's formula on a fixed
circle at one auxiliary level.  Theorem~\ref{v26:ambient} and
Corollary~\ref{v26:reconstruction} give exact reconstruction
and the uniform error bounds.

For general observables, Theorem~\ref{s4v3:exact-intertwining}
states the simultaneous parallelism and equivariance equation.
In the compact rigid case, the explicit geometric correction of
Proposition~\ref{s4v3:canonical-first-order} solves it through first
order for all smooth functions.  Higher-order and exact equivariance
retain the further compatibility conditions proved in the final section.

The distinction between topological labels and classical functions is
essential.  Descent through all linear identities among trace
functions is an additional problem.
Under a weak-mixing hypothesis, an exactly equivariant horizontal
quantization which is linear and $L^2$-bounded at each level satisfies
$A_k(f)=(\int f\,d\nu)A_k(1)$
(Proposition~\ref{s4v3:bounded-obstruction}).  For a unital
quantization this is the scalar mean.
We verify this dynamical hypothesis for the closed $\mathrm{SU}(n)$
character variety.  This restriction does not apply to a formal series
or automatically to a labelwise assignment.  Formal reconstruction
from quantum trace realizations and projective descent from irreducible
observable representations remain separate compatibility criteria.

Section~\ref{sec:finite} develops the finite-order symbol calculus and
obstruction theory.  Section~\ref{sec:infinite} gives the normalized
formal construction, projection, and symbol transport.
Section~\ref{sec:analytic} establishes the analytic estimates,
Borel--Laplace summation criteria, and Toeplitz comparison.
Section~\ref{sec:examples} applies these results to geometric examples,
including families of curves and the flat models that illustrate the
limits of summability.  Section~\ref{sec:holonomy} treats moduli spaces
as phase spaces.  It develops holonomy quantization, parallel completion,
and geometric equivariance, and concludes with the Andersen--Ueno
comparison and exact reconstruction of the fixed-colour curve operators
in Theorem~\ref{intro:au-comparison}.

This manuscript was prepared with editing assistance from AI based on personal handwritten notes compiled over a longer period.

\section{Finite-order theory for connections and observables}
\label{sec:finite}

\subsection{Prequantization, conventions, and the quantum bundle}
Let \(M\) be a connected smooth manifold without boundary of real dimension \(2m\), and let
\(\omega\) be a symplectic form.  A prequantum structure is a Hermitian
line bundle \((\mathcal{L},h^{\mathcal{L}})\) with a unitary connection \(\nabla^{\mathcal{L}}\) such that
\begin{equation}\label{eq:prequantum}
 F_{\nabla^{\mathcal{L}}}=-i\omega,\qquad c_1(\mathcal{L})=[\omega/(2\pi)].
\end{equation}
Thus \([\omega/(2\pi)]\) must be integral.  At level \(k\in\Nbb_{>0}\)
we use \(\mathcal{L}^k=\mathcal{L}^{\otimes k}\), with curvature \(-ik\omega\).

A compatible polarization is an integrable complex structure \(I\) with
\(\omega(I X,IY)=\omega(X,Y)\) and positive metric
\(g(X,Y)=\omega(X,IY)\).  Write \(T=T^{1,0}M\), \(\bar T=T^{0,1}M\).
The curvature convention on every bundle is
\[
 R^\nabla(X,Y)=[\nabla_X,\nabla_Y]-\nabla_{[X,Y]}.
\]
For the tangent connection write \(R=R^T\) and \(\rho=i\tr R\).
All tensor contractions are complex bilinear unless a Hermitian pairing
is expressly indicated.  The K\"ahler connection preserves \(g,\omega,I\)
and the type splitting.  The induced curvature on the canonical bundle
\(K_M=\det T^*\) is \(F^{K_M}=i\rho\).

The connection \((\nabla^{\mathcal{L}})^{0,1}\) squares to zero because \(\omega\)
has type \((1,1)\), and thus defines the holomorphic line bundle.
For vector fields \(X,Y\), the curvature identity is
\begin{equation}\label{eq:localframe}
 [\nabla_X,\nabla_Y]-\nabla_{[X,Y]}
       =-ik\omega(X,Y)\,\id .
\end{equation}
In particular, if \(Z\in\bar T\), \(X\in T\), and \(s\) is holomorphic,
\[
 \nabla_Z\nabla_Xs
     =\nabla_{\nabla_ZX}s-ik\omega(Z,X)s.
\]

For a function \(f\), use
\begin{equation}\label{eq:hamiltonian}
 \iota_{X_f}\omega=df,\qquad \{f,g\}=X_f(g)=-\omega(X_f,X_g).
\end{equation}
Cartan's formula gives \(\mathcal L_{X_f}\omega=0\) and
\([X_f,X_g]=X_{\{f,g\}}\).  The prequantum operator is
\[
 P_k(f)=f+\frac{i}{k}\nabla_{X_f}.
\]
Indeed, putting \(h=k^{-1}\), its commutator is
\begin{align*}
 [P_k(f),P_k(g)]
 &=ih(X_fg-X_gf)+(ih)^2
       \bigl(\nabla_{[X_f,X_g]}-ik\omega(X_f,X_g)\bigr)\\
 &=2ih\{f,g\}-h^2\nabla_{X_{\{f,g\}}}
       -ih\{f,g\}=ih P_k(\{f,g\}).
\end{align*}
For real \(f\), Hamiltonian invariance of
\(d\mu=\omega^m/m!\) and metric compatibility give
$$\nabla_{X_f}^*=-\nabla_{X_f}$$ on a compact manifold, so \(P_k(f)\)
is symmetric there.  On a noncompact manifold this assertion is initially
on compactly supported smooth sections.  
Let \(I_\sigma\), \(\sigma\in\Tcal\), be a smooth family of compatible
integrable structures.  The underlying \(M,\omega,\mathcal{L},\nabla^{\mathcal{L}}\) remain
fixed, and
\[
 \Hambient^{(k)}=\Tcal\times C^\infty(M,\mathcal{L}^k),\qquad
 \Hcal^{(k)}_\sigma=\ker\nabla^{0,1}_\sigma=H^0(M_\sigma,\mathcal{L}^k).
\]
No compactness assumption is made for the local calculus or the
fiberwise cohomological statements.  A smooth quantum bundle, when
used, is assumed to exist.  For \(L^2\) statements use
\(\Hcal^{(k)}_{\sigma,(2)}=H^0(M_\sigma,\mathcal{L}^k)\cap L^2(M,\mathcal{L}^k)\),
the kernel of the maximal closed \(\dbar_\sigma\) operator.
Its orthogonal projection is \(P=\pi^{(k)}_\sigma\).  The ambient
\(L^2\) metric is induced by the fixed \(h^{\mathcal{L}^k}\) and \(d\mu\).
On noncompact \(M\), smoothness of this projection and the required
operator domains and differentiable pairings are separate hypotheses.
In all projected formulas the quantum space means this \(L^2\)
realization.  On compact \(M\) it is the full, finite-dimensional
\(H^0(M_\sigma,\mathcal{L}^k)\), and constant dimension gives the smooth
bundle by the next lemma.  Positivity on compact \(M\) also gives
eventual higher-cohomology vanishing at large levels; no uniform
statement over a noncompact parameter space is presumed.

\begin{lemma}[Smooth projections]\label{lem:projection}
Assume \(M\) is compact.  On a relatively compact parameter neighbourhood on which the kernel
dimension is constant, \(P\) is smooth.  If
\(\square_\sigma=(\nabla^{0,1}_\sigma)^*\nabla^{0,1}_\sigma\), and
\(\mathcal G_\sigma\) is its inverse on the orthogonal complement of the kernel,
extended by zero on the kernel, then for a real parameter direction
\[
 \nabla^t_VP=-\mathcal G(\nabla^t_V\square)P-P(\nabla^t_V\square)\mathcal G.
\]
\end{lemma}
\begin{proof}
Ellipticity on compact \(M\) gives discrete spectrum and a positive gap
between zero and the next eigenvalue near a fixed parameter.  After
shrinking the neighbourhood the gap persists.  The contour formula
\(P=(2\pi i)^{-1}\int_\gamma(z-\square)^{-1}\,dz\), with \(\gamma\)
a small circle around zero, gives smooth dependence between Sobolev
spaces; elliptic regularity gives it on smooth sections.  Differentiating
\(\square P=0\) and multiplying by \(\mathcal G\) yields
\((1-P)(\nabla^t_VP)=-\mathcal G(\nabla^t_V\square)P\).
Differentiating \(P^2=P\) shows
\(P(\nabla^t_VP)P=(1-P)(\nabla^t_VP)(1-P)=0\).
Taking adjoints supplies the other off-diagonal block.
\end{proof}

The projected, or Berry, connection is
\begin{equation}\label{eq:berry}
 \nabla^B_Vs=P\nabla^t_Vs.
\end{equation}
It is metric-compatible because \(P=P^*\) and \(Ps=s\).
For commuting vector field $V,W$ along $\Tcal$ the relation \(P^2=P\) gives
\begin{equation}\label{eq:berrycurvature}
 F^B(V,W)=P\bigl((\nabla^t_VP)(\nabla^t_WP)
                -(\nabla^t_WP)(\nabla^t_VP)\bigr)P.
\end{equation}
To check this, expand \(P\nabla^t_V(P\nabla^t_Ws)\) and subtract its
\(V,W\) transpose; the second derivatives cancel.  In the remaining
terms use \((1-P)\nabla^t_Ws=(\nabla^t_WP)s\) and
\(P(\nabla^t_VP)P=0\).
Thus a smooth family of orthogonal projections gives a metric
connection; scalar curvature and differential-operator realizability
are additional demands.

\subsection{Holomorphic families and the Chern connection}
\label{subsec:holomorphic-families}
Suppose now that \(\Tcal\) is complex.  We use the characterization of
holomorphic families in Andersen--Gammelgaard~\cite[Definition~2.2 and
Proposition~2.3]{AGcurvature}.  A family is holomorphic when
\(V'[I]=V[I]'\) and \(V''[I]=V[I]''\), where the prime on \(V[I]\)
means its component \(\bar T\to T\).  This condition is equivalent to
integrability of the almost complex structure
\[
 \mathbb I(V,X)=(I_\Tcal V,I_\sigma X)
\quad\hbox{on }\Tcal\times M.
\]
Indeed, the Nijenhuis tensor vanishes on two horizontal or two vertical
fields by the respective integrability assumptions.  On a horizontal
field \(V\) and a vertical field \(X\), its remaining component is
\((I_\Tcal V)[I]X-I_\sigma V[I]X\), which vanishes exactly when the
derivative has the stated type.
The pullback of \(\mathcal{L}\), with trivial
horizontal connection, has curvature \(-i\omega\) of type \((1,1)\)
for this total complex structure.  It is therefore holomorphic.
Where the direct image is locally free and compatible with base
change, it gives the holomorphic structure on \(\Hcal^{(k)}\).
For the following metric statements assume the chosen \(L^2\)
quantum spaces form a holomorphic Hilbert subbundle, with smooth
projection and differentiable pairings as specified above.

The Chern connection of the quantum bundle is characterized intrinsically
by metric compatibility and its given \((0,1)\) part.  In the present
unweighted metric these properties hold for the projected connection:
\begin{equation}\label{eq:chern}
 \nabla^{\rm Ch}=\nabla^B=\pi^{(k)}_\sigma\nabla^t,
 \qquad (\nabla^{\rm Ch})^{0,1}=\dbar_{H^{(k)}} .
\end{equation}
Indeed, orthogonality of the projection and compatibility of \(\nabla^t\)
with the fixed ambient metric give, for a real parameter vector \(V\),
\[
 V\langle s,t\rangle
 =\langle\nabla^B_Vs,t\rangle+\langle s,\nabla^B_Vt\rangle .
\]
The holomorphic subbundle structure identifies its \((0,1)\) part.
The difference of two metric connections is skew-adjoint in real
directions; if its \((0,1)\) part vanishes, so does its \((1,0)\) part.
This proves uniqueness.  Integrability and metric compatibility then
imply that the curvature has type \((1,1)\).
For a weighted metric
\[
 \langle s,t\rangle_{\sigma,\chi}
 =\int_M h^{\mathcal{L}^k}(s,t)e^{\chi_\sigma}d\mu,
\]
the same characterization applies, using the Chern connection of the
weighted ambient metric and its orthogonal projection.  We use the
unweighted metric in all later integration-by-parts formulas.

\subsection{Variation of polarization and the preservation equation}
Differentiating \(I^2=-1\) gives \(V[I]I+IV[I]=0\).  Therefore
\(V[I]\) exchanges \(T\) and \(\bar T\).  Put
\begin{equation}\label{eq:source}
 \mu(V)=\frac i2 V[I]'=\frac i2G(V)\cdot\omega
             \in\Omega^{0,1}(M,T).
\end{equation}
For a moving \((0,1)\) field \(Z_t\) through \(Z\in\bar T\),
differentiating \(I_tZ_t=-iZ_t\) gives
\[
 0=V[I]Z+(I+i)\dot Z=V[I]Z+2i(\dot Z)^{1,0}.
\]
Thus \((\dot Z)^{1,0}=\mu(V)Z\).  Taking \(Z_t\) to have fixed
projection \(Z\) onto \(\bar T\) along \(T\), we obtain
\(Z_t=Z+t\mu(V)Z+O(t^2)\).

\begin{lemma}\label{lem:source}
The source satisfies
\begin{equation}\label{eq:sourceclosed}
 \dbar \mu(V)=0,\qquad
 \omega(Z,\mu(V)W)=\omega(W,\mu(V)Z)\quad(Z,W\in\bar T).
\end{equation}
\end{lemma}
\begin{proof}
Integrability says that the \(T_t\) component of
\([Z_t,W_t]\) vanishes.  Expanding its \(T\) component at first order,
including the movement of the projection, gives
\[
 [Z,\mu(V)W]' +[\mu(V)Z,W]' -\mu(V)[Z,W]=0.
\]
The first two terms are
\(\nabla_Z(\mu(V)W)-\nabla_W(\mu(V)Z)\), because the connection is
torsion-free and preserves type.  This is precisely
\((\dbar \mu(V))(Z,W)\).  Compatibility says
\(\omega(Z_t,W_t)=0\).  Its derivative is
\(\omega(\mu(V)Z,W)+\omega(Z,\mu(V)W)=0\), which gives the second identity.
\end{proof}

A differential correction \(u(V)\) defines
\(\widehat\nabla_V=\nabla^t_V+u(V)\).  It is a Hitchin connection
in the global sense if it preserves \(\Hcal^{(k)}\).
We call it \emph{locally preserving}, or \emph{local Hitchin}, if it
preserves all smooth parameter families of local holomorphic sections.
The intrinsic finite-order results below concern this condition.
Orders and equality of corrections in those results refer to their
actions on holomorphic germs.

\begin{lemma}[Preservation]\label{lem:preserve}
A correction is locally preserving if and only if
\begin{equation}\label{eq:preserve}
 \nabla_Z(u(V)s)=\nabla_{\mu(V)(Z)}s
\end{equation}
for every local holomorphic section \(s\) and every \(Z\in\bar T\).
\end{lemma}
\begin{proof}
In the fixed smooth line bundle,
\(\nabla^{0,1}s=\tfrac12(\nabla s+i\nabla s\circ I)\).
For a smooth family of fibrewise holomorphic sections differentiation gives
\[
 0=\nabla^{0,1}(\nabla^t_Vs)
       +\frac i2(\nabla s)\circ V[I].
\]
Evaluation at \(Z\) yields
\(\nabla_Z\nabla^t_Vs=-\nabla_{\mu(V)Z}s\).
Adding \(\nabla_Zu(V)s\) proves sufficiency.  For necessity,
every holomorphic germ at the given parameter extends locally
to such a family.  Indeed, the vertical \((0,1)\) distribution on
\(\Tcal\times M\) is integrable and its sum with its conjugate
is the complexified vertical tangent bundle.  The smooth
Frobenius--Nirenberg theorem \cite[Theorem~1.3(i)]{Gong}
therefore gives fibrewise holomorphic coordinates varying smoothly
with the parameter.  In a smooth local frame write the fibrewise
operator as \(\dbar+\alpha\).  Since \(\dbar\alpha=0\), the
Dolbeault homotopy on a smaller polydisc gives a smooth family
of solutions of \(\dbar b=\alpha\).  Multiplying the frame by
\(e^{-b}\) makes it fibrewise holomorphic.  Keeping the holomorphic
coefficient of the germ fixed in these coordinates and frame gives
the required extension.
\end{proof}

The same equation tested only on global sections characterizes global
preservation at a fixed level.  Those tests may not determine every
local symbol.  For instance, on \(\mathbb P^1\) with \(\mathcal{L}^k=\Ocal(k)\), the
evaluation map identifies the trivial bundle
\(H^0(\mathbb P^1,\Ocal(k))\otimes\Ocal\) with \(J^k\Ocal(k)\).
The image of these global sections in \(J^{k+1}\Ocal(k)\) therefore
has corank one.  A nonzero smooth local homomorphism from its quotient
to \(\Ocal(k)\), multiplied by a cutoff, defines a global differential
operator annihilating all global sections but not all holomorphic germs.
Its coefficients need not be holomorphic.
Conversely, for any fixed jet order \(N\), sufficiently
large powers of a positive line bundle generate \(N\)-jets, uniformly
in the point on a compact manifold.  This follows by the vanishing of
\(H^1(\mathcal{L}^k\otimes\mathcal I_x^{N+1})\) in the jet-evaluation exact
sequence (or its uniform diagonal version).  Thus testing global
sections recovers the local equations at any fixed bounded order for
large \(k\).  In the connection problem one tests jets of order
\(\max\{1,N\}\) for a correction of order at most \(N\), since the
source has order one.  No assertion with \(N\) growing arbitrarily with
\(k\) follows.

\subsection{Covariant derivatives, symbols, and holomorphic jets}
For an ordered tensor \(X\otimes H\), with \(H\) of rank \(r-1\), set
\begin{equation}\label{eq:covrec}
 \nabla^0s=s,\qquad
 \nabla^r_{X\otimes H}s
 =\nabla_X(\nabla^{r-1}_Hs)-\nabla^{r-1}_{\nabla_XH}s.
\end{equation}
The connection on tensors in this formula is the K\"ahler connection.

The principal symbol of \(\nabla^r_{S_r}\) is \(\Sym S_r\).
Consequently every scalar differential operator on a line bundle has
a unique decomposition
\[
 A=\sum_{r=0}^n\nabla^r_{S_r},\qquad S_r\in S^r(T_\Cbb M).
\]

On holomorphic germs only the \(T\)-symbols are needed.
Any antiholomorphic derivative can be commuted to the right; it
then annihilates the germ, while commutators lower the order.
Equivalently, and without choosing such a normal ordering, use
\begin{equation}\label{eq:jetbundle}
 E_{n,k}=\Hom_{\Ocal_M}(J^n\mathcal{L}^k,\mathcal{L}^k),\qquad
 0\longrightarrow E_{n-1,k}\longrightarrow E_{n,k}
   \longrightarrow S^nT\longrightarrow0.
\end{equation}
The line-bundle factor cancels in the last symbol.
Covariant differentiation defines a smooth isomorphism
\begin{equation}\label{eq:q}
 {\mathcal D}_k:\bigoplus_{r=0}^n S^rT\longrightarrow E_{n,k},
 \qquad {\mathcal D}_k(S_\bullet)s=\sum_{r=0}^n\nabla^r_{S_r}s.
\end{equation}
In a holomorphic frame, arbitrary Taylor polynomials prescribe all
holomorphic jets at a point.  The coefficient of their highest
derivatives proves injectivity of \({\mathcal D}_k\); subtraction of that symbol
proves surjectivity.  This is a local jet argument and does not require
global generation at the particular level \(k\).

At order two the intrinsic definition specializes to
\begin{equation}\label{eq:secondlocal}
 \nabla^2_{X,Y}s=\nabla_X\nabla_Ys-\nabla_{\nabla_XY}s,
 \qquad
 \Delta_Bs=\operatorname{tr}\nabla(B\cdot\nabla s)
          =\nabla_B^2s+\nabla_{\delta B}s.
\end{equation}
The derivative of \(Y\) is essential for tensoriality.  Pure
holomorphic covariant jets of a holomorphic germ are symmetric:
torsion vanishes and both curvatures have no \((2,0)\) part.

We shall also use the full Leibniz rule
\begin{equation}\label{eq:leibniz}
 \nabla^r_{X_1\otimes\cdots\otimes X_r}(fs)
 =\sum_{A\subset\{1,\ldots,r\}}
   (\nabla^{|A|}f)(X_A)
   (\nabla^{r-|A|}s)(X_{A^c}),
\end{equation}
with the induced order of the selected slots.  For \(r=1\) it is the
connection product rule.  To pass from \(r-1\) to \(r\), the outer
derivative differentiates either the function derivative or the
section derivative, giving subsets that contain the new first index
and subsets that do not.  Derivatives of the vector fields cancel
with the second term of \eqref{eq:covrec}.  This proves the formula.

\subsection{The complete curvature commutator}
For a one-form \(\alpha\), contraction in a single slot is
\[
 \alpha\lrcorner(X_1\odot\cdots\odot X_r)
 =\frac1r\sum_{\nu=1}^r\alpha(X_\nu)
      X_1\odot\cdots\widehat X_\nu\cdots\odot X_r.
\]
Here \(\odot\) is the averaged symmetric product.  Thus the sum
over all slots is \(r\,\alpha\lrcorner S_r\); it does not change
the single-contraction convention for the dot notation.
The curvature contraction is
\begin{equation}\label{eq:curvtrace}
 \mathcal C_r(Z;X_1\otimes\cdots\otimes X_r)
 =\sum_{a<b}X_1\otimes\cdots\widehat X_a\cdots
       \otimes R(Z,X_a)X_b\otimes\cdots\otimes X_r.
\end{equation}
Outputs are symmetrized when read as symbols.  In particular
\(\mathcal C_2(Z;X\otimes Y)=R(Z,X)Y\).

Define \(B_1^1(Z;X)=ik\omega(Z,X)\).  For \(r\ge2\) put
\begin{equation}\label{eq:Btop}
 B_1^r(Z;S)=ikr(\iota_Z\omega)\lrcorner S+\mathcal C_r(Z;S).
\end{equation}
For \(2\le j\le r-1\) define, on ordered inputs \(X\otimes H\),
\begin{equation}\label{eq:Brec}
 B_j^r(Z;X\otimes H)
   =(\nabla_XB_{j-1}^{r-1})(Z;H)+X\otimes B_j^{r-1}(Z;H).
\end{equation}
The last term is zero if \(j>r-2\).  The derivative of the bundle map is
\[
 (\nabla_XB)(Z;H)
 =\nabla_X(B(Z;H))-B(\nabla_XZ;H)-B(Z;\nabla_XH).
\]
For the boundary \(B_1^1\), this derivative vanishes because
\(\nabla\omega=0\).  Multilinearity and symmetrization make these
intrinsic maps on \(S^rT\).

\begin{theorem}[Commutation in every rank]\label{thm:commutation}
For \(Z\in\bar T\) and a holomorphic germ \(s\),
\begin{align}
 \nabla_Z\nabla_{S_1}s
   &=\nabla_{\nabla_ZS_1}s-ik\omega(Z,S_1)s,\label{eq:comm1}\\
 \nabla_Z\nabla^r_{S_r}s
   &=\nabla^r_{\nabla_ZS_r}s
      -\sum_{j=1}^{r-1}\nabla^{r-j}_{B_j^r(Z;S_r)}s
       \quad(r\ge2).                         \label{eq:commall}
\end{align}
\end{theorem}
\begin{proof}
For \(X\in T\), the curvature identity and torsion-freeness give
\[
 \nabla_Z\nabla_Xs
 =\nabla_X\nabla_Zs+\nabla_{\nabla_ZX}s
       -\nabla_{\nabla_XZ}s-ik\omega(Z,X)s.
\]
The first and third terms vanish since \(s\) is holomorphic and
\(\nabla_XZ\in\bar T\).  This proves \eqref{eq:comm1}.

Here is the complete rank-two calculation.  Write
\(\nabla^2_{X\otimes Y}s=\nabla_X\nabla_Ys-\nabla_{\nabla_XY}s\).
Using the rank-one identity three times, the first term has derivative
\begin{align*}
 \nabla_Z\nabla_X\nabla_Ys
 &=\nabla^2_{X\otimes\nabla_ZY}s
       +\nabla^2_{\nabla_ZX\otimes Y}s\\
 &\quad+\nabla_{\nabla_X\nabla_ZY}s
       +\nabla_{\nabla_{\nabla_ZX}Y}s
       -\nabla_{\nabla_{\nabla_XZ}Y}s\\
 &\quad-ikX(\omega(Z,Y))s+ik\omega(\nabla_XZ,Y)s\\
 &\quad-ik\omega(Z,Y)\nabla_Xs-ik\omega(Z,X)\nabla_Ys.
\end{align*}
The second term has derivative
\begin{align*}
 \nabla_Z\nabla_{\nabla_XY}s
 &=\nabla_{\nabla_X\nabla_ZY}s
       +\nabla_{\nabla_{\nabla_ZX}Y}s
       -\nabla_{\nabla_{\nabla_XZ}Y}s\\
 &\quad+\nabla_{R(Z,X)Y}s-ik\omega(Z,\nabla_XY)s.
\end{align*}
Subtracting cancels the three displayed nested derivatives.
The remaining scalar coefficient is
\[
 -ik\{X(\omega(Z,Y))-\omega(\nabla_XZ,Y)
                         -\omega(Z,\nabla_XY)\}=0.
\]
The two second-order terms are \(\nabla^2_{\nabla_Z(X\otimes Y)}s\).
The other terms combine into
\[
 -\nabla_{ik(\omega(Z,X)Y+\omega(Z,Y)X)+R(Z,X)Y}s.
\]
This proves rank two.

For the induction it is useful to retain the whole defect.  Set
\(P_H=\nabla^{r-1}_H\) and
\[
 C_{r-1}(Z,H)s=\nabla_ZP_Hs-P_{\nabla_ZH}s.
\]
Expansion of \eqref{eq:covrec}, using the curvature identity on the
line bundle in the outer derivative and on the tensor \(H\) in the
inner derivative, gives
\begin{align}
 C_r(Z,X\otimes H)s
 &=-ik\omega(Z,X)P_Hs-P_{R(Z,X)\cdot H}s \notag\\
 &\quad+\nabla_X(C_{r-1}(Z,H)s)
       -C_{r-1}(Z,\nabla_XH)s
       -C_{r-1}(\nabla_XZ,H)s.             \label{eq:defectrec}
\end{align}
Here \(R(Z,X)\cdot H\) means its action on each tensor slot.
For clarity, the tensor term comes from
\[
 \nabla_X\nabla_ZH-\nabla_Z\nabla_XH
       +\nabla_{\nabla_ZX}H-\nabla_{\nabla_XZ}H
 =-R(Z,X)H.
\]

Insert the induction hypothesis into the last three terms of
\eqref{eq:defectrec}.  When \(\nabla_X\) differentiates
\(\nabla^{r-1-j}_{B_j^{r-1}}s\), formula \eqref{eq:covrec} produces
\(\nabla^{r-j}_{X\otimes B_j^{r-1}}s\) and the covariant derivative
of the coefficient.  The other two defects subtract the derivatives
of \(Z\) and \(H\), leaving exactly \(\nabla_XB_j^{r-1}\).
The terms of rank \(r-1\) consist of all \(r\) contractions with
\(\omega\) and all pairs in \eqref{eq:curvtrace}: the pairs with
first index \(1\) come from \(R(Z,X)\cdot H\), and the other pairs
come from \(X\otimes\mathcal C_{r-1}\).  The lower ranks give
\eqref{eq:Brec}.  No scalar term is introduced beyond rank one,
because the derivative of \(B_1^1\) is zero.  This completes the
induction.
\end{proof}

At ranks three and four these definitions can be inspected directly:
\begin{align*}
 B_2^3(Z;X\otimes Y\otimes W)&=(\nabla_XR)(Z,Y)W,\\
 B_2^4(Z;X\otimes Y\otimes W\otimes U)
  &=(\nabla_XR)(Z,Y)W\otimes U
     +W\otimes(\nabla_XR)(Z,Y)U\\
  &\quad+Y\otimes(\nabla_XR)(Z,W)U
     +X\otimes(\nabla_YR)(Z,W)U,\\
 B_3^4(Z;X\otimes Y\otimes W\otimes U)
  &=(\nabla^2_{X,Y}R)(Z,W)U .
\end{align*}
These are ordered-input formulas followed by symmetrization.
They display the first and second curvature derivatives explicitly.
If \(\nabla R=0\), every \(B_j^r\) with \(j\ge2\) vanishes by
induction.  Without this hypothesis those terms must be retained.

\subsection{The symbol complex in every form degree}
Extend \({\mathcal D}_k\) to \((0,q)\)-forms with values in its bundles, and define
\begin{equation}\label{eq:Ddefinition}
 D_{n,k}={\mathcal D}_k^{-1}\dbar_{E_{n,k}}{\mathcal D}_k:
 \Omega^{0,q}\Bigl(\bigoplus_{r=0}^nS^rT\Bigr)
 \longrightarrow
 \Omega^{0,q+1}\Bigl(\bigoplus_{r=0}^nS^rT\Bigr).
\end{equation}
This is the Dolbeault complex of a holomorphic bundle in a smooth
splitting, so \(D_{n,k}^2=0\).  It is elliptic: the difference from
the diagonal Dolbeault operator is a zero-order bundle map.

For \(n=0\) we have \(D_{0,k}=\dbar\) on scalar forms.
For \(n\ge1\), on zero-forms Theorem~\ref{thm:commutation} gives
\begin{align}
 (D_{n,k} S)_0&=\dbar S_0-ik\omega(\,\cdot\,,S_1),\notag\\
 (D_{n,k} S)_d&=\dbar S_d-\sum_{r=d+1}^n B^r_{r-d}(S_r)
                      \quad(1\le d<n),\label{eq:Dcomponents}\\
 (D_{n,k} S)_n&=\dbar S_n.\notag
\end{align}
In higher form degrees every \(B\)-valued one-form acts by exterior
multiplication, and \(\dbar\) is the usual bundle Dolbeault operator.
For example, on \(S\in\Omega^{0,q}(S^rT)\),
\[
 (B\wedge S)(Z_0,\ldots,Z_q)
 =\sum_{\nu=0}^q(-1)^\nu
 B(Z_\nu;S(Z_0,\ldots,\widehat Z_\nu,\ldots,Z_q)).
\]
Thus \eqref{eq:Ddefinition} extends the symbol differential to every
form degree and proves the complex identity intrinsically.

For \(n\ge1\) let \(\eta_V\) have rank-one component \(\mu(V)\), all
other components zero.  Then
\begin{eqnarray}\label{eq:Dsource}
 D_{n,k}\eta_V & = &0,\nonumber\\
 \text{connection equation: }D_{n,k} S(V)& = &\eta_V,\nonumber\\
 \text{observable equation: }D_{n,k} S & = &0.
\end{eqnarray}
For the first identity, the rank-one component is \(\dbar \mu(V)=0\).
The scalar component evaluated on \(Z,W\) is
\(-ik\{\omega(Z,\mu(V)W)-\omega(W,\mu(V)Z)\}=0\).
These are exactly the two identities of Lemma~\ref{lem:source}.

The first few homogeneous equations make the downward coupling clear:
for an order-three observable,
\[
 \dbar S_3=0,\quad
 \dbar S_2-B_1^3S_3=0,\quad
 \dbar S_1-B_1^2S_2-B_2^3S_3=0,\quad
 \dbar S_0-B_1^1S_1=0.
\]
The term involving \(\nabla R\) contributes to the rank-one equation
even though the top equation is simply holomorphicity.

\subsection{Finite-order existence and smooth choices}
Use \(H^q(E_{n,k})\) for the cohomology of
\eqref{eq:Ddefinition}.  It is the ordinary sheaf cohomology of the
holomorphic differential-operator bundle.

\begin{theorem}[Finite-order obstruction]\label{thm:finite}
Fix \(n\ge1\).  At a fixed \((\sigma,V)\), a locally preserving correction
of order at most \(n\) exists exactly when
\[
 [\eta_V]=0\quad\hbox{in }H^1(E_{n,k}).
\]
If nonempty, its solution space is affine over \(H^0(E_{n,k})\).
A smooth family of such solutions exists locally in parameters if
\(M\) is compact, the source is smooth and exact at every parameter,
and the dimension of \(\ker D_{n,k}\) on zero-forms is locally constant.  Alternatively,
without a compactness assumption,
one may assume a smooth right inverse on the given exact sources.
\end{theorem}
\begin{proof}
By \eqref{eq:Dsource}, the desired correction is exactly a primitive
of \(\eta_V\); two primitives differ by a closed zero-form.
This proves the fiberwise assertions.

For smoothness in the compact case, endow the symbol bundles with smooth Hermitian
metrics and put \(A=D^*D\) on zero-forms.  It is a nonnegative
elliptic operator of order two.  Constant kernel dimension gives
a smooth spectral projection \(P_0\) onto the kernel, by the
contour argument in Lemma~\ref{lem:projection}.  The operator
\(A+P_0\) is invertible, and its inverse is smooth between the
appropriate Sobolev spaces.  In a local trivialization of the smooth
symbol bundles, differentiation gives
\[
 \nabla^t_V(A+P_0)^{-1}
 =-(A+P_0)^{-1}\nabla^t_V(A+P_0)(A+P_0)^{-1}.
\]
Set \(S=(A+P_0)^{-1}D^*\eta_V\).
If \(\eta_V=Dw\), then \(D^*\eta_V=Aw\), whence
\(S=(1-P_0)w\) and \(D S=\eta_V\).
Elliptic regularity makes \(S\) smooth on \(M\), with smooth
parameter dependence.  It is linear in \(V\), so it is a
connection one-form.  On parameter overlaps, a partition of unity
patches the choices because the equation is affine and the
partition functions depend only on the parameter.
When a smooth right inverse is supplied instead, applying it to
\(\eta_V\) gives the same smooth, linear choice and patching argument.
\end{proof}

At order zero the preservation equation is
\((\dbar S_0)(Z)s=\nabla_{\mu(V)Z}s\).  Independence of the value and
first derivative of a holomorphic germ shows that it is solvable
exactly when \(\mu(V)=0\), with \(S_0\) then holomorphic.

Pointwise exactness is not, by itself, sufficient for smooth
parameter-dependent inverses when kernel dimensions jump.
This distinction is needed even though the fiberwise obstruction
is completely cohomological.

\subsection{The finite obstruction as an explicit descending procedure}
The cohomological criterion can be implemented one rank at a
time.  This makes clear both which primitives must be computed
and where new obstructions can appear.
For the homogeneous problem, or for a connection with \(n\ge2\),
choose a holomorphic \(S_n\).  For an order-one connection start instead
by solving \(\dbar S_1=\mu(V)\).  This first step is possible
exactly when \([\mu(V)]=0\).  In both cases the top equation is now solved.
Suppose \(S_n,\ldots,S_{d+1}\) have been chosen and all equations
of ranks greater than \(d\) hold.  Set
\begin{equation}\label{eq:descendingrhs}
 b_d=
 \begin{cases}
   \eta_d+\displaystyle\sum_{r=d+1}^nB^r_{r-d}(S_r),
                    &d\ge1,\\[4pt]
   ik\omega(\,\cdot\,,S_1),&d=0 .
 \end{cases}
\end{equation}
The remaining rank-\(d\) equation is \(\dbar S_d=b_d\).

\begin{lemma}\label{lem:descent}
At every stage just described, \(b_d\) is \(\dbar\)-closed.
A next step exists exactly when its Dolbeault cohomology class
vanishes; the freedom at that step is a holomorphic section
of \(S^dT\).
\end{lemma}
\begin{proof}
Let \(S_{>d}\) denote the tuple of already chosen components.
Then \(R=D S_{>d}-\eta\) has no components of rank greater
than \(d\), and its rank-\(d\) component is \(-b_d\).
Since \(D^2=0\) and \(D\eta=0\), \(DR=0\).
At the highest potentially nonzero rank of \(R\), no
rank-lowering map contributes from above, so the rank-\(d\)
component of \(DR\) is just \(-\dbar b_d\).
This proves closedness.  Solving a closed form as
\(\dbar S_d\) is exactly the vanishing of its Dolbeault
class; the difference of two primitives is holomorphic.
\end{proof}

For example an order-three connection is found by the
four consecutive equations
\begin{align*}
 \dbar S_3&=0,\\
 \dbar S_2&=B_1^3(S_3),\\
 \dbar S_1&=\mu(V)+B_1^2(S_2)+B_2^3(S_3),\\
 \dbar S_0&=ik\omega(\,\cdot\,,S_1).
\end{align*}
The first obstruction is \(\Theta_{3,k}(S_3)\).
After it vanishes and \(S_2\) has been chosen, the next
obstruction is the class of
\(\mu(V)+B_1^2(S_2)+B_2^3(S_3)\) in \(H^1(T)\).
Changing \(S_2\) by a holomorphic tensor changes this
class by the image of \(\Theta_{2,k}\).
The explicit term
\(B_2^3(Z;X\otimes Y\otimes W)=(\nabla_XR)(Z,Y)W\)
shows exactly how the curvature derivative enters this
second obstruction.  Once \(S_1\) is found, the final
scalar class lies in \(H^{0,1}(M)\).
Thus vanishing of the first obstruction alone is
generally not a sufficient finite-order existence test.

The same procedure with \(\eta=0\) classifies finite
observable operators.  If an observable \(f\) is
prescribed in advance, the last equation must hold
with \(S_0=f\), not merely with some scalar primitive.
That constraint explains why the image
\(\Ocal_{N,k}\) can be much smaller than \(C^\infty(M)\).
It also explains why prescribing the scalar datum first
in the infinite-order recursion is a genuinely different
construction.

On compact \(M\), whenever \([b_d]=0\), a definite primitive can be
computed by the Dolbeault Green operator on \(S^dT\).
Writing \(\square_d=\dbar\dbar^*+\dbar^*\dbar\) on
\((0,1)\)-forms and \(\mathsf G_d\) for its Green
operator, one may take
\[
 S_d=\dbar^*\mathsf G_d b_d.
\]
Indeed Hodge decomposition gives
\(b_d=P_{\rm harm}b_d+\dbar\dbar^*\mathsf G_db_d
+\dbar^*\dbar\mathsf G_db_d\).
Exactness kills the harmonic part, and closedness
together with commutation of \(\dbar\) and the Green
operator kills the last term.
This formula gives the \(L^2\)-minimal primitive at
that stage, with the same constant-kernel qualification
for parameter dependence as in Theorem~\ref{thm:finite}.
On noncompact \(M\), this prescription requires a corresponding
Green operator with the stated properties, or a separately supplied
right inverse on the exact sources.

\subsection{Divergence and the first symbol obstruction}
For \(S\in S^rT\), define the single divergence by
\[
 \delta S=\operatorname{tr}(\nabla S).
\]
The trace pairs the derivative covector with one contravariant slot;
it contains no extra factor \(r\).  Extend it to tensor-valued forms
and mixed tensors by taking the same trace and differentiating all
remaining slots covariantly.  If \(R^{S^rT}\) is the induced curvature,
then for \(Z\in\bar T\),
\begin{equation}\label{eq:divall}
 ((\dbar\delta-\delta\dbar)S)(Z)
 =\operatorname{tr}_T\!\bigl(R^{S^rT}(Z,\,\cdot\,)S\bigr)
 =-i(\iota_Z\rho)\lrcorner S+\frac2r\mathcal C_r(Z;S).
\end{equation}
Here the trace pairs the displayed input with the first tensor slot.
To prove the identity, commute the two covariant derivatives before
taking this trace.  Curvature acts on every contravariant slot.
Its action on the traced slot gives the Ricci contraction by K\"ahler
symmetry and \(\rho=i\tr R^T\).  Its action on the other \(r-1\)
slots is the symmetrized curvature insertion; the pair sum
\(\mathcal C_r\) counts each insertion \(r/2\) times.  Consequently
\begin{equation}\label{eq:divtrace}
 \mathcal C_r(S)=\frac r2
   \bigl((\dbar\delta-\delta\dbar)S+i(\iota\rho)\lrcorner S\bigr).
\end{equation}
For \(r=1\), this gives \(\mathcal C_1=0\).

For holomorphic \(S\), \eqref{eq:Btop} thus becomes
\begin{equation}\label{eq:Bcohom}
 B_1^r(S)=\frac r2\dbar(\delta S)
       +ir\bigl(k\iota\omega+\tfrac12\iota\rho\bigr)\lrcorner S.
\end{equation}
This formula concerns the \emph{first lower symbol}.  It does not
remove the lower \(B_j^r\) from the full commutator.

Define
\begin{equation}\label{eq:Theta}
 \Theta_{r,k}:H^0(S^rT)\longrightarrow H^1(S^{r-1}T),
 \qquad \Theta_{r,k}(S)=[B_1^r(S)].
\end{equation}
It is well defined: apply \(D^2=0\) to a tuple with only a
holomorphic rank-\(r\) component and inspect rank \(r-1\).
Formula \eqref{eq:Bcohom} supplies a computable representative.

Suppose a global potential satisfies
\(\rho=\lambda\omega+2i\partial\dbar F\).
On compact K\"ahler \(M\), the \(\partial\dbar\)-lemma supplies
this from \([\rho]=\lambda[\omega]\).  On noncompact \(M\),
the potential identity must be assumed or proved separately;
de Rham proportionality alone does not supply it.
For holomorphic \(S\), contracting the last term with \(S\)
is \(\dbar\)-exact.  Hence
\begin{equation}\label{eq:Thetafano}
 \Theta_{r,k}(S)
 =ir(k+\lambda/2)[(\iota\omega)\lrcorner S].
\end{equation}
At \(k+\lambda/2\ne0\), injectivity reduces to that of the
single contraction map.  This includes the proportional Fano
case.  Proportionality of cohomology classes is not the assertion
that the chosen metric is K\"ahler--Einstein.  Nor does the Fano
condition alone imply injectivity, as \(\mathbb P^1\) below shows.

\begin{proposition}[Uniqueness and flatness]\label{prop:unique}
If \(\Theta_{r,k}\) is injective for \(1\le r\le N\), then
\(H^0(E_{N,k})=H^0(M,\Ocal_M)\), acting by multiplication.
For the connection statements impose the hypotheses fiberwise and
consider locally preserving connections.  Suppose also
\(H^0(M,\Ocal_M)=\Cbb\), as on connected compact \(M\) or in the
Hartogs setting below.  For \(n\ge1\), connections of order at most
\(n\) are unique up to scalar one-forms on \(\Tcal\) under injectivity
through \(n\), and are projectively flat under injectivity through
\(2n-1\).  Without the constancy assumption, the corresponding
differences and curvature are multiplication by holomorphic functions.
At order zero the same conclusions hold without any injectivity
hypothesis.  If injectivity holds for every \(r\ge3\), every
finite-order locally preserving connection has order at most two,
independently of compactness or the space of holomorphic functions.
\end{proposition}
\begin{proof}
Let \(D S=0\), and let \(r>0\) be its highest nonzero rank.
The two highest equations are
\(\dbar S_r=0\) and \(\dbar S_{r-1}=B_1^r(S_r)\).
Thus \(S_r\in\ker\Theta_{r,k}\), a contradiction.
Descending proves that only \(S_0\) remains, and then
\(\dbar S_0=0\).  Conversely every holomorphic \(S_0\) defines
a closed rank-zero tuple.  The extra hypothesis
\(H^0(M,\Ocal_M)=\Cbb\) makes these functions constant.

The difference of two locally preserving connections preserves
holomorphic germs at each parameter, so the first assertion applies
to that difference.  Curvature also preserves holomorphic germs.
Its formula is
\[
 F(V,W)=\nabla^t_Vu(W)-\nabla^t_Wu(V)-u([V,W])+[u(V),u(W)].
\]
At order zero the difference and curvature are already multiplication
operators.  For \(n\ge1\), the commutator of scalar differential operators of orders at most
\(n\) has order at most \(2n-1\): their order-\(2n\) symbols are
the same commutative product and cancel.  Parameter derivatives
have order at most \(n\).  Normal ordering on holomorphic germs
does not increase order.  Thus the curvature is a closed
zero-form in \(E_{2n-1,k}\), and is holomorphic multiplication
under the stated injectivity; it is scalar when
\(H^0(M,\Ocal_M)=\Cbb\).  Finally the same descending argument applies to
\(D S=\eta_V\) above rank two, because the source has rank one.
\end{proof}

\subsection{Solving the order-two equations}
At order two write \(u=\nabla_S^2+\nabla_A+a\).  The equations are
\begin{equation}\label{eq:ordertwoeq}
 \dbar S=0,\qquad
 \dbar A-B_1^2(S)=\mu(V),\qquad
 \dbar a=ik\omega(\,\cdot\,,A).
\end{equation}
The divergence identity gives
\[
 B_1^2(S)=\dbar(\delta S)+\Psi_{2,k}(S),\qquad
 \Psi_{2,k}(S)=i(2k\iota\omega+\iota\rho)\lrcorner S .
\]

\begin{theorem}\label{thm:ordertwo}
If \(H^{0,1}(M)=0\), a locally preserving correction of order at
most two exists at \((\sigma,V)\) if and only if
\([\mu(V)]\in\operatorname{im}\Theta_{2,k}\).
Choose a holomorphic \(S\) with
\(\Theta_{2,k}(S)=-[\mu(V)]\) and a smooth vector field \(Y\) solving
\begin{equation}\label{eq:orderY}
 \dbar Y-\Psi_{2,k}(S)=\mu(V).
\end{equation}
Then \(A=\delta S+Y\), followed by a scalar primitive
\(\dbar a=ik\omega(\,\cdot\,,A)\), gives a solution.
\end{theorem}
\begin{proof}
The middle equation of \eqref{eq:ordertwoeq} proves necessity.
Conversely, for such an \(S\), the form \(\mu(V)+\Psi_{2,k}(S)\)
has zero Dolbeault class by \eqref{eq:Bcohom}, so \(Y\) exists.
The chosen \(A\) solves the first two equations.
Let \(\beta=ik\omega(\,\cdot\,,A)\).
For the tuple \((0,A,S)\), its differential is
\((-\beta,\mu(V),0)\).  Applying \(D\), using \(D^2=0\) and
\(D\eta_V=0\), gives \(\dbar\beta=0\).
The hypothesis \(H^{0,1}(M)=0\) now supplies the existence of \(a\).
The primitive is unique modulo \(H^0(M,\Ocal_M)\).
On compact \(M\), choosing mean zero makes it unique, and smooth
dependence follows from the elliptic Green operator and smooth
choices of \(S,Y\).  Otherwise one needs a smooth choice of
primitives or a right inverse on the given scalar sources.
\end{proof}

Recall the variation tensor \(G(V)\) defined by
\(V[I]'=G(V)\cdot\omega\).  Lemma~\ref{lem:source} proves its
symmetry.  The family is \emph{rigid} if \(\dbar G(V)=0\) for
every \(V\).  Suppose
\[
 \rho=\lambda\omega+2i\partial\dbar F,\qquad
 H^{0,1}(M)=0,\qquad 2k+\lambda\ne0.
\]
An intrinsic rigid solution is
\begin{equation}\label{eq:rigid}
 S=\frac{G(V)}{2(2k+\lambda)},\qquad
 Y=2S\cdot dF,\qquad A=\delta S+Y,
 \qquad \dbar a=ik\omega(\,\cdot\,,A).
\end{equation}
Indeed, \(\dbar S=0\) and the wedge order in \(\partial\dbar F\)
give the tensor identity
\[
 (\iota\partial\dbar F)\lrcorner S=-\dbar(S\cdot dF).
\]
Since \(\mu(V)=-\tfrac i2(\iota\omega)\lrcorner G(V)\), it follows that
\[
 \Psi_{2,k}(S)
 =i(2k+\lambda)(\iota\omega)\lrcorner S
      +2\dbar(S\cdot dF)
 =-\mu(V)+\dbar Y.
\]
Theorem~\ref{thm:ordertwo} completes the construction, and
\(u(V)=\Delta_S+\nabla_Y+a\).

For compact \(M\) and a holomorphic rigid family with Ricci potentials normalized by
\(\int_M F\,d\mu=0\),
the Ricci-potential variation identity gives the familiar scalar
choice \(a=2kV'[F]/(2k+\lambda)\).  Thus
\begin{equation}\label{eq:Andersenconnection}
 \widehat\nabla_V=\nabla^t_V+
 \frac{1}
      {4k+2\lambda}\left(\Delta_{G(V)}+2\nabla_{G(V)\cdot dF}+4kV'[F]\right).
\end{equation}
This is the convention of \cite[Theorem~4.2]{AGcurvature} and the
rigid case of \cite{AR}.  An additive scalar parameter one-form
accounts for the freedom in the primitive.  Projective flatness
still requires a curvature argument or the hypotheses of
Proposition~\ref{prop:unique}.

\subsection{Half-form correction.}
If a metaplectic structure is chosen, let \(\delta_{\rm hf}^2=K_M\).
The corrected line is \(\mathcal{L}^k\otimes\delta_{\rm hf}\), with fiber curvature
\[
 F=-ik\omega+\frac i2\rho .
\]
For a holomorphic rank-two tensor $S$, its first lower symbol satisfies
\[
 B_{1,\delta}^2(S)
   =i(2k\iota\omega-\iota\rho)\lrcorner S+\mathcal C_2(S),
 \qquad
 B_{1,\delta}^2(S)-\dbar\delta S
   =2ik(\iota\omega)\lrcorner S.
\]
This computation explains the cancellation of the Ricci term
at the first lower rank.  For general smooth $S$, the second equality
has the additional term $-\delta(\dbar S)$ on its right, by
\eqref{eq:divtrace}.  There is also a scalar term, which
must not be lost when the line curvature is not parallel.
For any line curvature \(F\), the same rank-two calculation gives
\begin{align*}
 \nabla_Z\nabla^2_{X\otimes Y}s
 &=\nabla^2_{\nabla_Z(X\otimes Y)}s
   +F(Z,X)\nabla_Ys+F(Z,Y)\nabla_Xs\\
 &\quad-\nabla_{R(Z,X)Y}s+(\nabla_XF)(Z,Y)s.
\end{align*}
The last term results from
\(X(F(Z,Y))-F(\nabla_XZ,Y)-F(Z,\nabla_XY)\).
For the half-form line it is
\(\frac i2(\nabla_X\rho)(Z,Y)s\).
Consequently, for holomorphic symmetric \(S\), putting
\(\Delta_S=\nabla_S^2+\nabla_{\delta S}\) yields
\[
 \nabla_Z\Delta_Ss
 =-2ik\nabla_{(\iota_Z\omega)\lrcorner S}s
   +\left(-ik\omega(Z,\delta S)
       -\frac i2\delta(S\cdot\rho)(Z)\right)s .
\]
Here \(S\cdot\rho\) contracts one contravariant slot of \(S\)
with the first slot of \(\rho\), and its divergence differentiates
the remaining covector slot as well.  Thus the expression is
tensorial in \(Z\).
This displays both the vector and scalar terms.
The parameter reference connection is no longer the trivial
connection on a fixed line bundle; its mixed curvature contributes
to the preservation source.  Under the compact hypotheses of
Andersen--Gammelgaard--Lauridsen \cite{AGL}, the appropriate reference
connection, rigidity and \(H^{0,1}(M)=0\) give their half-form
Hitchin connection.  On noncompact \(M\), the displayed local
calculation still applies, but the required global primitives and
their smooth parameter dependence must be supplied separately.
The displayed cancellation is the fiber calculation needed here.
All subsequent unqualified formulas concern \(\mathcal{L}^k\); applying them
to half-forms requires inserting both the changed curvature and
the mixed reference source.

\subsection{Observable classes whose correction terminates}
For fixed \(k,\sigma,N\), define
\[
 \Ocal_{N,k}
 =\{f\in C^\infty(M):\exists\,S_1,\ldots,S_N,\
          D(f,S_1,\ldots,S_N)=0\}.
\]
Thus \(\Ocal_{N,k}\) is the image of \(H^0(E_{N,k})\) under
the scalar component of the covariant splitting.  It is a vector
space, finite dimensional on compact \(M\), and the spaces increase
with \(N\).  In general \(\Ocal_{0,k}=H^0(M,\Ocal_M)\);
this is \(\Cbb\) when all holomorphic functions are constant,
in particular on connected compact \(M\).
A function in \(\Ocal_{N,k}\) has an exact, terminating quantization
\[
 Q_f=f+\sum_{r=1}^N\nabla^r_{S_r}
\]
on holomorphic germs and hence on the global quantum space.
The tuple is not generally unique; its ambiguity is the kernel
of the scalar-component map on \(H^0(E_{N,k})\).

\begin{proposition}[The first-order class]\label{prop:firstobservable}
A smooth function \(f\) has a locally preserving first-order
quantization exactly when \(X_f'\) is holomorphic.  Its unique
first-order correction is
\begin{equation}\label{eq:firstobservable}
 Q_f=f+\frac i k\nabla_{X_f'}.
\end{equation}
For real \(f\) in this class, it is the restriction of \(P_k(f)\)
to holomorphic sections.  It is symmetric for the \(L^2\) metric
on compact \(M\), or on a specified noncompact operator domain
where integration by parts has no boundary contribution.
\end{proposition}
\begin{proof}
The two equations are
\(\dbar S_1=0\) and \(\dbar f=ik\omega(\,\cdot\,,S_1)\).
On \(Z\in\bar T\), the Hamiltonian convention gives
\(\omega(Z,X_f')=-Zf\).  Hence \(S_1=(i/k)X_f'\)
solves the scalar equation.  Nondegeneracy of the pairing between
\(T\) and \(\bar T\) makes this its only solution, and the remaining
equation is \(\dbar X_f'=0\).  On holomorphic sections the
\(X_f''\) derivative vanishes, so \(Q_f=P_k(f)\) there.
The symmetry assertion follows from the prequantum calculation.
\end{proof}

Equivalently,
\[
 X_f'=-i\widetilde g\cdot\dbar f,\qquad
 S_1=k^{-1}\widetilde g\cdot\dbar f,\qquad
 \dbar(\widetilde g\cdot\dbar f)=0.
\]
For real functions it means that the Hamiltonian flow preserves
the complex polarization.  Such real functions form a Poisson
Lie algebra: their Hamiltonian vector fields and their brackets
preserve \(I\).  On this class the exact prequantum commutator
descends to the polarized space.  This conclusion is specific
to this class.

When \(H^{0,1}(M)=0\), every holomorphic vector field \(X\)
has a complex potential, unique modulo \(H^0(M,\Ocal_M)\).  Its contraction
with \(\omega\) is \(\dbar\)-closed since
\(\dbar X=0\) and \(\dbar\omega=0\).
Thus there is the exact description
\[
 0\longrightarrow H^0(M,\Ocal_M)\longrightarrow\Ocal_{1,k}
 \stackrel{f\mapsto X_f'}{\longrightarrow}H^0(T)
 \stackrel{X\mapsto[\omega(\,\cdot\,,X)]}{\longrightarrow}H^{0,1}(M),
\]
with exactness at \(H^0(T)\); if \(H^{0,1}(M)=0\), the middle
map is surjective.  For real potentials the appropriate real
subspace of holomorphic vector fields must still be selected.

At order two the terminating test is equally explicit:
find holomorphic \(S_2\) and a vector field \(S_1\) such that
\[
 \dbar S_1=B_1^2S_2,\qquad
 \dbar f=ik\omega(\,\cdot\,,S_1).
\]
The final equation fixes \(S_1=(i/k)X_f'\); hence
\(f\in\Ocal_{2,k}\) precisely when
\(\dbar((i/k)X_f')=B_1^2S_2\) for a holomorphic \(S_2\).
At higher orders the full system \eqref{eq:Dcomponents}, including
all \(B_j^r\), supplies the analogous finite test.

\subsection{Extension across singular loci}
\label{subsec:singular-extension}
Following Hitchin's use of extension across loci of high
codimension \cite{Hitchin}, the finite-order conclusions extend
to a smooth dense open locus \(j:U\hookrightarrow X\) in a normal
projective compactification \(X\).  The relevant codimension is
that of the whole excluded locus \(Z=X\setminus U\), which may
contain smooth points as well as singularities.
Here the smooth phase space is \(M=U\), which need not be compact;
the local calculus and fiberwise obstruction criteria apply there
under the general hypotheses above.

\begin{proposition}[Hartogs extension of finite-order operators]
\label{prop:hartogs-operators}
Suppose \(X\) is connected and normal, \(\operatorname{codim}_X Z\ge2\),
and \(\mathcal{L}\) is a line bundle on \(X\).  Let
\[
 \mathcal D_{n,k}^X
   =\mathcal{H}om_{\Ocal_X}
       \bigl(\mathcal P_X^n(\mathcal{L}^k),\mathcal{L}^k\bigr),
 \qquad
 \mathcal S_X^{[r]}=(S^rT_X)^{**}=j_*S^rT_U,
\]
where \(\mathcal P_X^n(\mathcal{L}^k)\) is the sheaf of principal parts
and \(T_X=\mathcal{H}om(\Omega_X^1,\Ocal_X)\).
We take these algebraic coherent sheaves and their analytifications.
Then these are coherent reflexive sheaves and
\begin{equation}\label{eq:hartogs-operators}
 \mathcal{L}^k=j_*\mathcal{L}_U^k,\qquad
 \mathcal D_{n,k}^X=j_*E_{n,k}^U,\qquad
 H^0(X,\mathcal S_X^{[r]})=H^0(U,S^rT_U).
\end{equation}
In particular, quantum sections and holomorphic differential
operators extend uniquely, preserving their order, compositions,
and commutators.  If \(X\) is projective, then
\(H^0(U,\Ocal_U)=\Cbb\).
\end{proposition}
\begin{proof}
Normality and codimension two give the Hartogs extension
\(\mathcal{L}^k=j_*\mathcal{L}_U^k\).  Given an operator \(A\) on \(U\) and a local
section \(s\) of \(\mathcal{L}^k\) on \(X\), extend \(A(s|_U)\) by this
identity.  Uniqueness makes the resulting operation linear and
compatible with restriction.  Every iterated commutator of length
\(n+1\) with local holomorphic functions vanishes on \(U\), hence
on \(X\).  The extension therefore has order at most \(n\).
This proves the middle identity and compatibility with the
operator algebra.  Principal parts represent these differential
operators, including at singular points.  Reflexive extension
gives coherence and the assertion for symbols
\cite[Tags~09CQ, 0EBJ, and 0AY6]{Stacks}.
Finally holomorphic functions extend to the connected projective
variety \(X\), where they are constant.
\end{proof}

The principal-symbol filtration yields an injection
\[
 \mathcal D_{r,k}^X/\mathcal D_{r-1,k}^X
       \hookrightarrow\mathcal S_X^{[r]}.
\]
Surjectivity at singular points is not needed.  In particular,
the smooth jet-bundle splitting is used on \(U\), without asserting
that jets or tangent sheaves are vector bundles on all of \(X\).

\begin{corollary}[Finite-order conclusions on a normal compactification]
\label{cor:hartogs-connections}
Assume the hypotheses of Proposition~\ref{prop:hartogs-operators}
with \(X\) projective, and equip \(U\) with its prequantum K\"ahler
data.  If the maps \(\Theta_{r,k}\) on \(U\) are injective for
\(1\le r\le N\), then
\[
 H^0(X,\mathcal D_{N,k}^X)=H^0(U,E_{N,k}^U)=\Cbb.
\]
For locally preserving connections on \(U\) of order at most \(n\ge1\),
uniqueness modulo scalar one-forms holds under injectivity through
\(n\) and projective flatness under injectivity through \(2n-1\).
Injectivity for every \(r\ge3\) reduces every finite-order locally
preserving correction on \(U\) to order at most two.

For a proper flat family \(\pi:\mathcal X\to B\) over a smooth
base, with normal total space and connected normal projective
fibers, let \(\mathcal U\to B\) be the relative smooth open locus
under consideration.  Assume an extended line bundle
\(\mathcal L\) and
\(\operatorname{codim}_{\mathcal X}(\mathcal X\setminus\mathcal U)\ge2\),
with the fiberwise hypotheses above.  Holomorphic heat operators
on \(\mathcal U\) extend uniquely to
\(\mathcal X\).  When \(\pi_*\mathcal L^k\) is locally free,
and its formation commutes with base change, they induce
connections on the quantum bundle of the compact
fibers, with the same scalar ambiguity and projective flatness.
\end{corollary}
\begin{proof}
The descending-symbol proof of Proposition~\ref{prop:unique}
works on \(U\); its last step now uses
\(H^0(U,\Ocal_U)=\Cbb\) from Hartogs.  Differences and curvature
are holomorphic differential operators, so
\eqref{eq:hartogs-operators} extends their scalar identities.
For a local holomorphic vector field \(V\) on \(B\), extend the
\emph{total holomorphic heat operator} \(\mathcal H_V\) on the
normal total space by the same commutator argument.  The identity
\[
 [\mathcal H_V,\pi^*b]=\pi^*(Vb),\qquad b\in\Ocal_B,
\]
and the bound on its vertical order hold by restriction to the
dense open locus.  Local projective lifts still differ by scalars,
so they glue projectively.  One does not extend the inhomogeneous
correction \(u(V)\) as a fiberwise holomorphic operator: it satisfies
\(D_{n,k}S(V)=\eta_V\), not the homogeneous equation.
\end{proof}

For the family hypotheses in the algebraic setting, see
\cite[Tag~00R4]{Stacks} for the miracle flatness criterion and
\cite[Tags~0D2S, 0B5S, and 0D4E]{Stacks} for relative ampleness,
vanishing of higher direct images for sufficiently high powers,
and base change, respectively.

\begin{remark}[Codimension and the obstruction group]
\label{rem:hartogs-depth}
On \(U\), the fiberwise existence criterion remains exactly
\([\eta_V]=0\) in \(H^1(U,E_{n,k}^U)\).  For any coherent
reflexive sheaf \(\mathcal F\) on \(X\), local cohomology gives
\[
 0\longrightarrow H^1(X,\mathcal F)
  \longrightarrow H^1(U,\mathcal F|_U)
  \xrightarrow{\partial} H_Z^2(X,\mathcal F)
  \xrightarrow{\iota} H^2(X,\mathcal F).
\]
A class on \(U\) descends precisely when its image under
\(\partial\) vanishes.  Hence restriction on \(H^1\) is an
isomorphism exactly when \(\iota\) is injective.  A sufficient
condition is that the depth of \(\mathcal F\)
\emph{along \(Z\)} be at least three, meaning that
its local-cohomology sheaves \(\mathcal H_Z^q(\mathcal F)\)
vanish for \(q<3\).  For example, this follows from
codimension at least three when \(\mathcal F\) is locally free
and \(X\) is Cohen--Macaulay; codimension alone does not give it
for an arbitrary reflexive sheaf
\cite[Tags~0AVY and 0A39]{Stacks}.
Thus detecting classes already defined on \(X\) uses only the
initial injection.  The depth condition guarantees descent of all
classes by forcing \(H_Z^2(X,\mathcal F)=0\).  The compact elliptic argument
for smooth choices in Theorem~\ref{thm:finite} is not invoked on
the noncompact locus \(U\).  Smooth parameter-dependent choices
must instead be supplied by a holomorphic heat-operator construction
or by a suitable analytic right inverse.
\end{remark}

\subsection{The characteristic-class obstruction to projective flatness}
We now compute the obstruction in a holomorphic family; this
obstruction concerns any projectively flat connection, independently
of a differential-operator ansatz.
Let \(\pi:\mathcal X\to B\) be a proper smooth holomorphic
submersion of relative complex dimension \(m\), and let
\(\mathcal L\) be a holomorphic line bundle.  Suppose
\(R^j\pi_*\mathcal L^k=0\) for \(j>0\), and
\(E_k=\pi_*\mathcal L^k\) has positive rank.
Grothendieck--Riemann--Roch, in relative form, states
\begin{equation}\label{eq:GRR}
 \operatorname{ch}(E_k)
  =\pi_*\!\left(e^{kc}\operatorname{Td}(T_\pi)\right)
  =\sum_{d\ge0}R_d,\qquad c=c_1(\mathcal L),
\end{equation}
where \(R_d\in H^{2d}(B,\mathbb Q)\) and \(R_0=r=\rank E_k\).
Indeed, the absolute formula has a factor \(\operatorname{Td}(TB)\)
on both sides; the tangent sequence and the projection formula
cancel it.  The higher-direct-image assumption replaces the
alternating \(K\)-theory direct image by the actual bundle \(E_k\).

\begin{proposition}\label{prop:GRR}
If \(E_k\) admits a projectively flat connection, then
\begin{equation}\label{eq:GRRrelations}
 d!\,r^{d-1}R_d=R_1^d\quad(d\ge1).
\end{equation}
In particular \(2r\,\operatorname{ch}_2(E_k)-c_1(E_k)^2=0\).
Equivalently \((r-1)c_1(E_k)^2-2r c_2(E_k)=0\).
\end{proposition}
\begin{proof}
A projectively flat connection has curvature \(F=\beta\,\id\).
Bianchi's identity gives \(d\beta=0\).
Chern--Weil theory then gives
\(\operatorname{ch}(E_k)=r\exp(b)\), where
\(b=[i\beta/(2\pi)]\).  Thus \(R_d=rb^d/d!\) and
\(R_1=rb\), proving \eqref{eq:GRRrelations}.
The last equality follows from
\(\operatorname{ch}_2=\tfrac12(c_1^2-2c_2)\).
\end{proof}

\section{Infinite-order constructions for connections and observables}
\label{sec:infinite}

The formal complexes, homotopy and coefficientwise recursions in
this section do not require compactness.  Statements about actual
projected operators additionally use the \(L^2\) setup and the
integration-by-parts hypotheses specified below.  For numerical
infinite sums we distinguish convergence of the action on sections
from convergence of the scalar symbol after integration by parts.

\subsection{Completion and the two parts of the differential}
At a fixed polarization define
\[
 \Scal^q
 =\Omega^{0,q}\!\left(M,\bigoplus_{r\ge0}S^rT\right)[[\h]].
\]
An element is a formal series \(S=\sum_{p\ge0}\h^pS^{[p]}\);
each coefficient has finite tensor-rank support.
This condition makes every subsequent algebraic operation finite
at a fixed power of \(\h\).  The completed space is not the
unrestricted product over both rank and power.

The symbol differentials for finite cutoffs agree on overlaps.
Separate their level dependence as
\begin{equation}\label{eq:DK}
 D_\h=-i\h^{-1}\Omega+K,\qquad
 \Omega S_r=r(\iota\omega)\lrcorner S_r,\qquad
 K=\dbar-\Rcal .
\end{equation}
The map \(\Omega\) lowers rank by one and raises form degree by one.
The map \(\Rcal\) is the full curvature cascade:
its first lower-rank component is \(\mathcal C_r\), and its
remaining components are \(B_j^r\), \(j\ge2\).
It has no scalar output and is zero on ranks zero and one.
The derivative term \(\dbar\) preserves rank.
The codomain of \(D_\h\) is allowed a single power \(\h^{-1}\).

\begin{lemma}\label{lem:anticommute}
One has
\[
 \Omega^2=0,\qquad \Omega K+K\Omega=0,\qquad K^2=0.
\]
\end{lemma}
\begin{proof}
At each finite rank cutoff, \(D_{n,k}^2=0\) for every positive
integer \(k\).  Its expression is the polynomial
\[
 -k^2\Omega^2-ik(\Omega K+K\Omega)+K^2.
\]
A polynomial with values in linear differential operators which
vanishes at all positive integers has every coefficient zero:
evaluate it on arbitrary compactly supported test sections in a
chart, then at an arbitrary point and component.
This gives the three identities at the cutoff; compatibility
extends them coefficientwise to \(\Scal^\bullet\).
\end{proof}

\subsection{The contracting homotopy, with its full calculation}
Let \(b_\omega:T\to\bar T^*\) be the isomorphism
\(b_\omega(X)=\omega(\,\cdot\,,X)\).  Exterior multiplication by
\(b_\omega(X)\), together with contraction in a symmetric slot,
defines \(\Omega\).  In particular
\[
 \Omega(X_1\odot\cdots\odot X_r)
   =\sum_{\nu=1}^r b_\omega(X_\nu)\otimes
      X_1\odot\cdots\widehat X_\nu\cdots\odot X_r.
\]
On forms the new exterior factor is placed first.  Define the reverse
contraction on decomposable tensors by
\begin{equation}\label{eq:homotopy}
\begin{aligned}
 J\bigl((\alpha_1\wedge\cdots\wedge\alpha_q)\otimes S_r\bigr)
 &=\sum_{\nu=1}^q(-1)^{\nu-1}
   (\alpha_1\wedge\cdots\widehat\alpha_\nu\cdots\wedge\alpha_q)
        \otimes\bigl(b_\omega^{-1}(\alpha_\nu)\odot S_r\bigr),\\
 H&=\frac{J}{r+q}\quad(r+q>0),\qquad H=0\quad(r=q=0).
\end{aligned}
\end{equation}
All the operations are bundle maps, so \(H\) is globally defined.
In \(\Omega J+J\Omega\), terms acting on different exterior and
symmetric factors cancel by the alternating signs.  Contracting a
factor just inserted returns that factor.  There are \(q\) exterior
and \(r\) symmetric factors, hence
\(\Omega J+J\Omega=(r+q)\id\).  Since \(\Omega\) preserves total degree,
\begin{equation}\label{eq:homotopyid}
 \Omega H+H\Omega=\id-\pi_0,
\end{equation}
where \(\pi_0\) projects onto scalar zero-forms.

\begin{lemma}\label{lem:Koszul}
Every \(\Omega\)-closed one-form \(b\) has the primitive \(Hb\).
It is the unique zero-form primitive with zero scalar component.
\end{lemma}
\begin{proof}
Its form degree is positive, so \(\pi_0b=0\).  Equation
\eqref{eq:homotopyid} and \(\Omega b=0\) give \(\Omega Hb=b\).
If \(\Omega F=0\) on a zero-form, every single-slot contraction
of its positive-rank part vanishes, because \(b_\omega\) is an
isomorphism.  A symmetric tensor whose contractions all vanish is
zero.  Thus \(F\) is scalar.  This proves uniqueness
after prescribing that scalar to be zero.
\end{proof}

This homotopy is pointwise algebra, not an inverse of a
Dolbeault Laplacian.  Its use introduces no global cohomology
condition.  That is the reason the following formal construction
can exist when every bounded-order construction is obstructed.

\subsection{A normalized recursion for both problems}
Let \(\eta=0\) for the observable problem or \(\eta(V)=\eta_V\)
for the connection problem.  Lemma~\ref{lem:source} gives
\(\Omega\eta=K\eta=0\).
Prescribe an arbitrary scalar formal series
\(a(\h)=\sum_{p\ge0}\h^pa_p\); in the connection problem its
coefficients are parameter one-forms with values in functions.

\begin{theorem}[Formal existence and uniqueness]\label{thm:formal}
There is a unique solution \(S\), in \(\Scal^0\) for observables
and in \(T_\sigma^*\Tcal\otimes\Scal^0\) for connections, such that
\[
 D_\h S=\eta,\qquad \pi_0S=a.
\]
For connections we evaluate on \(V\) throughout.  The solution is given by
\begin{equation}\label{eq:recursion}
 S^{[0]}=a_0,\qquad
 S^{[p+1]}=a_{p+1}
       -iH\bigl(K S^{[p]}-\mathbf1_{p=0}\eta\bigr).
\end{equation}
For observables \(S^{[p]}\) has rank at most \(p\).
For connections it has rank at most \(p+1\) for \(p\ge1\).
Every coefficient is a finite differential expression in the
specified data.
\end{theorem}
\begin{proof}
The coefficient of \(\h^{-1}\) in the equation is
\(\Omega S^{[0]}=0\), so the prescribed scalar makes
\(S^{[0]}=a_0\).  The coefficient of \(\h^p\) is
\[
 \Omega S^{[p+1]}
 =-i\bigl(K S^{[p]}-\mathbf1_{p=0}\eta\bigr).
\]
At \(p=0\), its right side is \(\Omega\)-closed since
\(\Omega Ka_0=-K\Omega a_0=0\) and \(\Omega\eta=0\).
At \(p\ge1\), the preceding equation and
Lemma~\ref{lem:anticommute} give
\begin{align*}
 \Omega K S^{[p]}
 &=-K\Omega S^{[p]}\\
 &=iK\bigl(K S^{[p-1]}-\mathbf1_{p=1}\eta\bigr)=0.
\end{align*}
Lemma~\ref{lem:Koszul} supplies the unique positive-rank
primitive, exactly the second term of \eqref{eq:recursion}.
Adding the prescribed scalar completes the induction.
The same argument applied to a difference proves uniqueness.

The operator \(K\) does not increase rank and \(H\) increases
it by one.  Starting with a scalar, induction proves the
observable bound.  The single extra rank-one source contributes
rank two at \(p=1\), and then at most one new rank at each step,
proving the connection bound.  On each finite rank the maps
in \(K\) contain one derivative of the input or a finite
collection of curvature contractions.  Thus finitely many
iterations give a finite differential expression.
\end{proof}

Writing \(T_0=-iHK\), the formula can also be expanded as
\begin{equation}\label{eq:iteration}
 S^{[p]}=\sum_{j=0}^p T_0^{\,p-j}a_j
             +\mathbf1_{p\ge1}T_0^{\,p-1}iH\eta .
\end{equation}
Here a scalar is included as a rank-zero tuple before applying
\(T_0\).  For the first two positive powers this gives
\[
 S^{[1]}=a_1-iH\dbar a_0+iH\eta,\qquad
 S^{[2]}=a_2-iH\dbar a_1-HKH\dbar a_0+HKH\eta.
\]
For \(N\ge1\), a direct coefficient cancellation yields
\begin{equation}\label{eq:residual}
 D_\h\left(\sum_{p=0}^N\h^pS^{[p]}\right)-\eta
 =\h^NK S^{[N]}.
\end{equation}
The powers below \(N\) cancel by the defining recursion, and
the \(\Omega\) term from a nonexistent \(S^{[N+1]}\) is precisely
what is missing at the last order.

Denote the observable solution for \(a=f\), \(\eta=0\), by
\(S_f\).  It is linear in \(f\), sends \(1\) to the constant
tuple \(1\), and satisfies \(S_{r,f}=O(\h^r)\).
For connections \(S_r=O(\h^{r-1})\) for \(r\ge2\) and
\(S_1=O(\h)\).  Any finite-rank solution which has an expansion
in this completion and the same scalar symbol equals the
formal solution by uniqueness.  In particular the finite
solutions in Section~\ref{sec:finite} are recovered whenever
the hierarchy terminates.

\subsection{Low-order coefficients, including the first curvature term}
For an observable with scalar \(f\), the rank-zero equation determines
the full rank-one symbol:
\begin{equation}\label{eq:firstsymbols}
 S_{1,f}=i\h X_f'=\h\widetilde g\cdot\dbar f.
\end{equation}
The leading rank-two coefficient is
\begin{equation}\label{eq:secondobs}
 U:=S_{2,f}^{[2]}=\frac12\widetilde g^{\otimes2}\cdot\bar\nabla^{\,2}f.
\end{equation}
The factor \(1/2\) comes from the two contractions in
\(\Omega_2U=2(\iota\omega)\lrcorner U\); substitution in
\(-i\Omega_2U+\dbar S_1^{[1]}=0\) verifies it.  The tensor is
symmetric because pure antiholomorphic scalar covariant jets are
symmetric in the K\"ahler setting.

At power three the two positive-rank terms are
\begin{align}
 S_{3,f}^{[3]}&=\frac16\widetilde g^{\otimes3}\cdot\bar\nabla^{\,3}f,
                                      \label{eq:thirdobs}\\
 S_{2,f}^{[3]}&=iH\mathcal C_2(U)
   =-\frac12\Sym\bigl(\widetilde g\cdot\mathcal C_2(U)\bigr).
                                      \label{eq:thirdcurv}
\end{align}
In the last expression the inverse metric raises the \((0,1)\)
form slot, and \(\Sym\) averages the resulting two vector slots.
The two terms arise from the \(\dbar\) and curvature branches of
\(-iH(\dbar-\Rcal)\), respectively.  More generally,
\[
 S_{p,f}^{[p]}=\frac1{p!}\widetilde g^{\otimes p}\cdot\bar\nabla^{\,p}f.
\]
Only the \(\dbar\) branch reaches maximal rank, and each homotopy
divides by the new rank.  If the metric is flat, all curvature
branches vanish and the complete formula is
\begin{equation}\label{eq:flatformal}
 S_{r,f}=\frac{\h^r}{r!}\widetilde g^{\otimes r}\cdot\bar\nabla^{\,r}f.
\end{equation}
For a connection with \(a_0=0\), its initial rank-two coefficient is
\[
 C=iH\eta_V=-\frac12\Sym(\widetilde g\cdot\mu(V))=\frac14G(V).
\]
Here again the inverse metric raises the form slot.  This agrees
with the leading coefficient of \eqref{eq:rigid}; the same recursion
supplies all remaining coefficients.

\subsection{Exact projection by integration by parts}
Throughout the paper, the integration-by-parts hypothesis for an
actual projected operator on a noncompact manifold is understood
in the sense of Lemma~\ref{lem:ibp}.  In particular, for each input
the identities must hold for all test sections in a dense linear
subspace of the holomorphic \(L^2\) space.

In the \(L^2\) quantum realization, define
\(T^{(k)}_b=\pi^{(k)}_\sigma b\pi^{(k)}_\sigma|_{\Hcal^{(k)}_{\sigma,(2)}}\),
on the domain where multiplication by \(b\) takes values in \(L^2\).
Let \(\delta^rS_r\) mean \(r\) successive divergences, with
the single-divergence normalization used above.

\begin{lemma}\label{lem:ibp}
Fix a smooth symmetric tensor \(S_r\) and a section \(s\) in the
chosen quantum domain \(\mathcal D\subseteq\Hcal^{(k)}_{\sigma,(2)}\).
If \(M\) is noncompact, assume that \(\nabla^r_{S_r}s\) and
\((\delta^r S_r)s\) belong to \(L^2\) and that there is a dense
linear subspace of \(\Hcal^{(k)}_{\sigma,(2)}\) such that, for every
test section \(t\) in this subspace, all pairings in the \(r\)
successive integrations by parts below are integrable and all
boundary terms at infinity vanish.  Then
\begin{equation}\label{eq:ibp}
 \pi^{(k)}_\sigma\nabla^r_{S_r}s=T^{(k)}_{(-1)^r\delta^rS_r}s.
\end{equation}
\end{lemma}
\begin{proof}
Write \(S=S_r\) and take \(t\) in the indicated test space, or any
holomorphic section if \(M\) is compact.  For this calculation write
the Hermitian pairing linearly in its first entry.
For \(X\in T\),
\[
 Xh(s,t)=h(\nabla_Xs,t)+h(s,\nabla_{\bar X}t)
        =h(\nabla_Xs,t).
\]
At rank \(r\), define \(W\in T\) by its pairing with a covector:
\[
 \alpha(W)=h\bigl(\nabla^{r-1}_{\alpha\lrcorner S}s,t\bigr),
                      \qquad \alpha\in T^*.
\]
Metric compatibility and the connection on covariant tensor
slots give
\[
 \divg W
 =h(\nabla^{r-1}_{\delta S}s,t)+h(\nabla^r_Ss,t).
\]
The derivatives of the tensor basis in the second term are
exactly the covariant-jet corrections in \eqref{eq:covrec}.
Since the K\"ahler volume is parallel, Stokes' theorem makes its
integral zero on compact \(M\).  In the noncompact case this is
exactly the assumed vanishing of the boundary term.
Thus
\(\langle\nabla^r_Ss,t\rangle
 =-\langle\nabla^{r-1}_{\delta S}s,t\rangle\).
Iterating \(r\) times gives
\[
 \langle\nabla^r_Ss,t\rangle
   =(-1)^r\langle(\delta^r S)s,t\rangle .
\]
Both sides are continuous in \(t\) for the \(L^2\) norm, so density
gives equality against the whole quantum space.  Orthogonal
projection proves \eqref{eq:ibp}.  Only the test section had to
be holomorphic.  For a smooth input \(s\) satisfying the same
domain conditions the projected expression is still
\((-1)^r\pi^{(k)}_\sigma((\delta^r S)s)\).
No derivatives have been commuted, so no extra curvature terms arise.
\end{proof}

It follows coefficientwise that the projected symbols are
\begin{equation}\label{eq:projectedsymbol}
 \mathcal P S=\sum_{r\ge0}(-1)^r\delta^rS_r,\qquad
 b_f=E(\h)f:=\mathcal P S_f,\qquad b_u(V)=\mathcal P S(V).
\end{equation}
At every power only finitely many ranks occur.
These coefficientwise scalar expressions are defined on any
\(M\), independently of the existence of an \(L^2\) projection;
Lemma~\ref{lem:ibp} supplies their operator interpretation when its
hypotheses hold.
From \eqref{eq:firstsymbols},
\[
 E(\h)=\id-\h\Dc+\h^2E_2+\h^3E_3+\cdots,\qquad
 \Dc=\delta(\widetilde g\cdot\dbar)=-\tfrac12\Delta,\qquad E(1)=1,
\]
where the first coefficients have the explicit covariant forms
\[
 E_2f=\delta^2U,\qquad
 E_3f=\delta^2(S_{2,f}^{[3]})-\delta^3(S_{3,f}^{[3]}).
\]
Each is a differential operator; the observable coefficients
have order at most \(2p\) at power \(p\).
This follows because each recursive step differentiates the
input at most once, giving at most \(p\) derivatives before
projection, and rank is at most \(p\).
Derivatives of metric and curvature coefficients do not
increase the differential order on \(f\).
On a flat metric,
\begin{equation}\label{eq:backwardheat}
 E(\h)f=\sum_{p\ge0}\frac{(-\h)^p}{p!}\Dc^pf
            =\exp(-\h\Dc)f
\end{equation}
as a formal identity.  On a compact flat manifold \(\Dc\) has
nonpositive spectrum, so positive \(\h\) gives a backward
heat expansion.

There is a unique formal inverse
\(E^{-1}=\id+\sum_{p\ge1}\h^pF_p\):
comparison of the coefficient of \(\h^N\) in \(E^{-1}E=\id\)
gives
\[
 F_N=-E_N-\sum_{j=1}^{N-1}F_jE_{N-j}.
\]
This is a statement about composition of differential operators.
It does not assert convergence or boundedness of the inverse
on smooth functions.

At fixed \(k\), when the quantum space is finite dimensional
(in particular on compact \(M\)), its endomorphisms do not determine
a unique symbol in an infinite-dimensional admissible symbol class:
the symbol map has finite-dimensional target.  On compact \(M\)
one may take all of \(C^\infty(M)\) as this class.
Formula \eqref{eq:ibp} supplies a specified
symbol, not a proof of uniqueness.  Uniqueness of a complete
asymptotic expansion over all large levels will be proved
separately in Section~\ref{sec:analytic}.

\subsection{Naturality of the normalized symbol construction}
\label{s2v16:naturality}

The normalization in Theorem~\ref{thm:formal} is intrinsic: it
prescribes the scalar component and uses the algebraic homotopy
\eqref{eq:homotopy}.  In particular it makes no choice of a
coordinate chart, a primitive on parameter space, or an initial
complex structure.  We record its precise functoriality.

Let
\(\Phi:(M_\sigma,\omega_\sigma,I_\sigma)
\longrightarrow(M_\tau,\omega_\tau,I_\tau)\)
be a K\"ahler isomorphism, so
\(\Phi^*\omega_\tau=\omega_\sigma\) and
\(d\Phi\circ I_\sigma=I_\tau\circ d\Phi\).
Write \(\Phi_\sharp\) for its induced map on tangent tensors
and differential forms, with scalar action
\[
 \alpha_\Phi f=f\circ\Phi^{-1}.
\]
These maps preserve tensor rank, form degree, and formal power.
When line-bundle operators are considered, assume also a
Hermitian isomorphism \(\widetilde\Phi:\mathcal{L}_\sigma\to \mathcal{L}_\tau\)
covering \(\Phi\) and preserving the prequantum connections.
Its action on sections of \(\mathcal{L}^k\) is denoted
\(\mathcal U_\Phi^{(k)}\).

\begin{theorem}[Naturality of all normalized formal coefficients]
\label{s2v16:formal-naturality}
For the above K\"ahler isomorphism one has
\begin{gather}
 \Omega_\tau\Phi_\sharp=\Phi_\sharp\Omega_\sigma,
 \qquad H_\tau\Phi_\sharp=\Phi_\sharp H_\sigma,
 \qquad K_\tau\Phi_\sharp=\Phi_\sharp K_\sigma,
 \label{s2v16:eq-algebra-naturality}\\
 D_{\tau,\h}\Phi_\sharp=\Phi_\sharp D_{\sigma,\h},
 \qquad \delta_\tau\Phi_\sharp=\Phi_\sharp\delta_\sigma,
 \qquad \mathcal P_\tau\Phi_\sharp
                 =\alpha_\Phi\mathcal P_\sigma.
 \label{s2v16:eq-projection-naturality}
\end{gather}
Let \(S_\sigma(a,\eta)\) denote the unique normalized solution
of Theorem~\ref{thm:formal}, for \(\eta=0\) or a connection
source as in that theorem, and scalar formal series \(a\).
The target source is its tensor transform.  Then
\begin{equation}\label{s2v16:eq-tuple-naturality}
 \Phi_\sharp S_\sigma(a,\eta)
     =S_\tau(\alpha_\Phi a,\Phi_\sharp\eta).
\end{equation}
In particular the projected observable transform and its formal
inverse satisfy
\begin{equation}\label{s2v16:eq-E-naturality}
 E_\tau\alpha_\Phi=\alpha_\Phi E_\sigma,
 \qquad
 E_\tau^{-1}\alpha_\Phi=\alpha_\Phi E_\sigma^{-1}.
\end{equation}
The prescribed-projected-symbol construction of
Proposition~\ref{prop:prescribedprojected} is natural when both
its source and its prescribed symbol are transformed.
No compactness, convergence, or quantum-space dimension assumption
is needed for these formal statements.
\end{theorem}
\begin{proof}
The metric \(g_\sigma=\omega_\sigma(\,\cdot\,,I_\sigma\,\cdot\,)\)
is carried to \(g_\tau\).  Pulling the target Levi--Civita
connection back by \(\Phi\) gives a torsion-free connection
compatible with \(g_\sigma\); uniqueness of the Levi--Civita
connection therefore gives
\[
 \Phi_\sharp(\nabla^\sigma_X S)
       =\nabla^\tau_{\Phi_*X}(\Phi_\sharp S)
\]
for every tangent tensor or differential form \(S\).
Preservation of complex type gives the corresponding identity
for \(\dbar\).  Applying the same connection identity twice
and subtracting the bracket term gives
\[
 \Phi_*\bigl(R_\sigma(X,Y)Z\bigr)
       =R_\tau(\Phi_*X,\Phi_*Y)\Phi_*Z.
\]
Iterating covariant differentiation gives the identity for
every covariant derivative of curvature as well.

Symmetrization, exterior multiplication, and contraction of a
covector against a vector commute with \(\Phi_\sharp\).
The symplectic-form identity consequently intertwines
\(\Omega\) and the first curvature term \(\mathcal C_r\).
It intertwines every \(B_j^r\): the base terms use only
\(\omega\), \(R\), and the preceding contractions; the
recursive terms use covariant differentiation, tensor product,
and symmetrization, all of which have just been intertwined.
Induction on the recursion for \(B_j^r\) proves the assertion,
including all derivatives of tangent curvature.  Removing the
level-dependent symplectic term gives the same identity for
\(\Rcal\), and therefore for \(K=\dbar-\Rcal\).

The bundle map \(b_\omega\) obeys
\[
 b_{\omega_\tau}(\Phi_*X)
       =\Phi_\sharp\bigl(b_{\omega_\sigma}(X)\bigr).
\]
Its inverse is intertwined too.  Every summand defining
\(J\) in \eqref{eq:homotopy} therefore commutes with
\(\Phi_\sharp\).  Since \(\Phi_\sharp\) preserves \(r+q\)
and the scalar zero-form subspace, division by \(r+q\),
including the stipulated zero value at \(r=q=0\), proves
the identity for \(H\).  This establishes
\eqref{s2v16:eq-algebra-naturality} and, using
\eqref{eq:DK}, the identity for \(D_\h\).

For completeness, apply \(\Phi_\sharp\) directly to the
recursion.  Its initial term becomes \(\alpha_\Phi a_0\).
If the coefficient of order \(p\) is already intertwined,
then
\begin{align*}
 \Phi_\sharp S_\sigma^{[p+1]}
 &=\alpha_\Phi a_{p+1}
   -iH_\tau\bigl(K_\tau\Phi_\sharp S_\sigma^{[p]}
                   -\mathbf1_{p=0}\Phi_\sharp\eta\bigr)\\
 &=S_\tau(\alpha_\Phi a,\Phi_\sharp\eta)^{[p+1]}.
\end{align*}
This proves \eqref{s2v16:eq-tuple-naturality} by induction.
Equivalently it follows by transforming the equation and its
scalar normalization and applying uniqueness.  Finite rank
support at each formal power is preserved, so this argument
takes place in exactly the completion used above.

The single divergence is the contraction of one covariant
derivative slot with one contravariant tensor slot.  The
connection and contraction identities prove
\(\delta_\tau\Phi_\sharp=\Phi_\sharp\delta_\sigma\), and
iteration proves it for every successive divergence.
Summing the finitely many ranks in each coefficient of
\eqref{eq:projectedsymbol} proves the identity for
\(\mathcal P\).  With \(\eta=0\), applying this identity
to \eqref{s2v16:eq-tuple-naturality} gives the first identity
in \eqref{s2v16:eq-E-naturality}.  Multiplying on the left
by \(E_\tau^{-1}\) and on the right by \(E_\sigma^{-1}\)
gives the second.

Finally \(b^\eta=\mathcal P S(0,\eta)\) transforms to
\(\alpha_\Phi b^\eta\).  Thus
\(a=E^{-1}(b-b^\eta)\) transforms to
\(\alpha_\Phi a\) when \(b\) and \(\eta\) are
transformed.  Applying \eqref{s2v16:eq-tuple-naturality}
proves the last assertion.
\end{proof}

The same argument also intertwines the ambient finite-order
operators.  Preservation of the prequantum connection gives
\[
 \mathcal U_\Phi^{(k)}\nabla^{\sigma,\mathcal{L}^k}_X
     =\nabla^{\tau,\mathcal{L}^k}_{\Phi_*X}\mathcal U_\Phi^{(k)}.
\]
Induction using the covariant-jet normalization
\eqref{eq:covrec}, including the derivative of the tangent
tensor in its second term, gives for every finite tuple
\begin{equation}\label{s2v16:eq-q-naturality}
 \mathcal U_\Phi^{(k)}{\mathcal D}_{\sigma,k}(S)
      ={\mathcal D}_{\tau,k}(\Phi_\sharp S)\mathcal U_\Phi^{(k)}.
\end{equation}
This also holds coefficientwise for formal tuples.  It does
not require a numerical sum of an infinite-order ambient
operator.

\begin{corollary}[Naturality for an equivariant family]
\label{s2v16:family-naturality}
Suppose a group acts on the parameter space and on a fixed
symplectic manifold by parameter-independent symplectomorphisms
\(F_g\), with
\((F_g)_*I_\sigma=I_{g\sigma}\).  Set
\(\alpha_g f=f\circ F_g^{-1}\).
Then all the identities of
Theorem~\ref{s2v16:formal-naturality} hold from the fibre
at \(\sigma\) to the fibre at \(g\sigma\).
The connection source satisfies
\[
 (F_g)_\sharp\eta_{\sigma,V}
       =\eta_{g\sigma,dg(V)}.
\]
Consequently normalized connection tuples are natural
whenever their prescribed scalar one-form \(a\) satisfies
\(a_{g\sigma}(dg(V))=\alpha_g a_\sigma(V)\).
\end{corollary}
\begin{proof}
Each \(F_g\) is the K\"ahler isomorphism in the theorem.
Differentiate the equivariance identity for \(I\) in the
parameter direction \(V\).  Since \(F_g\) is independent
of that parameter, it gives
\[
 (F_g)_\sharp\bigl(V[I]\bigr)
        =dg(V)[I].
\]
Taking the component from \(\bar T\) to \(T\) and
multiplying by \(i/2\) intertwines \(\mu(V)\), and
therefore \(\eta_V=(0,\mu(V),0,\ldots)\).
The source and scalar data now satisfy precisely the
hypotheses of \eqref{s2v16:eq-tuple-naturality}.
\end{proof}

This corollary concerns the fibrewise correction and its
specified scalar normalization.  Naturality of a total
parameter-space connection also requires naturality of its
chosen reference connection.  In particular no assertion about
a parameter-dependent gauge of that reference is implicit here.

\subsection{Prescribing the projected symbol and recovering the Chern connection}
The scalar component \(a\) of an ambient tuple and its
projected scalar symbol \(b_u\) are not the same datum.
The formal construction describes their relation
completely.

Let \(S^\eta\) be the solution with connection source
\(\eta\) and zero scalar component, and put
\(b^\eta=\mathcal P S^\eta\).
Extend the observable construction \(\Cbb[[\h]]\)-linearly
to any scalar formal series \(a\), writing the result
as \(S_a\).  The rank bounds ensure that this extension
is well defined at each power.

\begin{proposition}\label{prop:prescribedprojected}
For any prescribed formal scalar connection symbol
\(b\), there is exactly one normalized formal tuple
with source \(\eta\) and projection \(b\).  It is
\[
 S=S^\eta+S_a,\qquad
 a=E^{-1}(b-b^\eta).
\]
In particular \(a_B=-E^{-1}b^\eta\) gives projected
correction zero.  When the quantum spaces form a smooth Hilbert
subbundle with smooth orthogonal projections and the hypotheses of
Lemma~\ref{lem:ibp} hold, this is the formal ambient representative
of its Berry connection.  For a holomorphic such subbundle with
the unweighted \(L^2\) metric and differentiable pairings, it is
the corresponding formal representative of the Chern connection.
\end{proposition}
\begin{proof}
The difference between any source-\(\eta\) solution
and \(S^\eta\) solves the homogeneous equation.
Its scalar component is \(a\), so uniqueness in
Theorem~\ref{thm:formal} makes that difference
\(S_a\).  Projecting gives
\(b=b^\eta+Ea\).
The formal inverse of \(E=\id+O(\h)\) uniquely
solves this equation for \(a\), proving all the
formal assertions.  The identification of the
reference connection is \eqref{eq:berry} and
the Chern computation \eqref{eq:chern}.
\end{proof}

For the zero-scalar source solution,
\(S^{\eta,[1]}=iH\eta=C\) has rank two.  Hence
\[
 b^\eta=\h\,\delta^2C+O(\h^2),\qquad
 a_B=-\h\,\delta^2C+O(\h^2).
\]
For a flat metric and parallel \(C\), we have \(KC=0\), so the
zero-scalar source solution is \(\h C\).  All its divergences vanish
and \(a_B=0\).
For a curved family, the first displayed scalar
correction need not vanish.

This proposition resolves the formal relationship
with the Chern connection whenever that quantum-bundle construction
is available.
It does not identify an arbitrary choice of \(a\)
with that connection, and it does not prove that
the ambient representative converges.
Suppose a summation gives an admissible preserving connection on
the quantum bundle, satisfies the global projection hypotheses below,
and commutes with \(\mathcal P\).  Then the numerical projection of
the tuple for \(a_B\) is zero, so \eqref{eq:Berry} identifies the
connection with the Berry connection, hence with the Chern connection
in the holomorphic case.  Without such a summation the proposition
still gives the formal symbol description of the reference connection.

\subsection{Realization of a tuple and the exact moving-projection identity}
\label{subsec:tuple-realization}
Fix a level \(k\) and a domain of holomorphic sections or families
of such sections.  A numerical infinite-rank tuple is
\emph{admissible on this domain} if, for each input there, its
differential-operator series, all terms of the commutation formula
(including the double sum), and the parameter derivatives in use
converge absolutely and locally uniformly.  For a tuple satisfying
the component equations, summing Theorem~\ref{thm:commutation}
then proves preservation on this domain.  Local preservation in
the sense of Lemma~\ref{lem:preserve} requires the assertion for
every holomorphic germ.  For instance, when a Taylor series
represents a translation, its disk of convergence must reach the
prescribed displacement.

For a global realization, on either a compact or a noncompact
manifold, assume the action on the chosen quantum domain and
the derivatives in use converge in \(L^2\), and assume
Lemma~\ref{lem:ibp} applies to each finite sum.  Write
\(P=\pi^{(k)}_\sigma\).  For a numerical tuple \(S\), set
\[
 b^{(R)}=\sum_{r=0}^R(-1)^r\delta^rS_r,\qquad
 P{\mathcal D}_k(S)s=\lim_{R\to\infty}T^{(k)}_{b^{(R)}}s .
\]
The equality follows from continuity of \(P\).  To represent this
limit by the scalar sum \(b=\mathcal P S\), assume in addition
that \(b^{(R)}s\to bs\) in \(L^2\) for every input in the domain.
A sufficient condition is \(\sum_r\|\delta^rS_r\|_\infty<\infty\).
Impose the corresponding convergence for derivatives when needed.
Then \(P{\mathcal D}_k(S)s=T^{(k)}_b s\).  A preserving observable equals
this compression on its quantum domain.  For a preserving connection
apply \(P\) to its full action, including the parameter derivative.
With \(b_u=\mathcal P S\) for the correction this gives
\begin{equation}\label{eq:Berry}
 \widehat\nabla=\nabla^B+T^{(k)}_{b_u}.
\end{equation}

The scalar convergence hypothesis is essential even on a compact
flat torus, as the Gaussian example in
Subsection~\ref{subsec:gaussian-fourier} will show.

Let \(P=\pi^{(k)}_\sigma\), \(Q=1-P\), and suppose
\(\nabla^t+u\) is an actual preserving connection.  Assume \(P\)
depends smoothly on the parameter and that the derivatives and
compositions below are defined on a common domain.
Differentiating \(P^2=P\) gives \(P(\nabla^t_VP)P=0\).
Preservation, applied to \(s=Ps\), gives
\begin{equation}\label{eq:offdiagonal}
 Q((\nabla^t_VP)+u(V))P=0.
\end{equation}
The induced endomorphism connection has the exact formula
\begin{equation}\label{eq:moving}
 \widehat\nabla^e_VT^{(k)}_f
 =T^{(k)}_{V[f]}+P[u(V),f]P
       +P\bigl((\nabla^t_VP)-u(V)\bigr)QfP .
\end{equation}
For verification, expanding its definition gives the five terms
\[
 P(\nabla^t_VP)fP+P(V[f])P
   +Pf(\nabla^t_VP)P+PuP fP-PfP uP.
\]
On the other hand, expansion of the right side of
\eqref{eq:moving} gives
\[
 P(V[f])P+PuP fP-PfP uP
    -PfQ uP+P(\nabla^t_VP)QfP.
\]
The last term equals \(P(\nabla^t_VP)fP\);
\eqref{eq:offdiagonal} makes
\(-PfQ uP=Pf(\nabla^t_VP)P\).
Thus the two expressions coincide term by term.

For \(u=\nabla_S^2+\nabla_A+a\), the Leibniz rule gives the
additional exact computation
\begin{equation}\label{eq:commmult}
 [u,f]s=2\nabla_{S\cdot df}s
                  +\bigl(\langle S,\nabla^2f\rangle+df(A)\bigr)s .
\end{equation}
At rank two the two choices of a single derivative on \(f\)
give twice the contraction \(S\cdot df\); both derivatives on \(f\)
give its Hessian.  Multiplication by \(a\) commutes with \(f\).
Even with this explicit commutator, the last term of
\eqref{eq:moving} remains.  Omitting it changes the induced
connection.

\subsection{The induced formal connection on observable symbols}
The formal ambient correction \(S(V;\h)\) and a formal
connection on scalar observable symbols are different objects.
To construct the second from an actual family, suppose its
endomorphism connection has, for all \(N\), the expansions
\begin{equation}\label{eq:induced}
 \widehat\nabla^e_V T^{(k)}_f
 =T^{(k)}_{V[f]}
   +\sum_{p=0}^{N-1}k^{-p}T^{(k)}_{A_p(V)f}+O(k^{-N}),
\end{equation}
where each \(A_p(V)\) is differential.
Remainders are locally uniform in parameters and controlled
under the parameter and function derivatives used below.
This is an explicit asymptotic-calculus hypothesis on the
chosen exact connection, including the moving-projection term.
In the usual rigid Hitchin setting see
\cite[Theorem~1.8 and Propositions~4.3 and~4.5]{Andersen}
and \cite{AG}.  The two propositions give the differentiated
product expansion and the curvature comparison, respectively.
Section~\ref{sec:holonomy} proves the analytic version under explicit uniform kernel hypotheses.
The algebraic recursion alone is not a proof for an arbitrary realization.

\begin{proposition}\label{prop:induced}
Assume \eqref{eq:induced} and the norm limit
\(\|T_b^{(k)}\|\to\|b\|_\infty\) on the bounded symbol class in
use, assumed to contain \(1\) and to be stable under the differential
and parameter operations used.  Then the unique induced formal connection is
\[
 D_Vf=V[f]+\sum_{p\ge0}\h^pA_p(V)f .
\]
It satisfies \(A_p(V)1=0\).  It has leading term
\(d_\Tcal\) exactly when \(A_0=0\).
If the exact connections are projectively flat and
\eqref{eq:induced} permits two successive covariant derivatives
with controlled remainders, then \(D\) is flat.
\end{proposition}
\begin{proof}
The Toeplitz norm limit
\(\|T^{(k)}_b\|\to\|b\|_\infty\), assumed here and proved below
in the compact positive setting,
makes the coefficients unique: subtract two expansions,
take the first nonzero coefficient, multiply by its power
of \(k\), and pass to the limit.
The exact connection rules, applied in the same manner,
give linearity in \(V\) and the Leibniz rule for scalar
parameter functions.  Since \(T^{(k)}_1=\id\) and
\(\widehat\nabla^e\id=0\), successive coefficients give
\(A_p(V)1=0\).

The induced curvature is
\([\widehat\nabla^e_V,\widehat\nabla^e_W]
-\widehat\nabla^e_{[V,W]}=[F_{\widehat\nabla}(V,W),\,\cdot\,]\).
It vanishes when the original curvature is scalar.
Expand this equality on \(T^{(k)}_f\), using the assumed
derivative control to expand both successive derivatives.
At each power of \(k^{-1}\), the resulting symbol is the
corresponding coefficient of \(F_Df\).  Coefficient uniqueness
then makes every one vanish.
\end{proof}

The observable assignment \(f\mapsto S_f\) uses \(Ef\) as its
projected symbol.  Its induced transport is consequently
\begin{equation}\label{eq:transportE}
 D^{\rm rec}=E^{-1}DE.
\end{equation}
For example \(D_V^{\rm rec}f\) means
\(E^{-1}(V[Ef]+\sum_p\h^pA_p(V)(Ef))\);
the parameter derivative of \(E\) is included.
A direct multiplication gives
\(F_{D^{\rm rec}}=E^{-1}F_DE\).

If \(D=d_\Tcal+O(\h)\) is flat on a contractible parameter
neighbourhood, its formal parallel transport can be constructed
without an additional existence assertion.  Seek
\(U=\id+\sum_{n\ge1}\h^nU_n\), \(U(\sigma_0)=\id\),
with \(DU=0\).  At power \(n\),
\begin{equation}\label{eq:parallelrec}
 dU_n=-\sum_{p=1}^n A_p U_{n-p},\qquad U_n(\sigma_0)=0.
\end{equation}
Using the lower equations and
\(dA+A\wedge A=0\), the exterior derivative of the right
side is zero: terms with \(dA_p\) cancel the terms with
\(A_p\wedge A_q\) after collecting \(p+q\).
The Poincar\'e homotopy on a star-shaped coordinate ball
therefore supplies \(U_n\).
The source is a finite sum of finite-order differential
operators, so \(U_n\) is again differential.
This proves existence coefficientwise; uniqueness follows
from zero initial value for the difference.
On larger bases path independence requires flatness and
trivial monodromy, not merely a local recursion.

\subsection{Equivariance and a quantization scheme without a product}
Let a group \(\Gamma\) act on \(M\) by symplectomorphisms with
chosen lifts to \((\mathcal{L},h^{\mathcal{L}},\nabla^{\mathcal{L}})\), and act on \(\Tcal\)
so that the family \(I\) is equivariant.
The lifted action intertwines \(\nabla\), \(R\), all the
\(B_j^r\), \(\Omega\), \(H\), and divergence: each is obtained
by natural tensor operations from the invariant data.
It also intertwines \(P\), since it is unitary and maps the
holomorphic subspace onto the corresponding subspace.
Thus it intertwines Toeplitz operators.

For equivariant scalar data \(a\) and source \(\eta\),
Theorem~\ref{thm:formal} gives equivariant formal solutions:
apply the lifted action, observe that the transformed
tuple solves the same normalized equation, and invoke
uniqueness.  At finite order an equivariant obstruction class
alone does not select an equivariant primitive.  Such a
primitive follows, for example, from the unique orthogonal
primitive for an invariant Hodge problem; other choices
must be checked.

The resulting scheme consists of the prequantum structure,
the lifted symmetry group, the polarization family, a
chosen preserving connection, and a chosen invariant
class of observables with its quantization.
If one additionally requires the quantized observables
to be parallel, their scalar symbols must solve the induced
connection equation.  Locally this is provided by
\eqref{eq:parallelrec} under flatness and the stated leading
term, then transferred by \(E^{-1}\).
A global equivariant choice requires compatible monodromy;
it is not supplied by formal fiberwise uniqueness.

For a simply connected parameter space and a projectively
flat equivariant connection, projective parallel transport
from a base point to its translates produces a projective
action of \(\Gamma\) on a reference quantum space.
For a general base, its fundamental group and the
\(\Gamma\)-action both enter the monodromy.
Increasing the symmetry or observable requirements imposes
additional compatibility equations, but no universal
dimension inequality or assertion that only constants
survive follows without further hypotheses.
For a one-point parameter space there is no transport
equation, and every smooth function has the formal
observable construction of Theorem~\ref{thm:formal}.

\section{Real-analytic estimates, Borel resummation, and Toeplitz comparison}
\label{sec:analytic}

\subsection{Analytic domains and what is being summed}
Assume in this section that the K\"ahler data are real analytic
in the manifold variables, and real analytic in parameters
where parameter differentiation is used.  An observable must
also be real analytic when an analytic estimate is claimed
for its quantization.  On a relatively compact subset of \(M\),
choose finitely many analytic trivializations and nested complex
neighbourhoods on which the tensors, their inverses, and the
transition maps have bounded holomorphic extensions.  Compactness
allows this finite collection to cover all of \(M\).  Without
compactness the resulting estimates are local on the covered sets;
global estimates require separately imposed uniform chart and
coefficient bounds.  This is the
complexification of the real manifold; it is distinct from holomorphicity
with respect to its original K\"ahler polarization.

Let \(\Acal_\rho\) be the Banach space of bounded holomorphic
extensions to the chosen neighbourhood of width \(\rho\),
with the maximum of chart sup norms and the compatibility
conditions on overlaps.  Tensor spaces are defined using
the same finite collection of analytic frames.
For \(0<\rho'<\rho\), Cauchy's estimate and the analytic connection give
\begin{equation}\label{eq:Cauchy}
 \|\nabla^j f\|_{\rho'}
 \le C_0 C_1^j\frac{j!}{(\rho-\rho')^j}\|f\|_\rho,
                  \qquad j\ge0,
\end{equation}
on the bounded range of widths under consideration.  For a fixed tensor
rank the same estimate holds with rank-dependent constants.  When rank
increases these constants must be included, as in the weighted estimates
below.  The use of a finite analytic atlas to prove this estimate does
not enter the geometric formulas.

There are three possible series to realize:
the tuple \(S\), its scalar projection \(\mathcal P S\),
and the induced scalar connection coefficients \(A_p\).
They live in different spaces.  For the projected series a
fixed scalar Banach space \(\Acal_{\rho'}\) is sufficient.
For the tuple, tensor-rank weights and shrinking domains
must make \(\Omega,K,H\) continuous between the relevant
spaces.  Identifying the projection of a summed tuple with
the sum of its projection requires control of \(\mathcal P\)
as well.  For \(A_p\), estimates are between analytic spaces,
such as \(\Acal_\rho\to\Acal_{\rho'}\); a positive-order
differential operator is not generally bounded
\(C^0(M)\to C^0(M)\).

We call \(\widehat b(\h)=\sum_{p\ge0}b_p\h^p\)
Gevrey of order one in a Banach space \(\mathcal B\) if
\begin{equation}\label{eq:Gevrey}
 \|b_p\|_{\mathcal B}\le C A^p p!.
\end{equation}
This is a coefficient statement.  A function \(b(\h)\)
has a strong Gevrey-one asymptotic expansion on a sector
when, on each specified closed subsector,
\begin{equation}\label{eq:strong}
 \left\|b(\h)-\sum_{p=0}^{N-1}b_p\h^p\right\|_{\mathcal B}
 \le C A^N N!|\h|^N
\end{equation}
for all \(N\), with constants independent of \(N,\h\).
We always state whether this estimate holds for all \(N\)
or only for the optimal-truncation range \(N\le\epsilon/|\h|\).

\subsection{Two quantitative criteria for the recursive coefficients}
Real analyticity of the input supplies Cauchy estimates
for its derivatives.  It does not, without further work,
bound the rank-dependent combinatorics of the curvature
cascade.  The following criteria isolate the estimates
needed to pass from that cascade to Gevrey bounds.

\begin{proposition}[A tame recursion criterion]\label{prop:tame}
Suppose a scale of tensor-symbol Banach spaces
\(\mathcal B_\rho\) contains the finite-rank coefficients
and satisfies
\begin{equation}\label{eq:tame}
 \|T_0v\|_{\rho'}\le
       \frac{C}{\rho-\rho'}\|v\|_\rho,\qquad T_0=-iHK.
\end{equation}
Assume the scalar inputs \(a_p\) are Gevrey-one in
\(\mathcal B_\rho\) and \(H\eta\in\mathcal B_\rho\).
Then \(S^{[p]}\) is Gevrey-one in each smaller
\(\mathcal B_{\rho'}\).
\end{proposition}
\begin{proof}
Put \(\delta=\rho-\rho'\).  To estimate \(T_0^p\),
use \(p\) equal losses \(\delta/p\):
\[
 \|T_0^pv\|_{\rho'}\le(Cp/\delta)^p\|v\|_\rho
                    \le(eC/\delta)^p p!\|v\|_\rho.
\]
The last inequality follows from
\(\log p!=\sum_{j=1}^p\log j\ge\int_1^p\log t\,dt
=p\log p-p+1\).
Insert this bound in \eqref{eq:iteration}.
If \(\|a_j\|_\rho\le C_0A^j j!\), each summand is at most
\[
 C_0A^j(eC/\delta)^{p-j}j!(p-j)!
 \le C_0\max(A,eC/\delta)^p p!.
\]
There are \(p+1\) summands, and \(p+1\le2^p\) for \(p\ge1\).
The source term has \(p-1\) iterations and is absorbed in
the same bound.  This proves the claim, with adjusted
constants for \(p=0\).
\end{proof}

The premise \eqref{eq:tame} is substantive: a norm which
ignores tensor rank need not satisfy it.  The next estimate
is especially useful because it controls the projection
without requiring convergence of the raw operator series.

\begin{proposition}[A mixed derivative and rank criterion]
\label{prop:mixed}
Suppose, on a fixed smaller analytic neighbourhood, that
the recursive tuple satisfies
\begin{equation}\label{eq:mixed}
 \|\nabla^mS_r^{[p]}\|
 \le C A^{p+m+r}\frac{(p+m)!}{r!}
 \quad(m,p\ge0),
\end{equation}
with \(S_r^{[p]}=0\) for \(r>p+1\).
Then \(b_p=\sum_r(-1)^r\delta^rS_r^{[p]}\) satisfies
\(\|b_p\|\le C'B^pp!\).
The assertion holds for both the connection and observable
projection; it also holds with controlled parameter
derivatives if they are included in the premise.
\end{proposition}
\begin{proof}
In a fixed finite atlas, each contraction is bounded by a
constant \(C_1\), so
\[
 \|\delta^rS_r^{[p]}\|
 \le C_1^r\|\nabla^rS_r^{[p]}\|
 \le C C_1^r A^{p+2r}\frac{(p+r)!}{r!}.
\]
Since \((p+r)!/r!=p!\binom{p+r}{r}\le p!2^{p+r}\),
and \(r\le p+1\), this is bounded by \(C_2B_0^pp!\)
after replacing \(A,C_1\) by numbers at least one.
There are at most \(p+2\) ranks; this factor is absorbed
by increasing \(B_0\).  The same calculation applies after
the stipulated parameter derivatives.
\end{proof}

\begin{proposition}[Verification in the flat model]\label{prop:flatgevrey}
On a flat analytic K\"ahler chart, the observable recursion
and the zero-scalar connection recursion satisfy
\eqref{eq:mixed} on smaller analytic neighbourhoods.
Their projected symbols are Gevrey-one.
\end{proposition}
\begin{proof}
For observables \eqref{eq:flatformal} has only \(r=p\)
at power \(p\).  Cauchy estimates on a neighbourhood
with fixed positive width loss give
\[
 \|\nabla^mS_p^{[p]}\|
 \le C C_2^{p+m}\frac{(p+m)!}{p!},
\]
which is \eqref{eq:mixed}.
For a connection with zero scalar part, \(S^{[1]}=iH\eta\)
has rank two; at each later step there is only the
\(\dbar\) branch.  Successive homotopies divide by
\(2,3,\ldots,p+1\).  Thus \(S^{[p]}\) has rank \(p+1\)
and is a fixed contraction of \(p-1\) derivatives of the
source, divided by \((p+1)!\).
Its \(m\)-th derivative is bounded by
\[
 C C_3^{p+m}\frac{(p-1+m)!}{(p+1)!}
 \le C C_3^{p+m}\frac{(p+m)!}{(p+1)!}.
\]
This again has the required form.  Scalar formal inputs
satisfying their own mixed bounds can be added linearly.
Proposition~\ref{prop:mixed} finishes the projection estimate.
\end{proof}

For curved analytic families, Lemma~\ref{lem:tameproved} below
constructs a weighted scale satisfying \eqref{eq:tame}, and
Theorem~\ref{thm:curvedGevrey} proves \eqref{eq:mixed}.
The proof retains every curvature derivative in \eqref{eq:Brec}
and estimates its binomial multiplicity.  Borel continuation
remains a separate issue, characterized sharply in the flat
projected model by Theorem~\ref{thm:heatcriterion}.

\subsection{A sufficient domain estimate for infinite-order operators}
A tensor series may have summable scalar projection while
its raw action by arbitrarily many derivatives is undefined
on a chosen section.  Here is a concrete sufficient
condition for the latter action.

Fix \(k\), a holomorphic frame on a complexified chart, and
two nested domains of widths \(R'>0\) and \(R>R'\).
For a holomorphic section extending to the larger domain,
successive Cauchy estimates, including the tensor
connection on derivative slots, give
\begin{equation}\label{eq:jetestimate}
 \|\nabla^rs\|_{R'}
 \le r!\left(\frac{C_k}{R-R'}\right)^r\|s\|_R .
\end{equation}
To see the rank dependence, split the width loss into
\(r\) equal parts.  At step \(j\), the derivative costs
\(C r/(R-R')\), and the connection acting on \(j\)
covariant slots costs at most \(C(k+j)\).
For \(j\le r\) their sum is bounded by
\(C'_k r/(R-R')\), after restricting \(R-R'\) to a fixed
bounded range.  The product of \(r\) such bounds is
\((C'_k r/(R-R'))^r\), and \(r^r\le e^r r!\)
proves \eqref{eq:jetestimate}.

Consequently
\begin{equation}\label{eq:admissiblesum}
 \sum_{r\ge0}r!
       \left(\frac{C_k}{R-R'}\right)^r\|S_r\|_{R'}<\infty
\end{equation}
is sufficient for normal convergence of
\(\sum_r\nabla^r_{S_r}s\) on the smaller domain.
To commute a \(\dbar\) derivative through the sum, impose
the corresponding bound on \(\nabla_{\bar Z}S_r\) and
on the double sum of the commutator coefficients
\(B_j^rS_r\), with derivative order \(r-j\).
Parameter derivatives require the same bounds for the
differentiated series.  These are explicit sufficient
admissibility conditions; they do not follow from an
unweighted bound on \(\sum_rS_r\).
The domains can be shrunk once more to estimate the
differentiated action.  The result is an operator from
sections analytic on the larger domain to sections on
the smaller domain.  It need not act continuously on
all smooth sections or all holomorphic germs at once.

\subsection{Factorial remainders and optimal truncation}
\begin{lemma}\label{lem:optimal}
Suppose a Banach-valued function \(F(t)\), \(t>0\), satisfies
\[
 \left\|F(t)-\sum_{p=0}^{N-1}b_pt^p\right\|
 \le C A^NN!t^N
\]
for every \(N\), or for \(N\le\epsilon/t\).
Then \(\|b_N\|\le CA^NN!\).
If \(N(t)=\lfloor\gamma/t\rfloor\) with
\(0<\gamma<\min(\epsilon,1/(2A))\), the corresponding
remainder is \(O(e^{-c/t})\).
\end{lemma}
\begin{proof}
Subtract the estimates at \(N\) and \(N+1\):
\[
 \|b_N\|t^N
 \le CA^NN!t^N+CA^{N+1}(N+1)!t^{N+1}.
\]
For fixed \(N\), both estimates are allowed when \(t\)
is small, including in the restricted range.  Divide by
\(t^N\) and let \(t\downarrow0\).
For the second assertion use \(N!\le N^N\).
Then \(A^NN!t^N\le(ANt)^N\le2^{-N}\).
Since \(N\ge\gamma/t-1\), this is at most
\(2\exp(-\gamma\log2/t)\).
\end{proof}

This lemma proves exponential accuracy from factorial
remainders.  A coefficient bound alone does not prove
a remainder estimate for a specified operator family.
Nor does exponential accuracy select a unique function
on the positive axis: adding \(e^{-c/t}\) leaves every
power-series coefficient unchanged.

\subsection{Gaussian stationary phase with explicit factorial control}
The local mechanism behind analytic kernel estimates can
already be proved in a quadratic model.  Let \(f\) be
holomorphic in a complex neighbourhood of the real ball
\(|u|\le r\) in \(\Rbb^d\), and bounded there by \(M\).
Take a smooth radial cutoff \(\chi\), equal to one for
\(|u|\le R\), supported in \(|u|<r\), where \(R\) is
small relative to the analytic radius.  Write
\(\Delta_{\Rbb^d}=d^*d=-\operatorname{tr}\nabla^2\), with the same
nonnegative convention as above, and define
\[
 I_f(t)=(\pi t)^{-d/2}\int_{\Rbb^d}
               e^{-|u|^2/t}\chi(u)f(u)\,du,\qquad t>0.
\]
The cutoff is only a device for the local integral; it
is not claimed to be analytic.

\begin{lemma}\label{lem:gaussian}
There are constants \(C,A,\epsilon>0\) for which
\begin{equation}\label{eq:gaussianexp}
 I_f(t)=\sum_{p=0}^{N-1}
       \frac{(-t)^p}{4^pp!}(\Delta_{\Rbb^d}^pf)(0)+R_N(t),
 \qquad |R_N(t)|\le CA^NN!t^N
\end{equation}
for \(N\le\epsilon/t\).
The displayed coefficients have Gevrey-one bounds.
\end{lemma}
\begin{proof}
The one-dimensional Gaussian integral and differentiation
in its quadratic coefficient give
\[
 (\pi t)^{-1/2}\int_{\Rbb}u^{2j}e^{-u^2/t}\,du
     =t^j\frac{(2j)!}{4^jj!},
\]
while odd moments vanish.  Rotation invariance and polarization of this
identity show that integrating the homogeneous Taylor tensor of degree
\(2p\) gives its \(p\)-fold metric trace, with coefficient
\[
 \frac{t^p}{4^pp!}\operatorname{tr}^{p}(\nabla^{2p}f)(0)
       =\frac{(-t)^p}{4^pp!}\Delta_{\Rbb^d}^{p}f(0).
\]
Cauchy's estimate for the Taylor tensors gives
\(\|\nabla^{2p}f(0)\|\le M C_0^{2p}(2p)!r_0^{-2p}\)
on a fixed smaller complex ball.  Taking \(p\) metric traces costs
at most \(d^p\).  Since \((2p)!\le4^p(p!)^2\), the coefficients
are bounded by \(M C_2^pp!\), proving the asserted Gevrey estimate.

On a sufficiently small real ball, absolute convergence
of the analytic Taylor series bounds its remainder after
total degree \(2N-1\) by
\(C(C_0|u|/r_0)^{2N}\).
The normalized integral of \(|u|^{2N}\) is
\[
 t^N\frac{\Gamma(N+d/2)}{\Gamma(d/2)}
 \le C C_d^N N!t^N.
\]
This proves the required bound for the local Taylor
remainder.

It remains to justify replacing the truncated polynomial
integral by its full Gaussian moments.  Outside
\(|u|\le R\), split the Gaussian into two factors and use
\(e^{-|u|^2/t}\le
e^{-R^2/(2t)}e^{-|u|^2/(2t)}\).
The integral of the degree-\(2p\) Taylor terms in absolute
value is then bounded by
\(C e^{-R^2/(2t)}B^pp!(2t)^p\).
For \(p<N\le\epsilon/t\), choose \(\epsilon\)
so that the ratio \(2Bt(p+1)\le1/2\).
Their sum is at most \(C'e^{-R^2/(2t)}\).
The same exponential bound holds for the bounded
amplitude on the cutoff annulus.
Finally, from \(e^x\ge x^N/N!\),
\[
 e^{-R^2/(2t)}\le N!\left(\frac{2t}{R^2}\right)^N.
\]
Combining these estimates proves \eqref{eq:gaussianexp}.
\end{proof}

Curved analytic Bergman and Toeplitz kernels require,
in addition, a complex phase, analytic amplitudes,
coordinate changes, and control uniform in the family.
The analytic kernel results of Charles and Deleporte
\cite{Charles,Deleporte} provide such factorial
calculi and exponentially accurate realizations in
their stated settings.  Lemma~\ref{lem:gaussian}
explains the local factorial mechanism; it does not
identify the recursively defined \(E\) or \(b_u\)
with any particular kernel amplitude.  That identification
and the moving-projection estimates must be checked
before applying an analytic Toeplitz comparison theorem.

\subsection{Borel transform and the directional Laplace integral}
Let \(\widehat b(\h)=\sum_{p\ge0}b_p\h^p\) be Gevrey-one
in a complex Banach space \(\mathcal B\).
Following the standard Borel--Laplace framework \cite{Costin,Sauzin}, use the unshifted Borel transform
\begin{equation}\label{eq:Borel}
 B(\zeta)=\mathcal B\widehat b(\zeta)
       =\sum_{p\ge0}\frac{b_p}{p!}\zeta^p .
\end{equation}
It is holomorphic for \(|\zeta|<A^{-1}\).
For a direction \(\theta\), the normalized Laplace integral is
\begin{equation}\label{eq:Laplace}
 \mathcal L_\theta B(\h)
   =\frac1\h\int_0^{e^{i\theta}\infty}
                         e^{-\zeta/\h}B(\zeta)\,d\zeta .
\end{equation}
The factor \(1/\h\) is part of the convention.  In particular
the constant \(b_0\) is included in the integral:
\[
 \frac1\h\int_0^{e^{i\theta}\infty}
       e^{-\zeta/\h}\frac{\zeta^p}{p!}\,d\zeta=\h^p
\]
whenever the ray is decaying.  This follows by the gamma
integral, initially for matching arguments and then by
holomorphic continuation.

\begin{hypothesis}[Directional continuation]\label{hyp:continuation}
The germ \(B\) continues holomorphically to the union of
a disk about zero and an unbounded open sector
\(|\arg\zeta-\theta|<\delta\), \(\delta>0\).
On every smaller closed sector it satisfies
\[
 \|B(\zeta)\|_{\mathcal B}\le C e^{\tau|\zeta|}.
\]
Constants may depend on the chosen smaller sector.
\end{hypothesis}

This directional hypothesis concerns the sector used for summation.
It imposes no continuation along general paths in the Borel plane
as in the theory of resurgence \cite{Sauzin}.

\begin{theorem}[Banach-valued Borel--Laplace summation]
\label{thm:Borel}
Under Hypothesis~\ref{hyp:continuation}, the integral
\eqref{eq:Laplace} converges normally where
\(\operatorname{Re}(e^{i\theta}/\h)>\tau\).
It is holomorphic and has \(\widehat b\) as a strong
Gevrey-one asymptotic expansion on closed subsectors
with \(\cos(\theta-\arg\h)\) bounded below by a positive
constant and \(|\h|\) sufficiently small.
Allowed contour rotations glue these functions to a
sector of \(\h\)-opening greater than \(\pi\).
On such a sector the strong Gevrey-one expansion
determines the function uniquely.
\end{theorem}
\begin{proof}
Write \(\zeta=e^{i\theta}t\).  The integrand norm is
bounded by
\[
 \frac C{|\h|}
       \exp\!\left(-t\operatorname{Re}(e^{i\theta}/\h)
                          +\tau t\right).
\]
This proves absolute convergence.  The same estimate
with polynomial factors in \(t\) justifies differentiation
in \(\h\) on compact subdomains, proving holomorphicity.

We give the all-orders remainder estimate explicitly.
Choose a circle \(|\zeta|=R\) in the original disk and
let \(M_R=\sup_{|\zeta|=R}\|B(\zeta)\|\).
Fix \(0<r<R/2\).  Cauchy's formula gives
\(\|b_p\|/p!\le M_RR^{-p}\) and, for \(0\le t\le r\),
\[
 \left\|B(e^{i\theta}t)
       -\sum_{p<N}\frac{b_p(e^{i\theta}t)^p}{p!}\right\|
 \le2M_RR^{-N}t^N.
\]
Put \(s=|\h|\), assume
\(\cos(\theta-\arg\h)\ge\kappa>0\), and take
\(s\le\kappa/(2\tau)\) when \(\tau>0\).
The Laplace integral of this local remainder is at most
\[
 \frac{2M_R}{s}R^{-N}
       \int_0^\infty e^{-\kappa t/s}t^Ndt
 =\frac{2M_R}{\kappa}
          (\kappa R)^{-N}N!s^N.
\]

For the tail \(t\ge r\), the original \(B\) contributes
at most \((2C/\kappa)e^{-\kappa r/(2s)}\).
For the polynomial tail split the exponential into
two equal factors.  Its bound is
\[
 \frac{2M_R}{\kappa}e^{-\kappa r/(2s)}
        \sum_{p<N}p!\left(\frac{2s}{\kappa R}\right)^p .
\]
Set \(a=\kappa r/2\).  For each \(p<N\),
\(e^{-a/s}\le(N-p)!(s/a)^{N-p}\).
Since \(p!(N-p)!\le N!\), the \(p\)-th summand is bounded
by
\[
 N!s^N
   \left(\frac{2}{\kappa R}\right)^p a^{-(N-p)}.
\]
There are \(N\) summands, and \(N\le2^N\).
The original tail is handled with \(p=0\).
All three contributions therefore give \(C'A'^NN!s^N\),
uniformly in the specified subsector, for every \(N\).
The case \(N=0\) follows from the original integral estimate.

For the contour rotation choose
\(0<\delta'<\delta''<\min(\delta,\pi/2)\).  On the closed interval
\(I=[\theta-\delta'',\theta+\delta'']\) of ray directions take
common growth constants \(C,\tau\) with \(\tau\ge0\).
Suppose \(\psi_1<\psi_2\) in \(I\) and
\(\operatorname{Re}(e^{i\psi_j}/\h)>\tau\) for \(j=1,2\).
Since \(\psi_2-\psi_1<\pi\), the two angles belong to the same
interval of positivity of \(\cos(\psi-\arg\h)\).  Its minimum
between them occurs at an endpoint.  Thus
\[
 \mu=\min_{\psi_1\le\psi\le\psi_2}
          \operatorname{Re}(e^{i\psi}/\h)-\tau>0 .
\]
On the connecting arc of radius \(L\) the integral has norm at most
\(C(\psi_2-\psi_1)L e^{-\mu L}/|\h|\), which tends to zero.
The inner arc tends to zero by boundedness of \(B\) near the origin.
Cauchy's theorem therefore identifies the two integrals on their
common domain with this growth bound.

For \(|\arg\h-\theta|<\pi/2+\delta'\), choose the direction
\(\psi\in I\) nearest to \(\arg\h\), using arguments centered at
\(\theta\).  Then
\(\cos(\psi-\arg\h)\ge\sin(\delta''-\delta')>0\).
The preceding estimates now give a common positive radius and
uniform Gevrey bounds.  The integrals glue to a holomorphic
function on a sector of opening \(\pi+2\delta'>\pi\).
Uniqueness follows from the next lemma.
\end{proof}

\subsection{Uniqueness on sectors: an explicit Watson argument}
\begin{lemma}\label{lem:Watson}
Let \(F\) be Banach-valued and holomorphic in a sector
of opening greater than \(\pi\), near \(\h=0\).
If its strong Gevrey-one expansion is zero on every
closed subsector, then \(F=0\).
\end{lemma}
\begin{proof}
Choose a closed subsector still of opening greater than
\(\pi\).  Optimizing its zero remainder estimate as in
Lemma~\ref{lem:optimal} gives
\(\|F(\h)\|\le C e^{-c/|\h|}\).
Rotate the variable and set \(z=1/\h\), so that
\(f(z)=F(1/z)\) is holomorphic on a sector containing a
right half-plane \(\operatorname{Re}z>R_0\), and
\(\|f(z)\|\le C e^{-c|z|}\) there.

First apply an arbitrary bounded linear functional on
the Banach space, reducing to a scalar function.
For \(R>R_0\), define
\[
 g_R(t)=\frac1{2\pi}
       \int_{-\infty}^{\infty}
              e^{(R+iy)t}f(R+iy)\,dy .
\]
It is holomorphic for \(|\operatorname{Im}t|<c/4\).
Indeed,
\(|R+iy|\ge(R+|y|)/2\), so the integrand is bounded
there by
\(C e^{R(\operatorname{Re}t-c/2)}e^{-c|y|/4}\).
Cauchy's theorem on rectangles between two vertical
lines shows \(g_R\) is independent of \(R\): the horizontal
sides tend to zero by the same exponential estimate,
with the two real parts held fixed.
For real \(t<c/2\), let \(R\to\infty\) in the displayed
bound.  It follows that \(g_R(t)=0\).
The identity theorem makes it zero throughout the strip.

For fixed \(R\), its values on the real axis are
\(e^{Rt}\) times the Fourier transform of the integrable
function \(y\mapsto f(R+iy)\), with a choice of Fourier
sign.  Uniqueness of the Fourier transform gives
\(f(R+iy)=0\).  One may obtain this last uniqueness
directly by convolving with Gaussian approximate
identities and using Fourier inversion for the
Gaussian convolution.  Holomorphic continuation
then gives \(f=0\), hence \(F=0\).
Since every bounded linear functional annihilates
the original Banach-valued \(F\), Hahn--Banach
separation gives the Banach-valued assertion.
\end{proof}

A sector of opening greater than \(\pi\) is essential
to this uniqueness argument.  On a narrow sector
where \(\operatorname{Re}(1/\h)>0\), a function such
as \(e^{-1/\h}\) is exponentially small and has
zero asymptotic series.  A prescription on the
positive axis alone does not exclude such a term.

\subsection{Differentiation and multiplication under summation}
Suppose \(B(\sigma,\zeta)\) is holomorphic jointly in
a complexified parameter neighbourhood and the Borel
domain, with the continuation bounds uniform on
smaller parameter neighbourhoods.  Cauchy estimates
in \(\sigma\) and the decaying Laplace bound justify
\[
 \nabla^t_V\mathcal L_\theta B
 =\mathcal L_\theta(\nabla^t_V B).
\]
The same argument applies to a spatial differential
operator which is continuous between the chosen
nested analytic spaces.  It does not justify applying
an unbounded operator on an unspecified space.

For completeness, summation respects a continuous
bilinear operation \(m:\mathcal B_1\times\mathcal B_2
\to\mathcal B_3\), provided the transforms continue
with the corresponding bounds on a common sector.
Use the shifted transforms
\[
 \beta_b(\zeta)=\partial_\zeta\mathcal B\widehat b
  =\sum_{p\ge1}b_p\frac{\zeta^{p-1}}{(p-1)!}.
\]
For the formal bilinear product \(c=m(b,d)\),
\begin{equation}\label{eq:Borelproduct}
 \beta_c=m(b_0,\beta_d)+m(\beta_b,d_0)
                     +(\beta_b*_m\beta_d),
\end{equation}
where
\[
 (\beta_b*_m\beta_d)(\zeta)
 =\int_0^\zeta m(\beta_b(s),\beta_d(\zeta-s))\,ds.
\]
The coefficient identity follows from
\[
 \int_0^\zeta\frac{s^{p-1}}{(p-1)!}
            \frac{(\zeta-s)^{q-1}}{(q-1)!}\,ds
 =\frac{\zeta^{p+q-1}}{(p+q-1)!}.
\]
Exponential bounds give absolute convergence of the
double Laplace integral.  Fubini's theorem and the
change of variables \(\zeta=s+t\) show that the
Laplace transform of the convolution is the bilinear
product of the two Laplace transforms.  Adding the
constant terms proves the assertion for the unshifted
normalization.

For connections this applies to composition of bounded
operators on compatible nested spaces.  Consequently
formal curvature identities pass to summed curvature
identities when the connection coefficients, their
parameter derivatives, and their compositions satisfy
these common continuation and domain hypotheses.
This is the additional analytic content needed to
sum a formal flatness assertion.

\subsection{Summing the ambient connection and observable equations}
Let \(B_S=\mathcal B S\) take values in a weighted symbol
scale on which \(\Omega\) and \(K\) are continuous after a fixed
domain loss.  When identifying its scalar projection with a
Borel sum, we also require continuity of the rank sum
\(\mathcal P\) into a scalar space on a smaller domain,
as detailed below.
The coefficient equations in Theorem~\ref{thm:formal}
give, near \(\zeta=0\),
\begin{equation}\label{eq:Borelequation}
 \Omega\partial_\zeta B_S=-iKB_S+i\eta,\qquad
 \Omega B_S(0)=0.
\end{equation}
Both sides are analytic in the Borel domain under the
continuity assumptions, so the identity theorem
extends the equation along the chosen continuation.

\begin{theorem}[Realization of the preservation equations]
\label{thm:realization}
Suppose \(B_S\), \(KB_S\), and
\(\Omega\partial_\zeta B_S\) have a common directional
continuation with uniform exponential bounds on the
required nested symbol spaces.  Then
\(S^\theta=\mathcal L_\theta B_S\) satisfies
\[
 (-i\h^{-1}\Omega+K)S^\theta=\eta.
\]
At an allowed integer level \(\h=1/k\), suppose the resulting
tuple is admissible on a specified analytic domain.  For
\(\eta=0\) its differential action preserves holomorphicity
on that domain.  For \(\eta=\eta_V\) the corrected parameter
derivative preserves holomorphicity on the stated domain of
families.  The claim extends to all local holomorphic germs
if admissibility holds for all of them.
\end{theorem}
\begin{proof}
Continuity and normal convergence allow \(\Omega,K\)
to pass through the integral.  Integrating by parts with
exponential decay at infinity gives
\[
 \mathcal L_\theta(\Omega\partial_\zeta B_S)
 =\h^{-1}\bigl(\Omega\mathcal L_\theta B_S-\Omega B_S(0)\bigr).
\]
Use \(\Omega B_S(0)=0\) and sum
\eqref{eq:Borelequation} to obtain
\[
 \h^{-1}\Omega S^\theta=-iK S^\theta+i\eta.
\]
Multiplication by \(-i\) gives the stated equation.
Admissibility now permits summation of the commutation
formula against each holomorphic section in the specified
domain.  The coefficient equation becomes exactly
\eqref{eq:preserve}, or its homogeneous version.
\end{proof}

The theorem treats both constructions with the same
hypotheses.  It does not turn an arbitrary scalar
Borel sum into an infinite-order differential operator
on all holomorphic germs.  If only the projected
symbols \(b_f,b_u\) have been summed, a direct global construction
is available provided the \(L^2\) quantum spaces form a smooth
subbundle with smooth projections and the sums are globally bounded,
with the required parameter bounds in global sup norm:
\begin{equation}\label{eq:projectedrealization}
 Q_{f,k}^{\theta}=T^{(k)}_{b_f^\theta(1/k)},\qquad
 \nabla_k^\theta=\nabla^B+T^{(k)}_{b_u^\theta(1/k)}.
\end{equation}
These are respectively an actual operator and an
actual connection on the quantum bundle at positive integer
levels in the summation sector.  Local analytic bounds alone do
not imply these global conditions on a noncompact manifold.

To compare with a summed tuple, suppose that \(\mathcal P\)
is given by a convergent rank sum and is bounded from the
continuation space of \(B_S\) to a scalar analytic space.
Since each formal coefficient has finite rank support,
\(\mathcal B(\mathcal P S)=\mathcal P B_S\) near zero.
The identity theorem continues this equality along the
common direction, and the exponential bound allows the
bounded map to pass through the Laplace integral.  Thus
\[
  \mathcal P S^\theta
  =\mathcal L_\theta(\mathcal P B_S)
  =\mathcal L_\theta\mathcal B(\mathcal P S).
\]
If the differential action is admissible on the global quantum
domain and the \(L^2\), integration-by-parts and multiplication
limits preceding \eqref{eq:Berry} hold, this identity proves
agreement with \eqref{eq:projectedrealization} on that domain.
The construction in \eqref{eq:projectedrealization} itself
requires only the projected sums and the stated global bounds.

Here is a sufficient continuity estimate.  Use the analytic
frames and projective tensor norms of Lemma~\ref{lem:tameproved}.
For \(0<d=\rho-\rho'\le1\) one has
\[
 \|\delta^r v_r\|_{\rho'}\le r!(C/d)^r\|v_r\|_\rho .
\]
Indeed, for \(r\ge1\) divide the width loss into \(r\) equal
parts.  Each derivative costs at most \(Cr/d\) by Cauchy's
estimate, each tensor connection acts on at most \(r\) slots,
and each single contraction has bounded norm.  The estimate
follows from \(r^r\le e^r r!\), with \(r=0\) immediate.
Consequently, if the common continuation and exponential bound
hold in the norm \(\|v\|_{\rho,t}=\sum_r r!t^r\|v_r\|_\rho\)
with \(t>C/d\), then
\[
 \sum_r\|\delta^r v_r\|_{\rho'}\le\|v\|_{\rho,t}.
\]
When these estimates are global they also give the required
convergence of scalar multipliers.  Admissibility of the
action on sections remains a separate hypothesis.

Uniform parameter estimates make the connection
one-form in \eqref{eq:projectedrealization} smooth
or analytic.  If the bounded symbol \(b_f^\theta(1/k)\) is real, its
Toeplitz operator is bounded and self-adjoint.  Such reality
must be checked from a conjugation-compatible
summation prescription; arbitrary scalar data for
a connection or arbitrary directional sums need
not have it.

\subsection{Toeplitz norm bounds and uniqueness of complete symbols}
For any of the chosen \(L^2\) realizations and every bounded symbol \(b\),
\begin{equation}\label{eq:Toeplitznormupper}
 \|T^{(k)}_b\|_{\op}\le\|b\|_\infty
\end{equation}
because orthogonal projection is a contraction.  For the remainder
of this subsection assume \(M\) is compact and \(\mathcal{L}\) is positive.
We then use the standard localization input
for a positive line bundle: the normalized coherent
state at a point concentrates in any prescribed
neighbourhood of that point as \(k\to\infty\).
This is a consequence of the local Bergman kernel
asymptotics and off-diagonal estimates
\cite{BMS,MM}.

Here is the precise implication of that input.
Let \(v_{x,k}\) be the normalized evaluation
coherent state, defined for large \(k\).
The reproducing property gives
\[
 \langle T^{(k)}_b v_{x,k},v_{x,k}\rangle
 =\int_M b(y)\,d\nu_{x,k}(y),\qquad
 d\nu_{x,k}(y)=
    \frac{|\pi^{(k)}_\sigma(y,x)|^2}{\pi^{(k)}_\sigma(x,x)}\,d\mu(y).
\]
The measure has mass one because \((\pi^{(k)}_\sigma)^2=\pi^{(k)}_\sigma\).
Its mass outside any fixed neighbourhood of \(x\)
tends to zero by localization.
For continuous \(b\), split the integral into
that neighbourhood and its complement.
Uniform continuity controls the first difference
from \(b(x)\); the complement is bounded by
\(2\|b\|_\infty\) times a mass tending to zero.
Thus the expectation tends to \(b(x)\).
Taking \(x\) where \(|b(x)|=\|b\|_\infty\), and using
\eqref{eq:Toeplitznormupper}, proves
\begin{equation}\label{eq:Toeplitznormlimit}
 \lim_{k\to\infty}\|T^{(k)}_b\|_{\op}=\|b\|_\infty.
\end{equation}

Suppose two complete expansions represent the same
operator sequence:
\[
 A_k\sim\sum_{p\ge0}k^{-p}T^{(k)}_{b_p}
       \sim\sum_{p\ge0}k^{-p}T^{(k)}_{c_p}.
\]
Subtracting at order zero and using the norm limit
gives \(b_0=c_0\).
If equality is known through \(p-1\), subtract the
expansions through order \(p\) and multiply by \(k^p\):
\(T^{(k)}_{b_p-c_p}=O(k^{-1})\).
The norm limit gives \(b_p=c_p\).
Induction proves uniqueness of the complete symbol.
This is the all-level statement used in
Proposition~\ref{prop:induced}; it is compatible with
the large kernel of the symbol map at any one level.

The usual Toeplitz commutator asymptotic, in the
Hamiltonian convention \eqref{eq:hamiltonian}, is
\[
 [T^{(k)}_f,T^{(k)}_g]
   =\frac i k T^{(k)}_{\{f,g\}}+O(k^{-2})
\]
for smooth \(f,g\), with the corresponding uniform
bounds on bounded smooth sets \cite{BMS}.
Consequently a quantization with leading symbol
\(f\) has the same leading Dirac correspondence
under the usual symbol estimates.
This does not assert the exact commutator identity
to every formal order for arbitrary observables.
No product on classical functions is required
for the comparison developed here.

\subsection{Exponentially accurate comparison for both constructions}
\begin{theorem}\label{thm:comparison}
Let \(A_k,\widetilde A_k\) be bounded operator sequences on
the chosen \(L^2\) quantum spaces, and suppose they have the same
complete Toeplitz symbol \(\sum_{p\ge0}b_p\h^p\)
with factorial remainders:
\[
 \left\|A_k-\sum_{p<N}k^{-p}T^{(k)}_{b_p}\right\|
 \le C A^NN!k^{-N},
\]
and the same estimate with possibly different
constants for \(\widetilde A_k\).
Assume the estimates hold at least for
\(N\le\epsilon k\), uniformly in the parameters
under consideration.  Then
\[
 \|A_k-\widetilde A_k\|=O(e^{-ck})
\]
for some \(c>0\).
The same conclusion holds for connection
one-forms after subtracting the common reference
connection \(\nabla^B\), and for induced
connections in the specified analytic operator
norms when their complete symbols and
factorial remainders agree.
\end{theorem}
\begin{proof}
Take the larger coefficient constant and smaller
allowed \(\epsilon\) for the two sequences.
Choose \(0<\gamma<\min(\epsilon,1/(2A))\) and
\(N=\lfloor\gamma k\rfloor\).
Subtract the common finite sum and apply the
triangle inequality.  Lemma~\ref{lem:optimal}
bounds each remainder by \(C'e^{-ck}\).
For connections the subtraction of \(\nabla^B\)
makes the difference a tensorial endomorphism
one-form; apply the same proof in each bounded
parameter direction.  For induced connections
use their stipulated norms between analytic
spaces and the identical common truncation.
\end{proof}

A scalar Borel sum \(b^\theta\) from
Theorem~\ref{thm:Borel}, with its factorial remainder bounds in
global sup norm, supplies one operator sequence with these remainders:
\[
 A_k=T^{(k)}_{b^\theta(1/k)}.
\]
Indeed, its scalar remainder bound and
\eqref{eq:Toeplitznormupper} give the operator
bound with the same constants.
Thus an analytic Toeplitz construction with
the \emph{same complete symbol} and factorial
remainders agrees with the Borel realization
up to \(O(e^{-ck})\).
For a connection the common symbol is \(b_u\)
and the reference is \(\nabla^B\).
For the recursively quantized observable the
common symbol is \(E(\h)f\).

This last qualification changes the comparison
with ordinary multiplication symbols.
The recursive projected quantization has
\[
 Q_{f,k}^{\rm rec}
   =T^{(k)}_f-k^{-1}T^{(k)}_{\Dc f}+O(k^{-2}),
\]
whenever it has the indicated actual asymptotic
realization.  If \(\Dc f\ne0\) and the norm limit holds for \(\Dc f\)
(in particular in the compact positive setting), then
\[
 \lim_{k\to\infty}
     k\|Q_{f,k}^{\rm rec}-T^{(k)}_f\|
       =\|\Dc f\|_\infty>0
\]
by \eqref{eq:Toeplitznormlimit}.
The uncorrected \(T^{(k)}_f\) is therefore not
exponentially close to it.
One may instead compare \(Q_f^{\rm rec}\)
to the Toeplitz family with symbol \(Ef\),
or replace the formal scalar observable by
\(E^{-1}f\) to obtain complete Toeplitz symbol
\(f\).  Turning the latter replacement into
an actual Borel statement requires summability
of the inverse construction in the same
direction; formal invertibility alone is
insufficient.

For connection parallel transport, an
exponentially small one-form difference has
a useful consequence when the transports
are uniformly bounded along a fixed path.
Let \(U_1(t,s)\) and \(U_2(t,s)\) be the two
transport operators, and let their difference
of one-forms along the path be \(B_1-B_2\).
Variation of constants gives
\[
 U_1(t,0)-U_2(t,0)
 =-\int_0^t U_1(t,s)(B_1(s)-B_2(s))U_2(s,0)\,ds .
\]
If the two transports are unitary, or have a
common uniform norm bound, the integral is
\(O(e^{-ck})\) on a path of bounded length.
Without such a bound, growth of the transport
must be included; it cannot be discarded
from a holonomy comparison.

\subsection{Curved analytic estimates and the remaining realization questions}
\label{sec:research}
We now address the estimates and continuation questions left by the
conditional realization criteria.  The rank dependence of the entire
curvature cascade can be controlled, not only its first lower symbol.
This proves the mixed Gevrey estimate for general analytic K\"ahler data.
It does not prove directional Borel continuation.  A spectral calculation
below characterizes exactly how restrictive positive-direction summability
already is in the compact flat model.

\subsubsection{A closed curvature formula and its analytic bound}
Write \(\nabla'\) for covariant differentiation in \((1,0)\) directions.
For \(1\le j\le r-1\), define a bundle map
\(\mathcal R_j^r:S^rT\to\bar T^*\otimes S^{r-j}T\) by
\begin{equation}\label{eq:Rjrclosed}
\begin{aligned}
 \mathcal R_j^r(Z;X_1\odot\cdots\odot X_r)
 &=\Sym_{\rm in,out}\!\left[
  ((\nabla')^{j-1}R)(X_1,\ldots,X_{j-1};Z,X_j)X_{j+1}
 \right.\\[-2pt]
 &\hspace{36mm}\left.
       {}\otimes X_{j+2}\otimes\cdots\otimes X_r\right].
\end{aligned}
\end{equation}
Here both symmetrizations are averages, rather than sums; \(\odot\)
denotes the averaged symmetric product.  The semicolon separates
derivative slots from curvature slots.  When \(j=1\), there are no
derivative slots.

\begin{lemma}[Binomial form of the curvature cascade]\label{lem:binomial}
The curvature part of \(B_1^r\) and all its lower components are
\[
 \mathcal C_r=\binom r2\mathcal R_1^r,\qquad
 B_j^r=\binom r{j+1}\mathcal R_j^r\quad(2\le j\le r-1).
\]
Consequently, in compatible projective tensor norms,
\begin{equation}\label{eq:Bmajorant}
 \|B_j^{r,\mathrm{curv}}\|
 \le \binom r{j+1}\|(\nabla')^{j-1}R\|,
 \qquad 1\le j\le r-1,
\end{equation}
where \(B_1^{r,\mathrm{curv}}=\mathcal C_r\).
\end{lemma}
\begin{proof}
The pair sum defining \(\mathcal C_r\) contains \(\binom r2\)
terms.  After averaging over all input slots each gives the same
averaged map \(\mathcal R_1^r\), proving the first identity.
In the recursion \eqref{eq:Brec}, covariant differentiation of a
bundle map differentiates its curvature coefficient and subtracts the
derivatives of all input and output frames.  Thus it replaces
\((\nabla')^{j-2}R\) by \((\nabla')^{j-1}R\), with no derivatives
of the input tensors left over.  After full input symmetrization,
the two terms in that recursion have respectively the multiplicities
\[
 \binom{r-1}{j}\quad\hbox{and}\quad\binom{r-1}{j+1}.
\]
Their sum is \(\binom r{j+1}\).  The boundary case uses
\(\nabla\omega=0\), so differentiation of the prequantum part of
\(B_1^{r-1}\) contributes nothing.  This proves the claim inductively
for every \(r,j\).  In particular no powers of \(k\) occur in these
curvature maps.  A projective tensor norm is nonincreasing under an
averaged permutation of slots; contraction by the indicated curvature
tensor has its multilinear operator norm.  These facts give
\eqref{eq:Bmajorant}.
\end{proof}

Fix finitely many analytic holomorphic coordinate charts and a
complexification on which their metric and connection coefficients
are bounded and the complexified metric is invertible.  Choose two
strictly nested such neighbourhoods.  On the smaller one there are
constants \(C_R,A_R\), independent of \(j\), for which
\begin{equation}\label{eq:analyticR}
 \|(\nabla')^jR\|\le C_R A_R^j j!\quad(j\ge0).
\end{equation}
Here and below a maximum over the finite atlas is understood.
For completeness, split the fixed width loss into \(j\) equal parts.
At each differentiation, Cauchy's estimate costs at most \(Cj\);
the connection acts on at most \(j+4\) tensor slots, and hence costs
at most \(C(j+4)\).  Their product is bounded by
\(C_0(C_1(j+4))^j\).  Since \(j^j\le e^j j!\) and
\((1+4/j)^j\le e^4\), this has the form \eqref{eq:analyticR}.
The \(j=0\) case is covered by increasing \(C_R\).  This argument
also explains why a bound on coordinate derivatives of \(R\) alone
would not have been enough without including its growing number of
covariant derivative slots.

\subsubsection{A weighted analytic scale for the full recursion}
Inside the smaller neighbourhood just chosen, let \(U_\rho\),
\(0<\rho\le\rho_*\), be nested complex coordinate neighbourhoods
with the usual Cauchy estimates for coordinate derivatives.
Use analytic frames for \(T\); they may be chosen holomorphic at
a fixed polarization, but need not be holomorphic throughout a
parameter family.  In such frames split
\(\dbar=d_0+d_\Gamma\) on rank-\(r\) zero-forms, where
\[
 \|d_0v_r\|_{\rho'}\le\frac{C}{\rho-\rho'}\|v_r\|_\rho,
 \qquad \|d_\Gamma v_r\|_{\rho'}\le Cr\|v_r\|_\rho .
\]
The first term differentiates coefficients along the analytic
\((0,1)\) frame, and the second is its tensor connection.
If analytic parameters are present,
include a fixed small complex parameter polydisk in these norms.
Choose \(t_0>2A_R\) and set
\[
 t(\rho)=t_0+\rho,\qquad
 \|v\|_{\rho,t}
   =\sum_{r\ge0}r!\,t^r\|v_r\|_\rho,\qquad
 \mathcal B_\rho=\{v:\|v\|_{\rho,t(\rho)}<\infty\}.
\]
The components are required to agree on chart overlaps.  Fix the
finite atlas and the projective tensor norms once; a maximum of
their chart norms controls each local calculation.  Finite-rank analytic tensors
are dense in the rank completion.

On a rank-\(s\), form-degree-one tensor, the explicit homotopy obeys
\begin{equation}\label{eq:Hnorm}
 \|Hv\|_\rho\le\frac{C_H}{s+1}\|v\|_\rho .
\end{equation}
Indeed \(H=(s+1)^{-1}\sum y^a\iota_a\); contraction with the
inverse of the frame \(\omega(\,\cdot\,,e_a)\) is bounded by a
uniform \(C_H\), and averaged symmetric multiplication has norm
at most one.

\begin{lemma}[The curvature and derivative losses]\label{lem:tameproved}
For \(0<\rho'<\rho\le\rho_*\), the full operator \(T_0=-iHK\)
satisfies
\begin{equation}\label{eq:tameproved}
 \|T_0v\|_{\mathcal B_{\rho'}}
 \le \frac{C_*}{\rho-\rho'}\|v\|_{\mathcal B_\rho}.
\end{equation}
The constant is independent of tensor rank and of the formal order.
\end{lemma}
\begin{proof}
Put \(t=t(\rho)\), \(t'=t(\rho')\), and \(q=t'/t<1\).
For the derivative branch \(d_0\), Cauchy's estimate applies to
the coefficient functions in the chosen analytic frame.
The rank factor cancels exactly:
\[
 \frac{(r+1)!t'^{\,r+1}}{r+1}\|d_0 v_r\|_{\rho'}
 \le\frac{Ct'}{\rho-\rho'}q^r r!t^r\|v_r\|_\rho .
\]
The bounded coefficients of \(H\) can be included in \(C\).
The additional tensor connection contributes at most
\[
 C t'rq^r\,r!t^r\|v_r\|_\rho
 \le\frac{C t't}{t-t'}\,r!t^r\|v_r\|_\rho .
\]
It has the same single width loss because \(t-t'=\rho-\rho'\).
Thus analytic parameter-dependent frames cause no extra order
of loss.

For the curvature branch indexed by \(j\), the output of
\(HB_j^{r,\mathrm{curv}}\) has rank \(r-j+1\).  Combining
\eqref{eq:Bmajorant}, \eqref{eq:analyticR}, and \eqref{eq:Hnorm},
its weighted norm divided by \(r!t^r\|v_r\|_\rho\) is at most
\begin{align*}
 &C_HC_R\,
 \frac{(r-j+1)!}{(r-j+1)r!}
 \binom r{j+1} A_R^{j-1}(j-1)!
                   \frac{t'^{\,r-j+1}}{t^r}\\
 &\hspace{15mm}=
 C_HC_R\,\frac{r-j}{j(j+1)}
 A_R^{j-1}\frac{t'^{\,r-j+1}}{t^r}.
\end{align*}
This cancellation is the main point of the choice \(r!t^r\).
With \(\ell=r-j\ge1\), the last expression is
\[
 C_HC_R\,\frac{t'}t\,
 \frac{\ell q^\ell}{j(j+1)}
                    (A_R/t)^{j-1}.
\]
The elementary inequality
\(\ell q^\ell\le(1-q)^{-1}=t/(t-t')\) gives
\[
 \sum_{j=1}^{r-1}
 C_HC_R\,\frac{t'}t
 \frac{(r-j)q^{r-j}}{j(j+1)}(A_R/t)^{j-1}
 \le \frac{C_HC_R t'}{t-t'}
                 \sum_{j\ge1}(A_R/t)^{j-1}
 \le\frac{2C_HC_R(t_0+\rho_*)}{\rho-\rho'}.
\]
Sum over input ranks \(r\).  Absolute convergence permits the
reordering of these nonnegative bounds and proves the curvature
estimate, first for finite rank and then by completion.
Together with the derivative estimate it proves \eqref{eq:tameproved}.
\end{proof}

\begin{theorem}[General curved analytic Gevrey bounds]\label{thm:curvedGevrey}
Let the K\"ahler data satisfy the bounded analytic-chart hypotheses
at the start of this section, locally uniformly in the analytic
parameters under consideration.  The estimates below apply on the
covered relatively compact sets, and globally if these charts cover
\(M\), as they may when \(M\) is compact.  For either
source \(\eta=0\) or \(\eta=\eta_V\), prescribe scalar coefficients
holomorphic on a common complex neighbourhood and satisfying
\(\|a_p\|\le C_0A_0^pp!\).  Assume the connection source, when
present, is analytic there.  Then on smaller neighbourhoods the
normalized formal solution satisfies
\begin{equation}\label{eq:curvedmixed}
 \|\nabla^jS_r^{[p]}\|
       \le C A^{p+j+r}\frac{(p+j)!}{r!},
 \qquad r\le p+1,\quad j,p\ge0.
\end{equation}
The projected coefficients are Gevrey-one:
\[
 \left\|\sum_r(-1)^r\delta^rS_r^{[p]}\right\|
       \le C_1A_1^pp!.
\]
The conclusions hold with any specified finite number of parameter
derivatives on smaller parameter neighbourhoods.  In particular
they apply to every analytic observable with scalar input \(a=f\)
and to the analytic connection source with scalar input \(a=0\).
\end{theorem}
\begin{proof}
Lemma~\ref{lem:tameproved} verifies, rather than assumes, the
premise of Proposition~\ref{prop:tame}.  The scalar coefficient
norm in \(\mathcal B_\rho\) is its usual analytic norm.
The source \(H\eta\) has finite rank two and finite norm.
For a fixed positive width loss \(\delta\), that proposition gives
\[
 \|S^{[p]}\|_{\mathcal B_{\rho'}}
       \le C A^pp!,\qquad
 \|S_r^{[p]}\|_{\rho'}
       \le \frac{CA^pp!}{r!\,t(\rho')^r}.
\]
We record the additional derivative estimate because it is necessary
for projection.  For a rank-\(r\) analytic tensor \(v\) and a fixed
further width loss, repeated Cauchy estimates give
\[
 \|\nabla^jv\|_{\rho''}
       \le C_2^j(r+j)^j\|v\|_{\rho'}
       \le C_3^j\frac{(r+j)!}{r!}\|v\|_{\rho'}.
\]
The first inequality follows by dividing this further loss into
\(j\) pieces: differentiation costs \(Cj\), and the tensor connection
at step \(\nu\) acts on \(r+\nu\) slots.  For the second, use
\[
 \log\frac{(r+j)!}{r!}
 \ge\int_0^j\log(r+x)\,dx
 \ge j\log(r+j)-j
\]
for \(r>0\), with the \(r=0\) case given by \(j^j\le e^jj!\).
The formal rank bound \(r\le p+1\) now gives
\[
 p!\frac{(r+j)!}{r!}
 \le p!\frac{(p+j+1)!}{(p+1)!}
 \le (j+1)(p+j)!
 \le 2^j(p+j)! .
\]
Combine these inequalities and absorb the fixed factors
\(t(\rho')^{-r}\) into \(A^{p+j+r}\).  This proves
\eqref{eq:curvedmixed}, including \(j=0\).
Proposition~\ref{prop:mixed} proves the projected bound.
All operations are holomorphic in the complexified parameters;
Cauchy's formula on a further fixed parameter loss gives the
stated parameter derivatives.  Equivalently their orders can
be included in the factorial on the right.
\end{proof}

The theorem does not assert that the scalar series
\(-E^{-1}b^\eta\) defining the formal Berry representative satisfies
its scalar-input hypothesis.  The inverse-normalization estimates
will be proved in Theorem~\ref{thm:flat-inverse} for the flat model
and in Theorem~\ref{s4:inverse-normalization} for curved data under
additional hypotheses.
Nor does the theorem extend a local
Borel germ to an unbounded sector: the following result gives an
exact obstruction to such an inference.

\subsubsection{A necessary and sufficient spectral summability condition}
The following elementary Hilbert-space result separates Gevrey
regularity from positive-direction summability without estimating
individual Borel singularities.

\begin{theorem}[Backward heat summability]\label{thm:heatcriterion}
Let \(A\) be a nonnegative self-adjoint operator on a Hilbert space
\(\mathcal H\), with a complete orthonormal eigenbasis
\(Ae_\nu=\lambda_\nu e_\nu\), \(\lambda_\nu\ge0\).
Let \(f\in\bigcap_{p\ge0}\operatorname{Dom}(A^p)\).
For
\[
 \widehat u(\h)=\sum_{p\ge0}\frac{\h^p}{p!}A^pf
\]
the following are equivalent:
\begin{enumerate}[label=(\roman*)]
 \item \(\widehat u\) is positively Borel summable in \(\mathcal H\)
 in the sense of Hypothesis~\ref{hyp:continuation}.
 \item \(f\in\operatorname{Dom}(e^{aA})\) for some \(a>0\).
 \item The displayed power series converges in \(\mathcal H\)
 for \(|\h|\) sufficiently small.
\end{enumerate}
If (ii) holds, the sum is \(e^{\h A}f\), holomorphic for
\(\operatorname{Re}\h<a\); its Borel transform is entire and satisfies
\[
 \|\mathcal B\widehat u(\zeta)\|_{\mathcal H}
       \le \|e^{aA}f\|_{\mathcal H}e^{|\zeta|/a}.
\]
Its positive Laplace sum equals \(e^{\h A}f\) for \(0<\h<a\).
\end{theorem}
\begin{proof}
Write \(f_\nu=\langle f,e_\nu\rangle\), with the pairing linear
in its first entry.  If (i) holds, continuity of this functional
and the identity theorem give, on the entire positive Borel ray,
\[
 \langle\mathcal B\widehat u(\zeta),e_\nu\rangle
       =f_\nu I_0(2\sqrt{\lambda_\nu\zeta}).
\]
The right side is an entire function of \(\zeta\), independent
of the notation for the square root.  Choose any sufficiently
small positive \(\h\) for which the Hilbert-valued Laplace integral
converges.  Passing the bounded functional through this integral
and integrating the nonnegative scalar power series gives
\begin{align*}
 \langle u^\theta(\h),e_\nu\rangle
  &=\frac{f_\nu}{\h}\int_0^\infty
       e^{-\zeta/\h}I_0(2\sqrt{\lambda_\nu\zeta})\,d\zeta\\
  &=f_\nu\sum_{p\ge0}
       \frac{\lambda_\nu^p}{(p!)^2}
       \frac1\h\int_0^\infty e^{-\zeta/\h}\zeta^p\,d\zeta
    =f_\nu e^{\h\lambda_\nu}.
\end{align*}
Monotone convergence justifies the scalar interchange; the case
\(f_\nu=0\) is immediate.  Parseval's identity therefore implies
\(\sum_\nu |f_\nu|^2e^{2\h\lambda_\nu}<\infty\).
This is exactly (ii), with \(a=\h\).  No cancellation between
different Fourier modes can evade this argument.

Conversely assume (ii).  For \(p\ge1\), spectral calculus gives
\[
 \|A^pf\|
 \le \|e^{aA}f\|\sup_{\lambda\ge0}\lambda^pe^{-a\lambda}
 =\|e^{aA}f\|(p/(ea))^p
 \le \|e^{aA}f\|a^{-p}p!.
\]
The \(p=0\) estimate also holds.  The ordinary power series thus
converges for \(|\h|<a\), proving (iii), and its Borel transform
has the stated entire exponential bound.  The spectral series
for \(e^{\h A}f\) is holomorphic for \(\operatorname{Re}\h<a\):
on a compact subset of that half-plane, the remaining positive
gap to \(a\) controls every additional power of \(\lambda_\nu\).
Termwise integration for \(0<\h<a\), now justified by the
geometrically summable norm bounds, identifies the Laplace sum.
This proves (i) as well.

Finally, if (iii) holds, choose a positive \(\h\) inside its
convergence disk.  Applying the eigenfunctionals to the convergent
series again gives coefficients \(f_\nu e^{\h\lambda_\nu}\).
Parseval proves (ii).  This completes all implications.
\end{proof}

\subsubsection{Uniform analytic parameter estimates for the projection}
For the projection and Hankel estimates that follow, assume \(M\) is compact.
We next keep the ambient \(L^2(M,\mathcal{L}^k)\) space fixed, as in the
geometric setup.  All parameter derivatives in this subsection are
in real-analytic local coordinates on \(\Tcal\).  The symplectic
form, Hermitian prequantum line, and its connection are fixed.
The analytic dependence of \(I_\sigma\) implies that of \(g_\sigma\).

\begin{lemma}[Gap and relative form bound]\label{lem:gapform}
On a relatively compact parameter neighbourhood there are uniform
constants \(c,C>0\) and \(k_0\) such that, for \(k\ge k_0\),
\[
 \operatorname{Spec}(\square_{\sigma,k})
       \subset\{0\}\cup[ck,\infty),\qquad
 \|\nabla^{\mathcal{L}^k}s\|_\sigma^2
       \le C\bigl(\|\dbar_\sigma s\|_\sigma^2+k\|s\|^2\bigr),
\]
where \(\square_{\sigma,k}=\dbar_\sigma^*\dbar_\sigma\) on
sections.  At a fixed real parameter \(x\), set
\(A_{x,k}=k^{-1}\square_{x,k}\) and
\(S_{x,k}=(1+A_{x,k})^{1/2}\).
The real-analytic family of scaled quadratic forms extends
holomorphically to a complex parameter neighbourhood and satisfies
\begin{equation}\label{eq:formperturb}
 \bigl\|S_{x,k}^{-1}(A_{z,k}-A_{x,k})S_{x,k}^{-1}\bigr\|
       \le C|z-x|.
\end{equation}
The middle expression is defined as a bounded form operator; its
norm is on the fixed \(L^2\) space.  The constants and the available
complex parameter radius are independent of \(k\ge k_0\).
\end{lemma}
\begin{proof}
We spell out the positivity input, using the K\"ahler identities
in the usual Chern-connection normalization.  The canonical
identification of \(\mathcal{L}^k\)-valued \((0,1)\)-forms with
\(\mathcal{L}^k\otimes K_M^{-1}\)-valued \((m,1)\)-forms is parallel
and isometric.  The curvature of the latter line has the form
\(k\omega+\rho\) after multiplication by \(i\).
The identity
\(\square''=\square'+[iF,\Lambda]\), applied to bidegree
\((m,1)\), gives
\[
 \langle\square''v,v\rangle
       \ge (k-C_0)\|v\|^2 .
\]
To see the coefficient of \(k\), diagonalize the curvature in a
unitary frame.  On a component of an \((m,q)\)-form, the
commutator contributes the sum of the \(q\) eigenvalues
corresponding to its antiholomorphic slots; for \(q=1\) the
\(k\omega\) contribution is \(k\).  The Ricci contribution is
bounded uniformly on the compact parameter and manifold sets.
The nonnegative \(\square'\) term can be dropped.
If \(\square^{(0)}s=\lambda s\), \(\lambda>0\), then
\(\dbar s\ne0\) and
\(\square^{(1)}\dbar s=\lambda\dbar s\).
This proves the asserted gap, for example with \(c=1/2\)
after increasing \(k_0\).

On sections, the same local commutation computation gives
\[
 (\nabla^{\mathcal{L}^k})^*\nabla^{\mathcal{L}^k}
       =2\square_{\sigma,k}+mk .
\]
Equivalently, the Bochner--Kodaira identity on sections reads
\(2\square''=\nabla^*\nabla-i\Lambda F^{\mathcal{L}^k}\).
Since \(F^{\mathcal{L}^k}=-ik\omega\) and \(\Lambda\omega=m\), its scalar
curvature contraction is \(mk\).  Integration gives the energy bound.

The form of \(A_{\sigma,k}\) is
\[
 a_{\sigma,k}(s,t)
       =k^{-1}\langle\dbar_\sigma s,\dbar_\sigma t\rangle_\sigma .
\]
Intrinsically, \(\dbar_\sigma=\pi^{0,1}_\sigma\nabla^{\mathcal{L}^k}\).
Thus this form is the integral of the pairing of the fixed covariant
derivatives, contracted with the analytic family of type projections
and inverse metrics.  Its domain is the common
first Sobolev space for each fixed \(k\).
The coefficient differences on a small complex parameter
polydisk are bounded by \(C|z-x|\).  Extend these coefficients
holomorphically; this means complexifying their real-analytic
expressions, not taking an adjoint at a complex value of \(z\).
Cauchy--Schwarz and the energy estimate imply
\[
 |(a_{z,k}-a_{x,k})(s,t)|
 \le C|z-x|\,
  (a_{x,k}(s,s)+\|s\|^2)^{1/2}
  (a_{x,k}(t,t)+\|t\|^2)^{1/2}.
\]
This is precisely \eqref{eq:formperturb}.  Bounded analytic
coefficients on a fixed complex polydisk and the fixed
prequantum structure make every constant independent of \(k\).
\end{proof}

\begin{theorem}[Uniform analytic Bergman projections]\label{thm:analyticP}
Under the preceding hypotheses, locally in parameters the orthogonal
projections \(P_{\sigma,k}\), \(k\ge k_0\), have holomorphic
extensions \(P_{z,k}\) to a complex parameter polydisk of radius
independent of \(k\), with
\[
 \|P_{z,k}\|\le C,\qquad
 \|\partial_\sigma^\alpha P_{\sigma,k}\|
       \le C C_1^{|\alpha|}\alpha! .
\]
These are operator norms on the fixed \(L^2(M,\mathcal{L}^k)\) spaces.
No power of \(k\) is required in the derivative bound.
\end{theorem}
\begin{proof}
Choose \(0<\gamma<c\), for example \(\gamma=c/2\), and let
\(|\xi|=\gamma\).  With \(A_0=A_{x,k}\) and
\(S=(1+A_0)^{1/2}\), the bounded operator
\[
 M_0(\xi)=S^{-1}(\xi-A_0)S^{-1}
        =(\xi-A_0)(1+A_0)^{-1}
\]
is uniformly invertible.  Indeed spectral calculus gives
\begin{align*}
 \|M_0(\xi)^{-1}\|
 &=\sup_{\lambda\in\operatorname{Spec} A_0}
       \frac{1+\lambda}{|\xi-\lambda|}
 \le \sup_{\lambda\in\{0\}\cup[c,\infty)}
       \frac{1+\lambda}{|\xi-\lambda|}\\
 &\le \max\left(\gamma^{-1},
                 \sup_{\lambda\ge c}\frac{1+\lambda}{\lambda-\gamma}
          \right)=:C_2<\infty .
\end{align*}
Let \(D(z)=S^{-1}(A_{z,k}-A_0)S^{-1}\) be the form
operator of Lemma~\ref{lem:gapform}.  For a sufficiently small
parameter polydisk, independent of \(k\),
\(\|M_0(\xi)^{-1}D(z)\|<1/2\).  The Neumann series gives
\[
 M(z,\xi)^{-1}
    =\bigl(1-M_0(\xi)^{-1}D(z)\bigr)^{-1}M_0(\xi)^{-1},
 \qquad M(z,\xi)=M_0(\xi)-D(z).
\]
The weak resolvent is
\[
 R(z,\xi)=S^{-1}M(z,\xi)^{-1}S^{-1},
 \qquad \|R(z,\xi)\|\le2C_2 .
\]
For real \(z\) this is the ordinary resolvent
\((\xi-A_{z,k})^{-1}\), since its form equation has a unique
solution.  The complex form is closed on the same form domain
after adding a fixed positive scalar; the displayed inverse
also gives its resolvent directly, so no unbounded-operator
differentiation is being used.

Define
\[
 P_{z,k}=\frac1{2\pi i}\int_{|\xi|=\gamma}R(z,\xi)\,d\xi .
\]
It is a bounded holomorphic family.  For real \(z\), the uniform
gap shows that the contour encloses precisely the zero eigenspace,
so this is \(P_{\sigma,k}\).  The integral estimate is
\(\|P_{z,k}\|\le2\gamma C_2\).  Cauchy's formula on a smaller
polydisk proves the multi-index derivative bound.  A finite
parameter cover supplies uniform constants on the prescribed
compact subset.
\end{proof}

\subsubsection{Hankel bounds and the leading observable transport}
\begin{proposition}\label{prop:leadingBerry}
For a smooth function \(f\) and bounded parameter direction \(V\),
\[
 \|(1-P)fP\|\le Ck^{-1/2}\|\dbar f\|_\infty,\qquad
 \|\nabla^{B,e}_VT^{(k)}_f-T^{(k)}_{V[f]}\|
       \le Ck^{-1/2}\|f\|_{C^1}.
\]
If \(b_k(V)\) is uniformly bounded in \(C^1(M)\), the connection
\(\nabla^B+T^{(k)}_{b_k}\) satisfies the same \(O(k^{-1/2})\)
leading transport estimate.  If it admits an expansion of the
form \eqref{eq:induced} in integer powers of \(k^{-1}\), its
coefficient \(A_0(V)\) is zero.
\end{proposition}
\begin{proof}
The spectral gap gives
\(\|(1-P)v\|\le(ck)^{-1/2}\|\dbar v\|\).
Apply this to \(v=fs\), with \(s\) holomorphic.  Since
\(\dbar(fs)=(\dbar f)s\), the first estimate follows.
The Berry endomorphism derivative has the exact expression
\[
 \nabla^{B,e}_VT^{(k)}_f-T^{(k)}_{V[f]}
       =P(\nabla^t_VP)(1-P)fP
          +Pf(1-P)(\nabla^t_VP)P .
\]
Use Theorem~\ref{thm:analyticP}, the Hankel bound for \(f\),
and its adjoint version for \(\bar f\).
For the additional correction, the identity
\[
 [T^{(k)}_b,T^{(k)}_f]=-Pb(1-P)fP+Pf(1-P)bP
\]
and two Hankel bounds give \(O(k^{-1})\) when \(b\) is uniformly
\(C^1\).  Finally \eqref{eq:induced} at its first order would give
\(T^{(k)}_{A_0(V)f}=O(k^{-1/2})\).  The Toeplitz norm limit forces
\(A_0(V)f=0\) for every \(f\).
\end{proof}

This last assertion identifies the leading term if the full local
symbol expansion exists.  It is not a proof of the higher
differential operators \(A_p(V)\).  In particular an operator norm
bound for \(\nabla^t_VP\) does not itself supply its differentiated
kernel expansion.

\subsubsection{Global analytic realizations by optimal truncation}
An analytic symbol in the sense used in analytic Toeplitz analysis has
factorial coefficient bounds on a common complex neighbourhood.
It need not have a Borel transform continuable along a chosen
unbounded sector.  The distinction is present already in the
analytic-symbol and optimal-truncation definitions of
\cite{Charles,Deleporte}.  We use only scalar multiplication and
projection here, and construct no deformation-quantization product.

\begin{theorem}[Truncation with all fixed parameter derivatives]
\label{thm:truncated}
Let \(b(\h)=\sum_{p\ge0}b_p\h^p\) be either projected series
from Theorem~\ref{thm:curvedGevrey}.  On a common complex
neighbourhood suppose \(\|b_p\|\le CA^pp!\).
Choose \(\epsilon>0\) sufficiently small that \(2A\epsilon<1\),
and for sufficiently large \(k\) put
\[
 n_k=\lfloor\epsilon k\rfloor,\qquad
 b_k^\epsilon=\sum_{p=0}^{n_k-1}k^{-p}b_p .
\]
Then, for all \(1\le N\le n_k\),
\begin{equation}\label{eq:trunctail}
 \left\|b_k^\epsilon-\sum_{p=0}^{N-1}k^{-p}b_p\right\|
       \le C' A^NN!k^{-N}.
\end{equation}
On smaller complex neighbourhoods the same statement holds with
every fixed number of spatial and parameter derivatives.
Different allowed positive choices of \(\epsilon\) change
\(b_k^\epsilon\) by \(O(e^{-ck})\), with those derivatives.

If, in addition, \(M\) is compact, the coefficient bounds hold on
a common complex neighbourhood covering all of \(M\), and the
analytic polarization family satisfies Theorem~\ref{thm:analyticP}, then
\[
 Q_{f,k}^\epsilon=T^{(k)}_{b_{f,k}^\epsilon},\qquad
 \nabla_k^\epsilon=\nabla^B+T^{(k)}_{b_{u,k}^\epsilon}
\]
are actual global operators and connections with the complete
projected formal symbols specified by the recursion.  They are
independent of the allowed truncation choice up to an exponentially
small error, including every fixed number of parameter covariant
derivatives.  If a compatible Borel realization exists, it lies
in the same exponential equivalence class.
\end{theorem}
\begin{proof}
For \(p<n_k\), set \(t_p=A^pp!k^{-p}\).  Its consecutive ratio is
\[
 t_{p+1}/t_p=A(p+1)/k\le A\epsilon<1/2 .
\]
The sum from \(p=N\) to \(p=n_k-1\) is therefore at most
\(2t_N\), proving \eqref{eq:trunctail}.
On a fixed smaller neighbourhood, Cauchy's formula bounds a
derivative of multi-order \(\alpha\) by
\(\alpha!\delta^{-|\alpha|}\) times the same tail norm.
These constants do not depend on \(N,k\).  Covariant spatial
derivatives are finite sums of such terms with bounded analytic
connection coefficients for this scalar expression.

For two truncation choices, subtract their common partial sum at
the smaller cutoff.  The same geometric-tail estimate bounds
the difference by
\[
 C A^{n_k}n_k!k^{-n_k}
       \le C(A n_k/k)^{n_k}
       \le C2^{-n_k}=O(e^{-ck}).
\]
The first finitely many levels can be assigned separately and do
not affect any asymptotic assertion.

Orthogonal projection proves the operator estimate on real
parameters because \(\|T^{(k)}_b\|\le\|b\|_\infty\).
For parameter derivatives use the common complex extension from
Theorem~\ref{thm:analyticP}:
\[
 T^{(k)}_{b,z}=P_{z,k}M_{b(z)}P_{z,k},\qquad
 \|T^{(k)}_{b,z}\|\le C_P^2\|b(z)\|_\infty .
\]
Apply Cauchy's formula to this bounded holomorphic operator
family.  Thus ordinary parameter derivatives preserve both the
factorial-tail estimates and the exponential errors.

For completeness, if an endomorphism \(R\) is represented on the
ambient Hilbert space by \(R=PRP\), then
\(\nabla^{B,e}_VR=P(\nabla^t_VR)P\).
A second derivative is the compression of
\[
 (\nabla^t_WP)(\nabla^t_VR)P
       +P(\nabla^t_W\nabla^t_VR)P
       +P(\nabla^t_VR)(\nabla^t_WP),
\]
with the usual correction for a nonconstant vector field.
The uniform bounds for \(P\) and its derivatives show that these
operations retain the same remainder order.  Induction gives
every fixed number of covariant derivatives.
For \(\nabla^B+B_k\), add the commutator \([B_k,R]\).
The constructed \(B_k=T^{(k)}_{b_{u,k}^\epsilon}\), together with all
fixed parameter derivatives, is uniformly bounded by the same
geometric-series argument.  Consequently the induction still
applies.  Finally a compatible Borel sum has the same factorial
remainders by Theorem~\ref{thm:Borel}; Theorem~\ref{thm:comparison}
gives the asserted exponential agreement.
\end{proof}

\begin{corollary}[Differentiated comparison]\label{cor:derivativecomparison}
Represent each of two realized endomorphism families on the fixed
ambient Hilbert space by extending it by zero on the orthogonal
complement of the quantum space.  Suppose both families extend
holomorphically in operator norm to a common complex parameter
neighbourhood and have the same Toeplitz expansion there with
uniform factorial remainder estimates.  Their difference and every fixed
number of its parameter derivatives on a smaller neighbourhood
are exponentially small.  If the projections \(P_{z,k}\) also
have a common uniformly bounded holomorphic extension, as in
Theorem~\ref{thm:analyticP}, the same is true for covariant
derivatives formed with the Berry connection or with a uniformly
bounded analytic Toeplitz correction.  In particular, two
successive derivatives of the remainders are controlled under
these explicit complex-parameter hypotheses.
\end{corollary}
\begin{proof}
Optimal truncation gives the exponential estimate on the complex
neighbourhood.  Operator-valued Cauchy estimates give its ordinary
derivatives.  The compression and commutator formulas just proved
give the covariant derivatives.
\end{proof}

This conclusion concerns differentiated remainders of already
specified expansions.  It does not replace the separate task of
deriving the differential operators \(A_p(V)\) in
\eqref{eq:induced}.  Theorem~\ref{thm:analyticP} controls the
projection itself, and Proposition~\ref{prop:leadingBerry} forces
the classical leading term when an integer-power symbol expansion
is available.  Computing all higher coefficients with uniform
analytic kernel remainders is carried out in
Section~\ref{sec:holonomy} under its explicit kernel hypotheses.

\subsubsection{Sectorial summability in every direction and for the inverse}
The choice of a fixed global Banach space in the summability definition
has a substantial consequence.  Even the forward heat series need not
be summable in the sectorial sense of Hypothesis~\ref{hyp:continuation}.
Existence of the heat semigroup on the positive real axis is a different
statement.  We prove a criterion for both signs of the generator
that also applies to the flat inverse.  Heat-equation summability
and its dependence on continuation of the initial data are classical
subjects \cite{LMS}.  We work in a fixed global Hilbert-space norm
and give the proof in full.

\begin{theorem}[Every-direction spectral criterion]\label{thm:all-directions}
Let \(A\) be any nonnegative self-adjoint operator on a Hilbert space
\(\mathcal H\), let \(f\in\bigcap_{p\ge0}\operatorname{Dom}(A^p)\),
and let \(s\in\Cbb\setminus\{0\}\).  A discrete spectrum is not required.
For the formal series
\[
 \widehat u_s(\h)=\sum_{p\ge0}\frac{s^p\h^p}{p!}A^pf,
\]
the following four conditions are equivalent:
\begin{enumerate}[label=(\roman*)]
 \item It is Borel summable in one direction, with a Hilbert-valued
 Borel transform satisfying Hypothesis~\ref{hyp:continuation}.
 \item It is Borel summable in every direction under that hypothesis.
 \item \(f\in\operatorname{Dom}(e^{aA})\) for some \(a>0\).
 \item The ordinary power series converges in \(\mathcal H\) near zero.
\end{enumerate}
Under (iii), the analytic sum is \(e^{s\h A}f\) on
\(\operatorname{Re}(s\h)<a\), and the entire Borel transform satisfies
\begin{equation}\label{eq:allspectralbound}
 \|\mathcal B\widehat u_s(\zeta)\|
 \le \|e^{aA}f\|\exp(|s\zeta|/a).
\end{equation}
In particular the criterion applies with both \(s=1\) and \(s=-1\).
\end{theorem}
\begin{proof}
Assume (i), with summation direction \(\theta\).  Shrink its open
Borel sector so that its half-opening \(\delta\) satisfies
\(0<\delta<\pi/4\), and write its bound as
\(\|B(\zeta)\|\le C e^{L|\zeta|}\), increasing \(L\) if needed.
For every \(\psi\) with \(|\psi-\theta|<\delta\), the Bochner integral
\[
 u_\psi(\h)=\frac1\h\int_0^{e^{i\psi}\infty}
                 e^{-\zeta/\h}B(\zeta)\,d\zeta
\]
exists whenever
\begin{equation}\label{eq:rotatedLaplacecondition}
 \operatorname{Re}(e^{i\psi}/\h)>L.
\end{equation}
Indeed its integrand norm is bounded by
\(C\exp[-r(\operatorname{Re}(e^{i\psi}/\h)-L)]\)
after putting \(\zeta=e^{i\psi}r\).  This also gives local
holomorphy by dominated differentiation.

We identify this integral on bounded spectral intervals without assuming
that the desired unbounded exponential is already defined.  Let
\(P_R=\mathbf1_{[0,R]}(A)\) and let \(A_R\) be the restriction of
\(A\) to \(P_R\mathcal H\).  It is bounded with norm at most \(R\).
The local Borel series and the identity theorem give
\[
 P_RB(\zeta)=\sum_{p\ge0}
       \frac{s^p\zeta^p}{(p!)^2}A_R^pP_Rf
\]
throughout the Borel sector; the expression on the right is entire.
It may be integrated term by term on the selected ray.  To check this
directly, put \(q=\operatorname{Re}(e^{i\psi}/\h)>0\); the sum of
the integrals of the termwise norms is bounded by
\[
 \frac{\|P_Rf\|}{|\h|}
 \sum_{p\ge0}\frac{(|s|R)^p}{(p!)^2}
          \int_0^\infty e^{-qr}r^p\,dr
 =\frac{\|P_Rf\|}{|\h|q}\exp(|s|R/q)<\infty .
\]
The elementary complex Laplace moment, evaluated for \(q>0\), is
\[
 \frac1\h\int_0^{e^{i\psi}\infty}
          e^{-\zeta/\h}\zeta^p\,d\zeta=p!\h^p.
\]
Consequently
\begin{equation}\label{eq:spectralcutoffsum}
 P_Ru_\psi(\h)=e^{s\h A_R}P_Rf.
\end{equation}

There exist a ray \(\psi\) in the Borel sector and an \(\h\)
satisfying \eqref{eq:rotatedLaplacecondition} for which
\(a:=\operatorname{Re}(s\h)>0\).  Here is the geometric reason
with the angular ranges specified.  The union, over
\(|\psi-\theta|<\delta\), of the angles
\(|\arg\h-\psi|<\pi/2\) is an arc of length \(\pi+2\delta\).
The set of angles where \(\operatorname{Re}(s\h)\le0\) is a
closed semicircle of length \(\pi\).  The former arc cannot be
contained in the latter.  Choose an angle in their difference,
choose the corresponding \(\psi\) with a strict angular margin,
and then make \(|\h|\) small enough to obtain
\eqref{eq:rotatedLaplacecondition}.  This argument is also valid
when the original direction is the forward heat direction.

Let \(\mu_f\) be the spectral measure of \(f\) for \(A\).
The norm of \eqref{eq:spectralcutoffsum} gives
\[
 \int_{[0,R]}e^{2a\lambda}\,d\mu_f(\lambda)
 =\|e^{s\h A_R}P_Rf\|^2
 =\|P_Ru_\psi(\h)\|^2\le\|u_\psi(\h)\|^2.
\]
Monotone convergence as \(R\to\infty\) proves
\(f\in\operatorname{Dom}(e^{aA})\).  Thus (i) implies (iii)
without any assumption on eigenvectors or spectral multiplicities.

If (iii) holds, the same spectral estimate as before yields
\[
 \frac{\|s^pA^pf\|}{p!}
       \le \|e^{aA}f\|(|s|/a)^p.
\]
It proves ordinary convergence for \(|s\h|<a\) and, after
division by one further \(p!\), proves
\eqref{eq:allspectralbound}.  This bound supplies Borel--Laplace
sums in every direction for sufficiently small \(|\h|\).
On their overlap with \(|s\h|<a\) they equal the convergent
series.  The spectral integral defines its continuation
\(e^{s\h A}f\) for \(\operatorname{Re}(s\h)<a\).
Every compact subset has a positive gap to \(a\), which bounds
all differentiated spectral integrands and proves holomorphy.
Thus (iii) implies both (ii) and (iv), while (ii) implies (i).

Finally assume (iv) and choose \(\h=t/s\), with \(t>0\)
small enough to be in its convergence disk.  Applying \(P_R\)
to the convergent sum identifies it with \(e^{tA_R}P_Rf\).
Its norms are bounded independently of \(R\) by the norm of
the unprojected sum.  The preceding spectral-measure argument,
now with \(a=t\), proves (iii).  All four conditions are equivalent.
\end{proof}

\subsubsection{Precisely what is resolved and what remains}
The general curved mixed majorant is proved by
Theorem~\ref{thm:curvedGevrey}: the binomial curvature formula and
the \(r!t^r\) weights control every curvature derivative and every
tensor rank.  This yields local Borel germs for both normalized
constructions and factorial projected symbols.  The raw-series
admissibility criterion in \eqref{eq:admissiblesum} remains a
separate condition at a specified numerical level.  In particular,
the tensor radius used for a Borel sum must be large enough for
the \(k\)-dependent covariant-jet bounds on its section domain.
A Gevrey estimate alone does not establish this numerical condition.

Section~\ref{sec:examples} applies
Theorems~\ref{thm:heatcriterion} and~\ref{thm:all-directions} to
the compact flat model.  There the Gaussian Fourier condition
characterizes sectorial summability of the scalar heat series for
both signs and every direction.  The same criterion applies to
the projected symbols of the corresponding constant-family
connections.  The flat examples also show why real analyticity
alone cannot ensure positive-direction continuation.  For the flat
inverse, Gevrey-one estimates and a positive-ray heat realization
with factorial remainders remain available.  This realization uses
a parabolic Borel domain.  Sectorial continuation requires the
additional Gaussian condition.

For general curved data, numerical continuation and raw action
require additional hypotheses on the chosen source and section domains.
In particular, the sectorial bounds of
Hypothesis~\ref{hyp:continuation} and the raw-series admissibility
criterion \eqref{eq:admissiblesum} are separate conditions.
No general identification of the curved operator \(E\) with a heat
semigroup has been used.

Uniform analytic parameter bounds for \(P_k\) are proved in
Theorem~\ref{thm:analyticP}.  Differentiated factorial remainders
follow from common complex-parameter bounds, as in
Corollary~\ref{cor:derivativecomparison}.
Theorem~\ref{s4:thm-induced} supplies the full local analytic symbol
of the induced endomorphism connection, including the moving projection,
under uniform analytic kernel hypotheses.  Theorem~\ref{s4:inverse-normalization}
supplies curved Gevrey-one inverse normalization under its additional
kernel and coherent-jet hypotheses.  The flat case uses only
the explicit estimates for the heat exponential.
The norm estimate in Proposition~\ref{prop:leadingBerry} identifies
the leading coefficient; the kernel calculation is what supplies
the higher coefficients.

Finally, in this compact setting, Theorem~\ref{thm:truncated}
gives actual global quantizations and connections for analytic data, well defined
modulo exponentially small errors, whether or not a directional
Borel sum exists.  These are realizations on the quantum bundle.
They are not asserted to come from convergent local ambient
infinite-order operators, to be exactly projectively flat, or to
satisfy an exact Dirac identity on arbitrary observables.
For observables transported by an already projectively flat Hitchin
connection, Section~\ref{sec:holonomy} supplies the additional
transport argument: Theorem~\ref{s4p:exact-completion} gives an exact
parallel completion with the corrected full symbol, and
Theorem~\ref{s4p:exponential-repair} proves exponential closeness to
the corrected truncation in the stated rigid analytic setting.
These results do not impose flatness on an arbitrary newly constructed
quantum connection.  For the fixed-colour curve operators of
Subsections~\ref{probe:section}--\ref{real:transfer}, the additional identity
\eqref{v26:right} will verify the summation and action estimates
directly, including the identification with the prescribed geometric
operator.

\section{Geometric examples}
\label{sec:examples}

We apply the obstruction criteria of Section~\ref{sec:finite}, the
formal construction of Section~\ref{sec:infinite}, and the analytic
results of Section~\ref{sec:analytic} to concrete phase spaces.
We begin with explicit differential operators on flat domains,
projective spaces, and polarized tori.  We then study curved families
and obstructions to finite-order quantization.  For the universal
curve, each fibre is a phase space and the moduli space is the base.
In Section~\ref{sec:holonomy} the moduli spaces themselves serve as
phase spaces.

\subsection{Explicit finite observable calculations}
\label{subsec:geometric-examples}

On a flat K\"ahler domain, suppose \(\bar\nabla^{\,N+1}f=0\).
Then the terminating formula is
\begin{equation}\label{eq:flatfinite}
 Q_fs=\sum_{r=0}^N\frac{\h^r}{r!}
       \nabla^r_{\widetilde g^{\otimes r}\cdot\bar\nabla^{\,r}f}s.
\end{equation}
Indeed, the covariant derivative of the rank-\(r\) coefficient
cancels the prequantum-curvature contraction of the rank-\((r+1)\)
coefficient.  The only residual is the covariant derivative of
the highest coefficient, which vanishes by hypothesis.
This is the flat specialization of Theorem~\ref{thm:commutation}.

For a concrete Bargmann--Fock example, let \(E\) be a Hermitian vector
space, let \(\ell\in E^*\), and let \(v\in E\) be characterized by
\(\widetilde g\cdot\dbar\overline\ell=v\).  Write \(D_v\) for
ordinary directional differentiation of holomorphic functions on \(E\).
In the canonical Fock trivialization, the prequantum connection obeys
\(\h\nabla_v=\h D_v-\overline\ell\).  Consequently, for holomorphic \(a\),
\[
 Q_{a\overline\ell^{\,N}}=a(\overline\ell+\h\nabla_v)^N
                          =a\h^ND_v^N.
\]
The coefficients commute since \(D_v\overline\ell=0\).  In particular
\[
 Q_{\overline\ell}=\h D_v,\quad
 Q_{\overline\ell^{\,2}}=\h^2D_v^2,\quad
 Q_{\ell\overline\ell}=\h\ell D_v,\quad Q_\ell=\ell.
\]
These are identities on holomorphic germs; boundedness on a specified
Hilbert space is a separate question.

For the compact example \(M=\mathbb P^1\), take \(\mathcal{L}=\Ocal(1)\) with
its Fubini--Study metric.  Fix an orthonormal basis \(e_0,e_1\) of
\(\Cbb^2\), with dual linear functions \(\ell_0,\ell_1\), and set
\[
 f_m=\frac{|\ell_1|^2}{\|\,\cdot\,\|^2},\qquad
 f_+=\frac{\overline\ell_0\ell_1}{\|\,\cdot\,\|^2},\qquad
 f_-=\frac{\overline\ell_1\ell_0}{\|\,\cdot\,\|^2},\qquad f_0=1-2f_m.
\]
The homogeneous ratios descend to global functions on projective space.
Identify \(H^0(\mathbb P^1,\Ocal(k))\) with homogeneous degree-\(k\)
polynomials on \(\Cbb^2\), and put \(D_j=D_{e_j}\).  The first-order
formula of Proposition~\ref{prop:firstobservable} becomes
\begin{equation}\label{eq:CPoperators}
 Q_{f_m}=\h\ell_1D_1,\quad
 Q_{f_+}=\h\ell_1D_0,\quad
 Q_{f_-}=\h\ell_0D_1,\quad
 Q_{f_0}=\h(\ell_0D_0-\ell_1D_1).
\end{equation}
Euler's identity \(\ell_0D_0+\ell_1D_1=k\) gives the last equality
with \(1-2Q_{f_m}\).  The identities follow directly from the
infinitesimal linear action on homogeneous polynomials, equivalently
from the prequantum lift of the corresponding Hamiltonian action.
On \(\ell_0^{k-j}\ell_1^j\), raising has coefficient \(1-j/k\)
and lowering has coefficient \(j/k\).  The raising term therefore
vanishes at the top weight, and
\[
 [Q_{f_-},Q_{f_+}]=\h Q_{f_0}.
\]
Each operator preserves homogeneous degree and hence is global on
\(\Ocal(k)\).  Since \(f_- = \overline{f_+}\), we have
\(Q_{f_+}^*=Q_{f_-}\).  Thus \(zQ_{f_+}+\bar zQ_{f_-}\) is symmetric
in the quantum metric for every \(z\in\Cbb\).  This also exhibits
nonscalar holomorphic differential operators and explains why
projective uniqueness is not automatic on \(\mathbb P^1\).

\subsection{Projective spaces and homogeneous Hamiltonian observables}
\label{subsec:nonmoduli-homogeneous}
The first-order criterion gives curved compact examples in every
dimension.  It also distinguishes a finite-order operator at a fixed
level from a quantization prescription whose order stays bounded as the
level grows.

\begin{proposition}[Projective matrix observables and finite matrix units]
\label{prop:nonmoduli-projective}
Let \(M=\mathbb P^d\), \(d\ge1\), with its Fubini--Study form normalized
by \([\omega]=2\pi c_1(\Ocal(1))\), and take \(\mathcal{L}=\Ocal(1)\).
In homogeneous coordinates \(z_0,\ldots,z_d\), put
\[
 f_{ab}([z])=\frac{\bar z_a z_b}{\sum_{j=0}^d|z_j|^2},
 \qquad 0\le a,b\le d.
\]
Under the identification of \(H^0(M,\mathcal{L}^k)\) with homogeneous polynomials
of degree \(k\), their first-order quantizations are
\begin{equation}\label{eq:nonmoduli-projective-moments}
 Q_{f_{ab}}=\frac1k z_b\partial_{z_a},\qquad
 \sum_{a=0}^d Q_{f_{aa}}=\id,
\end{equation}
and
\[
 [Q_{f_{ab}},Q_{f_{ce}}]
   =\frac1k\bigl(\delta_{ae}Q_{f_{cb}}
                    -\delta_{cb}Q_{f_{ae}}\bigr).
\]
Moreover, every endomorphism of \(H^0(M,\mathcal{L}^k)\) is induced by a global
holomorphic differential operator of order at most \(k\) on \(\mathcal{L}^k\).
\end{proposition}
\begin{proof}
The real and imaginary parts of the matrix functions are Hamiltonians
for the unitary linear action on projective space.  Their Hamiltonian
flows are holomorphic, so Proposition~\ref{prop:firstobservable} applies.
Computing its Chern covariant derivative in a homogeneous trivialization
gives \eqref{eq:nonmoduli-projective-moments}; equivalently this is the
infinitesimal prequantum lift of the linear action, with the normalization
of \eqref{eq:firstobservable}.  This is the same computation as
\eqref{eq:CPoperators}, with arbitrary coordinate indices.  Euler's
identity on degree-\(k\) polynomials gives the sum, and the displayed
commutator follows by differentiating the two linear coefficients.

For multi-indices \(\alpha,\beta\in\Nbb^{d+1}\) with
\(|\alpha|=|\beta|=k\), define
\begin{equation}\label{eq:nonmoduli-projective-units}
 D_{\beta\alpha}
     =\frac{z^\beta}{\alpha!}\partial_z^\alpha .
\end{equation}
This differential operator is invariant under the scalar action on
\(\Cbb^{d+1}\setminus\{0\}\): its coefficient and its derivatives have
opposite weights.  Consequently it acts on weight-\(k\) holomorphic
functions and descends to a holomorphic differential operator on
\(\Ocal(k)\), of order at most \(k\).  This descent is local on the
base: in any trivialization of the scalar bundle, replace the derivatives
in the scalar direction by their action on a weight-\(k\) function.
For every degree-\(k\) monomial,
\[
 D_{\beta\alpha}z^\gamma=\delta_{\alpha\gamma}z^\beta.
\]
Indeed, \(\partial^\alpha z^\gamma\) can be nonzero only when
\(\gamma_j\ge\alpha_j\) for every \(j\), and equality of total
degrees then forces \(\gamma=\alpha\).  Thus these operators act as
all matrix units, proving the last assertion.
\end{proof}

The Fubini--Study metric is nonflat.  This example has many nonscalar
holomorphic differential operators, so the scalar-uniqueness conclusion
of Proposition~\ref{prop:unique} does not apply.  The last assertion is
at a fixed numerical level: its bound \(k\) grows with the level, and
it does not say that every prescribed smooth function has a terminating
quantization, or that the resulting scalar symbol is independent of
\(k\).

\begin{example}[Grassmannians and integral coadjoint orbits]
\label{ex:nonmoduli-grassmannians}
Let \(M=\operatorname{Gr}(p,N)\), \(0<p<N\), with its Pl\"ucker line
\(\mathcal{L}=\det\mathcal S^*\), where \(\mathcal S\) is the tautological bundle,
and the invariant K\"ahler form representing \(2\pi c_1(\mathcal{L})\).
For a Hermitian matrix \(A\), let
\[
 f_A(W)=\tr(A P_W),
\]
where \(P_W\) is the orthogonal projection onto \(W\).
These are the components of the Hamiltonian moment map, with the sign
of the infinitesimal action chosen to agree with
\(\iota_{X_f}\omega=df\).  Their flows are the unitary action on the
Grassmannian and hence preserve the complex structure.  Therefore
\[
 Q_{f_A}=f_A+\frac{i}{k}\nabla_{X_{f_A}'}
\]
is an exact first-order operator on holomorphic germs and on
\(H^0(M,\mathcal{L}^k)\).  It is symmetric when \(A\) is Hermitian, and the
prequantum commutator is exact on this Hamiltonian Lie algebra.
The same argument applies to an integral compact coadjoint orbit with
its invariant complex polarization and equivariant prequantum line,
using its moment-map components; see \cite{Kostant}.

For the Grassmannian, \(\dim_\Cbb M=p(N-p)\).  It contains projective
lines obtained by varying a one-dimensional subspace between a fixed
\((p-1)\)-plane and a fixed \((p+1)\)-plane, so its invariant metric is
not flat.  Indeed, a holomorphic map from \(\mathbb P^1\) to a compact
flat K\"ahler manifold lifts to its Euclidean universal cover and is
constant.  Products of the displayed operators give terminating
holomorphic differential operators of higher order.  Their scalar
components in the covariant splitting belong to \(\Ocal_{r,k}\) at
order at most \(r\); this does not identify that scalar component with
the uncorrected product of the moment-map functions.
\end{example}

\subsection{Polarized tori in arbitrary dimension}
\label{subsec:nonmoduli-tori}
The obstruction maps can be injective even when positive-degree
holomorphic symbols never vanish.  Flat polarized tori give an explicit
calculation in every degree and a complete finite-dimensional family of
polarizations.  Their interpretation here is simply as compact phase
spaces with a lattice; no representation-space description is needed.

Let \(M=V_{\Rbb}/\Lambda\) be a real torus of dimension \(2d\), with
a constant symplectic form satisfying
\([\omega/(2\pi)]\in H^2(M,\mathbb Z)\), and fix its prequantum line
and connection.  For a translation-invariant compatible complex
structure \(I\), write \(W=T^{1,0}_0M\).  The holomorphic tangent bundle
is trivial, and
\[
 H^0(M,S^rT)=S^rW,\qquad
 h^0(M,S^rT)=\binom{d+r-1}{r}.
\]

\begin{proposition}[All-degree injectivity and the torus heat connection]
\label{prop:nonmoduli-torus-connection}
For every \(r\ge1\) and \(k>0\),
\begin{equation}\label{eq:nonmoduli-torus-theta}
 \Theta_{r,k}(S)=\bigl[ikr(\iota\omega)\lrcorner S\bigr]
\end{equation}
is injective.  Hence \(H^0(E_{N,k})=\Cbb\) for every finite \(N\).
The family of all translation-invariant compatible complex structures,
parametrized by the Siegel space \(\mathfrak H_d\) of complex dimension
\(d(d+1)/2\), has the locally preserving connection
\begin{equation}\label{eq:nonmoduli-torus-connection}
 \widehat\nabla_V=\nabla^t_V+\frac{1}{4k}\nabla^2_{G(V)}.
\end{equation}
It is projectively flat and is the unique finite-order locally
preserving connection modulo scalar parameter one-forms.  In a
direction with \(\mu(V)\ne0\), the minimal order of a locally preserving
correction is two.  This includes every real direction with
\(V[I]\ne0\).
\end{proposition}
\begin{proof}
All holomorphic tangent symbols are constant: their coefficients in a
translation-invariant frame are global holomorphic functions on a
connected compact complex manifold.  Both tangent curvature and
divergence vanish, so the first lower symbol is exactly the constant
form in \eqref{eq:nonmoduli-torus-theta}.  Constant forms represent the
harmonic Dolbeault cohomology of the flat torus.  Contraction with
\(\omega\) identifies \(W\) with \((\overline W)^*\), and the map
\[
 S^rW\longrightarrow (\overline W)^*\otimes S^{r-1}W,
 \qquad S\longmapsto r(\iota\omega)\lrcorner S
\]
is injective: after this identification it is the derivative of the
homogeneous degree-\(r\) polynomial corresponding to \(S\).  A
homogeneous polynomial of positive degree with zero derivative is zero.
The harmonic representative is therefore nonzero whenever \(S\ne0\).
This proves injectivity, and Proposition~\ref{prop:unique} gives the
assertion about \(H^0(E_{N,k})\).

The tensors \(G(V)\) are translation invariant.  Put
\(S_2=G(V)/(4k)\) and \(S_1=S_0=0\).  Since tangent curvature is
zero, the rank-two equations reduce to
\[
 \dbar S_2=0,\qquad
 -2ik(\iota\omega)\lrcorner S_2
     =-\tfrac i2(\iota\omega)\lrcorner G(V)=\mu(V),
 \qquad \dbar S_0=0.
\]
Thus \eqref{eq:nonmoduli-torus-connection} preserves holomorphic germs.
The quantum spaces form a smooth bundle of constant rank: for the
polarization type \((d_1,\ldots,d_d)\), positivity, the triviality of
the canonical line, and Riemann--Roch give
\(h^0(M_I,\mathcal{L}^k)=k^d\prod_jd_j\).
Injectivity through every order proves projective uniqueness and,
through order three, projective flatness by
Proposition~\ref{prop:unique}.  Finally, if \(\mu(V)\ne0\), it is a
nonzero constant harmonic \((0,1)\)-form with values in \(T\).
An order-one locally preserving correction would require
\(\dbar S_1=\mu(V)\), contradicting this nonzero cohomology class.
For real \(V\) the two type components of \(V[I]\) are conjugate, so
\(V[I]\ne0\) implies \(\mu(V)\ne0\).
\end{proof}

The local qualification is essential even in dimension one.
On an elliptic curve with \(\deg \mathcal{L}^k=d>0\), put \(H=H^0(M,\mathcal{L}^k)\).
The evaluation \(j_x^d:H\to J_x^d\mathcal{L}^k\) is injective for every \(x\),
since a nonzero section has a zero divisor of degree \(d\).
Smooth metrics give smooth left inverses
\(R_x=((j_x^d)^*j_x^d)^{-1}(j_x^d)^*\), also in a local family.
For any \(A\in\End H\), the jet functional
\(u_x=\operatorname{ev}_x A R_x\) gives a smooth differential operator
of order at most \(d\) by \eqref{eq:q}, acting as \(A\) on global sections.
When \(d\ge2\), take a smooth nonscalar \(A\) locally in the parameter
and add \(\alpha u\) to the heat connection.  This preserves the global
quantum spaces.  At a parameter where the one-form \(\alpha\) vanishes
and \(d\alpha\ne0\), the curvature changes by \((d\alpha)A\).
When \(d=1\), a local quantum frame \(s_\sigma\) has a single simple
zero on each fiber, so \(j_x^1s_\sigma\) never vanishes.  A smooth
first-order jet functional depending linearly on \(V\) can therefore send
\(j_x^1s_\sigma\) to \(-\nabla^t_Vs_\sigma(x)\), making the frame
horizontal with an order-at-most-one correction on global sections.

The finite-dimensional quantum connection in
\eqref{eq:nonmoduli-torus-connection} has complete transport along
every smooth path on a compact parameter interval.  Its curvature is
scalar; the displayed normalization is not asserted to be flat.
The theta-function heat equation supplies the familiar flat scalar
normalization over the Siegel space
\cite{AndersenAbelian2005,AndersenBlaavand2011}.
This example also shows why the number of holomorphic symbols alone
does not determine the order or ambiguity of a preserving connection:
there are symbols in every positive degree, but every global
holomorphic differential operator on the prequantum power is scalar,
as its first lower-symbol obstruction excludes a nonzero top symbol
of positive degree.

\subsection{Product quantization and nonflat families with a quadratic connection}
\label{subsec:product-examples}
Products give genuinely varying, nonflat examples for which a preserving
connection can be computed without the cohomological assumptions used in
the rigid order-two formula.  They also show why existence and projective
uniqueness must be distinguished.

\begin{proposition}[Tensor products of preserving operators]
\label{prop:product-observables}
Let \((M_i,\omega_i,\mathcal{L}_i)\), \(i=1,2\), be prequantized K\"ahler
manifolds, and give
\[
 M=M_1\times M_2,\qquad
 \omega=\operatorname{pr}_1^*\omega_1+
             \operatorname{pr}_2^*\omega_2,\qquad
 \mathcal{L}=\mathcal{L}_1\boxtimes \mathcal{L}_2
\]
the product structures.  Suppose \(Q_i\) is a locally preserving
differential operator on \(\mathcal{L}_i^k\), of order at most \(N_i\),
with scalar covariant symbol \(f_i\).  Then
\(Q_1\boxtimes Q_2\) is a locally preserving operator on \(\mathcal{L}^k\),
of order at most \(N_1+N_2\), with scalar symbol
\(\operatorname{pr}_1^*f_1\operatorname{pr}_2^*f_2\).
If the two manifolds are compact, then
\[
 H^0(M,\mathcal{L}^k)=H^0(M_1,\mathcal{L}_1^k)\otimes H^0(M_2,\mathcal{L}_2^k),
\]
and the induced quantum operator is the tensor product of the two
factor operators.
\end{proposition}
\begin{proof}
The product Chern connection has no mixed connection or curvature
terms.  Operators lifted from different factors commute, and the
coefficients lifted from one factor are covariantly constant in the
directions of the other.  The product rule therefore expresses their
composition as the symmetrized tensor products of their covariant
symbols.  Only the product of the two rank-zero symbols contributes
to rank zero.  Each lifted operator commutes with the other factor's
Dolbeault operator and preserves holomorphic germs in its own factor;
their composition consequently preserves holomorphic germs on the
product.  The last assertion follows from the holomorphic K\"unneth
identification and the action on decomposable sections.
\end{proof}

\begin{example}[A curved product with an exact quadratic connection]
\label{ex:nonflat-product-connection}
Let \((Y,\omega_Y,\mathcal{L}_Y)\) be any fixed compact prequantized K\"ahler
manifold.  Let \(A\) be a fixed real two-torus with a translation-invariant
area form \(\omega_A\) such that \([\omega_A/(2\pi)]\) is integral, a
fixed prequantum line \(\mathcal{L}_A\), and the family \(I_\tau\), \(\tau\in\mathbb H\),
of compatible translation-invariant complex structures.  On
\[
 M=Y\times A,\qquad
 \mathcal{L}=\mathcal{L}_Y\boxtimes \mathcal{L}_A,
\]
vary only the second complex structure.  If \(G_A(V)\) denotes
the variation bivector on that factor, extended by zero on the first,
then
\begin{equation}\label{eq:product-heat-connection}
 \widehat\nabla_V
   =\nabla^t_V+\frac1{4k}\nabla^2_{G_A(V)}
\end{equation}
preserves every local holomorphic germ and is projectively flat on the
quantum bundle whenever its rank is nonzero.  The family is nonconstant whenever the elliptic
polarization varies, and the product K\"ahler metric is nonflat
whenever the metric on \(Y\) is nonflat.

Indeed, the source \(\mu(V)\) and the bivector \(G_A(V)\) have
only torus components.  The component equations for
\eqref{eq:nonmoduli-torus-connection} hold on this factor because
its tangent curvature and all mixed curvature components vanish,
and its bivector is parallel.
Thus \eqref{eq:product-heat-connection} is an exact local correction.
The quantum bundle and its connection are
\[
 H^0(Y,\mathcal{L}_Y^k)\otimes H^0(A,I_\tau,\mathcal{L}_A^k),\qquad
 \id\otimes\widehat\nabla^A,
\]
where the first factor is a fixed vector space.  The elliptic heat
connection is projectively flat by
Proposition~\ref{prop:nonmoduli-torus-connection} in dimension one.
Its tensor product with a fixed vector space has the same scalar
curvature, proving the claim.  Its parallel transport is the identity
on the first factor tensored with the elliptic quantum transport.

For example, take \(Y=\mathbb P^1\),
\(\mathcal{L}_Y=\Ocal(1)\), and the Fubini--Study metric.  This gives a
nonflat compact complex surface with a one-complex-dimensional family
of polarizations and the explicit quadratic correction above.  The
operators \eqref{eq:CPoperators}, acting on the first factor, are
exactly parallel for this connection.  They also show that projective
uniqueness fails: adding a parameter one-form times a nonscalar
first-factor preserving operator still gives a preserving connection.
If \(d=\deg \mathcal{L}_A>0\), its quantum rank is
\[
 \dim H^0(M,\mathcal{L}^k)=(k+1)kd.
\]
Here \(h^0(\mathbb P^1,\Ocal(k))=k+1\), and Riemann--Roch
and Serre duality on the elliptic factor give \(h^0(\mathcal{L}_A^k)=kd\).
Thus the construction has a nonzero finite-dimensional quantum space
at every positive level, with no summation or infinite-order domain
condition.
\end{example}

\subsection{A curved connection family with an explicit Borel sum}
The rigid construction gives an actual summable connection
example without requiring a flat metric.
Assume \(M\) is compact and its geometric data and normalized primitives are
real analytic.  Put \(q=\lambda/2\) and define tensors
independent of \(\h\) by
\[
 S_*=\frac14G(V),\qquad
 A_*=\delta S_*+2S_*\cdot dF,\qquad
 \dbar a_*=i\omega(\,\cdot\,,A_*).
\]
Choose \(a_*\) with zero mean.  The scalar right side is
closed by the order-two calculation.  Under
\(H^{0,1}(M)=0\), its normalized primitive exists;
analytic elliptic regularity gives analyticity on \(M\).
Locally in analytic parameters, the constant scalar
kernel and the inverse construction in
Theorem~\ref{thm:finite} give analytic dependence as well.

In this notation the exact order-two symbols are
\begin{equation}\label{eq:rationalconn}
 S(\h)=\frac{\h}{1+q\h}S_*,\qquad
 A(\h)=\frac{\h}{1+q\h}A_*,\qquad
 a(\h)=\frac1{1+q\h}a_*.
\end{equation}
The last formula follows directly from
\(ik\omega(\,\cdot\,,A(\h))
 =(1+q\h)^{-1}i\omega(\,\cdot\,,A_*)\).
Their projected symbol is
\[
 b_u(\h)=\frac{a_*+\h c_*}{1+q\h},\qquad
 c_*=\delta^2S_*-\delta A_*.
\]
The projected formal expansion is infinite precisely when \(q\ne0\)
and \(c_*\ne q a_*\), although the differential order is at most two.
Its Borel transform is entire and explicitly
\begin{equation}\label{eq:rationalBorel}
 \mathcal B b_u(\zeta)
 =a_*e^{-q\zeta}
     +c_*\frac{1-e^{-q\zeta}}q ,
\end{equation}
with the second quotient interpreted as \(\zeta\)
when \(q=0\).
Indeed the coefficient of \(\h^p\), \(p\ge1\),
is \((-q)^{p-1}(c_*-q a_*)\), giving precisely
\eqref{eq:rationalBorel}.

For positive \(\h\) with
\(1/\h>\max(0,-q)\), the elementary integrals
\[
 \frac1\h\int_0^\infty e^{-\zeta/\h}e^{-q\zeta}d\zeta
     =\frac1{1+q\h},\qquad
 \frac1\h\int_0^\infty e^{-\zeta/\h}
            \frac{1-e^{-q\zeta}}q\,d\zeta
     =\frac{\h}{1+q\h}
\]
recover \(b_u\) exactly.  The same calculation sums
each raw coefficient in \eqref{eq:rationalconn}.
There are only three tensor ranks, so no infinite-rank
domain issue remains.  This gives Borel resummation
of the formal Hitchin connection in this analytic
rigid case, followed by the exact Toeplitz identity
\(\widehat\nabla=\nabla^B+T^{(k)}_{b_u}\).
The exceptional value \(1+q\h=0\) is the resonance
already excluded in the finite construction.

\subsection{Flat exponential observables and the exact Toeplitz comparison}
Let \(E\) be an \(m\)-dimensional Hermitian vector space, with pairing
linear in its first entry.  Use its canonical Bargmann--Fock prequantum
structure, of potential \(\|w\|^2\), and take
\[
 f(w)=\exp\bigl(\ell(w)+\langle v,w\rangle\bigr),
                         \qquad \ell\in E^*,\quad v\in E.
\]
The flat formula gives \(S_{r,f}=\h^rfv^{\otimes r}/r!\).
In the canonical trivialization,
\(\nabla_v=D_v-\h^{-1}\langle v,\,\cdot\,\rangle\), where \(D_v\)
is ordinary directional differentiation.  Since the antiholomorphic
linear function commutes with \(D_v\), summation gives
\begin{equation}\label{eq:FockQ}
 Q_fs(w)=f(w)\exp(\h\nabla_v)s(w)
             =e^{\ell(w)}s(w+\h v).
\end{equation}
A sufficient condition for this Taylor expansion is that
\(t\mapsto s(w+t v)\) be holomorphic on a disk about \(0\)
of radius strictly larger than \(|\h|\).  For example,
in one dimension with \(v=1\), \(\ell=0\) and \(\h=1/k\), the germ
\(s(z)=(1-2kz)^{-1}\) gives Taylor terms \(2^r\) at zero.
Thus \eqref{eq:FockQ} illustrates the domain restriction in
Subsection~\ref{subsec:tuple-realization}.  It applies to entire
sections and to germs with sufficient Taylor radius.  For
Hilbert-space identities require square integrability of the output
as well.

Write \(d\nu_\h(y)=(\pi\h)^{-m}e^{-\|y\|^2/\h}d\operatorname{vol}_E(y)\).
The Fock reproducing kernel is \(\exp(\langle w,y\rangle/\h)\).
For polynomials, and then on the common integrable domain, reproduction
therefore yields
\begin{align*}
 T^{(k)}_f s(w)
 &=\int_E e^{\langle w,y\rangle/\h}
       e^{\ell(y)+\langle v,y\rangle}s(y)\,d\nu_\h(y)\\
 &=e^{\ell(w+\h v)}s(w+\h v)=e^{\h\ell(v)}Q_fs(w).
\end{align*}
Consequently
\begin{equation}\label{eq:Fockcomparison}
 E(\h)f=e^{-\h\ell(v)}f,\qquad Q_f=T^{(k)}_{E(\h)f}.
\end{equation}
The scalar series converges, its Borel transform is entire of at most
exponential type, and its positive Laplace sum recovers this expression
for small positive \(\h\).  Finite linear combinations give further
summable examples \cite{Bargmann}.

For comparison, the covariant Berezin symbol is the Gaussian average
\[
 \mathcal B_\h f(w)=(\pi\h)^{-m}\int_E
       e^{-\|y-w\|^2/\h}f(y)\,d\operatorname{vol}_E(y).
\]
Its expansion is \(\mathcal B_\h f\sim e^{\h\Dc}f\), and on the
exponential above it is \(e^{\h\ell(v)}f\).  The opposite sign in
\(Ef\) distinguishes the covariant and contravariant symbols, and
explains the symbol change in the exact Toeplitz comparison.

\subsection{Vanishing hypotheses in higher dimensions}
Let \(M\) be a connected compact K\"ahler manifold.  The following
higher-dimensional applications use vanishing of positive-degree
holomorphic symbols; these geometric hypotheses are not assumptions
on the general symbol calculus.
Kobayashi's vanishing results \cite{Kobayashi} give
\(H^0(S^rT)=0\), \(r>0\), if \(c_1(M)<0\), or if
\(c_1(M)=0\) and \(\pi_1(M)\) is finite.  The analytic mechanism
in the negative case can be seen in a K\"ahler--Einstein metric
with \(\operatorname{Ric}=-a g\), \(a>0\):
for a holomorphic contravariant rank-\(r\) tensor \(S\),
the integrated Bochner identity is
\[
 0=\|\nabla S\|_{L^2}^2+ar\|S\|_{L^2}^2.
\]
Each contravariant slot contributes the same negative Ricci
endomorphism before it is moved to the right side.  Thus \(S=0\).
In the Ricci-flat case the identity makes \(S\) parallel; the
finite fundamental group and the holonomy argument in the
cited theorem exclude positive-degree symmetric invariants.
A flat torus, whose fundamental group is infinite, correctly
falls outside that assertion.

For a smooth minimal projective surface \(Y\) of general type,
Bogomolov's tensor-vanishing theorem also gives
\(H^0(Y,S^rT_Y)=0\) for \(r>0\) \cite{Bogomolov}.
In the standard symmetric-differential form of the theorem,
\(H^0(S^a\Omega_Y^1\otimes K_Y^{-b})=0\) for \(a<2b\);
the rank-two identity
\(T_Y\cong\Omega_Y^1\otimes K_Y^{-1}\) gives the claimed
case \(a=b=r\).
The bundle identity follows from
\(v\mapsto(w\mapsto v\wedge w)\) for a rank-two vector space.
General type means \(\kappa(Y)=2\), equivalently \(K_Y\)
is big; minimal means that there is no smooth rational
curve of self-intersection \(-1\).  For a minimal surface of
general type the canonical bundle is nef as well as big.

In any of these vanishing situations, the top-symbol descent
proves \(H^0(E_{N,k})=\Cbb\) for every finite \(N\).
It also reduces every finite-order locally preserving connection
on holomorphic germs to order at most one, and then requires
\([\mu(V)]=0\).  Thus these examples supply
strong uniqueness conclusions \emph{and} strong finite order
existence obstructions.  

\begin{example}[An explicit quartic family with no finite-order correction]
\label{ex:quartic-k3-obstruction}
The higher-dimensional vanishing criterion has a concrete polarized
family for which the infinitesimal obstruction can be checked directly.
For \(t\) in a sufficiently small disk about zero, put
\[
 X_t=\left\{[x_0:x_1:x_2:x_3]\in\mathbb P^3:
       F_t(x)=\sum_{j=0}^3x_j^4+t x_0x_1x_2x_3=0\right\},
 \qquad \mathcal{L}_t=\Ocal_{\mathbb P^3}(1)|_{X_t}.
\]
The Fermat fiber is smooth, and smoothness persists after shrinking
the disk.  Every fiber is a K3 surface: adjunction gives
\(K_{X_t}\simeq\Ocal_{X_t}\), the hypersurface sequence gives
\(H^1(X_t,\Ocal_{X_t})=0\), and Lefschetz theory gives
\(\pi_1(X_t)=0\); see
\cite[Chapter~1, Example~1.3, and Chapter~7, Corollary~1.4]{HuybrechtsK3}.
The preceding vanishing theorem therefore yields
\[
 H^0(X_t,S^rT_{X_t})=0\qquad(r>0).
\]
These compact simply connected surfaces admit no flat K\"ahler
metric: a complete simply connected flat Riemannian manifold of
positive dimension is Euclidean and hence noncompact.

We check that the displayed parameter has nonzero Kodaira--Spencer
class at \(t=0\), rather than assuming that variation of an equation
already proves variation of its complex structure.  Write \(X=X_0\).
The normal sequence is
\[
 0\longrightarrow T_X\longrightarrow T_{\mathbb P^3}|_X
   \xrightarrow{\,dF_0\,}\Ocal_X(4)\longrightarrow0.
\]
Its connecting homomorphism sends the normal variation
\(q=x_0x_1x_2x_3\) to the Kodaira--Spencer class, up to the
irrelevant choice of its sign.  The restricted Euler sequence and
\(H^1(X,\Ocal_X)=0\) show that every global section of
\(T_{\mathbb P^3}|_X\) comes from four linear forms, modulo the
Euler field.  Its image under \(dF_0\) is consequently in the span
of the quartic monomials \(x_i^3x_j\), viewed modulo \(F_0\).
Conversely these are precisely the images of the linear ambient
vector fields.  The monomial \(q\) does not belong to that span:
its four exponents equal one, whereas each \(x_i^3x_j\) has an
exponent at least three; moreover \(F_0\) itself belongs to the
same span.  Exactness proves
\[
 [\mu(\partial_t)]\ne0\quad\hbox{in }H^1(X,T_X).
\]

Equip \(\mathcal{L}_t\) with the restricted Fubini--Study metric and write
\(\omega_t\) for its positive curvature form in the normalization
\(F_{\mathcal{L}_t}=-i\omega_t\).  A smooth local trivialization identifies
the polarization classes \([\omega_t]=2\pi c_1(\mathcal{L}_t)\).
The parameter-dependent Moser argument then fixes the symplectic
form.  After unitary identification of the lines, the remaining
difference of their connections is an imaginary closed one-form;
it is exact since \(H^1(X,\Rbb)=0\), and a smoothly chosen unitary
gauge fixes the prequantum connection as well.  Thus the example
fits the fixed symplectic and prequantum setup locally in the
parameter.  These are smooth identifications, not a holomorphic
product trivialization.  Changing them changes the representative
of the Kodaira--Spencer class by an exact term and cannot remove
the nonzero class just computed.

Suppose a finite tuple solved \(D_{N,k}S=\eta_{\partial_t}\) at
zero.  The top equation and the vanishing of all positive-degree
holomorphic symbols force successively \(S_r=0\) for every
\(r\ge2\).  The next equation would be
\(\dbar S_1=\mu(\partial_t)\), a contradiction.  Hence no
finite-order locally preserving correction exists in this direction
at any positive level.  This is a germwise preservation obstruction;
it is not a claim about arbitrary endomorphisms of one quantum space.
In fact positivity, Kodaira vanishing and surface Riemann--Roch give
\[
 h^0(X_t,\mathcal{L}_t^k)=2+\tfrac12 k^2 c_1(\mathcal{L}_t)^2=2+2k^2,
 \qquad k>0,
\]
so the quantum spaces form a nonzero smooth finite-rank bundle.
The formal construction of Section~\ref{sec:infinite} still applies.
The example separates that formal existence from existence at any
finite differential order; it supplies no convergence or projective-
flatness assertion for the formal correction.
\end{example}

\subsection{Curves of genus zero, one, and at least two}
\label{subsec:curve-examples}
For a compact Riemann surface \(\Sigma\), \(S^rT=T^{\otimes r}\).
The three genus cases behave differently.

On \(\mathbb P^1\), \(T=\Ocal(2)\), so
\(h^0(S^rT)=2r+1\) and
\[
 H^1(S^{r-1}T)
 =H^1(\Ocal(2r-2))
 \cong H^0(\Ocal(-2r))^*=0 \qquad(r\ge1).
\]
Every \(\Theta_{r,k}\) is therefore a zero map with nonzero
domain.  The uniqueness criterion fails, in agreement with
\eqref{eq:CPoperators}.

On a flat elliptic curve, \(T\cong\Ocal\), and both
\(H^0(\Ocal)\) and \(H^1(\Ocal)\) have dimension one.
For a nonzero translation field \(X\), the class
\([\omega(\,\cdot\,,X)]\) is nonzero: pairing it by Serre duality
with a nonzero holomorphic one-form is a nonzero constant
multiple of the total area.  Thus \(\Theta_{r,k}\) is injective
for every \(r\ge1\).  For a translation-invariant variation with
the fixed invariant area form, \(G(V)\) is parallel.
Since \(R=0\), its exact solution is
\begin{equation}\label{eq:flatconnection}
 u(V)=\frac1{4k}\Delta_{G(V)}=\frac1{4k}\nabla^2_{G(V)}.
\end{equation}
Indeed, \(\delta G(V)=0\) and
\(B_1^2(G(V))=2ik(\iota\omega)\lrcorner G(V)=-4k\mu(V)\).
Thus \(S_2=G(V)/4k\), \(S_1=S_0=0\) solve every component equation.
Here \(H^{0,1}\ne0\), so it was necessary to check the scalar
equation instead of invoking its vanishing.  Proposition~\ref{prop:unique}
gives uniqueness modulo scalar one-forms among finite-order
locally preserving connections and projective flatness of
the induced quantum connection.  Translation invariance makes
all divergences of the coefficients vanish, so \(b_u=0\).
By \eqref{eq:Berry} the induced connection is the Berry connection
even when the ambient differential correction is nonzero.

For genus \(g\ge2\), \(\deg T=2-2g<0\), whence
\begin{equation}\label{eq:curvevanishing}
 H^0(S^rT)=0\quad(r>0).
\end{equation}
A nonzero holomorphic section of a line bundle has an effective
zero divisor with degree equal to that of the bundle; this proves
the vanishing.  Serre duality and Riemann--Roch give, for \(r\ge2\),
\[
 H^1(S^{r-1}T)\cong H^0(K_\Sigma^r)^*,\qquad
 h^0(K_\Sigma^r)=(2r-1)(g-1).
\]
If a finite-order connection solved \(D S=\eta_V\), the top equation
and \eqref{eq:curvevanishing} would successively force every
\(S_r\), \(r\ge2\), to vanish.  The next equation would be
\(\dbar S_1=\mu(V)\).  Therefore any nonzero Kodaira--Spencer class
\([\mu(V)]\in H^1(T)\) obstructs every finite-order local correction.
For the universal Teichm\"uller family this class is nonzero
in every nonzero real tangent direction.  Rigidity would force
\(G(V)=0\) and hence \(V[I]=0\) for every real direction \(V\).
All finite-order locally preserving observable operators are
scalar, by the same downward argument with zero source.

\subsection{Beltrami representatives and global jet tests on curves}
The higher-genus obstruction admits an intrinsic integral test.
For \(q\in H^0(\Sigma,K_\Sigma^2)\) and
\(\mu\in\Omega^{0,1}(\Sigma,T)\), define the \((1,1)\)-form
\(q\mathbin{\lrcorner}\mu\) by
\[
 (q\mathbin{\lrcorner}\mu)(X,Z)=q(X,\mu(Z)),
                 \qquad X\in T,\quad Z\in\bar T,
\]
and extend by alternation.  The pairing
\begin{equation}\label{eq:KSpair}
 ([\mu(V)],q)\longmapsto\int_\Sigma q\mathbin{\lrcorner}\mu(V)
\end{equation}
is the Serre-duality pairing between \(H^1(T)\) and \(H^0(K^2)\).
It is defined by tensor contraction and exterior multiplication,
so no coordinate invariance check is needed.  If \(\mu(V)=\dbar X\),
the integrand is exact, up to the fixed wedge-order sign, and its
integral vanishes by Stokes' theorem.  Nondegeneracy of Serre duality
gives the converse.

For a nonzero holomorphic quadratic differential \(q\), let
\(\mu_q=\widetilde g\cdot\overline q\), raising one of the two
antiholomorphic covector slots.  This is the harmonic Beltrami
representative associated with \(q\), up to normalization.  With the
positive orientation, contraction gives
\[
 i\int_\Sigma q\mathbin{\lrcorner}\mu_q
       =\int_\Sigma |q|_g^2\,d\mu>0.
\]
This gives an explicit witness for the obstruction:
any such nonzero direction has no bounded-order
local Hitchin correction on the curve itself.
Riemann--Roch gives \(h^0(K^2)=3g-3\), which is also
the complex dimension of the deformation space.

There is also a useful numerical version of the
global-versus-local distinction.  Let \(\mathcal{L}\) have
degree \(d>0\).  The exact sequence
\[
 0\longrightarrow \mathcal{L}^k(-(N+1)x)
 \longrightarrow \mathcal{L}^k
 \longrightarrow J_x^N \mathcal{L}^k\longrightarrow0
\]
shows that global sections generate \(N\)-jets at \(x\)
if \(H^1(\mathcal{L}^k(-(N+1)x))=0\).
Serre duality identifies its dual with
\[
 H^0(K_\Sigma\otimes \mathcal{L}^{-k}((N+1)x)).
\]
The degree of this line is \(2g-2-kd+N+1\).
It is negative when
\begin{equation}\label{eq:curvejetbound}
 kd>2g-2+N+1.
\end{equation}
A negative-degree line bundle has no section, proving
jet generation uniformly in \(x\) under this explicit
inequality.

For \(\mathcal{L}=K_\Sigma\), the bound becomes
\((k-1)(2g-2)>N+1\).
Take \(N\ge1\) so that the jets also detect the order-one source.
If an order-at-most-\(N\) ambient correction preserved
the global quantum spaces throughout a family at
such a level, the preservation identity, tested on
the surjective global \(N\)-jet evaluations, would
hold on every holomorphic germ.
The nonzero class detected by \eqref{eq:KSpair}
would then contradict the finite local obstruction.
Thus a genuinely varying family of higher-genus
curves has no such globally preserving differential
connection of one fixed bounded order at all
sufficiently large levels.  This statement is
stronger than a purely local warning and more
precise than an assertion about arbitrary orders
at one fixed small level.

\subsection{The universal curve: all coefficients and the degree-four test}
\label{subsec:universal-curve}
Let \(g\ge2\), and use the moduli stack \(\mathcal M_g\) of smooth
curves, or a finite level cover carrying a universal family.
This avoids asserting the existence of a universal curve over
a coarse space with automorphisms.  Let
\(\pi:\mathcal C_g\to\mathcal M_g\), put
\(c=c_1(K_\pi)\), and define
\[
 \kappa_d=\pi_*(c^{d+1}),\qquad
 E_k=\pi_*K_\pi^k,\qquad k\ge2.
\]
Serre duality gives
\(H^1(\Sigma,K_\Sigma^k)\cong H^0(\Sigma,K_\Sigma^{1-k})^*=0\),
because \((1-k)(2g-2)<0\).
Thus GRR applies to an actual locally free bundle.
Riemann--Roch independently gives its rank
\[
 r=k(2g-2)+1-g=(2k-1)(g-1).
\]

Since \(c_1(T_\pi)=-c\), the Todd factor is
\[
 \operatorname{Td}(T_\pi)=\frac{-c}{1-e^c}
 =\frac{c}{e^c-1}
 =1-\frac c2+\frac{c^2}{12}-\frac{c^4}{720}+\cdots .
\]
The sign of the linear term is fixed by using the canonical
class \(c\), not the tangent class.
Define the Bernoulli polynomials by
\[
 \frac{te^{xt}}{e^t-1}=\sum_{j\ge0}B_j(x)\frac{t^j}{j!}.
\]
Multiplication by \(e^{kc}\) and integration along a curve
select the coefficient of \(c^{d+1}\), so
\begin{equation}\label{eq:curveGRR}
 \operatorname{ch}(E_k)
 =\sum_{d\ge0}\frac{B_{d+1}(k)}{(d+1)!}\,\kappa_d.
\end{equation}
This is the smooth-family form of Mumford's GRR calculation
\cite{Mumford}; boundary corrections belong to a compactified
family and are not being suppressed here.

To display the required coefficients without relying on a
generating-function abbreviation, multiply the first terms:
\begin{align*}
 e^{kc}\frac{c}{e^c-1}
 &=\left(1+kc+\frac{k^2c^2}{2}
             +\frac{k^3c^3}{6}+\frac{k^4c^4}{24}+\cdots\right)
       \left(1-\frac c2+\frac{c^2}{12}
                         -\frac{c^4}{720}+\cdots\right)\\
 &=1+(k-\tfrac12)c
    +(\tfrac{k^2}{2}-\tfrac k2+\tfrac1{12})c^2\\
 &\quad+(\tfrac{k^3}{6}-\tfrac{k^2}{4}+\tfrac k{12})c^3\\
 &\quad+(\tfrac{k^4}{24}-\tfrac{k^3}{12}
                +\tfrac{k^2}{24}-\tfrac1{720})c^4+\cdots .
\end{align*}
Since \(\kappa_0=2g-2\), this gives
\begin{align}
 R_0&=(2k-1)(g-1),\notag\\
 R_1&=\frac{6k^2-6k+1}{12}\,\kappa_1,\label{eq:curveR}\\
 R_2&=\frac{k(k-1)(2k-1)}{12}\,\kappa_2,\notag\\
 R_3&=\frac{30k^4-60k^3+30k^2-1}{720}\,\kappa_3.\notag
\end{align}
The projective-flatness equation in degree four is therefore
\begin{equation}\label{eq:curvetest}
 \frac{(g-1)k(k-1)(2k-1)^2}{6}\,\kappa_2
 =\frac{(6k^2-6k+1)^2}{144}\,\kappa_1^2.
\end{equation}
Both coefficients are nonzero for every \(k\ge2\).
Whenever \(\kappa_2,\kappa_1^2\) are linearly independent in
the \emph{ordinary rational cohomology of the chosen base},
\(E_k\) admits no projectively flat connection at any of these
levels.  At \(k=2\), for example,
\[
 r=3(g-1),\quad R_1=\frac{13}{12}\kappa_1,\quad
 R_2=\frac12\kappa_2,\quad
 2rR_2-R_1^2
 =3(g-1)\kappa_2-\frac{169}{144}\kappa_1^2.
\]
The general discriminant is
\[
 (r-1)c_1(E_k)^2-2r c_2(E_k)
 =\frac{(g-1)k(k-1)(2k-1)^2}{6}\kappa_2
   -\frac{(6k^2-6k+1)^2}{144}\kappa_1^2.
\]
These formulas give a concrete obstruction on any specified
subfamily by pulling back the two classes and checking this
single class.

For sufficiently large genus, independence in degree four
follows from stability and the polynomial description of
stable rational cohomology \cite{MW}.  
  In small genus, or on a particular subfamily where
the classes become dependent or vanish, it must be evaluated
there and can be inconclusive.

A finite level cover does not erase a nonzero rational class:
for a finite cover \(p\) of degree \(d\), the transfer satisfies
\(p_*p^*=d\,\id\), so \(p^*\) is injective over \(\mathbb Q\).
On Teichm\"uller space itself the pullback characteristic
classes vanish because the base is contractible.  The GRR
argument therefore obstructs descent to the moduli base,
not the existence of an arbitrary smooth connection on a
trivial bundle over a contractible cover.

For the canonical line on a hyperbolic curve, its Hermitian
curvature is \(F_K=i\rho=-i\omega\) when \(\omega=-\rho\).
Its area is \(2\pi(2g-2)\), so it is a positive prequantum line
in the normalization of \eqref{eq:prequantum}.
Locally, a smooth family of these area forms can be put into
a fixed symplectic trivialization by Moser's argument.

Fixing the prequantum connection requires one further step:
equal curvature leaves a closed one-form ambiguity.
Along a radial parameter path, identify the Hermitian lines
smoothly and write the connections, after the symplectic
trivialization, as \(\nabla_t=\nabla_0+i\alpha_t\),
where \(d\alpha_t=0\).
Choose \(X_t\) by \(\iota_{X_t}\omega=\dot\alpha_t\).
It is symplectic since \(d\dot\alpha_t=0\).
The variation of the pulled-back connection under its
horizontally lifted flow is
\(i\dot\alpha_t+\iota_{X_t}F
=i\dot\alpha_t-i\iota_{X_t}\omega=0\),
up to an exact unitary gauge term if another lift is used.
This supplies compatible local prequantum identifications.
Following radial paths gives smooth choices in a parameter
ball; no path-independent global trivialization is asserted.

Globally the family can have monodromy, and GRR deliberately
retains this topology.  The local Kodaira--Spencer obstruction
and the global projective-flatness obstruction are separate
tests, and neither is a substitute for the other.

\subsection{Universal curves: absolute quantum action along paths}
\label{sec:universal-curves}
\label{s4:universal-curves}

We continue the preceding universal-curve application, now constructing
the infinite-order correction on its global
quantum spaces of a universal curve, with an absolute integral formula
along real parameter paths.  The construction retains the
projective-flatness obstruction \eqref{eq:curvetest}.

\begin{lemma}[Horizontal representatives and fixed prequantum data]
\label{s4:horizontal-gauge}
Let \(X\) be a closed oriented surface of genus \(g_X\ge2\).
A smooth real path of marked complex structures, represented by smooth
hyperbolic metrics, has, locally in the path parameter, a representative
\(G_t\) whose velocity \(h_t=\dot G_t\) is the real part of a
holomorphic quadratic differential.  For such a horizontal path the
area form \(\omega\) is independent of \(t\).  Moreover, there are
smooth unitary, connection-preserving isomorphisms
\begin{equation}\label{s4:canonical-gauge}
 J_t:(\mathcal{L},\nabla^{\mathcal{L}})=(K_{I_0},\nabla^{K_{I_0}})
       \longrightarrow (K_{I_t},\nabla^{K_{I_t}}),\qquad J_0=\id.
\end{equation}
Thus the fixed connection has curvature \(-i\omega\), and its
\((0,1)\) part defines the canonical holomorphic line at every \(t\).
In an \(I_t\)-holomorphic coordinate, write
\[
 G_t=g_t(dz\otimes d\bar z+d\bar z\otimes dz),\qquad
 \omega=ig_t\,dz\wedge d\bar z,\qquad
 q_t=-\tfrac12(h_t)_{zz}\,dz^2.
\]
Then \(q_t\) is holomorphic, and the variation source and its first
homotopy lift are
\begin{equation}\label{s4:harmonic-source}
 \mu_t=g_t^{-1}\overline{q_t}\,d\bar z\otimes\partial_z,
 \qquad C_t=iH\eta_t
       =-\frac{\overline{q_t}}{2g_t^2}\partial_z^{\odot2}.
\end{equation}
Here \(q_t\) inside a coefficient means its coefficient in the frame
\(dz^2\).
\end{lemma}

\begin{proof}
We first prove the assertion about representatives.  At a hyperbolic
metric \(G\), let
\(\mathcal A Y=(\mathcal L_YG)_0\) be the trace-free conformal
Killing operator.  Its symbol is injective, so
\(\mathcal A^*\mathcal A\) is elliptic and nonnegative.  Its kernel
consists of conformal Killing fields.  Such a field has a holomorphic
\((1,0)\) part, which vanishes by \eqref{eq:curvevanishing}; hence
the kernel is zero.  The self-adjoint elliptic alternative on the
closed surface therefore solves, uniquely and smoothly,
\[
 \mathcal A^*\mathcal A Y=\mathcal A^*h_0.
\]
Consequently \(b=h_0-\mathcal A Y\) is trace-free and divergence-free.
In a conformal coordinate, these two conditions say
\(b_{z\bar z}=0\) and \(\partial_{\bar z}b_{zz}=0\); thus \(b\)
is the real part of a holomorphic quadratic differential.  Write
\(h-\mathcal L_YG=b+fG\).  Differentiating Gauss curvature along
a hyperbolic path gives \(\dot K(h)=0\).  Also
\(\dot K(\mathcal L_YG)=Y(K)=0\) and \(\dot K(b)=0\), the latter
by the trace-free and divergence-free conditions in the curvature
variation formula.  For a conformal variation, that formula is
\[
 \dot K(fG)=\tfrac12(\Delta+2)f,
\]
where \(\Delta\) is the nonnegative scalar Laplacian and \(K=-1\).
Pairing \((\Delta+2)f=0\) with \(f\) gives \(f=0\).
The inverse of \(\mathcal A^*\mathcal A\) depends smoothly on the
metric, locally in the parameter, by elliptic regularity and
invertibility.  The isotopy generated by \(-Y_t\) therefore changes
the original velocity into the pullback of \(b_t\).  This produces
the required horizontal representative in the same marked moduli
path.

For a horizontal velocity, \(h_t\) is trace-free and Codazzi.  Indeed,
its only nonzero complex components are holomorphic \((h_t)_{zz}\)
and its conjugate; the mixed Christoffel symbols vanish.  The Codazzi
identity and symmetry of \(h_t\) make \(\nabla^t h_t\) fully
symmetric.  Trace-freeness gives
\(\partial_t d\mu_{G_t}=\tfrac12\tr_{G_t}(h_t)d\mu_{G_t}=0\).

Put \(A_t=G_t^{-1}h_t\) and solve the pointwise bundle ODE
\[
 \dot B_t=-\tfrac12A_tB_t,\qquad B_0=\id.
\]
Differentiating \(G_t(B_tY,B_tZ)\) gives zero, so \(B_t\) is an
orientation-preserving isometry from \(G_0\) to \(G_t\), intertwining
\(I_0\) and \(I_t\).  Transform only the bundle slot in the
Levi--Civita connection:
\(D_X^t=B_t^{-1}\nabla_X^tB_t\).  Direct differentiation yields
\[
 \dot D_X^t=B_t^{-1}
       \bigl(\dot\nabla_X^t-\tfrac12\nabla_X^tA_t\bigr)B_t.
\]
The differentiated Koszul formula is
\[
 2G_t(\dot\nabla_X^tY,Z)
  =(\nabla_X^th_t)(Y,Z)+(\nabla_Y^th_t)(X,Z)
                              -(\nabla_Z^th_t)(X,Y).
\]
Codazzi therefore gives
\(\dot\nabla_X^t=\tfrac12\nabla_X^tA_t\), and hence
\(D^t=\nabla^0\).  The dual isometry \((B_t^{-1})^*\), restricted
to \((1,0)\)-covectors, is \(J_t\).  Its induced connection is the
canonical Chern connection.  This proves equality of connections,
including their flat parts.  Hyperbolicity gives
\(F_{K_{I_t}}=i\rho_t=-i\omega\).

Finally, freeze \(t\) and write the next antiholomorphic tangent
line as the graph of \(\epsilon\mu\,d\bar z\otimes\partial_z\).
Metric isotropy implies
\[
 0=(h_t)_{\bar z\bar z}+2g_t\mu.
\]
This proves the first formula in \eqref{s4:harmonic-source} with
the source convention of \eqref{eq:preserve}; applying the rank-one
homotopy \eqref{eq:homotopy} gives the second.
\end{proof}

\begin{proposition}[Explicit hyperbolic source and its projection]
\label{s4:hyperbolic-ranks}
Fix a hyperbolic fiber with the data \eqref{s4:harmonic-source}, and
put \(\mathsf P=-iH\dbar\).  The zero-scalar formal source solution
has \(S_0=S_1=0\) and
\begin{equation}\label{s4:rank-formula}
 S_{n+2}(\h)=
 \frac{\h^{n+1}\mathsf P^nC}
      {\prod_{j=1}^{n+1}(1+j\h/2)},\qquad n\ge0.
\end{equation}
With the ordinary Borel convention
\(\Bcal(\sum_{m\ge0}a_m\h^m)(\zeta)
 =\sum_{m\ge0}a_m\zeta^m/m!\), its individual rank components are
\begin{equation}\label{s4:rank-borel}
 (\Bcal S_{n+2})(\zeta)
   =\frac{\psi(\zeta)^{n+1}}{(n+1)!}\mathsf P^nC,
 \qquad \psi(\zeta)=2(1-e^{-\zeta/2}).
\end{equation}
They are entire, and each positive Laplace integral equals
\eqref{s4:rank-formula} at \(\h=1/k\), for every \(k>0\).
Moreover,
\begin{align}
 \delta C&=0,\notag\\
 \delta\mathsf P^nC
   &=-\frac{n(n+3)}{2(n+2)}\mathsf P^{n-1}C\quad(n\ge1),
       \label{s4:divergence-ladder}\\
 \delta^n\mathsf P^nC
   &=(-1)^n\frac{n!(n+3)}{3\,2^n}C,
 \qquad \delta^{n+1}\mathsf P^nC=0.\notag
\end{align}
Thus every rank has zero projected action on global holomorphic
sections, and the formal projected source correction is zero.
\end{proposition}

\begin{proof}
Use a uniformizing disk with
\[
 g=2(1-|z|^2)^{-2},\qquad
 \Gamma=\partial_z\log g=\frac{2\bar z}{1-z\bar z},\qquad
 \partial_{\bar z}\Gamma=g.
\]
Curvature is parallel.  In the ordered slots of the symbol calculus,
\(R(\partial_{\bar z},\partial_z)\partial_z=g\partial_z\).
For a coefficient \(v\partial_z^{\odot r}\), the curvature pair
sum is therefore \(\binom r2 gv\).  The line-curvature contribution
is \(krgv\).  All curvature-derivative branches vanish.  Consequently
the rank-two equation and the succeeding equations for the source are
\[
 (1+\h/2)S_2=\h C,\qquad
 (1+(r-1)\h/2)S_r=\h\mathsf P_{r-1}S_{r-1}\quad(r\ge3),
\]
where, on a rank-\(r\) coefficient,
\begin{equation}\label{s4:raising-divergence}
 \mathsf P_rv=\frac{g^{-1}}{r+1}\partial_{\bar z}v,
 \qquad \delta_rv=\partial_zv+r\Gamma v.
\end{equation}
These equations prove \eqref{s4:rank-formula}, including its sign.
The Borel transform converts multiplication by \(\h\) into
integration from zero.  Differentiating the resulting triangular
system and using \(\psi'+\psi/2=1\), \(\psi(0)=0\), verifies
\eqref{s4:rank-borel}.  Finally the substitution
\(x=e^{-u/(2k)}\) gives
\begin{equation}\label{s4:fixed-rank-beta}
 \int_0^\infty e^{-u}
       \frac{\psi(u/k)^{n+1}}{(n+1)!}\,du
 =\frac{2^{n+1}\Gamma(2k+1)}{\Gamma(2k+n+2)}
 =\frac{k^{-n-1}}{\prod_{j=1}^{n+1}(1+j/(2k))}.
\end{equation}
This is a statement at each fixed rank, not yet an interchange of
an infinite rank sum with an integral.

For the projection claim, differentiating
\eqref{s4:raising-divergence} gives the identity
\[
 (r+1)\delta_{r+1}\mathsf P_rv
     =r\mathsf P_{r-1}\delta_rv-rv.
\]
Indeed, the mixed second derivative and the terms involving
\(r\Gamma\partial_{\bar z}v\) agree, and the remaining term is
\(rg^{-1}\partial_{\bar z}\Gamma\,v=rv\).
Since \(C=-\bar q/(2g^2)\), one has
\(\partial_zC=-2\Gamma C\), so \(\delta C=0\).
If \(\delta\mathsf P^nC=c_n\mathsf P^{n-1}C\), the identity gives
\[
 c_1=-\tfrac23,\qquad
 c_{n+1}=\frac{n+2}{n+3}(c_n-1).
\]
Induction gives \(c_n=-n(n+3)/(2(n+2))\); multiplying these
factors proves \eqref{s4:divergence-ladder}.  In particular, the
\((n+2)\)-fold divergence of the rank-\((n+2)\) symbol vanishes.
The exact integration-by-parts identity \eqref{eq:ibp} now gives
zero projection separately at every rank.  It also gives zero
coefficientwise in the formal projected symbol, without any
summability assumption on a formal inverse.
\end{proof}

\begin{theorem}[Absolute quantum action along universal-curve paths]
\label{s4:universal-path-connection}
Let \(G_t\), \(t\in T\subset\Rbb\), be a smooth horizontal
hyperbolic path as in Lemma~\ref{s4:horizontal-gauge}, and use its
fixed Hermitian prequantum line and connection.  Fix an integer
\(k\ge2\), and let \(P_{t,k}\) be the orthogonal projection for
the fixed \(L^2\) metric onto
\[
 H_{t,k}=H^0(X,I_t,\mathcal{L}^k)
        \simeq H^0(X,I_t,K_{I_t}^k).
\]
Let \(S_{t,r}\) be \eqref{s4:rank-formula} and define, for a global
quantum section \(s\in H_{t,k}\),
\[
 a_{r,t}(u,s)=\nabla^r_{(\Bcal S_{t,r})(u/k)}s,
 \qquad x_k(u)=1-e^{-u/(2k)}.
\]
For each compact interval \(J\Subset T\) and each continuous
quantum section \(s_t\),
\begin{equation}\label{s4:absolute-source-action}
 \int_0^\infty e^{-u}\sup_{t\in J}
       \left\|\sum_{r\ge2}|a_{r,t}(u,s_t)|\right\|_{C^0(X)}du
 \le C_{J,k}\sup_J\|q_t\|_\infty\sup_J\|s_t\|_\infty.
\end{equation}
The pointwise sum of absolute values is inside the spatial supremum.
The action has normal \(C^0\)-valued holomorphic continuation on
compact subsets of the component containing zero of
\(\{u\in\Cbb:|x_k(u)|<1\}\), locally uniformly in \(t\).
Its Bochner Laplace value
\begin{equation}\label{s4:actual-universal-correction}
 U_{t,k}s=\int_0^\infty e^{-u}
               \sum_{r\ge2}a_{r,t}(u,s)\,du
\end{equation}
is smooth-valued and depends smoothly on \(t\) on the quantum
bundle.  It satisfies
\begin{align}
 \dbar_tU_{t,k}s&=\nabla_{\mu_t}s,
 & P_{t,k}U_{t,k}s&=0,\label{s4:universal-preservation}\\
 U_{t,k}s&=-\dot P_{t,k}s,
 & (\partial_t+U_{t,k})s_t&=P_{t,k}\partial_ts_t.
       \label{s4:universal-berry}
\end{align}
Thus the explicit infinite-order action realizes the Berry connection
throughout the path on its global pluricanonical quantum spaces.
\end{theorem}

\begin{proof}
First, \(\deg K^k=k(2g_X-2)>2g_X-2\), so Serre duality gives
\(H^1(X,K^k)=0\), and Riemann--Roch gives
\(\dim H_{t,k}=(2k-1)(g_X-1)\).  The family of Dolbeault
Laplacians is smooth and elliptic on the compact surface, after
smoothly identifying its target bundles.  A small resolvent contour
around zero represents its kernel projection.  Constant kernel
dimension and spectral continuity keep the other eigenvalues away
from this contour locally in \(t\).  The resolvent formula and
elliptic regularity give smooth projections and local smooth quantum
frames.  A finite cover suffices on \(J\); no estimate uniform in
\(k\) is being used.

We prove absolute convergence using the automorphic coefficients,
rather than bounding separate arbitrary holomorphic germs.  Center a
uniformizing unit disk at any \(x\in X\), for any \(t\in J\), and
write the lifted coefficients in the canonical frames as
\[
 q_t(z)=\sum_{n\ge0}q_nz^n,\qquad
 s_t(z)=\sum_{j\ge0}s_jz^j.
\]
The coefficients here depend on \((t,x)\).  Invariant norms on the
compact quotient imply, with constants independent of \((t,x)\),
\[
\begin{aligned}
 |q_t(z)|\le C Q(1-|z|^2)^{-2},\qquad
 &|s_t(z)|\le C_k S(1-|z|^2)^{-k},\\
 Q=\sup_J\|q_t\|_\infty,\qquad
 &S=\sup_J\|s_t\|_\infty.
\end{aligned}
\]
For \(N\ge1\), angular Parseval at
\(\rho_N=1-(4N+4)^{-1}\) gives
\begin{equation}\label{s4:automorphic-blocks}
 \sum_{N\le n<2N}|q_n|^2\le CQ^2N^4,
 \qquad
 \sum_{N\le n<2N}|s_{n+2}|^2\le C_kS^2N^{2k}.
\end{equation}
Indeed, \(\rho_N^{-2(2N+2)}\) is bounded and
\(1-\rho_N^2\ge(4N+4)^{-1}\).  The same proof permits fixed
index shifts.  Cauchy--Schwarz consequently gives
\(\sum_{N\le n<2N}|q_ns_{n+2}|\le C_kQS N^{k+2}\).

At the center, the pure holomorphic jets of the connection
coefficients vanish: on the complex slice \(\bar z=0\),
\(\Gamma=\partial_z\log g=0\).  Thus
\((\nabla^rs_t)(0)=r!s_r\).  To compute the symbol jet, complexify
\(\bar z\) to \(w\).  On the slice \(z=0\), \(g=2\), and
\eqref{s4:raising-divergence} gives
\[
 (\mathsf P^nC_t)(0)
     =-\frac{\overline{q_t^{(n)}(0)}}{2^{n+2}(n+2)!}.
\]
Here the initial coefficient is \(-\bar q(w)/8\), each raising
contributes \(1/2\), and the homotopy denominators have product
\(2/(n+2)!\).  Combining this identity with
\eqref{s4:rank-borel} proves the exact centered action formula
\begin{equation}\label{s4:centered-action}
 a_{n+2,t}(u,s_t)(x)
       =-\frac{\bar q_ns_{n+2}}{2(n+1)}x_k(u)^{n+1}.
\end{equation}
These are coefficients in the centered frame, whose conversion to
an invariant norm contributes only a fixed \(k\)-dependent factor.
For \(u\ge0\), the supremum over \((t,x)\) of the absolute sum
on \(N\le n<2N\) is therefore at most
\(C_kQS N^{k+1}x_k(u)^N\).

The elementary beta integral supplies the integrable majorant:
\begin{equation}\label{s4:dyadic-beta}
 \int_0^\infty e^{-u}x_k(u)^Ndu
   =\frac{\Gamma(2k+1)\Gamma(N+1)}{\Gamma(N+2k+1)}
   \le (2k)!(N+1)^{-2k}.
\end{equation}
For completeness, substitute \(y=e^{-u/(2k)}\) to obtain
\(2k\int_0^1y^{2k-1}(1-y)^Ndy\); repeated integration by parts
gives the displayed gamma ratio.  Its denominator is a product of
\(2k\) factors at least \(N+1\).  The integrated dyadic block is
at most \(C_kQS N^{1-k}\).  Summing over \(N=1,2,4,\ldots\),
and handling \(n=0\) separately, proves
\eqref{s4:absolute-source-action}, including the endpoint \(k=2\).
The same calculation gives an integrated absolute rank tail
\(O_k(QS R^{1-k})\).  It justifies rank truncation under the Bochner
integral and uniform convergence of the integrated action.
On a compact complex subset with \(|x_k(u)|\le a<1\), the
corresponding block bound is \(C_kQS N^{k+1}a^N\), proving normal
holomorphic convergence.  Uniform tails and the continuity of finite
partial sums give continuity of \(U_{t,k}\) in local quantum frames.

It remains to prove preservation; convergence of the differentiated
infinite series is not needed.  Fix \(t\) and \(s\in H_{t,k}\),
temporarily suppress \(t\), and put
\[
 U_{k,R}s=\sum_{r=2}^R\nabla^r_{S_r(1/k)}s.
\]
The finite commutation formula and the rank recursion cancel all
interior ranks and give
\begin{equation}\label{s4:top-residual}
 \dbar U_{k,R}s=\nabla_\mu s+\mathcal R_Rs,
 \qquad \mathcal R_Rs=\nabla^R_{\dbar S_R(1/k)}s.
\end{equation}
In a centered disk its residual coefficient is
\begin{equation}\label{s4:residual-coefficient}
 (\mathcal R_Rs)(0)
   =-\frac{\Gamma(2k+1)}2
      \frac{\Gamma(R)}{\Gamma(R+2k)}\bar q_{R-1}s_R.
\end{equation}
Indeed, on the slice \(z=0\), the coefficient of \(S_R(1/k)\) is
\(-\Gamma(2k+1)\bar q^{(R-2)}(w)/(2R!\Gamma(R+2k))\).
Apply \(\partial_w\), and contract with the section jet \(R!s_R\).
The shifted version of \eqref{s4:automorphic-blocks} and the gamma
ratio in \eqref{s4:residual-coefficient} yield
\[
 \sum_{N\le R<2N}|\mathcal R_Rs|(x)
       \le C_k\|q\|_\infty\|s\|_\infty N^{2-k},
\]
uniformly in \(x\).  Integrating over the compact surface and
averaging over this block selects one \(R_j\in[2^j,2^{j+1})\)
with
\[
 \|\mathcal R_{R_j}s\|_{L^1}
       \le C_{X,k}\|q\|_\infty\|s\|_\infty 2^{j(1-k)}
           \longrightarrow0.
\]
The full sequence \(U_{k,R}s\) converges uniformly.  Passing along
the selected subsequence in \eqref{s4:top-residual} proves
\(\dbar U_{t,k}s=\nabla_{\mu_t}s\) in distributions.
The right side is smooth; local elliptic regularity for \(\dbar\)
makes \(U_{t,k}s\) smooth.  Proposition~\ref{s4:hyperbolic-ranks}
gives \(P_{t,k}U_{k,R}s=0\) for every \(R\); continuity of the
finite-rank projection in \(L^2\) gives \(P_{t,k}U_{t,k}s=0\).

Extend \(s\) to a smooth quantum section \(s_t\).  Differentiation
of its graph-polarization equation gives
\(\dbar_t\dot s_t=-\nabla_{\mu_t}s_t\).  Hence
\(\dot s_t+U_{t,k}s_t\) is holomorphic.  Projection and the zero
projection of \(U_{t,k}s_t\) identify this sum with
\(P_{t,k}\dot s_t\).  Differentiating \(P_{t,k}s_t=s_t\) gives
\((1-P_{t,k})\dot s_t=\dot P_{t,k}s_t\), proving
\eqref{s4:universal-berry}.  This also proves smooth dependence of
the correction on \(t\): it is the smooth family
\(-\dot P_{t,k}|_{H_{t,k}}\).  Smoothness has thus been established
without differentiating the infinite rank sum term by term.
\end{proof}

\begin{remark}[Moduli variation, locality, and descent]
\label{s4:universal-scope}
The theorem applies to horizontal representatives of smooth real
Teichm\"uller paths.  For \(q_t\ne0\), the infinitesimal moduli
class is nonzero.  With the convention of \eqref{eq:KSpair},
\[
 i\int_X q_t\mathbin{\lrcorner}\mu_t
    =\int_X |q_t|^2g_t^{-1}i\,dz\wedge d\bar z>0,
\]
where \(q_t\) on the right denotes the local coefficient.  If
\(\mu_t=\dbar Y\), Stokes' theorem and holomorphicity of \(q_t\)
would make this pairing zero.  Such directions have no finite-order
local correction by \eqref{eq:curvevanishing}.  The theorem provides
an infinite-order action on global quantum sections, whose
automorphic growth was essential in the proof; it does not assert
convergence on every local holomorphic germ.

The bundle being quantized is precisely the pullback of
\(E_k=\pi_*K_\pi^k\) considered in \eqref{eq:curveGRR}.  The
connection-preserving ODE above provides a real-path gauge.  It does
not give a flat prequantum gauge over a multiparameter family, or
prove convergence on a common complex parameter neighborhood.
The Borel domain \(|1-e^{-u/(2k)}|<1\) contains the positive ray but
is not a fixed open sector at infinity.  All action estimates are
at a fixed level and on compact parameter intervals.

An interval has no curvature two-form, so the pathwise construction
does not establish projective flatness over Teichm\"uller space or
projectively flat descent to the moduli base.  The necessary
degree-four identity \eqref{eq:curvetest} continues to obstruct such
descent whenever its characteristic class is nonzero.  Its pullback
vanishes on contractible Teichm\"uller space; that vanishing alone
does not supply a projectively flat connection with the required
local operator realization.
\end{remark}

For completeness, in genus one a translation-invariant family with
fixed invariant area form and a fixed positive-degree prequantum
line has the finite correction
\(u(V)=(4k)^{-1}\nabla^2_{G(V)}\) from
\eqref{eq:flatconnection}.  Parallelness gives \(\delta G(V)=0\),
so \eqref{eq:ibp} gives zero projected correction.  The exact
preservation identity then identifies this finite correction on
global quantum sections with the Berry connection, by the same
projection argument as above.  In this case the canonical line has
degree zero and is not the positive prequantum line.  The
higher-genus theorem instead uses the canonical line of degree
\(2g_X-2\) and its nonterminating hyperbolic source.

\subsection{A real-analytic obstruction on a compact flat torus}
\label{subsec:torus-summability}
The following example shows that the continuation
hypothesis cannot be removed from the general
analytic assertions of Section~\ref{sec:analytic}.  Take a prequantized
rectangular elliptic curve with a real circle factor of angular variable \(x\)
and period \(2\pi\), and normalize its constant metric
so that, for functions of \(x\) alone,
\(\Dc=c\partial_x^2\), \(c>0\).
Choose \(\rho>0\) and the real-analytic periodic function
\begin{equation}\label{eq:torusfunction}
 f(x)=\sum_{n=1}^{\infty}e^{-\rho n}\cos(nx).
\end{equation}
It extends holomorphically to every strip
\(|\operatorname{Im}x|<\rho'<\rho\).
The flat recursion has projected symbol
\[
 \widehat b(\h)=e^{-\h\Dc}f,\qquad
 b_p(x)=\frac{c^p}{p!}
        \sum_{n=1}^{\infty}n^{2p}e^{-\rho n}\cos(nx).
\]
In particular
\[
 b_p(0)=\frac{c^p}{p!}\sum_{n\ge1}n^{2p}e^{-\rho n}>0 .
\]
The estimate
\[
 \sum_{n\ge1}n^me^{-\rho n}
 \le e^\rho\int_0^\infty t^me^{-\rho t}dt
 =e^\rho\frac{m!}{\rho^{m+1}}
\]
follows by integrating on each interval \([n,n+1]\).
Together with \((2p)!\le4^p(p!)^2\), it gives
\[
 |b_p(0)|\le\frac{e^\rho}{\rho}
                  (4c/\rho^2)^p p!.
\]
Replacing \(\rho\) by \(\rho-\rho'\) gives the
corresponding analytic strip norm estimate.
Thus the series is Gevrey-one in exactly the sense
required for a local Borel germ.

At \(x=0\), positivity allows interchange of the
two convergent sums near \(\zeta=0\):
\begin{equation}\label{eq:BesselBorel}
 \mathcal B\widehat b(\zeta)(0)
 =\sum_{n\ge1}e^{-\rho n}I_0(2n\sqrt{c\zeta}),\qquad
 I_0(t)=\sum_{p\ge0}\frac{(t^2/4)^p}{(p!)^2}.
\end{equation}
The integral identity
\[
 I_0(t)=\frac1\pi\int_0^\pi e^{t\cos\varphi}\,d\varphi
\]
can be proved by expanding the exponential and
integrating its even powers, or by the Fourier
constant term of \(e^{(t/2)(w+w^{-1})}\).
For \(t\ge1\) it implies
\begin{equation}\label{eq:Besselbounds}
 \frac{e^{t-1/2}}{\pi\sqrt t}\le I_0(t)\le e^t.
\end{equation}
For the lower bound integrate only
\(0\le\varphi\le t^{-1/2}\) and use
\(\cos\varphi\ge1-\varphi^2/2\).

For real \(0\le\zeta<\zeta_0=\rho^2/(4c)\),
the upper bound makes \eqref{eq:BesselBorel} finite.
At \(\zeta=\zeta_0\), its \(n\)-th term is bounded
below by a positive constant times \(n^{-1/2}\).
The sum diverges.  By monotone convergence the
Borel transform tends to infinity as
\(\zeta\uparrow\zeta_0\), so the singularity cannot
be removed by holomorphic continuation through
that point.  Evaluation at \(x=0\) is continuous
on the analytic Banach space, so its scalar
singularity also obstructs a Banach-valued
continuation along the whole positive ray.

This is a compact, real-analytic metric with a
real-analytic observable, yet its recursive
projected quantization is not Borel summable in
the positive direction of Hypothesis~\ref{hyp:continuation}.
It is not a failure of the ordinary Toeplitz
operator \(T^{(k)}_f\), which is defined at every
level.  It is a failure of that particular
complete symbol to have the specified directional
sum.

It also supplies a connection example: take a
constant polarization family over a real parameter
interval, so \(\eta=0\), and prescribe the scalar
connection symbol \(a=f\,dt\).  The normalized
formal connection correction is \(S_f\,dt\);
its projection is \(\widehat b\,dt\), with the
same positive Borel singularity.
Thus real analyticity of the connection data
does not by itself fix the difficulty.

For a finite Fourier sum the situation is different:
\[
 f(x)=\sum_{|n|\le N}f_ne^{inx}
 \quad\Longrightarrow\quad
 E(\h)f=\sum_{|n|\le N}f_ne^{cn^2\h}e^{inx}.
\]
This is entire in \(\h\).  Its Borel transform
has subexponential growth on each ray (a finite
sum of the Bessel-type transforms above), so its
positive Laplace sum exists for every positive
\(\h\) and recovers the entire expression.
This provides a compact summable observable
class whose tensor-rank expansion generally
does not terminate.

\subsection{Gaussian Fourier data and the summable elliptic class}
\label{subsec:gaussian-fourier}
The general Hilbert-space criterion proved in
Theorem~\ref{thm:heatcriterion} gives a precise answer for the preceding
flat curve model.

\begin{corollary}[Positive Borel summability of the projected flat symbol]\label{cor:Gaussian}
On the rectangular flat torus of \eqref{eq:torusfunction}, put
\(A=-\Dc\).  For \(f=f(x)=\sum_{n\in\mathbb Z}f_ne^{inx}\),
the projected formal symbol \(Ef=e^{\h A}f\) is positively Borel
summable in an analytic strip norm if and only if, for some \(a>0\),
\begin{equation}\label{eq:Gaussianclass}
 \sum_{n\in\mathbb Z}|f_n|^2e^{2acn^2}<\infty .
\end{equation}
If this condition holds, it is summable in every fixed finite
strip for \(0<\h<a\), with sum
\(\sum_n f_ne^{cn^2\h}e^{inx}\).  The formal series is then
convergent for sufficiently small \(|\h|\) in each such norm.
In a constant polarization family with prescribed scalar correction
\(f\,dt\), the projected connection symbol
\((\mathcal P S_f)\,dt=(Ef)\,dt\) satisfies the same criterion.
\end{corollary}
\begin{proof}
An analytic strip norm bounds the \(L^2\) norm on the real torus,
so necessity follows from Theorem~\ref{thm:heatcriterion}.
For sufficiency choose \(0<a'<a\) and a strip of width \(s>0\).
Cauchy--Schwarz gives
\[
 \sum_n |f_n|e^{a'cn^2+s|n|}
 \le
 \left(\sum_n|f_n|^2e^{2acn^2}\right)^{1/2}
 \left(\sum_ne^{-2(a-a')cn^2+2s|n|}\right)^{1/2}<\infty .
\]
The same coefficient estimate as in the theorem, now with \(a'\),
proves convergence for \(|\h|<a'\) and an entire Borel transform
of exponential type at most \(1/a'\) in the strip norm.  Given
\(0<\h<a\), take \(a'\) between \(\h\) and \(a\).
For the constant family the source vanishes, so the normalized
correction is \(S_f\,dt\).  Its projection is \(Ef\,dt\) by
linearity, and the same scalar estimates apply.
\end{proof}

The cosine series \eqref{eq:torusfunction} has \(f_0=0\) and
\(f_n=\tfrac12 e^{-\rho|n|}\) for \(n\ne0\).  These coefficients
fail \eqref{eq:Gaussianclass} for every \(a>0\).
Finite Fourier sums satisfy it for every \(a\).  Thus these two
examples are endpoints of a complete classification in this flat
class.  Positive summability here cannot recover a genuinely
divergent backward heat series as a function in a fixed analytic
Banach space.  We make no assertion that the curved operator
\(E(\h)\) is a heat exponential; the spectral criterion applies
where that identity has actually been established.

The full tensor tuple can have quite different growth.  Write
\(\lambda_n=cn^2\) and take \(f_n=e^{-a\lambda_n}\) with \(a>0\).
Then \eqref{eq:Gaussianclass} holds with any exponent in \((0,a)\).
In a parallel unitary frame \(D\) of \(T\), write \(v_r\) for the
coefficient of \(D^{\odot r}\).  For \(s,t>0\) use the weighted
norm of Section~\ref{sec:analytic} in this frame,
\[
 \|v\|_{s,t}=\sum_{r\ge0}r!\,t^r\|v_r\|_s,\qquad
 \|v_r\|_s=\sup_{|\operatorname{Im}x|<s}|v_r(x)|.
\]
Since \(\Dc=D\bar D\), the multiplier of \(\bar D\) on
\(e^{inx}\) has modulus \(\sqrt{\lambda_n}\).  By
\eqref{eq:flatformal}, the rank-\(r\) term occurs only at power
\(\h^r\).  Thus its Borel transform has Fourier coefficients
\[
 \left|\widehat{(\Bcal S_f)_r}(\zeta,n)\right|
 =e^{-a\lambda_n}\frac{(|\zeta|\sqrt{\lambda_n})^r}{(r!)^2}.
\]
Summing absolute values over modes and ranks gives
\[
 \|\Bcal S_f(\zeta)\|_{s,t}
 \le \sum_{n\in\mathbb Z}
        e^{-acn^2+(s+t\sqrt c\,|\zeta|)|n|}.
\]
This majorant converges locally uniformly in \(\zeta\), so the
tuple transform is entire.  Conversely, the strip norm dominates
each Fourier coefficient.  Summing over ranks for one fixed mode
and taking \(n\) nearest to \(t|\zeta|/(2a\sqrt c)\) yields
\[
 \|\Bcal S_f(\zeta)\|_{s,t}
 \ge e^{-acn^2+t\sqrt c\,|n\zeta|}
 \ge \exp\!\left(\frac{t^2|\zeta|^2}{4a}-\frac{ac}{4}\right).
\]
Hence on every ray the full tuple violates the exponential bound
of Hypothesis~\ref{hyp:continuation}.  Its original power series
also diverges in this norm for each \(\h\ne0\).  Indeed, choose
\(n\) with \(t|\h|\sqrt{\lambda_n}>1\).  The norm of the term of
degree \(r\) is at least
\(e^{-a\lambda_n}(t|\h|\sqrt{\lambda_n})^r\).

In the compact flat model Theorem~\ref{thm:all-directions} strengthens
Corollary~\ref{cor:Gaussian}: the Gaussian Fourier condition is
necessary and sufficient for sectorial Borel summability in
\emph{any} direction, for both \(E f\) and \(E^{-1}f\).
The assertion holds in any fixed positive-width analytic strip.
Necessity follows by the continuous inclusion into \(L^2\), and
sufficiency follows from the same Gaussian Cauchy--Schwarz estimate
used in that corollary.  In particular a change of summation
direction does not remedy the lack of Gaussian Fourier decay in
this fixed global function space.

At a fixed quantum level the same Gaussian data illustrate why
Subsection~\ref{subsec:tuple-realization} imposes a separate
convergence condition on the scalar projection.  Write
\(A=-\Dc\), \(\lambda_n=cn^2\), and
\(f(x)=\sum_{n\in\mathbb Z}e^{-a\lambda_n}e^{inx}\).
Fix \(k\) large enough that \(\mathcal{L}^k\) is globally generated, put
\(\h=1/k\), and choose \(\h/2<a'<a<\h\).
For a parallel unit \((1,0)\) vector \(D\),
\([\nabla_{\bar D},\nabla_D]=-k\) and
\(\nabla_D^*=-\nabla_{\bar D}\).  Commuting \(\nabla_{\bar D}\)
through \(r\) derivatives and using \(\nabla_{\bar D}s=0\) gives
\(\|\nabla_D^r s\|_2^2=k^r r!\|s\|_2^2\) by induction.
On mode \(n\), \(\bar D\) has multiplier of modulus
\(\sqrt{\lambda_n}\).  Bounding the Fourier sum by
\(\sum_n e^{-(a-a')\lambda_n}\) times the maximum of
\(\lambda^{r/2}e^{-a'\lambda}\) gives
\[
 \|\bar D^r f\|_\infty\le C\frac{\sqrt{r!}}{(2a')^{r/2}},
 \qquad
 \left\|\frac{\h^r}{r!}(\bar D^r f)\nabla_D^r s\right\|_2
 \le C\left(\frac{\h}{2a'}\right)^{r/2}\|s\|_2 .
\]
Each fixed number of additional derivatives costs at most a
polynomial factor in \(r\) by the same estimates and commutator.
Thus \eqref{eq:flatformal} acts by an absolutely convergent series
in every fixed smooth norm on global holomorphic sections, by
Sobolev embedding.  Its scalar projection at \(x=0\) has
nonnegative terms and diverges, since
\[
 \sum_{r\ge0}\frac{\h^r}{r!}(A^rf)(0)
   =\sum_{n\in\mathbb Z}e^{(\h-a)\lambda_n}=+\infty .
\]
For the partial projected symbols
\(b^{(R)}=\sum_{r=0}^R \h^r A^r f/r!\), the Fourier coefficients
increase to
\(e^{(\h-a)\lambda_n}\), so \(\|b^{(R)}\|_2\to\infty\) by
Parseval.  For a basis \((s_j)\) of the quantum space,
\(\sum_j|s_j|^2\) has a positive minimum by global generation.
Hence the \(L^2\) norms of \(b^{(R)}s_j\) cannot all stay bounded.
Multiplying the tuple by \(dt\) gives the same phenomenon for a
constant polarization family.

\subsection{The flat inverse: factorial estimates and a ray integral}
For precision in the following estimates, on the circle set
\[
 \mathcal W_\rho=\left\{f(x)=\sum_{n\in\mathbb Z}f_ne^{inx}:
       \|f\|_{\mathcal W_\rho}:=
          \sum_n|f_n|e^{\rho|n|}<\infty\right\},\qquad \rho>0.
\]
Its elements are holomorphic and bounded on every closed smaller
strip.  Conversely, a bounded holomorphic periodic function on a
strip of width \(\rho_0\) belongs to every \(\mathcal W_\rho\)
with \(\rho<\rho_0\): shift the Fourier-coefficient contour to
any intermediate width and sum the resulting geometric bound.
Thus these spaces cover the real-analytic periodic functions,
after the usual fixed loss of width.

\begin{theorem}[Flat inverse normalization and its exact heat realization]
\label{thm:flat-inverse}
On the flat torus, restrict to observables depending on the real
angular variable \(x\), so that \(\Dc=c\partial_x^2\), \(c>0\),
and put \(A=-\Dc\).  Let \(f\in\mathcal W_\rho\).
Then the formal scalar normalization with projected symbol \(f\) is
\begin{equation}\label{eq:inverseheatseries}
 a_f(\h)=E^{-1}f=e^{-\h A}f
     =\sum_{p\ge0}\h^pa_p,\qquad
 a_p=\frac{(-A)^p}{p!}f.
\end{equation}
For \(0<s_0<\rho\), set \(K=4c/(\rho-s_0)^2\).  Then
\begin{equation}\label{eq:inverseGevrey}
 \|a_p\|_{\mathcal W_{s_0}}
       \le \|f\|_{\mathcal W_\rho}K^pp! .
\end{equation}
The normalized formal lift with this scalar input has the mixed
Gevrey estimate of Theorem~\ref{thm:curvedGevrey} on smaller
neighbourhoods and its projected formal symbol is exactly \(f\).
More generally, if a formal target \(b=\sum_{p\ge0}\h^pb_p\)
satisfies \(\|b_p\|_{\mathcal W_\rho}\le C_0B_0^pp!\), then
\begin{equation}\label{eq:inverseGevreysequence}
 (E^{-1}b)_p=\sum_{j=0}^p\frac{(-A)^j}{j!}b_{p-j},\qquad
 \|(E^{-1}b)_p\|_{\mathcal W_{s_0}}
       \le 3C_0\max(B_0,K)^pp!.
\end{equation}
Thus flat inverse normalization preserves Gevrey-one formal
targets with a fixed analytic width loss.  These estimates hold
uniformly on common complex parameter neighbourhoods, and hence
with any fixed number of parameter derivatives after shrinking them.

The Borel germ of \eqref{eq:inverseheatseries} has a holomorphic
continuation to the parabolic domain
\begin{equation}\label{eq:parabolicBorel}
 \mathfrak P_{\rho,s_0}
 =\left\{\zeta\in\Cbb:
     2\sqrt c\,|\operatorname{Im}\sqrt\zeta|<\rho-s_0\right\},
\end{equation}
where the condition is independent of the sign of the square root.
There it is given by
\begin{equation}\label{eq:circularBorel}
 B_-f(\zeta,x)=\frac1{2\pi}\int_0^{2\pi}
           f\bigl(x+2\sqrt{c\zeta}\cos\vartheta\bigr)\,d\vartheta,
 \qquad \|B_-f(\zeta)\|_{\mathcal W_{s_0}}
                   \le\|f\|_{\mathcal W_\rho}.
\end{equation}
For every positive \(\h\), its Laplace integral along the positive
real ray exists in \(\mathcal W_{s_0}\) and is exactly
\begin{equation}\label{eq:rayheat}
 u(\h)=\frac1\h\int_0^\infty e^{-\zeta/\h}B_-f(\zeta)\,d\zeta
       =e^{-\h A}f
       =\sum_n f_ne^{-cn^2\h}e^{inx}.
\end{equation}
For \(N\ge1\) and \(\operatorname{Re}\h\ge0\), the heat realization
satisfies
\begin{equation}\label{eq:heatfactorialremainder}
 \left\|e^{-\h A}f-\sum_{p=0}^{N-1}\h^pa_p\right\|_{\mathcal W_{s_0}}
       \le \|f\|_{\mathcal W_\rho}K^NN!|\h|^N.
\end{equation}
These ray and half-plane statements do not require the Gaussian
condition.  Sectorial Borel summability in any direction requires
and is equivalent to that condition by Theorem~\ref{thm:all-directions}.
\end{theorem}
\begin{proof}
The formal identity follows by composing the two exponentials of
the single constant-coefficient operator \(A\).  Coefficientwise,
for \(N\ge1\), the product coefficient is
\[
 A^Nf\sum_{p=0}^N\frac{(-1)^p}{p!(N-p)!}
       =\frac{A^Nf}{N!}(1-1)^N=0.
\]
No convergence assertion is used in this cancellation.

Write \(d=\rho-s_0>0\).  For every \(n\), the inequality
\(e^{d|n|}\ge(d|n|)^{2p}/(2p)!\) gives
\[
 \|A^pf\|_{\mathcal W_{s_0}}
 \le c^p(2p)!d^{-2p}\|f\|_{\mathcal W_\rho}.
\]
Divide by \(p!\), and use
\(\binom{2p}{p}\le4^p\), to obtain
\eqref{eq:inverseGevrey}, including \(p=0\).
It holds on a common fixed smaller complex neighbourhood, so it
verifies the scalar-input hypothesis of
Theorem~\ref{thm:curvedGevrey}.  That theorem proves the mixed
estimate for the lift.  Alternatively, the flat formula gives
each of its coefficients explicitly:
\begin{equation}\label{eq:inverseflatlift}
 (S_{a_f}^{[p]})_r
   =\frac1{r!(p-r)!}\widetilde g^{\otimes r}\cdot
       \left(\bar\nabla^{\,r}\Dc^{p-r}f\right),
      \quad 0\le r\le p,
\end{equation}
and zero for \(r>p\); these parallel covariant differential operators commute on flat data.  Projection gives \(E a_f=f\), by the displayed
coefficient cancellation.  The theorem's mixed estimate also
controls the finitely many ranks in each projected coefficient.

For the general formal target, the coefficient formula in
\eqref{eq:inverseGevreysequence} follows from the same commuting
exponential.  The derivative estimate just proved, applied to
\(b_{p-j}\), bounds its \(j\)-th summand by
\[
 C_0K^jB_0^{p-j}j!(p-j)!
 \le C_0\max(B_0,K)^pp!\binom pj^{-1}.
\]
For \(p\ge2\), every interior binomial coefficient is at least
\(p\), so
\(\sum_{j=0}^p\binom pj^{-1}\le2+(p-1)/p<3\).
The cases \(p=0,1\) satisfy the same bound directly.  This proves
\eqref{eq:inverseGevreysequence}; no width loss is accumulated
over the different summands, because each is estimated directly
between the same two widths.  Apply
Theorem~\ref{thm:curvedGevrey} to the resulting scalar sequence
on a further smaller neighbourhood to obtain its mixed Gevrey
lift, with complete projection \(b\).
All coefficient formulas are holomorphic in analytic parameters
on any common complex neighbourhood where the hypotheses hold.
Cauchy's formula after a fixed parameter shrink proves the
parameter-derivative assertion.

We next verify the Borel formula, rather than inferring it from
formal inversion.  For small \(|\zeta|\), Taylor expansion of
\(f(x+2\sqrt{c\zeta}\cos\vartheta)\) converges normally in a
smaller strip.  Its odd moments vanish, and its even moments are
\[
 \frac1{2\pi}\int_0^{2\pi}\cos^{2p}\vartheta\,d\vartheta
        =\frac{(2p)!}{2^{2p}(p!)^2}.
\]
One obtains this identity by taking the constant Fourier term of
\(((e^{i\vartheta}+e^{-i\vartheta})/2)^{2p}\).
The integral therefore equals
\(\sum_{p\ge0}c^p\zeta^p\partial_x^{2p}f/(p!)^2\), which is
precisely the Borel germ of \eqref{eq:inverseheatseries}.

For a complex translation \(w\), Fourier coefficients show
\[
 \|f(\,\cdot+w)\|_{\mathcal W_{s_0}}
       \le\|f\|_{\mathcal W_{s_0+|\operatorname{Im}w|}}.
\]
Every translation in \eqref{eq:circularBorel} has imaginary part
bounded by \(2\sqrt c\,|\operatorname{Im}\sqrt\zeta|\).
This proves the norm estimate throughout
\(\mathfrak P_{\rho,s_0}\).  The integrand is holomorphic locally
after choosing either square root.  Changing the root changes
\(\vartheta\) by \(\pi\), so the integral is single-valued.
At zero the convergent germ just computed removes the apparent
branch point.  Normal convergence on compact subsets proves
holomorphy with values in \(\mathcal W_{s_0}\).

On \(\zeta\ge0\), all translations are real, so the bound
even holds in \(\mathcal W_\rho\).  The ray integral is therefore
absolutely convergent for every positive \(\h\).  For one Fourier
mode the circular mean is
\[
 J_0(2n\sqrt{c\zeta})e^{inx},\qquad
 J_0(w)=\sum_{p\ge0}\frac{(-1)^p(w/2)^{2p}}{(p!)^2}.
\]
Its absolute value on the real ray is at most one by the same
circle integral.  For each fixed \(n\), the sum of the integrals
of the absolute values of its power-series terms is
\(e^{cn^2\h}<\infty\).  Termwise integration hence gives
\[
 \frac1\h\int_0^\infty e^{-\zeta/\h}
              J_0(2n\sqrt{c\zeta})\,d\zeta=e^{-cn^2\h}.
\]
To pass from a mode to \(f\), use \(|J_0|\le1\) and
\(\sum_n|f_n|e^{s_0|n|}<\infty\); this justifies the interchange
of the Fourier sum with the ray integral.  Notice that the
larger modewise bound \(e^{cn^2\h}\) is \emph{not} summed over
\(n\).  Using it for that purpose would incorrectly introduce
the Gaussian assumption into the forward heat construction.
Equation~\eqref{eq:rayheat} follows.

For the remainder use the scalar Taylor formula with an integral
remainder, mode by mode, or equivalently its diagonal operator form:
\[
 e^{-\h A}f-\sum_{p=0}^{N-1}\frac{(-\h A)^p}{p!}f
 =\frac{(-\h)^N}{(N-1)!}
     \int_0^1(1-t)^{N-1}e^{-t\h A}A^Nf\,dt .
\]
For \(\operatorname{Re}\h\ge0\), each multiplier of
\(e^{-t\h A}\) has modulus at most one.  Thus this operator is
a contraction on \(\mathcal W_{s_0}\).  The preceding bound on
\(A^Nf\) gives
\[
 \|\text{remainder}\|_{\mathcal W_{s_0}}
 \le \frac{|\h|^N}{N!}\|A^Nf\|_{\mathcal W_{s_0}}
 \le \|f\|_{\mathcal W_\rho}
       (4c/d^2)^NN!|\h|^N,
\]
which proves \eqref{eq:heatfactorialremainder}.  All integrals
converge in the stated Banach spaces by these estimates.
The last summability assertion now follows from
Theorem~\ref{thm:all-directions} and the continuous inclusion
\(\mathcal W_{s_0}\hookrightarrow L^2\).
For sufficiency, Gaussian decay supplies every finite Fourier
analytic width, exactly as in Corollary~\ref{cor:Gaussian}.
\end{proof}

There is no inconsistency between the two conclusions of this
theorem.  Put \(b=(\rho-s_0)/(2\sqrt c)\).  Squaring the
inequality defining the parabolic domain gives its explicit form
\[
 \mathfrak P_{\rho,s_0}
   =\left\{\zeta:\operatorname{Re}\zeta>
          \frac{(\operatorname{Im}\zeta)^2}{4b^2}-b^2\right\}.
\]
This domain contains the full positive ray and a disk at zero,
but no unbounded sector of positive half-opening around that ray.
The ray integral is thus a weaker summation operation than
Hypothesis~\ref{hyp:continuation}.  Its heat realization is
holomorphic on \(\operatorname{Re}\h>0\), a sector of opening
\(\pi\), with the displayed strong asymptotic estimates.
The Watson uniqueness argument in Lemma~\ref{lem:Watson} requires
an opening strictly larger than \(\pi\) and therefore does not
apply to these weaker data.  The operator heat equation and its
initial value select
the particular realization in \eqref{eq:rayheat}.

For a concrete counterexample, take
\(f_n=e^{-\rho_0|n|}\), \(\rho_0>0\).  Then
\(f\in\mathcal W_\rho\) for every \(\rho<\rho_0\), so all
the inverse Gevrey estimates and ray formulas hold.  But
\(\sum_n |f_n|^2e^{2acn^2}=\infty\) for every \(a>0\).
Thus \(E^{-1}f\) fails the sectorial Borel criterion in every
direction, despite its bounded positive-ray transform and its
unambiguous heat realization.  This example prevents a change
of summation definition from being hidden inside an inversion
argument.

\begin{corollary}[Toeplitz normalization in the flat model]
\label{cor:inverseToeplitz}
For the flat analytic observables of Theorem~\ref{thm:flat-inverse},
the scalar-normalized formal lift \(S_{a_f}\) is mixed Gevrey-one
and has complete projected symbol exactly \(f\).
It therefore has the global quantum-space realization
\(Q_{f,k}=T^{(k)}_f\) for all positive integer levels.
Every realization with the same complete symbol and factorial
operator remainders differs from this one by \(O(e^{-c_1k})\)
for some \(c_1>0\).  The corresponding assertion holds for
\(\nabla^B+T^{(k)}_{f\,dt}\) in a constant polarization family.
These statements do not assert convergence or summability of the
unprojected infinite differential-operator series.
\end{corollary}
\begin{proof}
The coefficient formula \eqref{eq:inverseflatlift} and its
projection prove the first assertion.  The Toeplitz family has
the complete symbol \(b_0=f\), \(b_p=0\) for \(p>0\), with
zero remainder at every order.  Theorem~\ref{thm:comparison}
therefore gives the exponential comparison with any other
family satisfying its explicit remainder hypotheses.  In a
constant family the source \(\eta\) vanishes, so multiplying
the same homogeneous lift by \(dt\) gives the stated connection
correction.  Each conclusion concerns the quantum spaces and
does not require evaluation of the raw differential series.
\end{proof}

For a general Gevrey-one target \(b\) in this flat model,
\eqref{eq:inverseGevreysequence} and
Theorem~\ref{thm:truncated} give actual quantum-space realizations
of the prescribed complete symbol by optimal truncation.
For a constant polarization family with source zero the same
argument applies componentwise to scalar connection one-forms.
Thus both fixed and formal Gevrey-one targets have controlled
inverse normalization here.  The curved inverse estimate in
Theorem~\ref{s4:inverse-normalization} uses a coherent-symbol
factorization in place of the commuting heat exponential; the
flat proof cannot simply be transferred to curved data.

\section{Moduli spaces and parallel holonomy quantization}
\label{sec:holonomy}
\label{sec:moduli-applications}
We now use moduli spaces themselves as phase spaces.  We first
apply the finite-order theory to bundles with fixed determinant
and to parabolic bundles.  The assertions about injectivity in
all positive degrees and scalarity of holomorphic differential
operators refer to the higher-genus cases under the rank, flag, and
stability hypotheses specified below.  In these cases large
spaces of holomorphic tangent symbols coexist with scalar
holomorphic differential operators and projectively flat order-two
connections.  The closed and punctured surface holonomy functions then
provide observables to which the formal and analytic constructions can
be applied.  All determinant, weight, level, and descent data remain
part of the specified quantization problem.
For curvature calculations and consequences for quantum mapping-class
representations, see \cite{Faithfulness,AGcurvature,AP}.

The holonomy applications then turn the formal transport construction of
Section~\ref{sec:infinite} into an exactly Hitchin-parallel quantization
on smooth compact phase spaces.  Fixing an initial quantum operator,
we correct its scalar input by
\(E_\sigma^{-1}U_{\sigma,\sigma_0}E_{\sigma_0}\), and prove that
actual Hitchin transport has precisely that corrected complete symbol.
For the rigid connection we verify uniform transport bounds and the
differential-order estimate needed for Gevrey-one transport.  Under the
stated common analytic kernel hypotheses, an explicitly displayed
exponentially small repair of the corrected truncation gives an exactly
parallel family.  The quantum connection is projectively flat; its
induced endomorphism connection is flat.

The pointwise quantization is natural under the geometric group action.
For the coprime fixed-determinant spaces we describe the
\hyperref[sec:central-twists]{extension by central twists} and prove
descent of the action on invariant operators.
A single numerical truncation sequence gives exactly natural actual
operators with the complete normalized symbol on the span of the
countable holonomy family.  Its horizontal completion is natural when
the initial parameter and operator are transformed too; the precise
additional condition for fixed-initial-parameter covariance is proved
below.  All analytic and normalization hypotheses remain part of the
statements.

Theorem~\ref{s4v3:exact-intertwining} reduces simultaneous
parallelism and equivariance to a condition on the initial operator.
For a curve this is invariance under its stabilizer.  We derive a
first-order formula for smooth functions and explain the restriction
imposed by weak mixing on bounded linear quantization maps.  We also
give criteria for reconstructing a formal connection from quantum
traces and for obtaining projective transport from irreducible
representations of an observable algebra.

In rank two we solve the stabilizer equation for an essential simple
closed curve by quantizing its holonomy angle on the corrected
Bohr--Sommerfeld lines.  In
Subsections~\ref{probe:section}--\ref{real:transfer} we construct
these lines and their images in the holomorphic space.
Subsections~\ref{real:comparison}--\ref{au:twist} establish the
Andersen--Ueno identification, exact parallelism, mapping class
equivariance with the central sign and the Dehn twist identity.
In Subsections~\ref{real:defect-section}--\ref{probe:first-section}
we derive the fixed-colour Toeplitz expansion and compute its first
correction.  Finally, in
Subsections~\ref{real:uniform-ward}--\ref{real:uniform-reconstruction}
we use the equation for the geometric test to prove the exact
Borel--Laplace reconstruction of Theorem~\ref{intro:au-comparison}
uniformly on compact subsets of Teichm\"uller space.

\subsection{Smooth moduli spaces of bundles}
\label{subsec:moduli}
The finite-order criteria have nonflat examples in which the spaces of
holomorphic symbols are large in arbitrarily high degrees.  The phase
space is now a moduli space of bundles on a curve, while the curve
determines its K\"ahler polarization.  We use \(\ell\) for the rank of
the bundles on the curve, reserving \(r\) for symbol degree and \(n\)
for the order of a correction.

Fix a closed oriented surface \(\Sigma\) of genus \(g\ge3\) and
\(\ell\ge2\).  The compact smooth moduli space of projectively flat
unitary connections with fixed determinant of degree one has the
representation-space description
\[
 \mathcal N=
 \left\{(A_1,B_1,\ldots,A_g,B_g)\in SU(\ell)^{2g}:
       \prod_{j=1}^g[A_j,B_j]=e^{2\pi i/\ell}\id\right\}/SU(\ell).
\]
These are twisted representations.  One may view them as
representations on the once-punctured surface with prescribed central
holonomy, choosing the peripheral orientation to give the displayed
relation.  The projection to \(PSU(\ell)\) factors through the
closed surface group.  The primitive central holonomy forces
irreducibility, since on an invariant subspace of dimension \(d\)
the determinant of the relation gives \(e^{2\pi i d/\ell}=1\).
Thus the effective conjugation action is free.  The resulting symplectic
manifold is independent of a complex structure on \(\Sigma\).
Locally over Teichm\"uller space choose a holomorphic family
\(C_\sigma\) of marked curves and determinants \(\xi_\sigma\) of
degree one.  The induced polarizations identify
\[
 \mathcal N_\sigma\simeq SU_{C_\sigma}(\ell,\xi_\sigma),
 \qquad
 \dim_\Cbb\mathcal N_\sigma=(\ell^2-1)(g-1),\qquad
 \dim_\Cbb\Tcal=3g-3.
\]
This is the holomorphic rigid family used in
\cite{Andersen,ADW,Hitchin}.  Take \(\mathcal{L}\) to be the ample generator of
\(\operatorname{Pic}(\mathcal N_\sigma)\), and normalize the fixed
symplectic form by \([\omega]=2\pi c_1(\mathcal{L})\).  In this coprime case,
\[
 K_{\mathcal N_\sigma}\simeq \mathcal{L}^{-2},
 \qquad [\rho_\sigma]=2[\omega],
 \qquad H^{0,1}(\mathcal N_\sigma)=0;
\]
see \cite{Iyer}.  Thus these are Fano examples with nonzero first
Chern class, not flat K\"ahler manifolds.  Kodaira vanishing applied
to \(\mathcal{L}^k=K_{\mathcal N_\sigma}\otimes \mathcal{L}^{k+2}\) also makes the quantum
spaces \(H^0(\mathcal N_\sigma,\mathcal{L}^k)\) a bundle of locally constant
rank for every \(k>0\).

Write \(T=T^{1,0}\mathcal N_\sigma\) in a fixed fiber and put
\[
 \mathcal B_\sigma=\bigoplus_{j=2}^{\ell}H^0(C_\sigma,K_{C_\sigma}^j),
 \qquad
 A_\sigma=\bigoplus_{r\ge0}H^0(\mathcal N_\sigma,S^rT).
\]
The trace-free Hitchin map on the cotangent bundle is
\[
 h:T^*\mathcal N_\sigma\longrightarrow\mathcal B_\sigma,\qquad
 (E,\varphi)\longmapsto
       \bigl(\tr(\varphi^2),\ldots,\tr(\varphi^\ell)\bigr).
\]
The linear coordinates on the \(j\)-th summand have weight \(j\).
The spectral description of the Hitchin system
\cite{Baraglia,BNR,HitchinSystems} gives the graded-algebra identity
\begin{equation}\label{eq:moduli-symbol-algebra}
 A_\sigma\simeq\Cbb[\mathcal B_\sigma]
 \simeq
 \Sym\!\left(\bigoplus_{j=2}^{\ell}
                  H^0(C_\sigma,K_{C_\sigma}^j)^*\right),
 \qquad
 \deg H^0(C_\sigma,K_{C_\sigma}^j)^*=j.
\end{equation}
Indeed, a symbol of degree \(r\) is a fiberwise homogeneous
polynomial function on \(T^*\mathcal N_\sigma\).  The spectral
construction provides a normal variety \(\overline{\mathcal C}_\sigma\)
containing this cotangent bundle with complement of codimension at
least two, such that \(h\) extends to a proper morphism
\(\overline{\mathcal C}_\sigma\to\mathcal B_\sigma\) with connected
fibers.  Normality extends the function across the complement,
and the extended morphism descends it to \(\mathcal B_\sigma\).
Conversely, pullback gives a symbol from every weighted polynomial
on the base.
Consequently
\begin{equation}\label{eq:moduli-hilbert}
 \sum_{r\ge0}h^0(\mathcal N_\sigma,S^rT)t^r
       =\prod_{j=2}^{\ell}(1-t^j)^{-(2j-1)(g-1)}.
\end{equation}

\begin{proposition}[Polarization detects all positive-degree symbols]
\label{prop:moduli-injectivity}
For the above moduli spaces the maps
\[
 C_r:H^0(\mathcal N_\sigma,S^rT)
       \longrightarrow H^1(\mathcal N_\sigma,S^{r-1}T),
 \qquad
 C_r(S)=[(\iota\omega)\lrcorner S]
\]
are injective for every \(r\ge1\).  In the normalization
\([\omega]=2\pi c_1(\mathcal{L})\),
\begin{equation}\label{eq:moduli-Theta}
 \Theta_{r,k}=ir(k+1)C_r .
\end{equation}
In particular, every \(\Theta_{r,k}\) is injective at positive level.
\end{proposition}
\begin{proof}
We give the spectral-fiber argument for the cup product, as in
the proof of \cite[Lemma~4.1]{BiswasConnections}; it applies here
to the coprime fixed-determinant spectral system.  Let \(S\ne0\)
have positive degree, and let \(f\) be its nonconstant weighted
polynomial on \(\mathcal B_\sigma\) under
\eqref{eq:moduli-symbol-algebra}.  The Hamiltonian vector field
of \(h^*f\), for the canonical holomorphic symplectic form on the
cotangent bundle, is tangent to the Hitchin fibers.  Choose \(b\)
in the dense open set of regular values with smooth spectral curve
and \(df_b\ne0\), shrinking this set further as follows.  For each
irreducible component of
\(\overline{\mathcal C}_\sigma\setminus T^*\mathcal N_\sigma\)
whose image is not dense, omit the closure of its image.  For each
dominant component, generic fiber dimension gives a fiber of dimension
at most \(\dim\overline{\mathcal C}_\sigma-2-\dim\mathcal B_\sigma\)
on a dense open set.  Intersecting these finitely many open sets and
using the spectral description gives
\[
 h^{-1}(b)=P_b\setminus Z_b,\qquad
 \operatorname{codim}_{P_b}Z_b\ge2,
\]
where \(P_b\) is a torsor for a Prym abelian variety.  After choosing
an origin, the Hamiltonian field restricts to a nonzero
translation-invariant vector field on \(P_b\).

Let \(p:T^*\mathcal N_\sigma\to\mathcal N_\sigma\).
The restriction of \(p^*\mathcal{L}\) extends over \(P_b\) to an ample line
bundle \(\mathcal{L}_b\), by the determinant-of-cohomology description of the
theta polarization \cite{BNR}.  Hence the homomorphism
\[
 H^0(P_b,TP_b)\longrightarrow H^1(P_b,\Ocal_{P_b}),
 \qquad X\longmapsto X\lrcorner c_1(\mathcal{L}_b),
\]
is an isomorphism: it is the differential of the polarization
isogeny \(P_b\to\operatorname{Pic}^0(P_b)\).  The image of our
Hamiltonian field is therefore nonzero.  Moreover,
\[
 H^1(P_b,\Ocal_{P_b})\longrightarrow
 H^1(P_b\setminus Z_b,\Ocal)
\]
is injective, by the local-cohomology sequence and the codimension
bound.

Since \(p\) is affine, algebraic cohomology gives
\[
 H^1(T^*\mathcal N_\sigma,\Ocal)
       \simeq\bigoplus_{a\ge0}H^1(\mathcal N_\sigma,S^aT).
\]
Under this identification, contraction of the Hamiltonian field
of \(h^*f\) with \(p^*c_1(\mathcal{L})\) is, up to a nonzero scalar, the
image of \(C_r(S)\) in the summand of degree \(r-1\).
The factor \(r\) comes from differentiating a homogeneous
polynomial of degree \(r\) in a cotangent fiber.  Its nonzero
restriction to \(P_b\setminus Z_b\) proves \(C_r(S)\ne0\).
Algebraic and holomorphic cohomology on the projective variety
\(\mathcal N_\sigma\) agree.  Finally, \eqref{eq:Thetafano} with
\(\lambda=2\) proves \eqref{eq:moduli-Theta}.
\end{proof}

\begin{corollary}[Finite-order connections on bundle moduli]
\label{cor:moduli-connections}
For every \(k>0\) and finite \(N\),
\[
 H^0(\mathcal N_\sigma,E_{N,k})=\Cbb .
\]
The Teichm\"uller family admits smooth order-at-most-two locally
Hitchin connections.  They are unique modulo scalar parameter
one-forms among all finite-order locally Hitchin connections,
and their induced quantum connections are projectively flat.
Every finite-order local correction has order at most two; in a
direction with \([\mu(V)]\ne0\) its minimal order is two.
\end{corollary}
\begin{proof}
Choose normalized Ricci potentials
\(\rho_\sigma=2\omega+2i\partial\dbar F_\sigma\).
Rigidity gives \(\dbar G(V)=0\), so \eqref{eq:rigid} applies with
\(\lambda=2\).  Explicitly, the symbols are
\[
 S_2(V)=\frac{G(V)}{4(k+1)},\qquad
 S_1(V)=\delta S_2(V)+2S_2(V)\cdot dF_\sigma,
 \qquad
 S_0(V)=\frac{k}{k+1}V'[F_\sigma].
\]
They give the correction
\begin{equation}\label{eq:moduli-connection}
 u(V)=\frac{1}{4(k+1)}
       \left(\Delta_{G(V)}
             +2\nabla_{G(V)\cdot dF_\sigma}
             +4kV'[F_\sigma]\right).
\end{equation}
The equations are identities on holomorphic germs, as in
\eqref{eq:Andersenconnection}.  Proposition~\ref{prop:moduli-injectivity}
and Proposition~\ref{prop:unique} give the asserted scalar kernel,
uniqueness, flatness, and order reduction.  In particular the kernel
dimension is constantly one, so the smooth-choice hypothesis in
Theorem~\ref{thm:finite} holds.  An order-one correction would require
\(\dbar S_1=\mu(V)\), which is impossible when \([\mu(V)]\ne0\).
\end{proof}

The same scalar-kernel statement shows that every finite-order
locally preserving observable operator on these compact moduli
spaces is scalar.  Thus a nonconstant observable cannot have a
terminating local correction, even though there are many
holomorphic principal symbols.

\begin{example}[Rank two and rank three]\label{ex:moduli-ranks}
For \(\ell=2\), the algebra is generated by \(3g-3\) quadratic
symbols, and
\[
 H^0(\mathcal N_\sigma,S^{2a+1}T)=0,\qquad
 h^0(\mathcal N_\sigma,S^{2a}T)=\binom{3g+a-4}{a}.
\]
For \(\ell=3\) and \(g=3\), the phase space has complex dimension
\(16\), the parameter space has complex dimension \(6\), and
\[
 \sum_{r\ge0}h^0(S^rT)t^r=(1-t^2)^{-6}(1-t^3)^{-10}.
\]
In particular,
\[
 \begin{array}{c|rrrrrr}
 r&1&2&3&4&5&6\\ \hline
 h^0(S^rT)&0&6&10&21&60&111 .
 \end{array}
\]
The cubic obstruction is therefore injective on a ten-dimensional
space.  The projective-flatness criterion for an order-two
connection is nonvacuous in degree three, and the higher-order
reduction eliminates nonzero symbol spaces in every degree
\(r\ge3\).
\end{example}

\begin{remark}[A cutoff for new generators, not for symbols]
\label{rem:moduli-generators}
Let \(A_{\sigma,r}=H^0(\mathcal N_\sigma,S^rT)\), and define its
space of indecomposable symbols by
\[
 Q_{\sigma,r}
 =A_{\sigma,r}\Big/
       \sum_{a=1}^{r-1}A_{\sigma,a}A_{\sigma,r-a}.
\]
The graded algebra \eqref{eq:moduli-symbol-algebra} gives
\[
 Q_{\sigma,r}\simeq
 \begin{cases}
 H^0(C_\sigma,K_{C_\sigma}^r)^*,&2\le r\le\ell,\\
 0,&r=1\text{ or }r>\ell.
 \end{cases}
\]
For a prescribed \(n\ge3\), choosing \(\ell=n-1\) gives
\((2r-1)(g-1)\) independent new generators in each degree
\(2\le r<n\), and none in degrees \(r\ge n\).
This is a generator cutoff, not eventual vanishing of the symbol
spaces: a nonzero positive-degree symmetric tensor has nonzero
symmetric powers in arbitrarily high degrees.  Nor is it a
prescription of minimal connection order \(n\); the connections
above still have order at most two.
\end{remark}

\begin{example}[Intersections of two quadrics]
\label{ex:moduli-quadrics}
There is a concrete projective realization when \(g=2\), \(\ell=2\),
and the determinant has odd degree:
\[
 \mathcal N_\sigma\simeq X_\sigma
       =Q_{0,\sigma}\cap Q_{1,\sigma}\subset\mathbb P^5 .
\]
One may write a smooth member as
\[
 \sum_{j=0}^{5}x_j^2=0,\qquad
 \sum_{j=0}^{5}a_jx_j^2=0,
 \qquad a_i\ne a_j\quad(i\ne j).
\]
The associated genus-two curve is the double cover of
\(\mathbb P^1\) branched at the six singular members of the
quadric pencil.  Varying these branch points modulo
\(\operatorname{PGL}_2\) gives a three-dimensional local family.
Here \(\mathcal{L}=\Ocal_X(1)\), \(K_X=\mathcal{L}^{-2}\), and
\[
 A_\sigma\simeq\Cbb[q_1,q_2,q_3],\qquad
 \deg q_j=2,\qquad
 h^0(S^{2a}T_X)=\binom{a+2}{2},\qquad
 H^0(S^{2a+1}T_X)=0 .
\]
The moduli interpretation, the symbol algebra, and the description
of a generic cotangent Hitchin fiber as a Prym threefold minus a
curve are given in \cite[Theorem~1.1 and Section~2]{BEHLV}.
The codimension-two complement suffices for the injective
restriction on \(H^1\) used above.  With the theta polarization,
the proof of Proposition~\ref{prop:moduli-injectivity} therefore
applies also to this genus-two case.  Equipping the family with
the K\"ahler data from its moduli-space realization gives
\eqref{eq:moduli-connection} and all the conclusions of
Corollary~\ref{cor:moduli-connections}.
\end{example}

\subsection{Smooth parabolic moduli spaces}
\label{subsubsec:parabolic-moduli}
Fix \(s\ge1\) marked points and rational parabolic weights \(\alpha\)
in a generic chamber.  For the explicit examples below take \(g\ge3\),
\(G=SL_\ell\), and full flags, and suppose the nonempty semistable
moduli space has no strictly semistable points.  Stable objects have
only central automorphisms, so its coarse moduli space
\(\mathcal P_\sigma\) is smooth and projective.  Fixing the weights
fixes the boundary conjugacy classes in the unitary description;
varying the pointed complex structure gives a finite-dimensional
K\"ahler family on a fixed compact symplectic manifold \(\mathcal P\).
An admissible integral multiple of the parabolic determinant bundle
descends to an ample prequantum line \(\mathcal{L}\), with
\([\omega]=2\pi c_1(\mathcal{L})\).  Put \(D=p_1+\cdots+p_s\).  Then
\[
 \dim_\Cbb\mathcal P_\sigma
   =(\ell^2-1)(g-1)+\frac{s\ell(\ell-1)}2,
 \qquad \dim_\Cbb\Tcal_{g,s}=3g-3+s.
\]
For sufficiently small generic weights, flags over a fixed stable
underlying bundle give flag varieties inside \(\mathcal P_\sigma\).
Their rational curves show directly that these K\"ahler manifolds
are nonflat.

\begin{proposition}[Full-flag parabolic symbols and obstructions]
\label{prop:parabolic-symbols}
In this setting, with \(T=T^{1,0}\mathcal P_\sigma\), put
\[
 \mathcal B^{\rm par}_\sigma
   =\bigoplus_{j=2}^{\ell}
       H^0\bigl(C_\sigma,K_{C_\sigma}^j((j-1)D)\bigr).
\]
There is a graded-algebra identification
\begin{equation}\label{eq:parabolic-symbols}
 \begin{gathered}
 \bigoplus_{r\ge0}H^0(\mathcal P_\sigma,S^rT)
       \simeq\Cbb[\mathcal B^{\rm par}_\sigma],\\
 \sum_{r\ge0}h^0(S^rT)t^r
       =\prod_{j=2}^{\ell}(1-t^j)^{-m_j},
 \qquad m_j=(2j-1)(g-1)+(j-1)s,
 \end{gathered}
\end{equation}
where linear functions on the \(j\)-th summand have degree \(j\).
Moreover, \(\Theta_{r,k}\) is injective for every \(r\ge1\) and
\(k>0\).
\end{proposition}
\begin{proof}
The cotangent vectors are trace-free meromorphic bundle maps
\(\varphi:E\to E\otimes K_C(D)\) whose residues strictly lower
the parabolic flags; in particular, those residues are nilpotent.
The characteristic coefficients therefore have pole orders at most
\(j-1\), giving the displayed base.  Let \(Y_\alpha\) be the
moduli space of semistable strongly parabolic Higgs bundles with
these weights, fixed determinant and trace-free Higgs field.
Genericity makes it smooth.  Its Hitchin map
\(h:Y_\alpha\to\mathcal B^{\rm par}_\sigma\) is proper with
connected fibers, and the open set where the underlying parabolic
bundle is stable is \(T^*\mathcal P_\sigma\)
\cite[Section~4.3 and Lemmas~5.6--5.7]{BMWParabolic}.
For the complement we use the estimate
\[
 Z_\alpha=Y_\alpha\setminus T^*\mathcal P_\sigma,\qquad
 \operatorname{codim}_{Y_\alpha}Z_\alpha\ge2 .
\]
For full flags and \(g\ge3\) this is the bound of Faltings
recalled in the proofs of Propositions~3.7 and~4.4 of
\cite{AlfayaGomez}.  Proposition~3.7 itself gives the
stronger bound of three for \(g\ge4\).

A global symmetric tangent tensor is a fiberwise homogeneous
polynomial on the cotangent bundle.  We may work algebraically
by projectivity of \(\mathcal P_\sigma\) and GAGA.  Normality and
the codimension bound extend every regular function on this open
set uniquely to \(Y_\alpha\).  Stein factorization over the normal
Hitchin base gives \(h_*\Ocal_{Y_\alpha}=\Ocal_{\mathcal B^{\rm par}_\sigma}\).
Scaling the Higgs field gives weight \(j\) on the \(j\)-th
characteristic coefficient.  This proves the graded algebra
identity in \eqref{eq:parabolic-symbols}, and Riemann--Roch gives
the integers \(m_j\).

The obstruction requires the class
\begin{equation}\label{eq:parabolic-obstruction-class}
 \Theta_{r,k}(S)
   =ir\bigl[(\iota(k\omega+\tfrac12\rho))\lrcorner S\bigr],
 \qquad
 \frac{[k\omega+\tfrac12\rho]}{2\pi}
       =k c_1(\mathcal{L})-\tfrac12 c_1(K_{\mathcal P_\sigma}).
\end{equation}
Unlike the coprime unmarked example, the canonical class need not
be proportional to \(c_1(\mathcal{L})\) on \(\mathcal P_\sigma\).
Let \(a>0\) be the level of \(\mathcal{L}\), normalized by the basic
\(SL_\ell\) determinant class.  On a generic compact spectral
Prym \(P_b\), denote its induced theta class by \(\vartheta_b\).
The spectral extensions of the pullbacks of \(\mathcal{L}\) and
\(K_{\mathcal P_\sigma}\) have classes
\[
 c_1(\mathcal{L}_b)=a\vartheta_b,\qquad
 c_1((K_{\mathcal P_\sigma})_b)=-2\ell\vartheta_b.
\]
Here the flag-character factors have zero first Chern class on
\(P_b\): they are restrictions of evaluation line bundles from
the spectral Jacobian.  This is the abelianization computation of
\cite[Section~4.4]{BMWParabolic}; the canonical level is recorded
in \cite[Corollary~5.5]{BMWGeometrization}.
Consequently the rational class in
\eqref{eq:parabolic-obstruction-class} restricts to
\((ka+\ell)\vartheta_b\), a polarization.  No square root of the
canonical bundle is required.

Let \(S\ne0\) have degree \(r>0\), and let \(f\) be its weighted
polynomial on the Hitchin base.  Choose a regular value \(b\)
with smooth spectral curve and \(df_b\ne0\).  We can require in
addition that \(Z_b=Z_\alpha\cap P_b\) have codimension at least
two in \(P_b=h^{-1}(b)\).  Indeed, omit the closures of the images
of the nondominant components of \(Z_\alpha\).  For each dominant
component \(Z'\), the generic fiber dimension is
\[
 \dim Z'-\dim\mathcal B^{\rm par}_\sigma
 \le \dim Y_\alpha-2-\dim\mathcal B^{\rm par}_\sigma
 =\dim P_b-2.
\]
These conditions hold simultaneously on a dense open set.
Smoothness of \(P_b\) and the codimension bound give
\(H^1_{Z_b}(P_b,\Ocal)=0\) by depth.  The local cohomology
sequence therefore gives an injection
\[
 H^1(P_b,\Ocal)\hookrightarrow
 H^1(P_b\setminus Z_b,\Ocal).
\]

On the cotangent locus the Hamiltonian field \(X\) of \(h^*f\)
is tangent to the Hitchin fibers by involutivity of the Hitchin
Hamiltonians.  It is nonzero along \(P_b\setminus Z_b\) since
\(df_b\ne0\) and \(h\) is a submersion there.  It extends across
\(Z_b\) by Hartogs for \(TP_b\), hence is a translation field
on the Prym torsor.  As in
Proposition~\ref{prop:moduli-injectivity}, contraction with
\((ka+\ell)\vartheta_b\) gives a nonzero class in \(H^1(P_b,\Ocal)\).
For the cotangent projection \(p\), the component \(dp(X)\) at
\((x,\xi)\) is, up to sign, the fiber derivative
\(rS_x(\xi^{\otimes(r-1)},\,\cdot\,)\).  Thus on
\(P_b\setminus Z_b\) the restricted class is, up to a nonzero
constant, the pullback of \(\Theta_{r,k}(S)\) evaluated against
\(\xi^{\otimes(r-1)}\), by \eqref{eq:parabolic-obstruction-class}.
Its nonvanishing proves injectivity.  This last test also works
in analytic cohomology, since the same depth argument applies
on the complex manifold \(P_b\).
\end{proof}

Biswas--Mukhopadhyay--Wentworth independently constructed projectively
flat parabolic heat operators \cite{BMWParabolic}; their treatment
of the determinant Atiyah class is \cite{BMWAtiyah}.
In our smooth compact setting these second-order operators give
local solutions of \(D_{2,k}S(V)=\eta_V\).
Proposition~\ref{prop:parabolic-symbols} and
Theorem~\ref{intro:rigidity} now imply
\[
 H^0(\mathcal P_\sigma,E_{N,k})=\Cbb\quad(N<\infty):
\]
the connections are unique modulo scalar one-forms among all
finite-order local Hitchin connections, are projectively flat,
and every finite-order locally preserving correction has order at most two.
Thus the all-order conclusion here follows from the spectral
argument above, not merely from projective flatness of the quantum
bundle.  In general one must use the parabolic heat-operator
symbol; the unmarked formula \eqref{eq:moduli-connection} with
\(\lambda=2\) cannot be substituted without checking its hypotheses.

\begin{example}[More symbols from marked points]
For \(\ell=2\), there are \(m=3g-3+s\) quadratic generators and
\[
 H^0(\mathcal P_\sigma,S^{2b+1}T)=0,\qquad
 h^0(\mathcal P_\sigma,S^{2b}T)=\binom{m+b-1}{b}.
\]
For instance, \(g=3\), \(s=2\) gives an eight-dimensional compact
phase space over an eight-dimensional parameter space, with
\(h^0(S^2T)=8\), \(h^0(S^4T)=36\), and \(h^0(S^6T)=120\).
For \(\ell=3\) with the same \(g,s\), the phase space has dimension
\(22\), and the Hilbert series is
\((1-t^2)^{-8}(1-t^3)^{-14}\).
More generally the number of indecomposable degree-\(j\) symbols is
\(m_j\) for \(2\le j\le\ell\), and zero above \(\ell\).
Taking \(\ell=n-1\) again gives a cutoff for new generators,
while marked points increase their number in every permitted degree.
\end{example}

\begin{remark}[Other flag types, determinants, and genus zero]
The parabolic connection also exists for partial flags and arbitrary
fixed determinant by \cite{Ouaras}.  For multiplicities \(m_{i,b}\)
at \(p_i\), with \(\sum_bm_{i,b}=\ell\), the dimension is
\[
 (\ell^2-1)(g-1)
   +\frac12\sum_{i=1}^s\left(\ell^2-\sum_bm_{i,b}^2\right).
\]
For full flags and \(g\ge3\) we obtain the smooth compact examples
of Proposition~\ref{prop:parabolic-symbols} under its genericity
and nonemptiness hypotheses.  The
extension in Subsection~\ref{subsec:singular-extension} also treats
singular compactifications when the excluded locus has sufficiently
high codimension.
The full-flag pole orders in \eqref{eq:parabolic-symbols} must be
replaced by those dictated by the chosen residue types; the displayed
Hilbert series is not asserted for partial flags.

The construction of \cite{BMWParabolic} also treats simple simply
connected groups, under its orbifold-genus hypotheses.  These are
automatic for \(g\ge3\).  For a singular compactification we use
the Hartogs argument of Subsection~\ref{subsec:singular-extension}
on its regularly stable locus.
The comparison in \cite[Theorem~1.1]{BMWGeometrization}
identifies the parabolic connection projectively with TUY/WZW.
In genus zero, restriction to the open substack with trivial
underlying bundle gives the flat KZ connection on tensor-product
invariants.  Conformal blocks inject into this space and the injection
is an isomorphism for sufficiently large level at fixed weights
\cite[(7.1), Section~7.2 and Corollary~7.1]{BMWGeometrization}.
This independent construction concerns parabolic bundles on
\(\mathbb P^1\), as in the comparison problem of \cite{AH}.

The genus hypothesis matters for scalarity.  On \(\mathbb P^1\) take
four full flags in rank two with trivial determinant and weights
\(\pm\varepsilon_i\), where
\((\varepsilon_1,\ldots,\varepsilon_4)=(1,1,1,2)/10\).
Give the flag line weight \(+\varepsilon_i\).
Since \(\sum_i\varepsilon_i<1\), any positive-degree subline
destabilizes and every negative-degree subline has negative
parabolic degree.  The splitting theorem on \(\mathbb P^1\)
thus forces the underlying bundle of every parabolically
semistable object to be trivial.  Its degree-zero sublines are
constant.  Stability requires the
sum of the \(\varepsilon_i\) at each coincident set of flags
to be less than half the total, and equality is impossible.
Send the fourth flag to infinity.  The other three flags are
finite points \(z_1,z_2,z_3\), not all equal, modulo affine
transformations.  The quotient is \(\mathbb P^1\) with coordinate
\([z_2-z_1:z_3-z_1]\).  Here \(\Theta_{1,k}\) maps
\(H^0(T\mathbb P^1)\cong\Cbb^3\) to \(H^1(\Ocal)=0\), and
the order-one symbol sequence gives \(h^0(E_{1,k})=4\).
\end{remark}

\subsection{Singular moduli spaces}
\label{subsubsec:singular-moduli}
We apply Subsection~\ref{subsec:singular-extension} to the stable
or regularly stable locus of a normal projective moduli space.
The examples below check separately the codimension of the excluded
coarse-moduli locus and that of the complement in the normal spectral
completion of its cotangent bundle.  With a descended quantization line bundle, the
holomorphic heat-operator constructions
\cite{BMWParabolic,Hitchin,Ouaras} supply the parameter-dependent
choices required by Corollary~\ref{cor:hartogs-connections}.

\begin{example}[Noncoprime fixed determinant]
\label{ex:noncoprime-hartogs}
Let \(X=SU_C(\ell,\xi)\), \(d=\deg\xi\), and
\(e=\gcd(\ell,d)>1\).  Take \(g\ge3\), or \(g=2\) and
\(\ell\ge3\), and let \(U=X^s\).  The variety \(X\) is normal
and projective, its ample generator \(\mathcal{L}\) is a line bundle, and
\(K_U\simeq \mathcal{L}_U^{-2e}\) \cite{DrezetNarasimhan}.
Put \(q=\ell/e\).  The strictly semistable locus has codimension
\begin{equation}\label{eq:noncoprime-codim}
 \operatorname{codim}_X(X\setminus U)
       =2q(\ell-q)(g-1)-1
       \ge2(\ell-1)(g-1)-1\ge3.
\end{equation}
Indeed, a two-factor polystable stratum of ranks \(a,\ell-a\)
and equal slope has dimension
\((a^2+(\ell-a)^2-1)(g-1)+1\), with \(q\mid a\).
This is largest for \(a=q\) or \(\ell-q\); strata with more
factors lie in the corresponding two-block direct-sum images.

There is a second codimension to check.  The spectral construction
embeds \(T^*U\) in a normal variety
\(\overline{\mathcal C}_C(\ell,\xi)\), and the characteristic-coefficient
map extends to a proper morphism with connected fibers.  Moreover,
\[
 \operatorname{codim}
     \bigl(\overline{\mathcal C}_C(\ell,\xi)\setminus T^*U\bigr)
        \ge(\ell-1)(g-1)\ge2
\]
by \cite[Lemma~2.1]{ABGM}.  Hartogs and descent along the extended
characteristic-coefficient map therefore give
\[
 \bigoplus_{r\ge0}H^0(X,\mathcal S_X^{[r]})
   \simeq\Cbb\!\left[\bigoplus_{j=2}^{\ell}H^0(C,K_C^j)\right].
\]
Holomorphic symbols first extend to the projective \(X\), so
GAGA justifies using the algebraic spectral description.  By the
same generic fiber dimension argument a generic compact Prym loses
only a subset of codimension at least two.  The
polarization proof of Proposition~\ref{prop:moduli-injectivity}
then gives injectivity of
\[
 \Theta_{r,k}(S)=ir(k+e)[(\iota\omega)\lrcorner S]
       \quad(r\ge1,\ k>0).
\]
Nonvanishing is detected in analytic \(H^1\) on that Prym and
its open subset; no comparison theorem for \(H^1\) on the
nonproper \(U\) is required.  Consequently all the finite-order
conclusions of Corollary~\ref{cor:hartogs-connections} apply to
the usual second-order connections \cite{Hitchin,Ouaras}.

For rank two and even determinant, \(\dim X=3g-3\) and the
excluded Kummer locus has dimension \(g\), hence codimension
\(2g-3\).  Thus \(g=3\) already gives a singular six-dimensional
phase space with the required bounds.  The case \(g=2\) is
excluded: its stable complement is a divisor, even though the
coarse compactification is \(\mathbb P^3\).
\end{example}

\begin{example}[Parabolic weights on walls]
\label{ex:parabolic-walls}
For \(g\ge3\), let \(X_\alpha\) be the normal projective
fixed-determinant moduli space for full flags, with weights
strictly ordered at each marked point and lying on a
stability wall.  Put \(U_\alpha=X_\alpha^s\).  At a fixed assignment of the
parabolic weights, a two-factor stratum of ranks \(a,\ell-a\)
has codimension
\[
 a(\ell-a)(2g-2+s)-1.
\]
This follows by subtracting the dimensions of the two parabolic
factors, allowing their determinants to vary subject to the fixed
product.  More factors give no larger stratum, so
\[
 \operatorname{codim}_{X_\alpha}(X_\alpha\setminus U_\alpha)
      \ge(\ell-1)(2g-2+s)-1.
\]
This is at least two.  It gives extension across the excluded
locus of the bundle moduli space by
Proposition~\ref{prop:hartogs-operators}.  We establish separately
the codimension estimate needed on the Higgs side.

For the chamber argument one may use a rational point of the
same open face, since the walls have rational equations and all
stability inequalities have the same signs there.  Choose nearby
generic weights
\(\alpha_\pm=\alpha\pm\epsilon v\) on a line transverse to every
numerical wall through \(\alpha\), meeting no other wall on this
segment.  This works even at an intersection of walls.
Indeed, the ranks and induced flag types of subbundles are finite
in number, and only finitely many degrees can give equality of
parabolic slopes in a bounded neighborhood.  For full flags, a subbundle of
proper positive rank selects a proper subset of weights at each marked point, so each equality is a genuine
hyperplane even with the sums of weights fixed.  One may first
translate all weights at a given point by a common constant
without changing slope differences.  For small \(\epsilon\) both
perturbations preserve the strict ordering.
Let \(M_+\) be the smooth bundle moduli space for \(\alpha_+\)
with the same determinant.  Every \(\alpha\)-stable object remains
stable at both endpoints, so the same flagged bundles identify
\(U_\alpha\) with an open subset of \(M_+\).

For a proper nonzero subbundle \(F\subset E\) with induced flags
write \(d_\beta(F)=\mu_\beta(F)-\mu_\beta(E)\) for the difference
of parabolic slopes.  If \(E\in M_+\setminus U_\alpha\), choose
\(F\) with \(d_\alpha(F)\ge0\).  Affinity in the weights gives
\[
 d_{\alpha_-}(F)=2d_\alpha(F)-d_{\alpha_+}(F)>0.
\]
Thus the entire deletion lies in the \(\alpha_-\)-unstable locus
of \(M_+\), including when \(E\) is strictly semistable at the wall.
By \cite[Corollary~2.4]{AlfayaGomez} with codimension parameter
two, \(\operatorname{codim}_{M_+}(M_+\setminus U_\alpha)\ge2\),
since \(g\ge1+1/(\ell-1)\).

Use the generic-weight Higgs space \(Y_+\) of
Proposition~\ref{prop:parabolic-symbols} as a completion of
\(T^*U_\alpha\).  Inside \(T^*M_+\) the extra deletion is the
inverse image of \(M_+\setminus U_\alpha\) by the vector bundle
projection, so its closure in \(Y_+\) still has codimension at
least two.  The complement of \(T^*M_+\) in \(Y_+\) already has
this bound.  Consequently \(T^*U_\alpha\) omits a set of
codimension at least two in \(Y_+\), and the fiber dimension
argument of Proposition~\ref{prop:parabolic-symbols} gives the
same bound on a generic Prym.  Hartogs extension of tangent
symbols from \(U_\alpha\) to \(M_+\), followed by GAGA on
\(M_+\), now gives \eqref{eq:parabolic-symbols} for the reflexive
symbols on \(X_\alpha\).

On the common open set we retain the determinant and flag factors
of the original wall line \(\mathcal L\), with its level
\(a_{\mathcal L}>0\).  We use the nearby weights only to choose
the completion.  The canonical bundle satisfies
\(K_{U_\alpha}=K_{M_+}|_{U_\alpha}\).
On the generic spectral Prym the flag factors again have vanishing
first Chern class, so the spectral extension of
\(k c_1(\mathcal L)-\tfrac12 c_1(K_{U_\alpha})\) has class
\((ka_{\mathcal L}+\ell)\vartheta_b\).
The same contraction and restriction in analytic \(H^1\) on
the Prym detect every nonzero positive-degree symbol.  This
proves injectivity of all \(\Theta_{r,k}\) on \(U_\alpha\)
without a cohomology comparison on this nonproper open set.
At levels where the parabolic determinant descends to a line
bundle on \(X_\alpha\), Corollary~\ref{cor:hartogs-connections}
therefore extends the heat operators of \cite{BMWParabolic,Ouaras}
across the wall locus with the same uniqueness, projective
flatness, and order-two bound.

Concretely, take \(g=3\), \(\ell=2\), \(s=2\), trivial
determinant, and equal small rational weights \(\pm\varepsilon\)
at both points in the \(SL_2\) convention, with
\(0<\varepsilon<1/4\).  Assign opposite weights to a degree-zero
line \(A\) at the two points.  Then \(A\oplus A^{-1}\) is
polystable with equal parabolic slopes.  The strictly semistable
locus is a finite union of images of \(\operatorname{Pic}^0(C)\),
of dimension three, inside \(\dim X_\alpha=8\); its codimension
is five.  This supplies a singular parabolic example over the
eight-dimensional pointed Teichm\"uller space, with eight quadratic
symbol generators and Hilbert series \((1-t^2)^{-8}\).
\end{example}

Throughout these examples, the tangent tensors and the quantum
line bundle belong to the moduli space \(\mathcal N\), not to the
curve \(C_\sigma\).  The obstruction for quantizing a higher-genus
curve itself in Subsection~\ref{subsec:curve-examples} consequently
does not conflict
with the projectively flat Verlinde connection.  Likewise, the
comparison with the Knizhnik--Zamolodchikov connection in
\cite{AH,BMWGeometrization} concerns moduli of flat connections on a marked
genus-zero surface, not \(\mathbb P^1\) as the phase space.

\subsection{Holonomy functions on closed and punctured surfaces}
Let \(\Sigma^\circ=\Sigma\setminus\{p_1,\ldots,p_s\}\), where
\(s=0\) is allowed, and let \(K_c\) be a compact connected Lie group.
For \(s>0\), fix conjugacy classes \(\mathbf C=(C_1,\ldots,C_s)\)
for the peripheral loops \(c_i\).  Consider a smooth locus of
\[
 \mathcal M_{K_c}(\Sigma^\circ;\mathbf C)
 =\{\varrho:\pi_1(\Sigma^\circ)\longrightarrow K_c:
             \varrho(c_i)\in C_i\}/K_c.
\]
The conjugacy classes are held fixed so that the phase space is
a symplectic leaf; allowing them to vary gives the larger Poisson
moduli problem.  Work on a manifold locus, with an integral
normalization of its symplectic form and a descended prequantum
line bundle.  Varying the marked complex structure on the surface
gives the bundle or parabolic-bundle polarizations considered above
\cite{BMWParabolic,Hitchin,MehtaSeshadri}.

For a closed curve \(\gamma\) and a finite-dimensional unitary
representation \(\tau:K_c\to U(d_\tau)\), put
\begin{equation}\label{eq:Wilson-function}
 f_{\gamma,\tau}([\varrho])
       =\tr\tau(\varrho(\gamma)).
\end{equation}
These are the invariant holonomy functions of \cite{Goldman}.
They are complex-valued real-analytic functions, with
\(|f_{\gamma,\tau}|\le d_\tau\).  Indeed, evaluation of a word in
the representation matrices is analytic and conjugation invariant,
and hence descends on analytic quotient charts of the smooth locus.
They need not be holomorphic for the bundle polarization.  Their
real and imaginary parts are equally admissible analytic inputs.
For a peripheral curve, \eqref{eq:Wilson-function} is constant on
the fixed leaf.

For closed surfaces, the coprime projectively flat spaces of
Subsection~\ref{subsec:moduli} supply smooth compact nonabelian
examples.  The same analytic word-evaluation argument applies to
their central-extension presentation, with projective holonomy
functions pulled back to the fixed-determinant space.
Projective holonomy must be paired with a character
descending to the projective group, such as the adjoint character,
or with an explicitly chosen lift; an arbitrary matrix trace of
projective holonomy is not intrinsically defined.  In the former
case the function is unchanged by multiplying the holonomies by any
central character of the closed surface group.  In the latter case
we retain the lift in the label and transport it with the other
data, as explained in the
\hyperref[sec:central-twists]{discussion of central twists} below.
For punctured
surfaces, the generic rational-weight examples of
Subsection~\ref{subsubsec:parabolic-moduli}, with stability equal
to semistability and an admissible descended determinant line,
supply smooth compact parabolic examples.  The compact theorem below applies
to their real-analytic K\"ahler families.  Fixing these weights and
the integral normalization is part of fixing the prequantum problem.

\subsection{Pointwise holonomy quantization and initial operators}
\label{s4:curve-quantization}
The compact conclusion in this subsection concerns a smooth compact
phase space itself.  Thus it applies to the smooth coprime and generic
parabolic examples described above, after fixing the descended positive
prequantum line and its integral normalization.  All parameter estimates
are local on the Teichm\"uller space, or uniform on a fixed compact
parameter set contained in a common analytic family.  No uniformity over
an unrestricted collection of curves is asserted.

\begin{theorem}[Compact analytic holonomy quantization]
\label{s4:curve-analytic}\label{prop:holonomy-analytic}
Let \(M\) be a smooth compact moduli space as above, with a positive
real-analytic K\"ahler prequantum structure and a real-analytic family of
polarizations.  Assume the bounded analytic-chart hypotheses of
Theorem~\ref{thm:curvedGevrey}, uniformly on a finite cover of \(M\),
and the uniform analytic projection hypotheses of
Theorem~\ref{thm:analyticP} when parameter derivatives are considered.
For a fixed holonomy function \(f=f_{\gamma,\tau}\), the unique normalized
formal observable tuple with scalar component \(f\) has projected symbol
\begin{equation}\label{s4:curve-normalized-symbol}
 b_{\gamma,\tau}(\h)=E(\h)f
       =\sum_{p\ge0}\h^p b_{\gamma,\tau,p},\qquad
 b_{\gamma,\tau,0}=f,\qquad
 b_{\gamma,\tau,1}=\tfrac12\Delta f.
\end{equation}
On a common smaller complex neighbourhood of the finite cover,
\(\|b_{\gamma,\tau,p}\|\le CA^pp!\).
Choose \(\epsilon>0\) with \(2A\epsilon<1\), and put
\(n_k=\lfloor\epsilon k\rfloor\).  Then
\begin{equation}\label{eq:Wilson-truncation}
 Q^\epsilon_{\gamma,\tau,k}
    =T^{(k)}_{\sum_{p<n_k}k^{-p}b_{\gamma,\tau,p}}
\end{equation}
is a globally defined endomorphism of \(H^0(M,\mathcal{L}^k)\), and
\begin{equation}\label{s4:curve-factorial-remainder}
 \left\|Q^\epsilon_{\gamma,\tau,k}
       -\sum_{p<N}k^{-p}T^{(k)}_{b_{\gamma,\tau,p}}\right\|
       \le C' A^N N!k^{-N},\qquad 1\le N\le n_k.
\end{equation}
Two allowed positive truncation constants give operators differing by
\(O(e^{-ck})\).  These assertions also hold after any fixed number of
parameter covariant derivatives on smaller parameter neighbourhoods.
The constants can be chosen for any fixed finite set of curves and
representations.
\end{theorem}
\begin{proof}
Word evaluation and the character of \(\tau\) are analytic and invariant
under conjugation, so \(f\) is real analytic on the smooth quotient.
Theorem~\ref{thm:formal} gives the normalized tuple globally, since its
construction is intrinsic and unique on overlapping charts.
Theorem~\ref{thm:curvedGevrey} bounds its projected coefficients on each
smaller analytic chart.  Compactness permits a finite cover, a common
smaller width and the maximum of finitely many constants.  Formula
\eqref{eq:projectedsymbol} gives the projection, and
\(E=\id+\h\Delta/2+O(\h^2)\) gives the displayed first coefficients.

For \(p<n_k\), write \(t_p=A^pp!k^{-p}\).  The ratio
\(t_{p+1}/t_p=A(p+1)/k\) is at most \(A\epsilon<1/2\).
Consequently the scalar tail beginning at \(N\) is bounded by
\(2CA^NN!k^{-N}\).  Orthogonal projection has norm one, so
\(\|T^{(k)}_g\|\le\|g\|_\infty\) proves
\eqref{s4:curve-factorial-remainder}.  For two truncation constants,
use the same argument from the smaller cutoff \(m_k\) to obtain
\[
 C_1A^{m_k}m_k!k^{-m_k}
   \le C_1(A m_k/k)^{m_k}\le C_1 2^{-m_k}=O(e^{-ck}).
\]
The finitely many levels with \(n_k=0\) may be assigned separately.
Cauchy estimates on a fixed smaller complex parameter domain give the
same coefficient and tail bounds after fixed derivatives.  The uniform
complex extension of the projections in
Theorem~\ref{thm:analyticP} transfers these estimates to the operator
family and its covariant derivatives, as in
Theorem~\ref{thm:truncated}.  Taking maxima over a finite collection
of \((\gamma,\tau)\) proves the final assertion.
\end{proof}

Under the hypotheses of Corollary~\ref{cor:moduli-connections},
Proposition~\ref{prop:parabolic-symbols} for full flags,
or Examples~\ref{ex:noncoprime-hartogs} and~\ref{ex:parabolic-walls}
with the stated descent assumptions, we have
\(H^0(E_{N,k})=\Cbb\) for every finite \(N\) on the smooth locus
under consideration.  In these higher-genus cases a nonconstant
holonomy function cannot have a terminating local differential
quantization.  In the smooth compact setting the Toeplitz
construction above gives an actual quantum operator.  If a
directional Borel realization
is separately established with global analytic symbol bounds, it belongs
to the same exponential equivalence class by
Theorem~\ref{thm:comparison}.  Neither real analyticity nor compactness
alone supplies that unbounded continuation.

\begin{example}[A summable abelian holonomy class]
For \(K_c=U(1)\), a nonempty fixed-peripheral-holonomy moduli space
is a torsor for \(\Hom(\pi_1\Sigma,U(1))\).  Put
\(u_\gamma([\varrho])=\varrho(\gamma)\).  For a one-dimensional
character \(u\mapsto u^m\), \(m\in\mathbb Z\), its holonomy function
\(u_\gamma^m\) is a single Fourier mode up to a constant phase
after choosing an origin.  For the translation-invariant
K\"ahler metric, write
\(\Delta_\sigma u_\gamma=\lambda_{\gamma,\sigma}u_\gamma\)
with \(\lambda_{\gamma,\sigma}\ge0\).  Then
\[
 \Delta_\sigma u_\gamma^m=m^2\lambda_{\gamma,\sigma}u_\gamma^m,
 \qquad
 E_\sigma(\h)u_\gamma^m
       =e^{\h m^2\lambda_{\gamma,\sigma}/2}u_\gamma^m .
\]
For an arbitrary finite-dimensional unitary representation \(\tau\),
let \(d_m\) be the multiplicity of the character of weight \(m\).
Only finitely many \(d_m\) are nonzero.  By \eqref{eq:backwardheat}
and Theorem~\ref{thm:heatcriterion}, the projected series for
\(f_{\gamma,\tau}=\sum_m d_m u_\gamma^m\) is positively Borel
summable term by term.  The resulting global operator is
\[
 \sum_{m\in\mathbb Z}d_m\,e^{m^2\lambda_{\gamma,\sigma}/(2k)}
                  T^{(k)}_{u_\gamma^m}.
\]
The abelian Fourier decomposition gives the same conclusion for
finite linear combinations of such traces.  We make no analogous
summability assertion for the nonabelian examples.
\end{example}

\subsection{Correcting the quantization to make it formally parallel}
\label{s4p:formal-subsection}
Polarization preservation is a fibrewise condition on a differential
operator.  Parallel transport is an additional condition on its
dependence on the parameter.  The pointwise normalized observable
construction does admit a formal correction imposing the latter
condition, once the induced connection is flat.  We now give that
correction explicitly and subsequently construct an exactly parallel
operator family with the corrected complete symbol.

\begin{theorem}[Formal parallel correction]
\label{s4p:formal-correction}
Let \(\mathcal U\subset\Tcal\) be a contractible parameter
neighbourhood with base point \(\sigma_0\).  Suppose the induced
connection on scalar formal symbols is
\[
 D=d_\Tcal+\sum_{p\ge1}\h^p A_p,
 \qquad F_D=0,\qquad A_p(V)1=0,
\]
where every \(A_p(V)\) is differential.  Write
\(E_\sigma=\id+O(\h)\) for the projected observable transform,
with \(E_\sigma1=1\), and let
\(U_{\sigma,\sigma_0}=\id+O(\h)\) be the formal parallel transport
of \(D\), normalized to the identity at \(\sigma_0\).  Then
\begin{equation}\label{s4p:eq-R}
 R_\sigma
   =E_\sigma^{-1}U_{\sigma,\sigma_0}E_{\sigma_0}
\end{equation}
is a formal differential operator satisfying
\[
 R_{\sigma_0}=\id,\qquad R_\sigma=\id+O(\h),\qquad R_\sigma1=1.
\]
For every parameter-independent observable \(f\), the corrected
normalized tuple with scalar input \(R_\sigma f\) has projected
symbol
\begin{equation}\label{s4p:eq-corrected-symbol}
 c_{\sigma,f}=E_\sigma R_\sigma f
             =U_{\sigma,\sigma_0}E_{\sigma_0}f,
 \qquad D c_f=0.
\end{equation}
This is the unique formal parallel correction which agrees with the
original normalized quantization at \(\sigma_0\).

More generally, prescribing any complete initial symbol
\(c_{0,f}=f+O(\h)\) gives the unique horizontal symbol
\(c_{\sigma,f}=U_{\sigma,\sigma_0}c_{0,f}\), with normalized scalar
input \(a_{\sigma,f}=E_\sigma^{-1}c_{\sigma,f}\).
In particular, the initial ordinary Toeplitz symbol \(c_{0,f}=f\)
and the initial normalized symbol \(c_{0,f}=E_{\sigma_0}f\)
give two specified choices of initial quantization.
\end{theorem}
\begin{proof}
Write \(U=\sum_{n\ge0}\h^nU_n\), with \(U_0=\id\).
The coefficient equations for \(DU=0\) are
\[
 dU_n=-\sum_{p=1}^n A_p U_{n-p},\qquad U_n(\sigma_0)=0
 \quad(n\ge1).
\]
Assume the equations have been solved through degree \(n-1\).
The identity \(dA+A\wedge A=0\), together with these lower equations,
makes the right-hand side at degree \(n\) closed.  Integration by
the Poincar\'e homotopy gives \(U_n\); uniqueness follows since a
closed degree-zero difference with zero initial value is zero.
Only finitely many differential operators are composed at each
degree, so each \(U_n\) is differential.  This is the recursion
\eqref{eq:parallelrec}.

Both \(E_\sigma\) and its formal inverse have differential
coefficients and constant term \(\id\).  Formula \eqref{s4p:eq-R}
therefore defines a formal differential operator with the asserted
constant term and base-point value.  Since \(D1=0\), uniqueness of
horizontal extension gives \(U1=1\); hence \(E_\sigma1=1\) implies
\(R_\sigma1=1\).  Multiplication of \eqref{s4p:eq-R} by
\(E_\sigma\) proves \eqref{s4p:eq-corrected-symbol}.
The induced connection on normalized scalar inputs is
\(D^{\mathrm{rec}}=E^{-1}DE\), so the same identity says
\(D^{\mathrm{rec}}(R f)=0\).  A second correction with the same
initial value would give a second horizontal symbol with the same
complete initial symbol, and is therefore identical.  Replacing
\(E_{\sigma_0}f\) by \(c_{0,f}\) proves the general statement.
\end{proof}

The first correction is already informative.  Write
\(U=\id+\h U_1+O(\h^2)\), so that \(dU_1=-A_1\).
Since \(E_\sigma=\id+\h\Delta_\sigma/2+O(\h^2)\),
\begin{equation}\label{s4p:eq-first-correction}
 R_\sigma f
 =f+\h\left(U_1f+\tfrac12
                    (\Delta_{\sigma_0}-\Delta_\sigma)f\right)
       +O(\h^2).
\end{equation}
Thus the first-order term cancels precisely
\(A_1(V)f+\tfrac12V[\Delta_\sigma f]\), the possible first-order
transport defect of the uncorrected symbol \(E_\sigma f\).
The theorem establishes formal parallelism of the projected quantum
symbols.  It asserts neither convergence of the ambient differential
series nor an identity of unsummed ambient commutators.

\begin{remark}[Flatness and pathwise transport]
\label{s4p:flatness-scope}
Along a prescribed smooth path the same equations are ordinary
coefficientwise differential equations and can be solved without
flatness.  Flatness is what makes the answer independent of the path
on a simply connected neighbourhood.  Moreover, an invertible formal
correction making the quantization horizontal for every input cannot
exist in all parameter directions unless \(D\) is flat: applying
\(D^2\) to \(E R\) gives \(F_D E R=0\), and \(E R\) is formally
invertible.  A smaller collection of observables could be annihilated
by curvature without this conclusion.  The leading-term assumption
\(D=d_\Tcal+O(\h)\) ensures that the correction has leading term
\(\id\).  An arbitrary formal connection preserving polarizations
does not by itself supply either this induced calculus or flatness.
\end{remark}

\subsection{Naturality of the pointwise and parallel quantizations}
\label{s4v16:naturality}
The formal naturality theorem also gives exact identities for actual
compact Toeplitz operators.  Throughout this subsection, let
\(\Phi_g:M\to M\) be the symplectic action of \(g\in\Gamma\),
with \(\Phi_g:(M,J_b)\to(M,J_{gb})\) biholomorphic, and write
\(\alpha_g f=f\circ\Phi_g^{-1}\).  Assume the fixed prequantum
data have connection-preserving unitary lifts \(\rho_g(b)\).
We assume the lifts obey the group law up to scalars, so their
operator conjugations obey it exactly.  All additional moduli data, including
determinant data, puncture labels, and any choices of central holonomy
lifts, are transformed with the geometric data.

\phantomsection\label{sec:central-twists}
\noindent\textit{Central twists in the coprime model.}
In the degree-one presentation of Subsection~\ref{subsec:moduli},
the pointed mapping-class action factors through an extension
\[
 1\longrightarrow H\longrightarrow\widetilde\Gamma
   \longrightarrow\operatorname{Mod}(\Sigma)\longrightarrow1,
 \qquad H=H^1(\Sigma,\mathbb Z/\ell).
\]
Indeed, in the Birman exact sequence one quotients the point-pushing
subgroup by the kernel of reduction to \(H_1(\Sigma,\mathbb Z/\ell)\)
and uses Poincar\'e duality.  With \(\zeta=e^{2\pi i/\ell}\), a
twist of coordinates \((a_j,b_j)_{j=1}^g\) sends
\((A_j,B_j)\) to \((\zeta^{a_j}A_j,\zeta^{b_j}B_j)\)
\cite[(1), (10) and the discussion preceding Conjecture~4.4]{DaemiScaduto}.
The group \(H\) acts trivially on the Teichm\"uller space of the
closed surface but can move a point of \(\mathcal N\).  For example,
in the unit quaternion model of \(SU(2)\) choose \(A_1=i\),
\(B_1=j\) and all remaining entries equal to \(1\).  The first
commutator is \(-1\), and twisting \(A_2\) to \(-1\) changes its
trace.  The two tuples therefore represent distinct points.

In fact this extension need not split.  For \(\ell=2\), take the
unbranched double cover \(\Sigma_3\to\Sigma_2\) defined by reducing
a primitive character \(a:\pi_1(\Sigma_2)\to\mathbb Z\) modulo two.
Write \(\iota\) for the deck involution.  A pointed lift of its
mapping class is specified by a path from \(x\) to \(\iota x\),
up to homotopy relative to the endpoints.  This follows by tracking
the marked point in an isotopy to \(\iota\), with all other lifts
obtained by point pushing.  The path projects to a loop \(\gamma\)
with \(a(\gamma)\) odd.  Concatenating the path with its translate
shows that the square of the lift pushes along the lift of
\(\gamma^2\), up to inversion.  On the covering subgroup \(a/2\)
is integral and takes the odd value \(a(\gamma)\) on \(\gamma^2\).
Consequently the square survives in mod-two homology, and no lift
of this involution to \(\widetilde\Gamma\) has order two.

Accordingly, in this model we use \(\Gamma=\widetilde\Gamma\) or
the inverse image of the subgroup preserving the specified data,
with the above geometric lifts.  We prove below that the action on
\(H\)-invariant operators descends without a splitting.  If a label
retains finer pointed data on which the action does not factor
through \(\widetilde\Gamma\), we use the pointed group for that
label and pull back the geometric action along the quotient map.
The statements about descent concern the action of the extension.

\begin{theorem}[Exact naturality of compact Toeplitz realizations]
\label{s4v16:actual-naturality}
On a smooth compact phase space, the ordinary Toeplitz operators obey
\begin{equation}\label{s4v16:eq-Toeplitz-naturality}
 \rho_g(b)T^{(k)}_{b,f}\rho_g(b)^{-1}
       =T^{(k)}_{gb,\alpha_g f}.
\end{equation}
Write the natural normalized symbol of
Theorem~\ref{s2v16:formal-naturality} as
\(E_bf=\sum_{p\ge0}\h^p b_{b,f,p}\).  For every integer
\(N\ge1\), define the actual operator
\[
 Q^{[N]}_{b,f,k}
   =T^{(k)}_{b,\sum_{p=0}^{N-1}k^{-p}b_{b,f,p}}.
\]
Then, exactly at each level,
\begin{equation}\label{s4v16:eq-truncation-naturality}
 \rho_g(b)Q^{[N]}_{b,f,k}\rho_g(b)^{-1}
       =Q^{[N]}_{gb,\alpha_g f,k}.
\end{equation}
The integer \(N\) may depend on \(k\); more generally, the identity
holds for a data-dependent cutoff whenever the cutoff is unchanged
under simultaneous transformation of all the data.  The same assertions
hold for any prescribed formal symbol whose coefficients transform
by \(\alpha_g\).
\end{theorem}
\begin{proof}
The prequantum lift preserves the fibre Hermitian metric and the
symplectic volume form, so it is unitary on the ambient \(L^2\) spaces.
It intertwines the line connections and their \((0,1)\)-parts because
\(\Phi_g\) transports the complex structure.  It therefore maps
\(H^0(M_b,\mathcal{L}_b^k)\) onto \(H^0(M_{gb},\mathcal{L}_{gb}^k)\).
Uniqueness of orthogonal projection gives
\[
 \rho_g(b)\Pi_{b,k}=\Pi_{gb,k}\rho_g(b).
\]
Multiplication operators satisfy
\(\rho_g(b)M_f=M_{\alpha_g f}\rho_g(b)\).
Combining these identities with
\(T^{(k)}_{b,f}=\Pi_{b,k}M_f|_{H^0(M_b,\mathcal{L}_b^k)}\)
proves \eqref{s4v16:eq-Toeplitz-naturality}.
Theorem~\ref{s2v16:formal-naturality} gives
\(b_{gb,\alpha_g f,p}=\alpha_g b_{b,f,p}\) for every \(p\).
The finite sum with the same cutoff therefore transforms by
\(\alpha_g\), and \eqref{s4v16:eq-Toeplitz-naturality} proves
\eqref{s4v16:eq-truncation-naturality}.  This argument is an identity
between finite sums and uses no convergence assertion for an infinite
differential or symbol series.
\end{proof}

\begin{corollary}[Pointwise mapping-class covariance of holonomy operators]
\label{s4v16:pointwise-holonomy}
In the smooth compact moduli settings of
Theorem~\ref{s4:curve-analytic}, use the acting group and geometric
lifts specified above.  Restrict to symmetries preserving the moduli
problem or transform its labels along with the surface.  For a
holonomy function with compatible loop and representation conventions,
\[
 \alpha_g f_{\gamma,\tau}=f_{g\gamma,\tau}.
\]
Consequently ordinary Toeplitz holonomy operators and the normalized
GKQ operators at every common finite cutoff satisfy exact pointwise
mapping-class covariance.  In particular,
\begin{equation}\label{s4v16:eq-holonomy-naturality}
 \rho_g(b)Q^{[N]}_{b,f_{\gamma,\tau},k}\rho_g(b)^{-1}
       =Q^{[N]}_{gb,f_{g\gamma,\tau},k}.
\end{equation}
In the twisted model, for a character factoring through \(PSU(\ell)\),
the identity descends to the closed mapping-class group, or to the
chosen subgroup, on \(\End(H_b^{(k)})^H\).  For labels depending on
the lift, the identity uses the action on the full label.
For the analytic realization \(N_k=\lfloor\epsilon k\rfloor\),
this is an exact identity whenever the same \(\epsilon\) is used
and \(N_k\geq1\).
Its interpretation as an optimally truncated realization with the
factorial and exponential estimates of Theorem~\ref{s4:curve-analytic}
requires \(\epsilon\) to be admissible on the parameter domains
being compared.
\end{corollary}
\begin{proof}
For ordinary representations the character-variety action is
\(\Phi_g[\varrho]=[\varrho\circ g_*^{-1}]\), where changing
the fundamental-group base paths changes only inner automorphisms.
Consequently
\[
 (\alpha_g f_{\gamma,\tau})([\varrho])
   =\tr\tau\bigl((\varrho\circ g_*)(\gamma)\bigr)
   =f_{g\gamma,\tau}([\varrho]).
\]
In the twisted case take a pointed representative and apply the
same calculation on the once-punctured surface, transforming any
chosen lift of the loop.  For a projective character one may instead
apply the calculation to the projected \(PSU(\ell)\)-representation
of the closed surface group.  Theorem~\ref{s4v16:actual-naturality}
now gives the operator identities.

For descent, let \(h\in H\).  A projective character satisfies
\(\alpha_h f=f\) and \(hb=b\), so both its ordinary and truncated
Toeplitz operators are fixed by \(\operatorname{Ad}_{\rho_h(b)}\).
Normality of \(H\) implies that conjugation by \(\rho_g(b)\) sends
\(\End(H_b^{(k)})^H\) into \(\End(H_{gb}^{(k)})^H\).  Two lifts
of the same closed mapping class differ by right multiplication
by an element of \(H\), so their conjugations agree on this
subalgebra.  The resulting maps satisfy the group law there.

For a compact parameter set and a fixed mapping class, or finitely
many such classes, the analytic bounds on the finitely many source
and target domains admit a common sufficiently small \(\epsilon\).
This establishes the analytic assertion without imposing estimates
uniform over all curves or all mapping classes.
\end{proof}

Two independently chosen admissible truncation constants need not
give the same actual operator.  They give exponentially close operators
on the stated compact domains, so in that case the covariance identity
holds with an exponentially small error.  Exact covariance in
\eqref{s4v16:eq-holonomy-naturality} uses matching cutoffs, including
matching choices at any finitely many small levels assigned separately.
Pointwise naturality concerns simultaneous transformation of the
polarization and the observable; it makes no claim of Hitchin
parallelism for the uncorrected pointwise operator.

\begin{theorem}[A global natural realization of the complete holonomy symbols]
\label{s4v16:global-natural-realization}
Assume the smooth compact quantum family and geometric action of
Theorem~\ref{s4v16:actual-naturality} are defined over a second-countable
parameter manifold \(\Tcal\).  Let \(\{f_\ell\}_{\ell\ge1}\)
be a countable \(\Gamma\)-stable family of smooth observables, and
assume that every coefficient
\[
 c_{\ell,p}(b,x)=(E_{b,p}f_\ell)(x),
 \qquad E_b=\sum_{p\ge0}\h^pE_{b,p},
\]
is smooth jointly on \(\Tcal\times M\).  Holonomy functions of
free homotopy classes of loops with finite-dimensional representation
labels form such a countable family, after fixing the allowed moduli
and holonomy-lift conventions.  Let \(\mathcal F\) be their finite
complex linear span.

There is one sequence of positive integers \(N(k)\to\infty\),
independent of \(b\) and the observable, such that
\begin{equation}\label{s4v16:eq-global-realization}
 q_{b,f,k}=\sum_{p<N(k)}k^{-p}E_{b,p}f,
 \qquad
 \mathcal Q^{\mathrm{nat}}_{b,k}(f)=T^{(k)}_{b,q_{b,f,k}}
 \quad(f\in\mathcal F)
\end{equation}
has the following properties.  Its scalar symbols are smooth and have
the complete expansion \(E_bf\) in the \(C^\infty\) topology on
compact subsets of \(\Tcal\times M\).  In particular, for every
compact parameter set \(K\), every fixed \(N\ge1\), and every
\(f\in\mathcal F\),
\begin{equation}\label{s4v16:eq-global-asymptotics}
 \sup_{b\in K}
 \left\|\mathcal Q^{\mathrm{nat}}_{b,k}(f)
       -\sum_{p<N}k^{-p}T^{(k)}_{b,E_{b,p}f}\right\|
       =O_{K,N,f}(k^{-N}).
\end{equation}
At every level these actual operators obey the exact identity
\begin{equation}\label{s4v16:eq-global-covariance}
 \rho_g(b)\mathcal Q^{\mathrm{nat}}_{b,k}(f)\rho_g(b)^{-1}
       =\mathcal Q^{\mathrm{nat}}_{gb,k}(\alpha_gf)
       \qquad(g\in\Gamma).
\end{equation}
The assignment is linear on \(\mathcal F\), and is unital if the
constant function \(1\) is included.  No uniform estimates over an
unrestricted set of curve labels or over all of \(\Tcal\) are assumed.
\end{theorem}
\begin{proof}
Choose increasing seminorms \(\|\cdot\|_j\), \(j\ge1\), defining
the usual \(C^\infty\) topology on \(\Tcal\times M\); they can be
obtained from compact exhaustions and finitely many coordinate charts
at each stage.  Each seminorm uses only finitely many derivatives on
a compact set.  For every \(p\ge1\), put
\[
 S_p=\max\left(1,\max_{1\le\ell\le p}
                                  \|c_{\ell,p}\|_p\right).
\]
Choose strictly increasing positive integers \(k_p\ge p\), large
enough that
\begin{equation}\label{s4v16:eq-diagonal-threshold}
 S_p\le 2^{-p}\sqrt{k_p}.
\end{equation}
Set
\[
 m(k)=\max\bigl(\{0\}\cup\{p\ge1:k_p\le k\}\bigr),
 \qquad N(k)=m(k)+1.
\]
The maximum is finite because \(k_p\ge p\), and \(N(k)\to\infty\).
Thus \eqref{s4v16:eq-global-realization} is a finite smooth symbol at
every level.

Fix a label \(\ell\), a seminorm \(j\), and an expansion order
\(N\ge1\).  For \(p\ge\max(\ell,j)\) with \(p\le m(k)\),
the increasing seminorms and \eqref{s4v16:eq-diagonal-threshold} give
\[
 \|k^{-p}c_{\ell,p}\|_j
       \le k^{-p}S_p
       \le 2^{-p}k^{-p+1/2}.
\]
Take \(P=\max(\ell,j,N+1)\).  For all sufficiently large \(k\)
one has \(m(k)\ge N\).  In the remainder after the first \(N\)
terms, the finitely many terms with \(N\le p<P\) are
\(O(k^{-N})\) in the chosen seminorm.  The remaining terms satisfy
\[
 \sum_{p=P}^{m(k)}\|k^{-p}c_{\ell,p}\|_j
       \le k^{-N-1/2}\sum_{p=P}^{\infty}2^{-p}.
\]
This proves the full \(C^\infty\) symbol expansion for every label.
Finite linear combinations give the assertion for \(\mathcal F\).
Since the same finite differential sum defines the symbol of a linear
combination, it is independent of how that combination is expressed
using the generators.  The Toeplitz estimate
\(\|T^{(k)}_{b,u}\|\le\sup_M|u|\) proves
\eqref{s4v16:eq-global-asymptotics}.

The numbers \(k_p\) and \(N(k)\) are the same at every parameter
and for every label.  Although the exhaustion, the seminorms, and the
enumeration used to choose these numbers need not be invariant, they
never occur in the finite-sum transformation law.
Theorem~\ref{s4v16:actual-naturality}, applied with the common cutoff
\(N(k)\), therefore proves \eqref{s4v16:eq-global-covariance} for
every \(g\in\Gamma\), exactly at each level.  On \(H\)-invariant
observables in the twisted model the same descent argument as in
Corollary~\ref{s4v16:pointwise-holonomy} applies.  Linearity is immediate.
Finally \(E_b1=1\) implies \(q_{b,1,k}=1\), proving unitality.
\end{proof}

The thresholds in this theorem need not give optimal truncation, so
no exponential remainder is asserted.  They provide a noncanonical
but exactly natural actual realization with a complete asymptotic
symbol on the stated observable space.  Two such realizations have
the same complete symbol and hence differ by \(O(k^{-\infty})\) on
each compact parameter set for each fixed observable.  This result
concerns pointwise quantization; imposing Hitchin parallelism remains
the additional compatibility problem identified below.

\begin{proposition}[Naturality of transport and the fixed-initial-data defect]
\label{s4v16:parallel-naturality}
Suppose now that a single projectively flat quantum connection
\(\widehat\nabla^{(k)}\) has an induced endomorphism connection
invariant under the geometric lifts throughout a simply connected
\(\Gamma\)-invariant parameter domain.
This is the connection used in the compact moduli application of
Corollary~\ref{s4p:parallel-holonomy}.
Let \(\mathcal T^{(k)}_{b,o}\) be its endomorphism transport, and
let \(Q_{\gamma,o,k}\) be any natural pointwise seed assignment, so
\[
 \rho_g(o)Q_{\gamma,o,k}\rho_g(o)^{-1}
       =Q_{g\gamma,go,k}.
\]
Define
\(A^{(o)}_{\gamma,b,k}=\mathcal T^{(k)}_{b,o}Q_{\gamma,o,k}\).
Then
\begin{equation}\label{s4v16:eq-parallel-joint}
 \rho_g(b)A^{(o)}_{\gamma,b,k}\rho_g(b)^{-1}
       =A^{(go)}_{g\gamma,gb,k}.
\end{equation}
More precisely, its fixed-initial-parameter covariance defect is
\begin{equation}\label{s4v16:eq-parallel-defect}
\begin{split}
 &\rho_g(b)A^{(o)}_{\gamma,b,k}\rho_g(b)^{-1}
                       -A^{(o)}_{g\gamma,gb,k}\\
 &\qquad=\mathcal T^{(k)}_{gb,go}
      \left(Q_{g\gamma,go,k}
               -\mathcal T^{(k)}_{go,o}Q_{g\gamma,o,k}\right).
\end{split}
\end{equation}
Thus fixed-initial-parameter covariance holds if and only if the
parenthesized initial compatibility condition vanishes for every
group element and curve under consideration.  In the twisted model,
invariant endomorphism transport preserves the \(H\)-fixed
subalgebras, so the joint transformation law for \(H\)-invariant
seeds with labels fixed by \(H\) descends to the quotient group.

If \(D\) is the induced flat formal connection, its transport
\(U_{b,o}\) and the normalized formal correction satisfy
\begin{gather}
 \alpha_g U_{b,o}=U_{gb,go}\alpha_g,\label{s4v16:eq-formal-transport}\\
 R^{(o)}_b=E_b^{-1}U_{b,o}E_o,
 \qquad
 \alpha_gR^{(o)}_b=R^{(go)}_{gb}\alpha_g.
 \label{s4v16:eq-correction-naturality}
\end{gather}
These identities express naturality with the initial parameter
included among the data.
\end{proposition}
\begin{proof}
Projective flatness makes the endomorphism connection flat, hence its
transport is path independent on the specified domain.  Invariance
of that connection and uniqueness of the transport equation give
\[
 \operatorname{Ad}_{\rho_g(b)}\mathcal T^{(k)}_{b,o}
    =\mathcal T^{(k)}_{gb,go}\operatorname{Ad}_{\rho_g(o)}.
\]
Applying this to the natural seed proves
\eqref{s4v16:eq-parallel-joint}.  Taking \(g=h\in H\) in the
twisted model, we have \(hb=b\) and \(ho=o\).  The intertwining
identity thus sends an \(H\)-fixed operator at \(o\) to one at
\(b\), and the lift independence of
Corollary~\ref{s4v16:pointwise-holonomy} applies after transport.
The composition law
\(\mathcal T^{(k)}_{gb,o}
 =\mathcal T^{(k)}_{gb,go}\mathcal T^{(k)}_{go,o}\)
then proves \eqref{s4v16:eq-parallel-defect}.
The transport on its right is invertible, proving the equivalence.

The induced formal connection is equivariant: conjugate its defining
Toeplitz expansion by the geometric lift, use
\eqref{s4v16:eq-Toeplitz-naturality} and the invariance of the
endomorphism connection, and identify the coefficients by uniqueness
of the Toeplitz symbol expansion.  Uniqueness of formal horizontal
extension now gives \eqref{s4v16:eq-formal-transport}.
Combining it with \(\alpha_gE_b=E_{gb}\alpha_g\), and hence with
the corresponding identity for \(E_b^{-1}\), proves
\eqref{s4v16:eq-correction-naturality}.
\end{proof}

This proposition proves naturality of the parallel construction under
transformation of all its input data.  It does not assert that its
fixed-initial-parameter defect is nonzero in the compact case.
It identifies the additional equality required to establish its
vanishing.  In particular, the uniqueness of the pointwise normalized
tuple and the uniqueness of horizontal extension concern different
prescriptions and cannot replace this compatibility condition.

\subsection{Formal projective flatness detected by holonomy observables}
\label{s4v17:curve-flatness}
For the holonomy-quantization problem, projective flatness need not be
tested against every smooth observable.  A family whose classical
differentials span the real cotangent bundle suffices.  For
twist-invariant functions this spanning condition needs a separate
check.  At a point fixed by a twist their differentials lie in the
fixed space of its cotangent action, which can be a proper subspace.

For this criterion, assume that for each parameter \(b\) a unital
formal observable algebra is identified faithfully with
\(C^\infty(X;\Cbb)[[\h]]\) by \(Q_b\), so that
\[
 Q_b(f\star_b u)=Q_b(f)Q_b(u),\qquad Q_b(1)=\id.
\]
Here \(\star_b\) is a unital differential star product, and
``regular'' means containing only nonnegative powers of \(\h\).
This is additional algebraic input for the criterion; the formal
preservation construction of Section~\ref{sec:infinite} does not
assume such a product.

\begin{proposition}[A formal curve-observable criterion]
\label{s4v17:curve-flatness-criterion}
Let \(X\) be a connected symplectic manifold and let \(\star_b\)
be this formal observable product, with
\[
 [f,u]_{\star_b}=i\h\{f,u\}+O(\h^2).
\]
Suppose a formally preserving connection \(\nabla\) has curvature
\(Q_b(R)\), where \(R\) is a regular formal function-valued
two-form.  Suppose it makes the formal observables
\(C_{\lambda,b}=Q_b(c_{\lambda,b})\) horizontal, where
\(c_{\lambda,b}=f_\lambda+O(\h)\).  If
\[
 \operatorname{span}_{\Cbb}\{d f_\lambda(x)\}_\lambda
       =T_x^*X\otimes\Cbb\qquad(x\in X),
\]
then \(\nabla\) is formally projectively flat.

Alternatively, it is enough that
\(\{d f_\lambda,d\overline{f_\lambda}\}_\lambda\)
span the complexified real cotangent bundle, provided the observable
algebra has a formal involution \(\dagger\) with classical term
complex conjugation and the induced connection respects this
involution.  In this alternative it suffices to assume horizontality
of the \(C_{\lambda,b}\) alone.
\end{proposition}
\begin{proof}
The square of the induced connection applied to a horizontal
observable is zero.  Hence
\([R,c_{\lambda,b}]_{\star_b}=0\).  In the alternative case,
compatibility with \(\dagger\) makes
\(C_{\lambda,b}^{\dagger}\) horizontal as well, and their
classical symbols are \(\overline{f_\lambda}\).

Fix parameter tangent vectors and suppose the coefficients of
\(R\) below degree \(j\) have already been shown constant on
\(X\).  These lower coefficients commute with every formal
observable.  The coefficient of degree \(j+1\) in the remaining
commutator therefore gives
\[
 \{R_j,f_\lambda\}=0
\]
for every \(\lambda\), and also
\(\{R_j,\overline{f_\lambda}\}=0\) in the alternative case.
The spanning hypothesis and nondegeneracy of the symplectic form
imply \(d_XR_j=0\).  Connectedness makes \(R_j\) constant on
\(X\).  Starting with \(j=0\) and iterating proves that the
curvature symbol is scalar coefficientwise.
\end{proof}

This is a formal consequence of compatible horizontal curve
operators, not an existence theorem for those operators or their
connection.  For numerical operators, commutation on a common
domain does not by itself establish a scalar commutant, and
coefficientwise projective flatness does not exclude curvature
beyond all formal orders.  No finite-level or completion claim is
implicit in the criterion.

\subsection{Reconstructing the formal connection from quantum traces}
\label{s4v19:trace-reconstruction}
An algebra of quantum traces provides a different starting point
from a fixed differential star product on all smooth functions.
Once that algebra has compatible realizations in the polarized
observable algebras, the formal connection can be recovered from
the realizations themselves.  Neither a parameter base point nor
an equivariant linear splitting of the quantum trace algebra is
required.

\begin{theorem}[Relative reconstruction from an algebraic observable algebra]
\label{s4v19:trace-reconstruction-theorem}
Let \(X\) be a smooth real manifold and let
\(\mathcal A\subset C^\infty(X;\Cbb)\) be a finitely generated
commutative algebra containing the constants.  Assume that for
every \(x\in X\), with
\(\mathfrak m_x=\{a\in\mathcal A:a(x)=0\}\), the natural map
\begin{equation}\label{s4v19:eq-algebraic-cotangent}
 \mathfrak m_x/\mathfrak m_x^2
       \longrightarrow T_x^*X\otimes\Cbb,
 \qquad [a]\longmapsto da(x),
\end{equation}
is an isomorphism.  Let \(\star_b\), \(b\in B\), be a smooth
family of unital differential star products on \(X\).  Smooth
families of differential operators here have locally uniform finite
order at each formal degree, including on compact parameter sets.

Let \(\mathcal A_\h\) be a fixed, flat, separated and
\(\h\)-adically complete \(\Cbb[[\h]]\)-algebra with
\(\mathcal A_\h/\h\mathcal A_\h=\mathcal A\).
Suppose there are unital continuous \(\Cbb[[\h]]\)-algebra homomorphisms
\begin{equation}\label{s4v19:eq-trace-realizations}
 j_b:\mathcal A_\h\longrightarrow
               (C^\infty(X;\Cbb)[[\h]],\star_b),
 \qquad j_b\bmod\h=\mathcal A\hookrightarrow C^\infty(X;\Cbb),
\end{equation}
whose coefficients depend smoothly on \(b\).  Then there is a
unique formal differential connection
\[
 \mathsf D=d_B+\sum_{r\ge1}\h^r A_r,
 \qquad A_r\in\Omega^1(B,\operatorname{Diff}(X)),
\]
such that
\begin{equation}\label{s4v19:eq-trace-horizontal}
 \mathsf D j_b(s)=0\qquad(s\in\mathcal A_\h).
\end{equation}
It is compatible with \(\star_b\), is flat, and has trivial
formal holonomy on every connected component of \(B\).
Its pairwise formal transports are uniquely characterized by
\[
 T_{b,a}j_a(s)=j_b(s),\qquad T_{b,a}=\id+O(\h),
\]
among formal differential operators.  Thus they obey the
composition law without a chosen reference parameter.

If a group \(\Gamma\) acts on all the data and
\[
 j_{gb}(g s)=\alpha_g j_b(s),
\]
where \(\alpha_g\) is the geometric pullback action and the
family \(\star_b\) is equivariant, then \(\mathsf D\) and
its pairwise transports are equivariant.  If the source and
target algebras also have compatible formal involutions,
preserved by \(j_b\), and the smoothly varying target involution
has leading term \(f\mapsto\overline f\) and differential
coefficients after complex conjugation, the reconstructed
connection preserves the target involution.
\end{theorem}
\begin{proof}
The cotangent hypothesis has two consequences.  First,
\(\mathcal A\) spans arbitrary finite jets at each point:
choose elements whose differentials form a cotangent basis,
subtract their values, and take their polynomial products.
The associated graded pieces of the finite-jet filtration are
the corresponding symmetric powers of the cotangent space.
Second, every derivation
\(\epsilon:\mathcal A\to C^\infty(X;\Cbb)\) is the
restriction of a unique smooth complex vector field.  At each
point its value factors through \(\mathfrak m_x/\mathfrak m_x^2\),
and \eqref{s4v19:eq-algebraic-cotangent} identifies this functional
with a tangent vector.  Its coefficients are smooth, since they
are determined by the values of \(\epsilon\) on finitely many
local cotangent generators.  The same assertions hold smoothly
with auxiliary parameters.

Suppose inductively that
\(\mathsf D^{<r}=d_B+\sum_{1\le l<r}\h^l A_l\)
annihilates every \(j_b(s)\) modulo \(\h^r\), preserves
\(1\), and is compatible with the product modulo \(\h^r\).
For a parameter vector field \(V\), put
\[
 K(f,u)=\mathsf D^{<r}_V(f\star_bu)
       -(\mathsf D^{<r}_Vf)\star_bu
       -f\star_b(\mathsf D^{<r}_Vu)
       =\h^r K_r(f,u)+O(\h^{r+1}).
\]
The coefficient \(K_r\) is a normalized bidifferential
Hochschild two-cocycle.  Indeed, applying a linear operator to
the associativity identity shows that the full defect \(K\)
is a two-cocycle for \(\star_b\); taking its first coefficient
gives the ordinary Hochschild cocycle identity.

For \(a\in\mathcal A\), choose any lift
\(\widetilde a\in\mathcal A_\h\) and define
\[
 \epsilon(a)=[\h^r]\mathsf D^{<r}_Vj_b(\widetilde a).
\]
This is independent of the lift, since the difference of two
lifts is \(\h s\), we have \(j_b(\h s)=\h j_b(s)\), and
the inductive horizontality condition holds for every \(s\).
The algebra-homomorphism identity gives
\begin{equation}\label{s4v19:eq-trace-cocycle-defect}
 K_r(a,c)=\epsilon(ac)-\epsilon(a)c-a\epsilon(c)
                      \qquad(a,c\in\mathcal A).
\end{equation}
It follows that \(K_r\) is symmetric on \(\mathcal A\).
Finite-jet spanning makes it symmetric on all smooth functions.

A symmetric normalized differential Hochschild two-cocycle has
a differential primitive.  Here this can be seen directly,
with no integration in parameter space.  In real coordinates,
write its total polynomial symbol as \(k_x(p,q)\).
The cocycle identity is
\[
 k(q,r)-k(p+q,r)+k(p,q+r)-k(p,q)=0.
\]
Put \(a_i(p)=\partial_{q_i}k(p,0)\).  Differentiating in
\(r_i\) at zero gives
\(\partial_{q_i}k(p,q)=a_i(p+q)-a_i(q)\).
Symmetry of \(k\), followed by mixed differentiation, gives
\(\partial_j a_i=\partial_i a_j\).  Since normalization gives
\(a_i(0)=0\), the polynomial
\[
 F_x(p)=\int_0^1\sum_i a_i(tp)p_i\,dt
\]
satisfies
\(k_x(p,q)=F_x(p+q)-F_x(p)-F_x(q)\).
Consequently the differential operator with total symbol
\(-F_x(p)\) is a local operator \(Q\) satisfying
\[
 (\delta Q)(f,u)=fQ(u)-Q(fu)+Q(f)u=K_r(f,u).
\]
Its coefficients are smooth in \(x,b\) and linear in \(V\).

By \eqref{s4v19:eq-trace-cocycle-defect},
\(\epsilon+Q|_{\mathcal A}\) is a derivation.  Let \(Y\)
be its unique extending vector field.  Define locally
\[
 A_r(V)=Q-Y.
\]
Adding \(\h^r A_r(V)\) kills the horizontal defect, and
changes the compatibility defect by
\(-\h^r\delta A_r(V)=-\h^rK_r\).  It also preserves the
unit.  Thus the induction proceeds.

The result is independent of the coordinates and primitive
used in this step.  The difference of two possible correcting
operators annihilates every element of \(\mathcal A\), and
finite-jet spanning makes that differential operator zero.
The local operators therefore glue.  The same argument proves
uniqueness of the complete formal differential connection.

Its curvature annihilates every \(j_b(s)\).  The first
possibly nonzero coefficient of the curvature is a differential
operator annihilating \(\mathcal A\), hence vanishes.  Induction
proves flatness.  Formal parallel transport along a path exists
coefficientwise by ordinary integration in the parameter;
each coefficient is a differential operator.  Along a loop
it fixes every \(j_b(s)\), so the same first-coefficient
argument makes the holonomy the identity.  Uniqueness also
gives the asserted characterization and composition of
\(T_{b,a}\).  These characterizations, rather than any chosen
integration path or reference parameter, determine the result.

Finally, transporting \(\mathsf D\) by a symmetry gives
another formal differential connection satisfying
\eqref{s4v19:eq-trace-horizontal}, so uniqueness proves
equivariance.  Conjugating it by the formal involution gives
another such connection as well; the source involution and
the compatibility of \(j_b\) again give horizontality.
Uniqueness proves involution compatibility.
\end{proof}

The theorem assumes actual formal algebra homomorphisms
\(j_b\), including all quantum trace relations.  Assigning the
correct leading symbol to each curve does not establish that
hypothesis.  It provides an all-orders formal connection once the
quantum trace realizations are established.  Analytic summation,
Hilbert-space intertwiners, and domains for unbounded operators
remain separate requirements.

The cotangent isomorphism in the theorem is stronger than
merely requiring differentials of the chosen functions to span
the smooth cotangent space.  This distinction ensures that
algebraic derivations have no extra transverse directions.

\subsection{The complete analytic symbol of observable transport}
\label{s4:subsec-transport}

The dependence of a Toeplitz operator on the polarization has two
contributions: the variation of its scalar symbol and the variation of
the orthogonal projection.  We compute the second contribution before
adding a connection correction.  Throughout this subsection, \(M\) is
compact and the prequantum data are fixed.  All estimates are local in
the parameter, uniformly on a relatively compact real-analytic
parameter neighbourhood.  A parameter derivative is taken after
pulling moving analytic coordinates and frames back to the fixed
smooth manifold and line bundle.

\begin{hypothesis}[Uniform analytic kernel data]
\label{s4:hyp-kernels}
The K\"ahler structures, the positive prequantum metric, and their
local coordinate and frame descriptions admit common spatial and
parameter complexifications.  On a fixed neighbourhood of the
diagonal the Bergman kernels have the analytic expansions
\begin{equation}\label{s4:eq-kernel}
 P_{\sigma,k}(x,y)=
 \left(\frac{k}{2\pi}\right)^m
 \mathcal E_\sigma(x,y)^k
 \sum_{j<\epsilon k}k^{-j}\tau_{j,\sigma}(x,y)
 +R_{\sigma,k}(x,y).
\end{equation}
Here \(\mathcal E_\sigma\) is the normalized polarized metric
section, its diagonal value is the identity, its phase has a
nondegenerate transverse critical point on the diagonal, and the
amplitudes satisfy
\(\|\tau_j\|\le C^{j+1}j!\) on that common complexification.
We require \(C\epsilon<1\).  The remainder and the off-diagonal
contribution depend holomorphically on the parameter and are
exponentially small in the kernel and operator norms used in
composition, uniformly on a common complex parameter neighbourhood.
The phase Hessians are
uniformly nondegenerate there.  These assumptions also hold for the
analytic coordinate and frame changes in a finite cover.
\end{hypothesis}

For fixed compact positive analytic data these are the analytic
Bergman-kernel inputs of \cite{Charles,Deleporte}.  For a varying
polarization we impose their uniform common-domain version explicitly;
a pointwise expansion at each parameter is not a substitute for it.
Parameter Cauchy estimates on smaller neighbourhoods give
\begin{equation}\label{s4:eq-kernel-derivatives}
 \|\partial_\sigma^\alpha\tau_j\|
 \le C_0 C_1^{j+|\alpha|}j!\alpha!,
\end{equation}
and give exponential estimates for each fixed number of parameter
derivatives of the remainders.  As elsewhere, an \emph{analytic
symbol} means a formal series with factorial coefficient bounds on
a common complex neighbourhood; it need not be Borel summable along
an unbounded ray.

\begin{lemma}[The moving projection]
\label{s4:lem-moving}
Assume Hypothesis~\ref{s4:hyp-kernels}, and let \(f\) and the parameter
direction \(V\) be analytic on the neighbourhoods in use.  Put
\(P=P_{\sigma,k}\), \(Q=1-P\), and
\begin{equation}\label{s4:eq-moving-operator}
 \mathcal M_{V,k}(f)
 =P(\nabla^t_VP)QfP+PfQ(\nabla^t_VP)P.
\end{equation}
There are local differential operators \(M_p(V)\), \(p\ge1\),
with analytic coefficients such that
\begin{equation}\label{s4:eq-moving-expansion}
 \mathcal M_{V,k}(f)
 =\sum_{p<\epsilon' k}k^{-p}T^{(k)}_{M_p(V)f}
       +O(e^{-c k}),\qquad M_0(V)=0.
\end{equation}
The coefficients are unique, \(M_p(V)1=0\), and, on each fixed
pair of nested spatial and parameter complex neighbourhoods,
\begin{equation}\label{s4:eq-moving-factorials}
 \|\partial_\sigma^\alpha(M_p(V)f)\|_{\rho'}
 \le C_0 C_1^{p+|\alpha|}p!\alpha!\,
       \|f\|_\rho .
\end{equation}
The constants depend on the neighbourhoods and on a bound for \(V\),
but not on \(p,k,\alpha\).  The cutoff \(\epsilon'>0\) is chosen
sufficiently small that \(C_1\epsilon'<1\), also after increasing
the coefficient constant in compositions.  Remainders in
\eqref{s4:eq-moving-expansion} have the same exponential order after
each fixed number of parameter derivatives on smaller domains.
\end{lemma}

\begin{proof}
First differentiate \(P^2=P\); it gives
\(P(\nabla^t_VP)P=0\).  Differentiating \(P f P\) and compressing
to the holomorphic space consequently yields the exact identity
\begin{equation}\label{s4:eq-Berry-exact}
 \nabla^{B,e}_VT^{(k)}_f
       =T^{(k)}_{V[f]}+\mathcal M_{V,k}(f).
\end{equation}

Write \(\dot P=\nabla^t_VP\).  Since \(P\dot P P=0\), we have
\[
 \mathcal M_{V,k}(f)=P\dot P fP+Pf\dot P P.
\]
Each term is a composition of three kernels, with the parameter
derivative on the middle one.  In fixed local frames its phase
derivative contributes the factor \(k\,a_V(z,w)\), where
\[
 a_V(z,w)=\mathcal E_\sigma(z,w)^{-1}V[\mathcal E_\sigma(z,w)] .
\]
The quotient is defined near the diagonal.  The diagonal value of
\(\mathcal E_\sigma\) is fixed and its covariant first derivatives
vanish there.  Indeed, in a holomorphic frame with weight \(\phi\)
and polarization \(\psi\), the first Chern derivative in the output
variable contains \(\partial_z\psi(z,\bar w)-\partial_z\phi(z,\bar z)\),
which vanishes at \(w=z\).  Holomorphicity and the conjugate calculation
in the input variable give the other derivatives.  Differentiating
these identities after pullback to the fixed prequantum connection
shows that \(a_V\) and its first spatial derivatives vanish along
the diagonal.  Their analytic extensions vanish on its complexification.

To locate the critical point even for distinct external points \(x,y\),
use the holomorphic coordinates of the fixed polarization at which we
evaluate the derivative.  Write \((z,\zeta),(w,\xi)\) for the two
internal points, with the barred coordinates treated as independent
variables.  After factoring out \(\mathcal E_\sigma(x,y)^k\), the
exponent divided by \(k\) is
\[
 \psi(x,\zeta)-\psi(z,\zeta)+\psi(z,\xi)
 -\psi(w,\xi)+\psi(w,\bar y)-\psi(x,\bar y).
\]
Its critical point is
\((z,\zeta)=(w,\xi)=(x,\bar y)\).  This follows by differentiation
and local invertibility of the mixed Hessian of \(\psi\).  The two
arguments of the differentiated kernel thus coincide at the polarized
critical point.  In centred integration variables \(u\) we have
\(a_V=O(|u|^2)\), so at least one Gaussian contraction is needed
and its \(k^{-1}\) cancels the extra \(k\).  The kernels on the
outside give the required holomorphic and antiholomorphic dependence
on the external points.  Analytic stationary phase therefore gives
an order-zero analytic Toeplitz kernel.

For clarity, the coefficient mechanism is the same Gaussian
contraction calculation as in Section~\ref{sec:analytic}.  In analytic
coordinates centred at the critical point, write the phase as its nondegenerate quadratic
part plus \(c(u)=O(|u|^3)\), and let \(d(u)\) be the amplitude.
The coefficient of order \(p\) is a finite sum of terms of the form
\[
 \frac{\widetilde\Delta^{p+j}(c^j d)(0)}{j!(p+j)!},
 \qquad 0\le j\le2p,
\]
with constants and signs determined by the phase convention;
\(\widetilde\Delta\) contracts with the inverse quadratic Hessian.
For an amplitude coefficient of order \(q\), replace \(p\) with
\(p-q\), omitting negative indices.  For a term \(k\,a_V d_q\),
use \(p-q+1\) and include \(a_V\) in the amplitude.  Its quadratic
zero makes the contraction of degree zero vanish.  The one-index
shift in the factorial bound costs at most an exponential factor.
The analytic stationary-phase estimate, including its exponentially
small remainder, applies uniformly under
Hypothesis~\ref{s4:hyp-kernels}.  The two factorial denominators and
the analytic Cauchy bounds give \(C^{p+1}p!\) on fixed smaller
domains.  Parameter Cauchy estimates give the further
\(C^{|\alpha|}\alpha!\).  Each coefficient uses finitely many jets
of \(f\), hence is differential and local.  This use of the
analytic stationary-phase theorem is exactly the standard kernel
calculus of \cite{Charles,Deleporte}.

For a compressed operator with kernel \(A_k(x,y)\), its normalized
diagonal covariant symbol is \(A_k(x,x)/P_k(x,x)\), where the
quotient is scalar in the line fibre.  Let \(c_p(V;f)\) denote the
resulting coefficients for \(A_k=\mathcal M_{V,k}(f)\).
The preceding calculation gives an integer-power expansion.
The normalized diagonal is the matrix element in a unit coherent
section, so its absolute value is at most \(\|\mathcal M_{V,k}(f)\|\).
Proposition~\ref{prop:leadingBerry} bounds this norm by \(O(k^{-1/2})\),
which forces \(c_0(V;f)=0\).

Write the normalized covariant-symbol map as
\(\mathbf B(\h)=\id+\sum_{j\ge1}\h^j\mathbf B_j\).
To recover the contravariant symbol, the formal identity
\(c(V;f)=\mathbf B(\h)\sum_{p\ge1}\h^pM_p(V)f\) gives
\begin{equation}\label{s4:eq-M-recursion}
 M_p(V)f=c_p(V;f)
      -\sum_{j=1}^{p}\mathbf B_j M_{p-j}(V)f,
 \qquad M_0(V)=0.
\end{equation}
This proves locality and constructs every coefficient.  We give the
estimate for the inverse conversion explicitly.  The present kernel
hypothesis implies Hypothesis~\ref{s4:inverse-kernel} below.
Proposition~\ref{s4:coherent-factorization}, whose proof uses only
finite truncations, the spectral gap and the forward kernel expansion,
gives \(\mathbf B^{-1}=E\mathsf S^{-1}\).  The proof of
Lemma~\ref{s4:asymmetric-inverse} bounds the degree-\(j\) coefficient
of \(\mathsf S^{-1}\) by \(C^{j+1}j!\) between fixed nested analytic
domains.  Theorem~\ref{thm:curvedGevrey} applied to a scalar input
independent of \(\h\) gives the corresponding degree-\(i\) bound
\(C^{i+1}i!\) for \(E\), times the input norm by linearity.
Using an intermediate domain for each composition and
\(\sum_{i+j=p}i!j!\le3p!\) gives the same type of bound for
\(\mathbf B^{-1}\), and a further fixed domain loss gives
\eqref{s4:eq-moving-factorials} for \(\mathbf B^{-1}c(V;f)\).

The forward analytic kernel calculus of \cite{Charles,Deleporte}
applied to the resulting Toeplitz truncation gives the same normalized
diagonal coefficients as \(\mathcal M_{V,k}(f)\).  The polarized
amplitudes agree by uniqueness of analytic extension from the
diagonal.  A sufficiently small common linear cutoff thus leaves
only exponentially small kernel remainders near the diagonal and
exponentially small contributions away from it.  This gives
\eqref{s4:eq-moving-expansion} in operator norm.
Up to the cutoff, consecutive majorants \(C_1^p p!k^{-p}\)
have ratio at most \(C_1\epsilon'<1\).  Thus discarding the terms
of degree \(p\ge N\) costs \(O_N(k^{-N})\) for fixed \(N\), and
reducing \(\epsilon'\) to any smaller positive constant changes
the sum by an exponentially small term.  The Toeplitz norm limit
now proves uniqueness coefficient by coefficient.
Finally \(\mathcal M_{V,k}(1)=0\) exactly, so that
uniqueness gives \(M_p(V)1=0\).  Parameter Cauchy estimates and
the fixed projection bounds in Theorem~\ref{thm:analyticP} give
the stated differentiated remainders.
\end{proof}

\begin{theorem}[Complete analytic induced connection]
\label{s4:thm-induced}
Assume Hypothesis~\ref{s4:hyp-kernels}.  Let \(f\) be analytic on the
common spatial and parameter neighbourhoods, and let \(V\) be an
analytic parameter vector field there.  Suppose an actual quantum
connection has the form
\begin{equation}\label{s4:eq-exact-connection}
 \widehat\nabla_V=\nabla^B_V+
 T^{(k)}_{b(V;\epsilon,k)}+R_{V,k},\qquad
 b(V;\h)=\sum_{q\ge0}\h^q b_q(V),
\end{equation}
where \(b\) is an analytic symbol on common spatial and parameter
neighbourhoods, \(b(V;\epsilon,k)\) is its optimal truncation,
and \(R_{V,k}=O(e^{-ck})\), uniformly with the fixed parameter
derivatives in use.  Then \eqref{eq:induced} holds with analytic
differential operators \(A_p(V)\), \(A_0=0\), and with factorial
remainders and exponential optimal-truncation error.

More explicitly, let \(C_r(a,f)\) be the local bidifferential
coefficients of actual Toeplitz composition, so for analytic \(a,f\)
on these domains we have
\begin{equation}\label{s4:eq-composition}
 T^{(k)}_aT^{(k)}_f
 =\sum_{r<\epsilon' k}k^{-r}T^{(k)}_{C_r(a,f)}+O(e^{-ck}),
 \qquad C_0(a,f)=af.
\end{equation}
Then, for \(p\ge1\),
\begin{equation}\label{s4:eq-A-coefficients}
 A_p(V)f=M_p(V)f+
 \sum_{\substack{r+q=p\\ r\ge1,\ q\ge0}}
 \bigl(C_r(b_q(V),f)-C_r(f,b_q(V))\bigr).
\end{equation}
These operators annihilate constants, satisfy factorial estimates
of the form \eqref{s4:eq-moving-factorials}, and define
\[
 D_V=V+\sum_{p\ge1}\h^p A_p(V).
\]
If \(\widehat\nabla\) is projectively flat, then \(D\) is flat.
\end{theorem}

\begin{proof}
The exact endomorphism derivative is
\[
 \widehat\nabla^e_VT_f^{(k)}
 =T_{V[f]}^{(k)}+\mathcal M_{V,k}(f)
    +[T_{b(V;\epsilon,k)}^{(k)},T_f^{(k)}]
    +[R_{V,k},T_f^{(k)}].
\]
Expand the two products in the first commutator by
\eqref{s4:eq-composition}.  The terms with \(r=0\) cancel
because scalar multiplication commutes.  Collecting terms with
\(r+q=p\), and using Lemma~\ref{s4:lem-moving}, gives
\eqref{s4:eq-A-coefficients}.  The last commutator is
exponentially small because \(\|T_f^{(k)}\|\le\|f\|_\infty\).

For \eqref{s4:eq-composition}, analytic kernel composition followed
by the estimate for \(\mathbf B^{-1}\) in
Lemma~\ref{s4:lem-moving} applies to analytic symbols as well as
fixed analytic functions.  The convolution over \(r+q=p\) preserves
factorial growth since \(r!q!\le p!\), and its \(p+1\) summands are absorbed in
the exponential coefficient constant.  The stationary-phase
remainder estimates, followed by a sufficiently small common
linear truncation, give factorial remainders and
\(O(e^{-c'k})\) errors.  Parameter Cauchy estimates for the analytic
part and the assumed bounds for \(R_{V,k}\) give every fixed derivative
required here.  This proves the asserted analytic
version of \eqref{eq:induced}.

The identity \(T_1^{(k)}=\id\) and coefficient uniqueness imply
\(A_p(V)1=0\).  If the quantum curvature is scalar, its induced
endomorphism curvature vanishes.  Apply two successive
endomorphism derivatives to \(T_f^{(k)}\), using the differentiated
remainders just obtained.  The coefficient at every power of
\(k^{-1}\) is the corresponding coefficient of \(F_Df\).
The Toeplitz norm limit makes each coefficient zero, as in
Proposition~\ref{prop:induced}.  Testing on analytic functions
suffices here since each coefficient of \(F_D\) is differential.
Indeed, at a fixed parameter, a high power of the positive line
gives a projective embedding.  The entries of the orthogonal
projector onto the corresponding projective line give global
real-analytic functions whose differentials span the real cotangent
space when real and imaginary parts are taken.  Polynomials in
these functions realize arbitrary finite jets at a specified point.
One can keep these test functions fixed in the parameter on a
smaller neighbourhood.
\end{proof}

\begin{corollary}[Equations for a parallel curve symbol]
\label{s4:cor-parallel-symbol}
Under Theorem~\ref{s4:thm-induced}, let a holonomy-operator family
\(C_{\gamma,k}\) have a complete Toeplitz symbol
\(c_\gamma(\h)=\sum_{n\ge0}\h^n c_{\gamma,n}\), with
remainders controlled under the parameter derivatives in use.
If \(\widehat\nabla^e C_{\gamma,k}=0\), then
\begin{equation}\label{s4:eq-parallel-curve}
 \begin{aligned}
 D_Vc_\gamma&=0,\qquad V[c_{\gamma,0}]=0,\\
 V[c_{\gamma,n}]
   &=-\sum_{p=1}^{n}A_p(V)c_{\gamma,n-p}\quad(n\ge1).
 \end{aligned}
\end{equation}
For a projectively flat connection these equations have a unique
formal solution on a sufficiently small contractible parameter
neighbourhood for each prescribed complete initial symbol.
\end{corollary}

\begin{proof}
Apply the endomorphism connection to each finite truncation of
the complete symbol of \(C_{\gamma,k}\).  The controlled remainders
permit coefficient comparison on normalized diagonals.  For smooth
symbol coefficients, only fixed-order expansions there are needed.
Indeed, the composition integrals for the moving projection and
the commutator on the real diagonal have a nondegenerate critical
point at the common base point.  Ordinary stationary phase to any
fixed order uses finitely many jets of the input, and gives the
same differential coefficients as for analytic inputs.  The
normalized diagonal of the derivative therefore has formal series
\(\mathbf B(D_Vc_\gamma)\).  It vanishes by parallelism, and
\(\mathbf B_0=\id\) gives \eqref{s4:eq-parallel-curve}.
Flatness makes the right-hand side
of the equation at degree \(n\) a closed parameter one-form once
the lower-degree equations have been solved.  Indeed,
\(dA+A\wedge A=0\) cancels the terms obtained by differentiating
the lower equations.  The Poincar\'e homotopy, with the specified
initial value, supplies \(c_{\gamma,n}\); induction gives
existence and uniqueness.  This is the scalar version of
\eqref{eq:parallelrec}.
\end{proof}

The initial value in this corollary is the \emph{complete} symbol,
not just its leading trace function.  The next two subsections prove
factorial bounds for its transport in the compact rigid case, using
the precise differential order of the induced connection.
Theorem~\ref{s4:thm-induced} starts with an actual quantum connection;
projective flatness remains an explicit hypothesis.  It does not follow
from an arbitrary choice of the scalar correction \(b\).

\subsection{Uniform transport and differential order in the rigid case}
\label{s4p:rigid-subsection}
We next verify two inputs for the classical rigid Hitchin connection:
a uniform bound for its actual endomorphism transport, and a sharper
differential-order bound for its induced formal connection.  The first
propagates fixed-order asymptotics; the second controls the growth of
the formally transported coefficients.

\begin{proposition}[Uniform adjoint transport for the rigid Hitchin connection]
\label{s4p:rigid-bound}
Let \(M\) be compact, and consider the actual rigid Hitchin connection
\eqref{eq:Andersenconnection}, with the fixed prequantum and
\(L^2\) structures used above.  Its restriction to the quantum bundle
is exactly
\begin{equation}\label{s4p:eq-rigid-Berry}
 \widehat\nabla_V=\nabla^B_V+T^{(k)}_{b_k(V)},\qquad
 b_k(V)=
 \frac{4kV'[F]-2\delta(G(V)\cdot dF)}{4k+2\lambda}.
\end{equation}
For \(k\) sufficiently large these scalar symbols, and every fixed
number of their spatial and parameter derivatives, are uniformly
bounded on compact parameter sets.  In particular, let
\(P_k(t,s)\) be Hitchin parallel transport along any piecewise smooth
path \(\sigma:[0,1]\to B\) in a fixed compact parameter set.
For a fixed auxiliary metric on \(B\), there is a constant \(C\)
independent of \(k,s,t\) such that
\begin{equation}\label{s4p:eq-adjoint-bound}
 \|\operatorname{Ad}P_k(t,s)\|
 \le \|P_k(t,s)\|\,\|P_k(s,t)\|
 \le \exp\!\bigl(2C\,\operatorname{length}
                           (\sigma|_{[s,t]})\bigr)
 \quad(s\le t).
\end{equation}
The norms on endomorphisms are the operator norms for the quantum
\(L^2\) metrics.  Adding any scalar one-form to the connection
does not change its adjoint transport or this estimate.

If \(G,F\) and the family data are analytic on common spatial and
parameter complex neighbourhoods, the correction in
\eqref{s4p:eq-rigid-Berry} has the convergent scalar expansion
\begin{equation}\label{s4p:eq-rigid-analytic-symbol}
 \begin{gathered}
 v(V)=V'[F],\qquad w(V)=\delta(G(V)\cdot dF),\qquad
 b(V;\h)=\frac{v(V)-\frac\h2 w(V)}{1+\frac\lambda2\h},\\
 b_0(V)=v(V),\qquad
 b_p(V)=\left(-\frac\lambda2\right)^p v(V)
 -\frac12\left(-\frac\lambda2\right)^{p-1}w(V)\quad(p\ge1).
 \end{gathered}
\end{equation}
For \(\lambda=0\) the rational expression is a polynomial and is
used directly.  Consequently this connection satisfies the analytic
projected-correction hypothesis of Theorem~\ref{s4:thm-induced}
whenever its uniform kernel hypotheses hold.
\end{proposition}

\begin{proof}
By definition,
\(\Delta_{G(V)}=\nabla^2_{G(V)}+\nabla_{\delta G(V)}\).
Lemma~\ref{lem:ibp} gives, on holomorphic sections,
\[
 P\Delta_{G(V)}P
 =T^{(k)}_{\delta^2G(V)}-T^{(k)}_{\delta^2G(V)}=0,
 \qquad
 P\nabla_{G(V)\cdot dF}P
       =-T^{(k)}_{\delta(G(V)\cdot dF)}.
\]
The connection preserves the quantum spaces, so compressing its
action does not change it there.  Compressing \(\nabla^t\) gives
\(\nabla^B\); compressing the remaining terms in
\eqref{eq:Andersenconnection} proves
\eqref{s4p:eq-rigid-Berry}.
Compactness, smoothness, and a lower bound on
\(|1+\lambda/(2k)|\) now give
\(\|b_k(V)\|_\infty\le C|V|\) uniformly on the parameter set,
and the same argument applies after any fixed number of derivatives.

Trivialize the quantum bundle along the path using Berry parallel
transport.  This trivialization is unitary because the ambient
Hermitian structure is fixed and the Berry connection is its
orthogonal projection.  In this frame the Hitchin transport solves
the finite-dimensional equation
\[
 \partial_t P_k(t,s)=-B_k(t)P_k(t,s),\qquad
 \|B_k(t)\|\le\|b_k(\dot\sigma(t))\|_\infty
                         \le C|\dot\sigma(t)|.
\]
The integral equation and Gronwall's inequality imply
\(\|P_k(t,s)\|\le
 \exp(C\int_s^t|\dot\sigma|)\).
Apply the same argument to the reversed subpath to bound
\(P_k(s,t)=P_k(t,s)^{-1}\).  Multiplication of these two bounds
proves \eqref{s4p:eq-adjoint-bound}.  A scalar change of connection
multiplies each transport by a nonzero scalar, which cancels under
conjugation.

Finally divide numerator and denominator of
\eqref{s4p:eq-rigid-Berry} by \(4k\), and expand
\((1+\lambda\h/2)^{-1}\) as a geometric series.  This gives
\eqref{s4p:eq-rigid-analytic-symbol}.  Its coefficients satisfy
\(\|b_p\|\le C_0 C_1^p\) on each common smaller complex domain,
with parameter derivatives obtained by Cauchy's formula.  The
remainder after degree \(N-1\) is bounded by
\(C_2(C_3/k)^N\) for all sufficiently large \(k\).
At \(N=\lfloor\epsilon k\rfloor\) this is exponentially small,
and hence supplies the required analytic symbol realization with
controlled parameter derivatives.
\end{proof}

For the compact coprime fixed-determinant moduli spaces of
Subsection~\ref{subsec:moduli}, one has \(\lambda=2\) and
\eqref{eq:moduli-connection} gives explicitly
\[
 b_k(V)=\frac{kV'[F_\sigma]
            -\frac12\delta(G(V)\cdot dF_\sigma)}{k+1}.
\]
Thus the transport bound is verified for this family; it is not
an additional abstract assumption.  In the parabolic case the
corresponding estimate must be proved for the actual chosen
parabolic heat operator, or imposed as a hypothesis.  The unmarked
formula above is not substituted for that operator.

\begin{proposition}[Differential order of the rigid induced connection]
\label{s4:rigid-natural-order}
For the rigid Hitchin connection \eqref{eq:Andersenconnection}, write
its induced formal connection in the parameter \(\h=k^{-1}\) as
\(D_V=V+\sum_{p\ge1}\h^pA_p(V)\).  Then
\begin{equation}\label{s4:rigid-order}
 \operatorname{ord}A_p(V)\le\max\{2,p\}\le p+1.
\end{equation}
This assertion is unchanged by adding a scalar parameter one-form
to the quantum connection.
\end{proposition}
\begin{proof}
It suffices to consider real parameter directions \(V\) and then
extend complex linearly.  Put \(t=(k+\lambda/2)^{-1}\), and write
\(G=G(V)\), \(\widetilde G=G+\overline G\).  In the divergence
convention \(\Delta_B=\nabla_B^2+\nabla_{\delta B}\), define
\[
 o_V=-\tfrac14\bigl(\Delta_G+2\nabla_{GdF}
                                  -2\lambda V'[F]\bigr),
 \qquad u_+(V)=-t o_V+V'[F].
\]
Then \(\widehat\nabla=\nabla^t+u_+\) is exactly
\eqref{eq:Andersenconnection}.  Let \(P=P_{\sigma,k}\) and
\(Q=1-P\).  The ambient \(L^2\) metric is parameter independent,
since its volume form is the fixed symplectic volume form.
Preservation of the holomorphic subbundle and differentiation of
\(P^2=P\) give
\[
 Q(VP)P=-Q u_+P,\qquad
 P(VP)Q=-P u_+^*Q.
\]
The second identity is the adjoint of the first.  Differentiating
\(T_f^{(k)}=PfP\), compressing, and adding the commutator with
\(Pu_+P\), we obtain the exact identity
\begin{equation}\label{s4:rigid-exact-adjoint}
 \widehat\nabla^e_VT_f^{(k)}
 =T_{V[f]}^{(k)}-P(u_+^*f+fu_+)P
                   +P(u_++u_+^*)P\,T_f^{(k)}.
\end{equation}
Indeed, the two moving-projection terms are
\(-Pu_+^*QfP-PfQu_+P\); expanding \(Q=1-P\) and adding
\([Pu_+P,PfP]\) gives precisely the last two terms above.

We compute the compressed differential expressions directly.
For a vector field \(X\) of type \((1,0)\),
Lemma~\ref{lem:ibp} gives \(P\nabla_X=-P\delta X\).
For a symmetric tensor \(G\) of type \((2,0)\), the divergence
term in \(\Delta_G\) therefore cancels the integrated Hessian
term, giving \(P\Delta_G=0\).  The product rule
\[
 \Delta_G(fs)=f\Delta_Gs+(\Delta_Gf)s
                                      +2\nabla_{Gdf}s
\]
and \(\delta(Gdf)=\Delta_Gf\) consequently imply
\[
 P f\Delta_GP=T_{\Delta_Gf}^{(k)},\qquad
 P f\nabla_{GdF}P
       =-T_{\nabla_{GdF}f+(\Delta_GF)f}^{(k)}.
\]
Integration by parts also gives
\(\nabla_X^*=-\nabla_{\overline X}-\delta\overline X\) and
\(\Delta_G^*=\Delta_{\overline G}\).  Thus
\[
 o_V^*=-\tfrac14\bigl(\Delta_{\overline G}
             -2\nabla_{\overline GdF}-2\Delta_{\overline G}F
             -2\lambda V''[F]\bigr).
\]
All differentiations in this expression are of type \((0,1)\),
so they act only on \(f\) when applied to \(fs\) with
\(s\) holomorphic.  Combining these identities proves
\begin{align*}
 P(o_V^*f+fo_V)P&=T_{\mathcal F_V f}^{(k)},\\
 \mathcal F_V f
  &=-\tfrac14\bigl(\Delta_{\widetilde G}f
       -2\nabla_{\widetilde GdF}f
       -2(\Delta_{\widetilde G}F)f-2\lambda V[F]f\bigr).
\end{align*}
Set
\[
 a_V=V[F],\qquad
 H_V=\mathcal F_V1
       =\tfrac12(\Delta_{\widetilde G}F+\lambda V[F]),\qquad
 \mathcal L_V=\mathcal F_V-H_V
       =-\tfrac14\Delta_{\widetilde G}
                     +\tfrac12\nabla_{\widetilde GdF},
\]
where \(H_V\) in the operator difference means multiplication.
In particular, \(\operatorname{ord}\mathcal L_V\le2\).
Substitution in \eqref{s4:rigid-exact-adjoint} yields
\[
 \widehat\nabla^e_VT_f^{(k)}
   =T_{V[f]}^{(k)}+tT_{\mathcal F_Vf}^{(k)}
       -T_{a_Vf}^{(k)}
       +(T_{a_V}^{(k)}-tT_{H_V}^{(k)})T_f^{(k)}.
\]
Now define \(\widetilde C_r\) by the actual Toeplitz composition
expansion in the shifted parameter,
\[
 T_a^{(k)}T_f^{(k)}\sim
       \sum_{r\ge0}t^rT_{\widetilde C_r(a,f)}^{(k)},
 \qquad \widetilde C_0(a,f)=af.
\]
Coefficient uniqueness gives the structural identity
\begin{equation}\label{s4:rigid-structural-formula}
 D_Vf=V[f]+t\mathcal L_Vf
       +\sum_{r\ge1}t^r\widetilde C_r(a_V,f)
       -\sum_{r\ge1}t^{r+1}\widetilde C_r(H_V,f).
\end{equation}
This is the explicit formal Hitchin formula of
\cite[Theorem~12]{AG}, derived here in the plus-sign convention
of \eqref{eq:Andersenconnection}.

The contravariant Berezin--Toeplitz product has separation of
variables, with the two types interchanged if necessary
\cite[Section~6]{KarabegovSchlichenmaier}.  Such a product is
natural: its coefficient of degree \(r\) differentiates each
argument at most \(r\) times
\cite[Theorem~4]{KarabegovNatural}.  This statement concerns the
contravariant product appearing in Toeplitz composition.
Changing the formal parameter by a scalar power series with leading
term \(t\) preserves naturality, since the coefficient of degree
\(r\) is a linear combination of coefficients of degrees at most
\(r\).  Formula
\eqref{s4:rigid-structural-formula} gives
\[
 \widetilde A_1(V)=\mathcal L_V+
                       \widetilde C_1(a_V,\,\cdot\,),\qquad
 \widetilde A_p(V)=\widetilde C_p(a_V,\,\cdot\,)
                  -\widetilde C_{p-1}(H_V,\,\cdot\,)
       \quad(p\ge2).
\]
Consequently \(\operatorname{ord}\widetilde A_1\le2\) and
\(\operatorname{ord}\widetilde A_p\le p\) for \(p\ge2\).
Finally
\[
 t=\frac{\h}{1+\lambda\h/2},\qquad
 A_p=\sum_{j=1}^{p}
       \binom{p-1}{j-1}(-\lambda/2)^{p-j}\widetilde A_j,
\]
which proves \eqref{s4:rigid-order}.  A scalar connection term
has zero commutator on the endomorphism bundle, proving the last
assertion.
\end{proof}

\begin{corollary}[Analytic width estimate in the rigid case]
\label{s4:rigid-tame}
Assume the uniform analytic hypotheses of
Theorem~\ref{s4:thm-induced} for
\eqref{eq:Andersenconnection}.  On a smaller common family of
complex neighbourhoods there is a constant \(K\) such that
\begin{equation}\label{s4:rigid-tame-bound}
 \|A_p(V)f\|_{\rho'}
 \le K^{p+1}p!\,(\rho-\rho')^{-(p+1)}\|f\|_\rho,
 \qquad p\ge1,
\end{equation}
whenever \(0<\rho'<\rho\le\rho_*\) and
\(\rho-\rho'\le1\).  The constant is uniform for the parameter
directions under consideration.  Each fixed parameter derivative
satisfies the same conclusion on smaller parameter domains.
\end{corollary}
\begin{proof}
Work in a complexified real coordinate chart of dimension \(d\)
and reserve two fixed nested neighbourhoods
\(U_0\Subset U_+\).  Theorem~\ref{s4:thm-induced} gives
\[
 \|A_p(V)f\|_{U_0}\le C^{p+1}p!\|f\|_{U_+}.
\]
By Proposition~\ref{s4:rigid-natural-order}, in these coordinates
\[
 A_p(V)=\sum_{|\alpha|\le p+1}
          a_{p,\alpha}(z)\frac{\partial_z^\alpha}{\alpha!}.
\]
For \(z\in U_0\), apply the preceding fixed-domain estimate to
the polynomial \(f_{z,\alpha}(w)=(w-z)^\alpha\).  These tests are
legitimate local analytic inputs: the factorial estimates were
obtained for the local kernel integrals and local differential
coefficients, before assembling global operators.  No extension
of the polynomial to a global analytic function is required.
Evaluation
at \(z\) gives exactly \(a_{p,\alpha}(z)\).  If
\(R\ge1\) bounds the coordinate diameters of \(U_+\cup U_0\),
then
\[
 \|a_{p,\alpha}\|_{U_0}
      \le C^{p+1}p!R^{|\alpha|}.
\]
There are only \(\binom{p+1+d}{d}\) multi-indices in this sum.
Absorbing this polynomial factor and \(R^{p+1}\) into an
exponential constant yields
\[
 \sum_{|\alpha|\le p+1}\|a_{p,\alpha}\|_{U_0}
       \le K^{p+1}p!.
\]
Choose all variable-width neighbourhoods inside \(U_0\).
Cauchy's inequality for normalized derivatives gives
\[
 \left\|\frac{\partial^\alpha f}{\alpha!}\right\|_{\rho'}
 \le(\rho-\rho')^{-|\alpha|}\|f\|_\rho.
\]
Since \(|\alpha|\le p+1\) and the width loss is at most one,
summing proves \eqref{s4:rigid-tame-bound}.  A finite coordinate
cover gives uniform constants on the compact manifold.  Parameter
Cauchy estimates on a reserved fixed parameter neighbourhood prove
the final assertion.  Thus the estimate uses the uniform analytic
kernel hypotheses, not merely analyticity of individual fibres.
\end{proof}

\subsection{Factorial bounds for the formally transported symbols}
\label{s4:analytic-parallel-completion}

The factorial estimates for the coefficients of an induced formal
connection must be distinguished from estimates for its parallel
solutions.  The following elementary transport estimate gives a
sufficient condition under which the latter are Gevrey-one.

\begin{theorem}[Gevrey-one transport with one additional derivative]
\label{s4:gevrey-transport}
On nested analytic coordinate domains let
\[
 D_t=\partial_t+\sum_{p\ge1}\h^pA_p(t),\qquad 0\le t\le T.
\]
Suppose, for every pair of widths and \(0<d=\rho-\rho'\le1\),
\begin{equation}\label{s4:transport-tame}
 \|A_p(t)f\|_{\rho'}
 \le C^{p+1}p!d^{-(p+1)}\|f\|_\rho,
 \qquad p\ge1,
\end{equation}
uniformly in \(t\).  This holds, for example, if
\(\operatorname{ord}A_p\le p+1\) and their normalized coordinate
coefficient norms are bounded by \(C^{p+1}p!\) on a common larger
domain.  If \(g(\h)=\sum_{j\ge0}\h^jg_j\) satisfies
\(\|g_j\|_\rho\le A B^jj!\), the unique formal solution
\[
 D_tc=0,\qquad c(0;\h)=g(\h)
\]
satisfies, on each smaller fixed domain,
\begin{equation}\label{s4:transport-gevrey}
 \sup_{0\le t\le T}\|c_n(t)\|_{\rho'}
 \le A'K^n n!.
\end{equation}
Uniform holomorphic dependence on auxiliary parameters gives every
fixed parameter derivative on smaller parameter domains.  For a flat
formal connection the same conclusion holds locally on a parameter
neighbourhood, provided \eqref{s4:transport-tame} is uniform along
its radial paths.
\end{theorem}
\begin{proof}
Coefficientwise Picard iteration is finite at every formal degree.
For an initial coefficient \(g_j\), put \(m=n-j\).  A contribution
to degree \(n\) has an ordered composition
\(p_1+\cdots+p_\ell=m\), \(p_i\ge1\), and is the time-ordered
integral of
\[
 (-1)^\ell A_{p_1}(t_1)\cdots A_{p_\ell}(t_\ell)g_j,
 \qquad 0<t_\ell<\cdots<t_1<t.
\]
Allocate the single spatial width loss according to
\[
 d_i=d\frac{p_i+1}{m+\ell},\qquad \sum_i d_i=d.
\]
Applying \eqref{s4:transport-tame} on these successive domains
and using the simplex volume \(T^\ell/\ell!\), the norm of
this contribution is at most
\begin{equation}\label{s4:transport-word}
 C^{m+\ell}d^{-(m+\ell)}
 \frac{T^\ell}{\ell!}(m+\ell)^{m+\ell}
 \prod_i\frac{p_i!}{(p_i+1)^{p_i+1}}\,\|g_j\|_\rho.
\end{equation}
The product is at most one.  Furthermore,
\[
 (m+\ell)^{m+\ell}\le e^{m+\ell}(m+\ell)!,
 \qquad
 \frac{(m+\ell)!}{\ell!}\le2^{m+\ell}m!.
\]
Since \(\ell\le m\), \eqref{s4:transport-word} is bounded by
\(K_0^{m+1}m!d^{-2m}\|g_j\|_\rho\), with \(K_0\)
depending only on \(C,T\).  There are \(2^{m-1}\) ordered
compositions of \(m\), which changes only the exponential
constant.  The case \(m=0\) is the initial coefficient itself.
Sum over \(j+m=n\); the inequality
\(\sum_{j+m=n}j!m!\le3n!\) proves
\eqref{s4:transport-gevrey} after fixing \(d\).

The same proof applies to complex radial paths in a smaller
parameter polydisk, with their uniformly bounded lengths in place
of \(T\).  Its coefficients are holomorphic there; parameter
Cauchy estimates give the differentiated statement.  Flatness
identifies radial-path transport with the unique formal parallel
section with the prescribed initial symbol.
\end{proof}

\begin{remark}[The displayed order-two-per-degree estimate is insufficient]
\label{s4:transport-counterexample}
The weaker estimates
\(\|A_pf\|_{\rho'}\le C^{p+1}p!d^{-2p}\|f\|_\rho\)
do not imply \eqref{s4:transport-gevrey}.  On a complex disk consider
\[
 D_t=\partial_t+\h^2\partial_x^4,
 \qquad c(0,x;\h)=\frac1{1-x}.
\]
This one-parameter connection is flat and annihilates constant
observables.  It obeys the weaker estimates, with only \(A_2\)
nonzero.  Its unique formal solution has
\[
 c_{2\ell}(t,x)
 =\frac{(-t)^\ell(4\ell)!}
        {\ell!(1-x)^{4\ell+1}},\qquad c_{2\ell+1}=0.
\]
For every fixed \(t\ne0\), already at \(x=0\) these coefficients
are not bounded by \(K^{2\ell}(2\ell)!\) for any fixed \(K\).
Indeed Stirling's estimate gives
\[
 \log\frac{(4\ell)!}{\ell!(2\ell)!}
 =\ell\log\ell+O(\ell).
\]
The model does not assert that such a connection is induced by
Hitchin's construction.  It shows that the stronger transport
hypothesis, or an independent analytic evolution theorem for that
geometric connection, cannot be omitted from the argument.
\end{remark}

\subsection{Analytic inverse normalization of a prescribed holonomy symbol}
\label{s4:inverse-subsection}

The scalar input of the normalized recursion and its complete Toeplitz
symbol differ by the differential transform \(E\) in
\eqref{eq:projectedsymbol}.  To prescribe a curve symbol one must therefore
control \(E^{-1}\).  Formal invertibility alone does not give the required
factorial bounds: for example, the inverse of
\(\id-\h\partial_x^2\) has coefficient \(\partial_x^{2p}\) at degree
\(p\).  We use instead a factorization in which only a transform of
differential order at most its formal degree is inverted.

\begin{lemma}[An asymmetric analytic inverse estimate]
\label{s4:asymmetric-inverse}
Let \(\Acal_\rho\) be the sup-norm spaces of holomorphic functions on
nested bounded coordinate polydisks.  Coefficients of all the operators
below are holomorphic on one common larger polydisk.  Write
\(\partial^{\langle\alpha\rangle}=\partial^\alpha/\alpha!\), and, on
that coefficient domain, put
\[
 \mathfrak n_\tau(P)=\sum_\alpha\tau^{|\alpha|}\|p_\alpha\|,
 \qquad P=\sum_\alpha p_\alpha\partial^{\langle\alpha\rangle},
 \qquad \tau>0.
\]
Suppose
\[
 \mathsf S=\id+\sum_{q\ge1}\h^q\mathsf S_q,
 \quad \operatorname{ord}\mathsf S_q\le q,
 \quad \mathfrak n_\tau(\mathsf S_q)\le AC^q q!,
\]
and
\[
 \mathbf B=\id+\sum_{j\ge1}\h^j\mathbf B_j,
 \quad \operatorname{ord}\mathbf B_j\le2j,
 \quad \mathfrak n_\tau(\mathbf B_j)\le A_BC_B^j j!.
\]
If \(\mathbf B E=\mathsf S\), then there is a constant \(K\), independent
of \(p\) and \(0<d=\rho-\rho'\le1\), such that
\begin{equation}\label{s4:inverse-width}
 \|[\h^p]E^{-1}f\|_{\rho'}
 \le K^{p+1}p!d^{-2p}\|f\|_\rho.
\end{equation}
The conclusion is uniform in holomorphic parameter families satisfying
these hypotheses on a common complex parameter neighbourhood.
\end{lemma}
\begin{proof}
Cauchy's estimate and the order bound first give
\[
 \|\mathsf S_q f\|_{\rho'}
 \le AC_0^q q!d^{-q}\|f\|_\rho.
\]
The fixed derivative weight only changes \(C_0\).  In an ordered word
\(\mathsf S_{q_1}\cdots\mathsf S_{q_\ell}\), where
\(q_i\ge1\) and \(\sum_iq_i=p\), allocate the width loss
\(d_i=dq_i/p\) to its \(i\)-th factor, in the order of action.  Then
\begin{align*}
 \|\mathsf S_{q_1}\cdots\mathsf S_{q_\ell}f\|_{\rho'}
 &\le A^\ell C_0^p d^{-p}p^p
       \prod_i\frac{q_i!}{q_i^{q_i}}\|f\|_\rho\\
 &\le \max(1,A)^p(eC_0)^p p!d^{-p}\|f\|_\rho,
\end{align*}
using \(q!\le q^q\) and \(p^p\le e^pp!\).
The coefficient \(R_p\) of \(\mathsf S^{-1}\) is the signed sum of
these words, and there are \(2^{p-1}\) ordered compositions of \(p\).
Consequently
\[
 \|R_pf\|_{\rho'}\le K_0^{p+1}p!d^{-p}\|f\|_\rho,
 \qquad \operatorname{ord}R_p\le p.
\]
The total width has been allocated once for each complete word, so no
fixed analytic buffer is repeatedly used.

The second coefficient hypothesis gives
\(\|\mathbf B_jf\|_{\rho'}\le K_1^{j+1}j!d^{-2j}\|f\|_\rho\).
Formal inverses exist and the factorization gives, in the indicated
order, \(E^{-1}=\mathsf S^{-1}\mathbf B\).  Estimate each
\(R_i\mathbf B_j\), \(i+j=p\), through the midpoint width.  Its
norm is at most
\[
 K_2^{p+2}i!j!(d/2)^{-i-2j}
 \le K_3^{p+2}i!j!d^{-2p}.
\]
The inequality \(\sum_{i+j=p}i!j!\le3p!\) now proves
\eqref{s4:inverse-width}.  Only two already controlled factors are
composed in this last step.  All constants are uniform on a common
complex parameter neighbourhood; Cauchy's formula on a smaller such
neighbourhood gives every fixed parameter derivative.
\end{proof}

We next verify the coefficient norms used in this lemma for the
geometric factors.  The analytic hypotheses are stated explicitly,
since pointwise estimates in the parameter do not provide a common
complex parameter domain.

\begin{hypothesis}[Kernel data for inverse normalization]
\label{s4:inverse-kernel}
The compact positive prequantum K\"ahler data and the volume density
have common analytic coordinate and frame complexifications on a
finite cover.  The Bergman kernel has, near the diagonal, an analytic
phase and amplitude expansion
\[
 \Pi_k(x,\bar y)\sim (k/2\pi)^m\mathcal E(x,\bar y)^k
             \sum_{a\ge0}k^{-a}\tau_a(x,\bar y),
 \qquad \|\tau_a\|\le AC^a a!,
\]
on one common complex neighbourhood.  The normalized diagonal phase
equals one; the real transverse phase of the squared kernel has
positive nondegenerate Hessian.  Contributions away from the diagonal
are \(O(k^{-\infty})\).  In a family, require the domains, coefficient
bounds, and Hessian lower bound uniformly on a common complex parameter
neighbourhood of the compact real parameter set under consideration.
\end{hypothesis}

These are analytic Bergman-kernel hypotheses, as in
\cite{Charles,Deleporte}.  For the following formal coefficient
arguments off-diagonal \(O(k^{-\infty})\) is sufficient; exponentially
small operator remainders require the stronger analytic realization
estimates used in the exact parallel-completion argument.

\begin{lemma}[Gaussian transfer to coordinate coefficient norms]
\label{s4:gaussian-transfer}
Let a local formal integral operator \(\mathsf C=\sum_{j\ge0}\h^j\mathsf C_j\)
be the stationary expansion of
\begin{equation}\label{s4:local-integral}
 (\pi\h)^{-N/2}\int
 e^{-\Phi(z,u)/\h}a(z,u;\h)f(z+u)\,du,
 \qquad a\sim\sum_{a\ge0}\h^aa_a.
\end{equation}
Assume that \(\Phi\) and \(a_a\) are holomorphic on a common
complex neighbourhood, that \(\Phi\) is real on the real integration
slice, that \(\Phi(z,0)=d_u\Phi(z,0)=0\), that its
real transverse Hessian is uniformly positive, and that
\(\|a_a\|\le AC^aa!\).  A cutoff equal to one near zero is
understood; omitted contributions are \(O(\h^\infty)\), and the
cutoff is supported in the positive-phase coordinate neighbourhood.
Assume \(\mathsf C_0\) is multiplication by a
nowhere-zero function.  After fixed domain shrinks,
\[
 \operatorname{ord}\mathsf C_j\le2j,
 \qquad \mathfrak n_\tau(\mathsf C_j)\le A_1C_1^j j!
\]
for every fixed \(\tau>0\).  If
\(\varrho=\mathsf C1\), the normalized transform
\(\mathbf B=M_{\varrho^{-1}}\mathsf C\) has leading coefficient
\(\id\) and satisfies the same type of estimates.
\end{lemma}
\begin{proof}
Taylor's formula writes
\(\Phi(z,u)=u^tH(z,u)u\) with \(H\) symmetric and holomorphic.
A constant linear change at each real base point, followed by a
uniform shrink, makes \(H=\id+K\), \(\|K\|<1/2\).  The
convergent matrix square root gives
\(v=H(z,u)^{1/2}u\), so \(\Phi=v^tv\).  Its derivative is
invertible at zero, and the holomorphic inverse function theorem
provides \(u=F(z,v)\) on fixed smaller domains.  A finite cover
makes the radii uniform.  Incorporating the Jacobian into the
amplitude gives coefficients \(A_a(z,v)\) with the same factorial
bound.

Choose a fixed \(v\)-polydisk of radius \(R>0\) on which
\(z+F(z,v)\) stays in the original input domain.  Put
\(b_a(z,v)=A_a(z,v)f(z+F(z,v))\).  The normalized Gaussian
moments, obtained by integration by parts, are
\[
 (\pi\h)^{-1/2}\int_{\mathbb R}e^{-v^2/\h}v^{2b}\,dv
 =\h^b\frac{(2b)!}{4^bb!},
 \qquad \int_{\mathbb R}e^{-v^2/\h}v^{2b+1}\,dv=0.
\]
Their products give the coefficient identity
\begin{equation}\label{s4:gaussian-coefficient}
 \mathsf C_jf(z)
 =\sum_{a+q=j}\sum_{|\beta|=q}
       \frac{\partial_v^{2\beta}b_a(z,0)}{4^q\beta!}.
\end{equation}
Taylor remainders and Gaussian scaling justify the identity at
each fixed order; the cutoff and tails change no coefficient.
Since
\[
 \frac{(2\beta)!}{4^q\beta!}
 =\prod_\nu\frac{(2\beta_\nu)!}{4^{\beta_\nu}\beta_\nu!}
 \le\prod_\nu\beta_\nu!\le q!,
\]
Cauchy's estimate, the exponential bound for the number of
multi-indices \(|\beta|=q\), and
\(\sum_{a+q=j}a!q!\le3j!\) give, across fixed domains,
\[
 \|\mathsf C_jf\|_{U'}\le K^{j+1}j!\|f\|_U.
\]
At most \(2q\le2j\) derivatives in
\eqref{s4:gaussian-coefficient} fall on \(f\), proving the order
bound.  To extract the normalized coordinate coefficient at
\(z_0\in U'\), test on \(f(z)=(z-z_0)^\alpha\).
At \(z_0\) precisely its \(\alpha\)-th normalized derivative is
one.  If \(D\ge1\) bounds the coordinate diameter, this yields
\[
 |c_{j,\alpha}(z_0)|\le K^{j+1}j!D^{|\alpha|}.
\]
Summing for \(|\alpha|\le2j\) with the fixed weight
\(\tau^{|\alpha|}\) costs only an exponential in \(j\).

Applying the action estimate to \(1\) gives factorial bounds for
the scalar series \(\varrho\).  Its leading coefficient is
invertible after a domain shrink.  Divide by that coefficient and
expand the scalar inverse as a formal geometric series.  At degree
\(p\), the ordered-composition estimate
\(\prod_iq_i!\le p!\), together with at most \(2^{p-1}\)
compositions, proves the factorial bound for \(\varrho^{-1}\).
In \(M_{\varrho^{-1}}\mathsf C\), multiplication is on the left,
so no derivative acts on the inverse coefficients.  The same factorial
convolution proves the assertion for \(\mathbf B\).
\end{proof}

\begin{proposition}[The coherent-symbol factorization]
\label{s4:coherent-factorization}
Assume Hypothesis~\ref{s4:inverse-kernel}.  Let \(\mathbf B\) be
the normalized covariant Berezin transform, and let
\(S_{r,f}^{[p]}\) be the normalized observable lift of
Theorem~\ref{thm:formal}.  Define the normalized coherent jets and
the formal map \(\mathsf S\) by
\begin{align}
 J_{r,k}(x)&=\Pi_k(x,\bar x)^{-1}
       \bigl(\nabla_x^r\Pi_k(x,\bar y)\bigr)_{y=x}
       \sim\sum_{s\ge0}k^{-s}J_{r,s}(x),\label{s4:coherent-jets}\\
 \mathsf S_q f&=\sum_{p+s=q}\sum_{r=0}^p
          \langle S_{r,f}^{[p]},J_{r,s}\rangle.
          \label{s4:coherent-symbol}
\end{align}
Then, coefficientwise,
\begin{equation}\label{s4:factorization}
 \mathbf B E=\mathsf S.
\end{equation}
On fixed smaller common coordinate domains,
\[
 \mathsf S_0=\mathbf B_0=\id,
 \quad \operatorname{ord}\mathsf S_q\le q,
 \quad \mathfrak n_\tau(\mathsf S_q)\le A_SC_S^qq!,
 \quad \operatorname{ord}\mathbf B_j\le2j,
 \quad \mathfrak n_\tau(\mathbf B_j)\le A_BC_B^jj!.
\]
All statements are uniform under the parameter hypotheses above.
\end{proposition}
\begin{proof}
In a holomorphic frame with metric \(e^{-\phi}\), write the
polarized phase as \(e^{\psi(x,\bar y)}\).  The Chern derivative
of this phase contains \(\partial_x\psi(x,\bar y)-\partial_x\phi(x,\bar x)\).
Every pure holomorphic derivative of this difference vanishes on
the diagonal, because \(\psi\) polarizes \(\phi\).  Hence all
positive-rank pure covariant derivatives of the phase section
\(\mathcal E(x,\bar y)^k\) vanish on the diagonal.  The tangent
connection terms involve lower such derivatives and vanish as well.
Thus in \eqref{s4:coherent-jets} the derivatives act on the amplitude
and no positive power of \(k\) appears.  To justify differentiation
to fixed rank \(r\), take the polarized kernel expansion to
arbitrarily high finite order first.  In a frame centred at the
evaluation point with \(\phi(0)=d\phi(0)=0\), the frame weights are
uniformly bounded above and below on balls of radius \(k^{-1/2}\).
Cauchy's estimate on those balls for the holomorphic remainder in
the output variable costs at most \(C_r k^{r/2}\) for the rank-\(r\)
jet.  Taking sufficiently many terms absorbs this fixed loss.
The scalar inversion argument in Lemma~\ref{s4:gaussian-transfer}
and Cauchy estimates for the amplitude give, on a common smaller
domain,
\begin{equation}\label{s4:coherent-bound}
 \|J_{r,s}\|\le C_J^{r+s+1}r!s!,
 \qquad J_{0,0}=1.
\end{equation}

Choose the base rank weight in Lemma~\ref{lem:tameproved} larger
than \(2C_J\).  Applying its estimate to \(T_0^pf\), dividing
one fixed width loss into \(p\) equal pieces, gives
\[
 \|S_f^{[p]}\|_{\mathcal B}\le K^{p+1}p!\|f\|_U,
 \qquad
 \|S_{r,f}^{[p]}\|\le
       \frac{K^{p+1}p!}{r!t^r}\|f\|_U.
\]
Combining this with \eqref{s4:coherent-bound} bounds the rank sum
in \eqref{s4:coherent-symbol} by a geometric series.  Summing over
\(p+s=q\) yields
\(\|\mathsf S_qf\|_{U'}\le K_1^{q+1}q!\|f\|_U\).
Each recursion step differentiates \(f\) at most once, and the
coherent contraction introduces no derivative of \(f\); therefore
\(\operatorname{ord}\mathsf S_q\le q\).  The polynomial probes
used in Lemma~\ref{s4:gaussian-transfer} convert this fixed-domain
action bound into the asserted coordinate coefficient bound.

For the other factor, take the rescaled diagonal kernel of
\(\Pi_k f\Pi_k\) before dividing by the diagonal of \(\Pi_k\).
In complexified real coordinates \(w=z+u\) it has the form
\eqref{s4:local-integral}, with \(N=2m\).  Its phase is the
positive transverse phase of the squared Bergman kernel and its
amplitude is a product of two analytic kernel amplitudes and the
analytic volume density.  The factorial amplitude bound follows
from \(\sum_{a+b=j}a!b!\le3j!\).  Lemma~\ref{s4:gaussian-transfer}
applies.  Reproduction \(\Pi_k^2=\Pi_k\) identifies
\(\mathsf C1=\varrho\) with the rescaled diagonal Bergman
amplitude, so \(\mathbf B=M_{\varrho^{-1}}\mathsf C\) is
precisely the normalized covariant transform.

It remains to compare the two diagonals in \eqref{s4:factorization}.
Fix the desired degree \(q\ge0\), choose \(N\ge 2q+1\), and set
\[
 P=\Pi_k,\qquad
 A_{N,k}={\mathcal D}_k\!\left(\sum_{p=0}^{N}k^{-p}S_f^{[p]}\right).
\]
We first take \(f\) globally smooth.  At \(x\in M\), choose a unit
vector \(e_x\in \mathcal{L}_x^k\), write \(B_k(x)=\Pi_k(x,\bar x)\) as a
scalar, and define
\[
 s_x=\frac{\Pi_k(\,\cdot\,,\bar x)e_x}{\sqrt{B_k(x)}},
 \qquad v=(1-P)A_{N,k}s_x .
\]
Here \(B_k(x)\asymp k^m\) uniformly for large \(k\) by the positive
line Bergman expansion, and reproduction gives \(\|s_x\|_2=1\).
By \eqref{eq:residual} and the commutation formula on holomorphic
sections,
\[
 \dbar v=k^{-N}{\mathcal D}_k(KS_f^{[N]})s_x .
\]
Every tensor on the right has rank at most \(N\), since \(K\) does
not increase rank and we are using the observable recursion.

For fixed \(r\), a holomorphic section \(s\) satisfies
\[
 \|\nabla^r s\|_2\le C_r k^{r/2}\|s\|_2,\qquad
 \|\nabla^r s\|_\infty\le C_r k^{(m+r)/2}\|s\|_2 .
\]
To see this, centre coordinates at a point \(y\) and choose a
holomorphic frame of \(\mathcal{L}\) with weight \(\phi\) satisfying
\(\phi(0)=0\), \(d\phi(0)=0\).  Multiplication of the frame by
the exponential of an affine holomorphic function effects this
normalization.  On a fixed ball in the variables \(u=\sqrt{k}\,z\),
the weights \(k\phi(u/\sqrt{k})\) and all their fixed-order
derivatives are bounded.  Thus the rescaled metrics are uniformly
equivalent to the Euclidean ones in the frame, and the coefficients
of the rescaled covariant derivatives of each fixed order are
bounded.  The local holomorphic \(L^2\) Cauchy estimate and rescaling
give, for a fixed \(b>0\),
\[
 |\nabla^rs(y)|^2
 \le C_r k^{m+r}\int_{B(y,b/\sqrt{k})}|s(z)|^2\,d\mu(z).
\]
The constants are uniform by compactness.  The pointwise estimate
follows at once.  Integration in \(y\) and the volume bound
\(\operatorname{vol}B(z,b/\sqrt{k})\le Ck^{-m}\) give the
\(L^2\) estimate.

Consequently
\[
 \|\dbar v\|_2\le C_N k^{-N/2},\qquad
 \|\dbar v\|_\infty\le C_N k^{(m-N)/2}.
\]
The constants may depend on \(f\) and \(N\), uniformly in \(x\).
Since \(v\perp\ker\dbar\), the spectral gap of
Lemma~\ref{lem:gapform} at the fixed polarization yields
\(\|v\|_2\le C_N k^{-(N+1)/2}\).  To pass to the diagonal, we use
the interior estimate
\[
 |v(x)|\le C\bigl(k^{m/2}\|v\|_2+
                         k^{-1/2}\|\dbar v\|_\infty\bigr).
\]
Indeed, in the same rescaled holomorphic frame centred at \(x\),
let \(w\) be the coefficient of \(v\).  On the unit ball choose
a smooth cutoff \(\chi\) supported in its interior and equal to one
near zero.  Apply the Euclidean fundamental solution of the scalar
operator \(\dbar^*\dbar\) to \(\dbar^*\dbar(\chi w)\) at zero,
integrating the adjoint derivative onto the kernel.  Its derivative
is \(O(|u|^{1-2m})\), locally integrable in real dimension \(2m\).
The term \(\chi\dbar w\) is therefore bounded in this integral by
\(C\|\dbar w\|_\infty\), and the term \(w\dbar\chi\) by \(C\|w\|_2\)
since its support avoids zero.  Rescaling the volume and the first
derivative gives the displayed estimate.

The normalized diagonals of \(A_{N,k}P\) and \(P A_{N,k}P\), applied
to \(e_x\), differ by \(v(x)/\sqrt{B_k(x)}\).  We have proved
\[
 \frac{|v(x)|}{\sqrt{B_k(x)}}\le C_N k^{-(N+1)/2}
                         =O_N(k^{-q-1}).
\]
Before compression, the normalized diagonal has coefficients
\(\mathsf S_p f\) through degree \(q\) by
\eqref{s4:coherent-jets}--\eqref{s4:coherent-symbol}.  Indeed, for
the finitely many ranks involved the diagonal jets start at degree
zero.  After compression, Lemma~\ref{lem:ibp} gives the exact identity
\[
 P A_{N,k}P\big|_{\Hcal^{(k)}_\sigma}
   =T^{(k)}_{\sum_{p=0}^{N}k^{-p}E_p f},
       \qquad E_p f=\mathcal P S_f^{[p]}.
\]
Its normalized diagonal has the coefficients of \(\mathbf B E f\)
through degree \(q\) by the forward Berezin expansion.  Only finite
Taylor expansions of the smooth input are needed for this comparison
at fixed order.  Since \(q\) was arbitrary, the two expansions agree
coefficientwise.  Each prescribed finite jet can be realized by a
smooth function using a cutoff, so the identities hold as equalities
of local differential operators.  They hold also for local analytic inputs
and extend to the common complex domains by analytic continuation.
This proves \eqref{s4:factorization} without a numerical sum of the
ambient series or an estimate uniform in \(N\).
\end{proof}

\begin{theorem}[Gevrey-one normalization of prescribed symbols]
\label{s4:inverse-normalization}
Under Hypothesis~\ref{s4:inverse-kernel}, the geometric transform
\(E\) satisfies \eqref{s4:inverse-width} on smaller common analytic
domains.  If a prescribed complete curve symbol
\(c_\gamma=\sum_{j\ge0}\h^jc_{\gamma,j}\) satisfies
\(\|c_{\gamma,j}\|_\rho\le A_\gamma C_\gamma^jj!\), then
\[
 a_\gamma=E^{-1}c_\gamma
 \quad\hbox{satisfies}\quad
 \|[\h^p]a_\gamma\|_{\rho'}\le A'_{\gamma}(C'_{\gamma})^pp!.
\]
Its normalized formal observable lift has complete projected symbol
\(c_\gamma\) and the mixed bounds of
Theorem~\ref{thm:curvedGevrey}.  The analogous statement for a
connection with analytic source is obtained with
\(a=E^{-1}(b-b^\eta)\).  Every fixed parameter derivative is
allowed under uniform complex-parameter hypotheses.
\end{theorem}
\begin{proof}
Proposition~\ref{s4:coherent-factorization} verifies the hypotheses
of Lemma~\ref{s4:asymmetric-inverse}, proving
\eqref{s4:inverse-width}.  At degree \(p\), the inverse-normalized
target is
\[
 [\h^p]E^{-1}c_\gamma
 =\sum_{i+j=p}([\h^i]E^{-1})c_{\gamma,j}.
\]
Fix the width loss once.  The \((i,j)\)-term is bounded by
\(K^{i+1}i!d^{-2i}A_\gamma C_\gamma^jj!\), and the factorial
convolution proves the claimed bound.  Reserve a further fixed
width loss for Theorem~\ref{thm:curvedGevrey}.  The formal identity
\(Ea_\gamma=c_\gamma\) gives the projected symbol.  For a
connection, that same theorem applied to the zero-scalar source
solution makes \(b^\eta\) Gevrey-one, and
Proposition~\ref{prop:prescribedprojected} gives the asserted
normalization.  Parameter Cauchy estimates prove the final assertion.
\end{proof}

This theorem concerns formal coefficients and their analytic bounds.
It does not assert convergence of the ambient differential series.
Actual compact quantum operators with the prescribed symbol are
supplied by optimal Toeplitz truncation.

\subsection{Prescribed holonomy symbols and their realizations}
The scalar component of a normalized tuple should be distinguished
from its projected Toeplitz symbol.  This distinction permits one to
prescribe the full symbol of a curve operator, including the ordinary
Toeplitz choice.

\begin{corollary}[Inverse normalization of a curve symbol]
\label{s4:curve-inverse-target}
In the compact setting of Theorem~\ref{s4:curve-analytic}, let
\[
 c_{\gamma,\tau}(\h)=\sum_{p\ge0}\h^p c_{\gamma,\tau,p},
 \qquad c_{\gamma,\tau,0}=f_{\gamma,\tau},
\]
be a prescribed formal scalar symbol.  There is exactly one normalized
formal observable tuple whose projection is \(c_{\gamma,\tau}\): its
scalar component is
\begin{equation}\label{s4:curve-inverse-input}
 a_{\gamma,\tau}=E^{-1}c_{\gamma,\tau}.
\end{equation}
Assume in addition the hypotheses of
Theorem~\ref{s4:inverse-normalization} which give a Gevrey-one inverse
between fixed analytic widths, and suppose
\(\|c_{\gamma,\tau,p}\|_\rho\le C_0A_0^pp!\).
Then \(a_{\gamma,\tau}\) is Gevrey-one on a common smaller
neighbourhood, its normalized tuple satisfies the mixed estimates
\eqref{eq:curvedmixed}, and the target symbol has the global realization
\begin{equation}\label{s4:curve-target-operator}
 Q^{c,\epsilon}_{\gamma,\tau,k}
      =T^{(k)}_{\sum_{p<\lfloor\epsilon k\rfloor}
                           k^{-p}c_{\gamma,\tau,p}}
\end{equation}
with factorial remainders and exponential independence of the allowed
cutoff.  In particular, the target \(c_{\gamma,\tau}=f_{\gamma,\tau}\)
has scalar input
\[
 a_{\gamma,\tau}=E^{-1}f_{\gamma,\tau}
       =f_{\gamma,\tau}-\tfrac\h2\Delta f_{\gamma,\tau}
          +O(\h^2),
\]
and its projected quantization can be chosen to be exactly
\(T^{(k)}_{f_{\gamma,\tau}}\).
\end{corollary}
\begin{proof}
The observable recursion is linear in its scalar input, so its
projection is \(Ea\).  Because \(E=\id+O(\h)\), its formal inverse
exists uniquely and has differential coefficients of finite order.
Thus \(Ea=c\) has exactly the solution \eqref{s4:curve-inverse-input};
uniqueness of the normalized tuple then follows from
Theorem~\ref{thm:formal}.

For completeness, write \(E^{-1}=\sum_{j\ge0}\h^jF_j\), with
\(F_0=\id\).  The fixed-width estimate supplied by
Theorem~\ref{s4:inverse-normalization} has the form
\[
 \|F_j u\|_{\rho'}
   \le K^{j+1}j!(\rho-\rho')^{-2j}\|u\|_\rho.
\]
For the fixed positive loss \(d=\rho-\rho'\), coefficientwise
composition gives \(a_p=\sum_{j=0}^pF_jc_{p-j}\).  Set
\(A_1=\max(A_0,Kd^{-2},1)\).  Then
\[
 \|a_p\|_{\rho'}
 \le C_0K A_1^p p!\sum_{j=0}^p\binom pj^{-1}
 \le 3C_0K A_1^p p!.
\]
For \(p\ge2\) each interior binomial coefficient is at least \(p\),
which proves the last inequality; \(p=0,1\) are immediate.
Every summand uses the same two widths, so no successive loss is
accumulated.  Theorem~\ref{thm:curvedGevrey}, on a further smaller
neighbourhood, gives the mixed estimate for the lift.  The tail proof
of Theorem~\ref{s4:curve-analytic} applies directly to the prescribed
coefficients \(c_p\), giving \eqref{s4:curve-target-operator} and
its remainders.  For the constant formal target \(c=f\), every
truncation containing its zeroth coefficient equals \(f\), so the
operator is exactly \(T_f^{(k)}\).
\end{proof}

The last assertion constructs a formal ambient representative and an
actual projected operator.  It does not assert numerical convergence
of the ambient differential series, or directional Borel summability
of its scalar input.  In fact, the target operator
\eqref{s4:curve-target-operator} is defined whenever its scalar target
has the stated Gevrey bounds; the additional inverse estimate controls
the normalized ambient representative of that target.

\subsection{An exactly parallel completion of the corrected quantization}
\label{s4p:exact-subsection}
The formal correction above can be realized by an exactly parallel
operator family using the actual Hitchin connection.  For complete
asymptotic expansions this requires only estimates at each finite
order, rather than Gevrey bounds for all transported coefficients.
The construction fixes the operator at the base point and transports
it; it is consequently a new completion of the corrected formal
quantization.

\begin{theorem}[Exact parallel completion and its complete symbol]
\label{s4p:exact-completion}
Let \(M\) be compact, and let \(\mathcal H_k\to\mathcal U\) be the
quantum bundles over a contractible parameter neighbourhood.  Suppose
\(\widehat\nabla^{(k)}\) are actual projectively flat connections.
Assume their induced endomorphism connections have the complete
Toeplitz expansions of Proposition~\ref{prop:induced}, with
\(A_0=0\), uniformly on compact parameter sets and for the symbol
derivatives used in those expansions, and with remainders controlled
under the two successive parameter derivatives required there.
Write \(D\) for the resulting flat formal connection.

Let \(\mathcal T^{(k)}_{\sigma,\tau}\) denote parallel transport
for the induced endomorphism connection.  On each compact family of
paths in use, assume
\begin{equation}\label{s4p:eq-ad-bound}
 \|\mathcal T^{(k)}_{\gamma(t),\gamma(s)}\|_{\End\to\End}
       \le C_K,\qquad 0\le s\le t\le1,
\end{equation}
uniformly for large \(k\), with operator norms supplied by the quantum
metrics.  For each observable \(f\), choose a base-point operator
\(A_{0,k}(f)\) with complete Toeplitz symbol
\(c_{0,f}(\h)=\sum_{n\ge0}\h^n c_{0,f,n}\), whose leading term
is \(f\).  Define
\begin{equation}\label{s4p:eq-exact-completion}
 \mathcal Q^{\parallel}_{\sigma,k}(f)
       =\mathcal T^{(k)}_{\sigma,\sigma_0} A_{0,k}(f).
\end{equation}
Then this is an exactly parallel family, independent of the chosen
path in \(\mathcal U\), and its complete symbol is
\begin{equation}\label{s4p:eq-exact-symbol}
 c_{\sigma,f}(\h)=U_{\sigma,\sigma_0}c_{0,f}(\h).
\end{equation}
Precisely, for every fixed \(N\), uniformly on compact parameter
sets covered by the path family,
\begin{equation}\label{s4p:eq-exact-asymptotic}
 \left\|\mathcal Q^{\parallel}_{\sigma,k}(f)
          -\sum_{n<N}k^{-n}T^{(k)}_{c_{\sigma,f,n}}\right\|
        =O_N(k^{-N}).
\end{equation}
No factorial growth estimate in \(N\) is required for this conclusion.
The construction is linear and unital whenever the chosen base-point
assignment is linear and unital.
\end{theorem}
\begin{proof}
Projective flatness makes the induced endomorphism connection flat,
since its curvature acts by commutator with the scalar quantum
curvature.  Its transport on a contractible base is therefore path
independent.  If \(P^{(k)}_{\sigma,\sigma_0}\) is quantum parallel
transport along a path, then
\[
 \mathcal T^{(k)}_{\sigma,\sigma_0} A
   =P^{(k)}_{\sigma,\sigma_0} A
                (P^{(k)}_{\sigma,\sigma_0})^{-1}.
\]
Scalar ambiguity in \(P\) cancels in this expression.  This proves
exact parallelism in every parameter direction and path independence
of \eqref{s4p:eq-exact-completion}.  It also proves the assertions
about linearity and the identity operator.

Let \(c_\sigma=U_{\sigma,\sigma_0}c_0\) be the formal horizontal
symbol, and fix \(N\).  Define the finite approximation
\[
 B^{(N)}_{\sigma,k}=\sum_{n=0}^{N-1}k^{-n}
                                     T^{(k)}_{c_{\sigma,n}}.
\]
For the summand with index \(n\), apply the induced expansion
through order \(N-n\).  After multiplication by \(k^{-n}\), its
remainder is \(O_N(k^{-N})\).  The coefficient of degree
\(q<N\) in \(\widehat\nabla^e_V B^{(N)}\) is
\[
 V[c_{\sigma,q}]+\sum_{p=1}^q A_p(V)c_{\sigma,q-p}=0.
\]
There are only finitely many summands, so the controlled induced
expansions give the finite-order defect estimate
\begin{equation}\label{s4p:eq-finite-defect}
 \widehat\nabla^e_V B^{(N)}_{\sigma,k}=O_N(k^{-N})
\end{equation}
uniformly for bounded parameter directions.  This argument uses only
the first \(N\) symbol coefficients and their required derivatives.

Choose a path \(\gamma\) from \(\sigma_0\) to \(\sigma\), from
a family of bounded lengths in the compact parameter set in use.
Variation of constants gives
\begin{align*}
 \mathcal Q^{\parallel}_{\sigma,k}-B^{(N)}_{\sigma,k}
 &=\mathcal T^{(k)}_{\sigma,\sigma_0}
          \bigl(A_{0,k}-B^{(N)}_{\sigma_0,k}\bigr)\\
 &\quad-\int_0^1\mathcal T^{(k)}_{\sigma,\gamma(t)}
       \bigl(\widehat\nabla^e_{\dot\gamma(t)}
                     B^{(N)}_{\gamma(t),k}\bigr)\,dt.
\end{align*}
The initial-symbol hypothesis bounds the first difference by
\(O_N(k^{-N})\); \eqref{s4p:eq-finite-defect} bounds the integrand
by the same order times the path speed.  The uniform transport
bound and bounded path lengths prove
\eqref{s4p:eq-exact-asymptotic}.  Coefficient uniqueness from the
Toeplitz norm limit identifies the complete symbol uniquely as
\eqref{s4p:eq-exact-symbol}.
\end{proof}

The uniform bound \eqref{s4p:eq-ad-bound} holds for the classical
compact rigid Hitchin connection by Proposition~\ref{s4p:rigid-bound}.
More generally, it suffices that the correction to the metric Berry
connection be uniformly bounded on the paths in use: parallel
transport and its inverse then satisfy Gronwall bounds independent
of \(k\).  The usual rigid Hitchin expansion is the one recalled
before Proposition~\ref{prop:induced}; that proposition identifies
its induced formal connection.  Under the explicit analytic kernel
assumptions, Theorem~\ref{s4:thm-induced} proves the required expansion
with factorial remainders.  For the projectively flat parabolic connections of
\cite{BMWParabolic,BMWGeometrization}, exact endomorphism transport
likewise gives a parallel family from a chosen initial operator.
The complete-symbol conclusion of the theorem also requires the
induced calculus and uniform transport bound for that particular
connection; these estimates must be verified in the parabolic model.

\begin{corollary}[Exactly parallel compact holonomy operators]
\label{s4p:parallel-holonomy}
For the smooth compact coprime fixed-determinant moduli spaces of
Subsection~\ref{subsec:moduli}, use their projectively flat rigid
Hitchin connection.  Its smooth induced Toeplitz calculus is the one
of \cite{Andersen,AG}, recalled in Proposition~\ref{prop:induced},
and Proposition~\ref{s4p:rigid-bound} verifies the transport bound.
Thus Theorem~\ref{s4p:exact-completion} applies.  More generally,
in any compact moduli setting satisfying that theorem,
take \(f=f_{\gamma,\tau}\).  The ordinary Toeplitz seed
\(A_{0,k}(f)=T^{(k)}_{\sigma_0,f}\) gives an exactly parallel
holonomy quantization with principal symbol \(f\) and complete
symbol \(U_{\sigma,\sigma_0}f\).

Alternatively, under the compact analytic hypotheses of
Theorem~\ref{s4:curve-analytic}, choose the base-point normalized
seed \(A_{0,k}(f)=Q^\epsilon_{\sigma_0,f,k}\).  The resulting exact
family has complete symbol
\(U_{\sigma,\sigma_0}E_{\sigma_0}f\), and hence is an actual
completion of the formally corrected quantization with scalar input
\(R_\sigma f\) from Theorem~\ref{s4p:formal-correction}.
Allowed changes of the base-point truncation change this exact
parallel family by \(O(e^{-ck})\), uniformly on the parameter sets
in the theorem.
\end{corollary}
\begin{proof}
The ordinary Toeplitz seed has complete symbol \(f\), with all
higher coefficients zero.  The normalized seed has complete symbol
\(E_{\sigma_0}f\) by Theorem~\ref{s4:curve-analytic}.  Apply
Theorem~\ref{s4p:exact-completion} in each case.  Since
\(U=\id+O(\h)\), both leading symbols are the fixed holonomy
function.  For the second seed,
\(U E_{\sigma_0}f=E_\sigma R_\sigma f\) by
\eqref{s4p:eq-R}.  Two allowed truncations differ exponentially at
\(\sigma_0\); applying the uniformly bounded endomorphism transport
preserves that estimate throughout the parameter set.
\end{proof}

The operator \(\mathcal Q^{\parallel}_{\sigma,k}(f)\) is exactly
parallel by construction.  It is not asserted to equal the original
pointwise operator \(Q^\epsilon_{\sigma,f,k}\), whose scalar input
was \(f\) rather than \(R_\sigma f\).  The finite-order argument already proves the complete expansion
\eqref{s4p:eq-exact-asymptotic}.  In the compact rigid case,
Corollary~\ref{s4:rigid-tame} and Theorem~\ref{s4:gevrey-transport}
give the stronger Gevrey bounds under the stated analytic kernel
hypotheses.  Theorem~\ref{s4p:exponential-repair} then proves that
an optimal truncation of the corrected symbol differs exponentially
little from its exact completion with the same initial operator.

\subsection{An exponentially small correction to exact parallelism}
\label{s4p:repair-subsection}
\begin{theorem}[Exponentially small repair to exact Hitchin parallelism]
\label{s4p:exponential-repair}
Let the compact rigid Hitchin family be projectively flat and satisfy
Hypothesis~\ref{s4:hyp-kernels}, with analytic geometric data on the
common spatial and complex parameter domains in use.  Let
\(c_{0,f}\) be a Gevrey-one analytic initial symbol with leading
term \(f\), and put
\[
 c_{\sigma,f}=U_{\sigma,\sigma_0}c_{0,f}.
\]
Then on a sufficiently small contractible parameter neighbourhood
this symbol has common-domain Gevrey-one bounds.  For a sufficiently small fixed
\(\epsilon>0\), let \(n_k=\lfloor\epsilon k\rfloor\) and define
\begin{equation}\label{s4p:eq-corrected-truncation}
 Q^{\mathrm{app}}_{\sigma,k}(f)
   =T^{(k)}_{\sum_{j<n_k}k^{-j}c_{\sigma,f,j}}.
\end{equation}
Its parallel defect and its difference from the exact completion
\[
 Q^{\parallel}_{\sigma,k}(f)
   =\mathcal T^{(k)}_{\sigma,\sigma_0}
                      Q^{\mathrm{app}}_{\sigma_0,k}(f)
\]
satisfy, uniformly on smaller compact parameter sets,
\begin{equation}\label{s4p:eq-exponential-parallel}
 \widehat\nabla^e Q^{\mathrm{app}}_{\sigma,k}(f)=O(e^{-ck}),
 \qquad
 Q^{\parallel}_{\sigma,k}(f)-Q^{\mathrm{app}}_{\sigma,k}(f)
        =O(e^{-c'k}),
 \qquad \widehat\nabla^e Q^{\parallel}_{\sigma,k}(f)=0.
\end{equation}
The exact family is independent of the parameter path, with its
specified initial operator.  Taking \(c_{0,f}=E_{\sigma_0}f\)
realizes the correction \(R_\sigma\) of
Theorem~\ref{s4p:formal-correction}; taking \(c_{0,f}=f\) realizes
the ordinary Toeplitz initial normalization.  Under the inverse
hypotheses of Theorem~\ref{s4:inverse-normalization}, the normalized
scalar input \(E_\sigma^{-1}c_{\sigma,f}\) is also Gevrey-one and
its formal ambient lift satisfies the mixed estimates.
\end{theorem}
\begin{proof}
Corollary~\ref{s4:rigid-tame} verifies
\eqref{s4:transport-tame}.  Theorem~\ref{s4:gevrey-transport}
therefore gives, on a common domain containing a further analytic
buffer,
\(\|c_{\sigma,f,j}\|_\rho\le C_0K^jj!\).
The bounds are uniform also in complexified parameters on a smaller
neighbourhood.  In particular the parameter derivatives below exist
on a common domain.

We record the uniformity in the input function in the analytic
induced calculus.  The kernel composition and inverse-symbol
arguments of Theorem~\ref{s4:thm-induced} are linear in that
function; Cauchy bounds on a fixed input buffer bound each amplitude
and its remainders by its analytic norm.  Thus, on fixed nested
domains and for \(1\le P\le\epsilon_0k\), they give
\begin{equation}\label{s4p:eq-uniform-induced-remainder}
 \left\|\widehat\nabla^e_VT^{(k)}_g-T^{(k)}_{V[g]}
       -\sum_{p=1}^{P-1}k^{-p}T^{(k)}_{A_p(V)g}\right\|
 \le C_1 C_2^P P!k^{-P}\|g\|_\rho
\end{equation}
for bounded \(V\).  Indeed, after subtracting \(T^{(k)}_{V[g]}\)
the expression is tensorial in \(V\) and depends only on the value of
\(g\) at the given parameter.  Apply the analytic estimate to a
local analytic frame of parameter directions with \(g\) held fixed,
then take bounded linear combinations.  A finite cover and the common
domains in Hypothesis~\ref{s4:hyp-kernels} give the uniform bound,
including along smooth paths with bounded velocities.

For a finite cutoff \(N\le\epsilon_0k\), apply
\eqref{s4p:eq-uniform-induced-remainder} to the summand
\(k^{-j}T_{c_j}^{(k)}\) with \(P=N-j\), for each \(j<N\).
Every coefficient below degree \(N\) cancels because
\(Dc_f=0\).  The sum of the remainders is bounded by
\[
 C_0C_1k^{-N}\sum_{j=0}^{N-1}
            C_2^{N-j}(N-j)!K^jj!
       \le C_3 L^N N!k^{-N},\qquad L=\max(C_2,K,1).
\]
Choose \(\epsilon\) so that \(L\epsilon<1/2\), in addition to
the preceding cutoff restrictions.  At \(N=n_k\), the elementary
bound \(N!\le N^N\) makes this estimate exponentially small.
This proves the defect assertion.

Proposition~\ref{s4p:rigid-bound} supplies a uniform bound for
\(\mathcal T^{(k)}\) along the paths under consideration.  For
any such path \(\gamma\) from \(\sigma_0\) to \(\sigma\),
variation of constants gives the exact repair formula
\begin{equation}\label{s4p:eq-exact-defect-repair}
 Q^{\parallel}_{\sigma,k}-Q^{\mathrm{app}}_{\sigma,k}
 =-\int_0^1\mathcal T^{(k)}_{\sigma,\gamma(t)}
   \bigl(\widehat\nabla^e_{\dot\gamma(t)}
              Q^{\mathrm{app}}_{\gamma(t),k}\bigr)\,dt.
\end{equation}
The transport bound and bounded path lengths prove the second
estimate in \eqref{s4p:eq-exponential-parallel}.  Exact parallelism
and path independence follow from Theorem~\ref{s4p:exact-completion}.
Finally, Theorem~\ref{s4:inverse-normalization} applies to the
transported Gevrey-one symbol and gives the assertion about its
normalized formal lift.
\end{proof}

This theorem supplies an actual parallel completion, with an
exponentially small change to the optimally truncated corrected
quantization.  It does not claim that the finite truncation itself
has zero defect, or that the raw ambient differential series
converges.  The initial operator is part of the construction.
On the full Teichm\"uller space the exact completion extends by
flat endomorphism transport; the displayed analytic constants are
local or uniform on the compact parameter sets to which their
common-domain hypotheses apply.

\subsection{The simultaneous parallelism and equivariance equation}
\label{s4v3:simultaneous-correction}
The dependence on the Teichm\"uller parameter can be corrected while
keeping the Hitchin connection fixed.  The correction must solve a
differential equation and a mapping-class equation simultaneously.
The following result states both equations without introducing an
external operator model.  Let $\mathcal F\subset C^\infty(M;\Cbb)$
be a $\Gamma$-stable vector space of observables, with action
$\alpha_g$, and retain the invariant flat endomorphism connection
and its transport $\mathcal T^{(k)}_{\sigma,\tau}$ from
Proposition~\ref{s4v16:parallel-naturality}.  We work over the full
contractible parameter domain on which these data are defined.

Throughout these equivariance statements, $\Gamma$ denotes the group
acting on the quantum family, as in the
\hyperref[sec:central-twists]{discussion of central twists}.
For the fixed-determinant extension and $h\in H$ the base is fixed,
so $\mathcal R_k(h)=\operatorname{Ad}_{\rho_h(o)}$ in
\eqref{s4v3:eq-return}.  This action can be nontrivial.  To formulate
the equations for the quotient group, restrict to $H$-invariant
functions and $H$-fixed endomorphisms, with the corresponding spaces
of maps between them.  Naturality of the symbol maps and invariance
of transport preserve these subspaces, and normality of $H$ makes
the restricted actions independent of the chosen lifts.

\begin{theorem}[Geometric correction and the return representation]
\label{s4v3:exact-intertwining}
Fix a parameter $o$ for writing the formulae and define
\begin{equation}\label{s4v3:eq-return}
 \mathcal R_k(g)
   =\mathcal T^{(k)}_{o,go}\operatorname{Ad}_{\rho_g(o)}
       \quad\hbox{on }\End(\mathcal H_{o,k}).
\end{equation}
Then $\mathcal R_k$ is an honest representation of $\Gamma$, even
when the quantum lifts are projective.  Exactly parallel, linear,
mapping-class-equivariant assignments
$\mathcal A_{\sigma,k}:\mathcal F\to\End(\mathcal H_{\sigma,k})$
are in bijection with linear maps $a_k$ satisfying
\begin{equation}\label{s4v3:eq-seed-intertwiner}
 \mathcal R_k(g)a_k(f)=a_k(\alpha_g f),
 \qquad
 \mathcal A_{\sigma,k}(f)
          =\mathcal T^{(k)}_{\sigma,o}a_k(f).
\end{equation}
In particular, let $\mathcal Q_{\sigma,k}$ be a natural pointwise
quantization.  Every correction
$B_{\sigma,k}$ for which
$\mathcal A_{\sigma,k}=\mathcal Q_{\sigma,k}+B_{\sigma,k}$ is
exactly parallel has the form
\begin{equation}\label{s4v3:eq-sigma-correction}
 B_{\sigma,k}(f)
   =\mathcal T^{(k)}_{\sigma,o}\bigl(\mathcal Q_{o,k}(f)+b_k(f)\bigr)
                          -\mathcal Q_{\sigma,k}(f).
\end{equation}
This correction is equivariant if and only if
\begin{equation}\label{s4v3:eq-correction-intertwiner}
 \mathcal R_k(g)b_k-b_k\alpha_g
                  =\mathcal Q_{o,k}\alpha_g-\mathcal R_k(g)\mathcal Q_{o,k}
                         \qquad(g\in\Gamma).
\end{equation}
It satisfies the differential equation
$\widehat\nabla^{e,k}B=-\widehat\nabla^{e,k}\mathcal Q$ exactly.
If $1\in\mathcal F$, unitality is equivalent to $a_k(1)=\id$.
\end{theorem}
\begin{proof}
Invariance of transport gives
\[
 \operatorname{Ad}_{\rho_g(o)}\mathcal T^{(k)}_{o,ho}
   =\mathcal T^{(k)}_{go,gho}
                         \operatorname{Ad}_{\rho_g(ho)}.
\]
Combining this with the transport composition law and the projective
composition law for $\rho$ proves
$\mathcal R_k(g)\mathcal R_k(h)=\mathcal R_k(gh)$; conjugation
removes the scalar multiplier.  Flatness and simple connectedness
identify any horizontal section uniquely with its value at $o$.
Thus it is of the form in \eqref{s4v3:eq-seed-intertwiner}.
Transport invariance gives
\[
 \operatorname{Ad}_{\rho_g(\sigma)}
              \mathcal T^{(k)}_{\sigma,o}a_k(f)
    =\mathcal T^{(k)}_{g\sigma,go}
                   \operatorname{Ad}_{\rho_g(o)}a_k(f).
\]
Compare this with
$\mathcal T^{(k)}_{g\sigma,o}a_k(\alpha_g f)$ and transport
back to $o$.  The equality of the two expressions is precisely the
intertwining equation.  Taking $a_k=\mathcal Q_{o,k}+b_k$ proves the correction
formula and its equivariance condition.  Covariant differentiation
of that formula proves the displayed differential equation.
The identity operator is horizontal, proving the unital assertion.
\end{proof}

Although \eqref{s4v3:eq-sigma-correction} depends on $\sigma$, its
remaining freedom is the initial map $b_k$.  Indeed, the difference
of two exactly parallel corrections is itself horizontal.  A
parameter-dependent change therefore does not bypass the return
representation.  Changing the coordinate point from $o$ to $o'$
replaces $a_k$ by $\mathcal T^{(k)}_{o',o}a_k$ and conjugates all
return maps by that same transport.  The existence problem is
independent of this coordinate choice; a specified solution need not
be canonical.

\begin{proposition}[The filtered equivariance obstruction]
\label{s4v3:filtered-obstruction}
Let $\mathcal V$ be a vector space of levelwise maps
$q=(\mathcal Q_{o,k}:\mathcal F\to\End(\mathcal H_{o,k}))_k$, stable under
\[
 (g\cdot q)_k=\mathcal R_k(g)\mathcal Q_{o,k}\alpha_g^{-1}.
\]
Let $\mathcal N\subset\mathcal V$ be a stable subspace of allowed
corrections.  If
\begin{equation}\label{s4v3:eq-defect-cocycle}
 z_g=g\cdot q-q\in\mathcal N\qquad(g\in\Gamma),
\end{equation}
then $z_{gh}=z_g+g\cdot z_h$.  There is an exactly equivariant
seed $a=q+b$ with $b\in\mathcal N$ if and only if
\[
 [z]=0\quad\hbox{in }H^1(\Gamma,\mathcal N).
\]
When nonempty, the set of such seeds is affine over
$\mathcal N^\Gamma$.  If $\mathcal Q_{o,k}(1)=\id$ at every level, the same assertion holds with
unitality imposed by requiring every allowed correction to vanish on $1$.
\end{proposition}
\begin{proof}
The representation law gives
$gh\cdot q-q=(g\cdot q-q)+g\cdot(h\cdot q-q)$.
Equivariance of $q+b$ is equivalent to
$z_g+(g\cdot b-b)=0$ for every $g$.  This is exactly the assertion
that the cocycle $z$ is a coboundary, with the indicated sign.
The difference of two solutions is invariant, which proves the
affine statement.  Since $\mathcal R_k(g)\id=\id$ and
$\alpha_g1=1$, the subspace of maps vanishing on $1$ is stable.
\end{proof}

There is a concrete principal-symbol version in the compact rigid
case.  Take $\mathcal V$ to be the levelwise maps that are bounded
in operator norm for each fixed $f\in\mathcal F$, and take
\[
 \mathcal N_{-1}
   =\{b:\|b_k(f)\|=O_f(k^{-1})
                         \text{ for every fixed }f\in\mathcal F\}.
\]
The uniform transport bound on each fixed path and the geometric
unitarity of $\rho_g(o)$ make these spaces stable for each fixed
$g$.  For the ordinary Toeplitz seed $\mathcal Q_{o,k}(f)=T^{(k)}_{o,f}$,
Theorem~\ref{s4p:exact-completion} and pointwise naturality imply
$z_g\in\mathcal N_{-1}$.  Consequently vanishing of its class in
$H^1(\Gamma,\mathcal N_{-1})$ is necessary and sufficient for an
exactly parallel, exactly equivariant correction retaining
\[
 \|\mathcal A_{\sigma,k}(f)-T^{(k)}_{\sigma,f}\|
                      =O_{K,f}(k^{-1})
\]
on every compact parameter set $K$.  If a complete asymptotic
expansion is required, the allowed correction space must be restricted
to sequences with that expansion; the operator-norm condition alone
does not provide it.  Similarly, preserving a prescribed complete
symbol requires the module of $O(k^{-\infty})$ corrections and
the corresponding stronger cocycle hypothesis.

\begin{proposition}[The formal geometric correction equation]
\label{s4v3:formal-intertwining}
Let $D=d+O(\h)$ be the invariant flat formal connection of
Theorem~\ref{s4p:formal-correction}, and let $U$ denote its
transport.  Put
\[
 \mathcal R(g;\h)=U_{o,go}\alpha_g
                  =\alpha_g+O(\h).
\]
An invertible unital formal differential family
$P_\sigma=\id+O(\h)$ satisfies
\[
 D(P_\sigma f)=0,\qquad
 \alpha_gP_\sigma=P_{g\sigma}\alpha_g
\]
if and only if its initial value $P_o$ satisfies
\begin{equation}\label{s4v3:eq-formal-intertwiner}
 \mathcal R(g;\h)P_o=P_o\alpha_g,
 \qquad P_\sigma=U_{\sigma,o}P_o.
\end{equation}
The corresponding normalized scalar modification is
\begin{equation}\label{s4v3:eq-normalized-natural-correction}
 R_\sigma=E_\sigma^{-1}P_\sigma,
 \qquad D(E_\sigma R_\sigma f)=0,
 \qquad \alpha_gR_\sigma=R_{g\sigma}\alpha_g.
\end{equation}
Its construction is recursive.  Suppose $P_o$ has been chosen so
that \eqref{s4v3:eq-formal-intertwiner} holds modulo $\h^r$.
Write
\[
 P_o^{-1}\mathcal R(g;\h)P_o\alpha_g^{-1}
                  =\id+\h^r a_r(g)+O(\h^{r+1}).
\]
Then $a_r$ is a cocycle for the action
$g\cdot B=\alpha_gB\alpha_g^{-1}$ on the differential operators
$B$ satisfying $B1=0$.  The correction
$P_o\mapsto P_o(\id+\h^rB_r)$ solves the next order exactly
when
\begin{equation}\label{s4v3:eq-formal-recursive-obstruction}
 a_r(g)+\alpha_gB_r\alpha_g^{-1}-B_r=0
                                      \qquad(g\in\Gamma).
\end{equation}
Thus vanishing of these successive differential-operator cohomology
classes is necessary and sufficient for this formal construction.
\end{proposition}
\begin{proof}
The proof of Theorem~\ref{s4v3:exact-intertwining}, applied
coefficientwise to the flat formal connection, proves
\eqref{s4v3:eq-formal-intertwiner}.  Naturality of $E$ then proves
\eqref{s4v3:eq-normalized-natural-correction}.
Conjugating the representation law for $\mathcal R$ by $P_o$ and
comparing the first nonzero coefficient gives
\[
 a_r(gh)=a_r(g)+\alpha_g a_r(h)\alpha_g^{-1}.
\]
Conjugating once more by $\id+\h^rB_r$ changes $a_r(g)$ into
$a_r(g)+\alpha_gB_r\alpha_g^{-1}-B_r$ modulo the next power.
This proves the criterion at order $r$.  Induction constructs a
formal series whenever every indicated class can be killed; no
convergence of that series is asserted.  All operators vanish on
$1$ at positive orders because the transport and $P_o$ are unital.
\end{proof}

Contractibility of Teichm\"uller space solves the differential
transport equation; it does not by itself solve
\eqref{s4v3:eq-formal-recursive-obstruction}.  Moreover, a formal
solution controls complete symbols and need not solve the exact
levelwise equation \eqref{s4v3:eq-correction-intertwiner}.  The
latter includes remainders smaller than every power of $k^{-1}$.
These criteria do not assert general vanishing.  The bounded linear
case has the additional restriction proved in
Proposition~\ref{s4v3:bounded-obstruction}.  The formal group-cohomology
requirement is consistent with the equivariant trivialization criterion
of \cite[Proposition~5.1]{Andersen}; contractibility alone supplies
ordinary formal transport, not its equivariant trivialization.

\begin{corollary}[Finite symmetries admit an exact geometric correction]
\label{s4v3:finite-geometric-average}
Let $F\le\Gamma$ be a finite subgroup.  Then the family defined by
\[
 a_k^F=\frac1{|F|}\sum_{g\in F}
                    \mathcal R_k(g)\mathcal Q_{o,k}\alpha_g^{-1},
 \qquad
 \mathcal A^F_{\sigma,k}
                       =\mathcal T^{(k)}_{\sigma,o}a_k^F
\]
is exactly parallel and $F$-equivariant.  For ordinary Toeplitz
seeds in the compact rigid case it is unital and has the required
principal symbol, with a complete Toeplitz expansion.  More
generally, if all defects $g\cdot q-q$ belong to any specified
stable correction space, then $a^F-q$ belongs to that space.
\end{corollary}
\begin{proof}
For $u\in F$ the substitution $g\mapsto ug$ permutes $F$, so
$u\cdot a_k^F=a_k^F$.  Also
$a^F-q=|F|^{-1}\sum_{g\in F}(g\cdot q-q)$, proving the last
assertion.  For an ordinary Toeplitz seed, naturality identifies
each summand evaluated at $f$ with the transport from $go$ to $o$
of $T^{(k)}_{go,f}$.  Each therefore has a complete expansion
with leading symbol $f$ by Theorem~\ref{s4p:exact-completion}.
Their average has the same property and sends $1$ to $\id$.
Theorem~\ref{s4v3:exact-intertwining} gives the claimed parallelism
and equivariance, and preserves unitality in this case.
\end{proof}

An infinite-group average requires more information.  In particular,
an equivariant partition of unity on Teichm\"uller space does not
automatically preserve horizontal sections: if $A_j$ are horizontal,
then
\[
 \widehat\nabla^{e,k}\Bigl(\sum_j\chi_j A_j\Bigr)
                         =\sum_j d\chi_j\otimes A_j.
\]
The sum is locally finite, but its right-hand side need not vanish.
Likewise, fixed-element $O(k^{-\infty})$ equivariance defects do
not control an average over infinitely many mapping classes.  These
observations explain why pointwise naturality alone does not finish
the simultaneous construction.

\begin{proposition}[The exact condition for a topological label]
\label{s4v3:label-stabilizer}
Let $\Lambda$ be a $\Gamma$-set of topological holonomy labels, with
$f_{g\lambda}=\alpha_g f_\lambda$.  Fix one label $\lambda$ and put
$\Gamma_\lambda=\{h:h\lambda=\lambda\}$.  At a temporary reference
parameter $o$, a seed $a_{\lambda,k}\in\End(\mathcal H_{o,k})$
extends to an exactly parallel, equivariant operator family on its
entire label orbit if and only if
\begin{equation}\label{s4v3:eq-stabilizer-seed}
 \mathcal R_k(h)a_{\lambda,k}=a_{\lambda,k}
                        \qquad(h\in\Gamma_\lambda).
\end{equation}
In that case the unique extension with this seed is
\[
 \mathcal A_{g\lambda,k}(\sigma)
     =\mathcal T^{(k)}_{\sigma,o}\mathcal R_k(g)a_{\lambda,k}.
\]
Under the compact transport estimates, a seed with principal symbol
$f_\lambda$ gives principal symbol $f_{g\lambda}$ on every fixed
label in the orbit.  The same assertion holds for complete expansions,
with the transformed and transported complete symbols.
\end{proposition}
\begin{proof}
If $g\lambda=g'\lambda$, then $g^{-1}g'\in\Gamma_\lambda$.
The representation law and \eqref{s4v3:eq-stabilizer-seed} therefore
make the displayed formula independent of the representative.  It is
horizontal by construction.  Transport invariance and the
representation law prove equivariance.  Conversely, equivariance for
a stabilizer element, followed by transport back to $o$, proves
\eqref{s4v3:eq-stabilizer-seed}.  Exact horizontal extension is unique.
Finally, pointwise Toeplitz naturality transforms the principal symbol
by $\alpha_g$, while Hitchin transport preserves that principal symbol
and transports the higher coefficients by $U$.  Apply
Theorem~\ref{s4p:exact-completion} for each fixed $g$.
\end{proof}

Writing $a_{\lambda,k}=T^{(k)}_{o,f_\lambda}+b_{\lambda,k}$,
the remaining equation for a simple loop is thus a concrete equation
in a finite-dimensional endomorphism space:
\[
 (\mathcal R_k(h)-\id)b_{\lambda,k}
   =-(\mathcal R_k(h)-\id)T^{(k)}_{o,f_\lambda}
                         \qquad(h\in\Gamma_\lambda).
\]
The required solution must also retain the holonomy principal symbol,
for example through $\|b_{\lambda,k}\|=O(k^{-1})$.  The zero
operator solves the invariance equation but cannot quantize a
nonzero principal symbol.  Commuting with the return of the twist
about the loop alone is weaker than invariance under its entire
stabilizer.  For a pointed simple closed curve in rank two, take
\(a_{\lambda,k}=\mathcal Q^{\mathrm{geom}}_{\gamma,j,k}(o)\)
as defined in \eqref{probe:all}.  Proposition~\ref{real:mcg} proves
invariance under the entire pointed stabilizer.  With
\(f_\lambda=\chi_j\), Corollary~\ref{probe:rate} gives the
required bound on \(b_{\lambda,k}\) for fixed \(j\).

\subsection{An explicit geometric correction through first order}
\label{s4v3:first-order-natural}
For the compact rigid connection the first equivariance equation can
be solved by a local geometric formula.  This is the first-order
trivialization of Andersen--Gammelgaard~\cite[Section~4]{AG}, written
with the nonnegative scalar Laplacian used here.  It applies to
ordinary smooth functions, so it respects all linear identities
between holonomy functions.

\begin{proposition}[A natural first-order horizontal symbol]
\label{s4v3:canonical-first-order}
Use the compact rigid Hitchin connection
\eqref{eq:Andersenconnection}, and normalize its Ricci potential by
$\int_M F_\sigma\,d\mu=0$.  Let $C_{1,\sigma}$ be the coefficient
of $k^{-1}$ in the contravariant Toeplitz product and define
\begin{equation}\label{s4v3:eq-first-order-P}
 P_{1,\sigma}f=\tfrac14\Delta_\sigma f
                         -C_{1,\sigma}(F_\sigma,f),
 \qquad P^{[1]}_\sigma=\id+\h P_{1,\sigma}.
\end{equation}
For each parameter-independent $f\in C^\infty(M;\Cbb)$, one has
\[
 D(P^{[1]}f)=O(\h^2),\qquad
 \alpha_gP^{[1]}_\sigma=P^{[1]}_{g\sigma}\alpha_g,
 \qquad P^{[1]}_\sigma1=1.
\]
Consequently the normalized scalar input
\begin{equation}\label{s4v3:eq-first-order-R}
 R^{[1]}_\sigma f
       =f-\h\bigl(\tfrac14\Delta_\sigma f
                         +C_{1,\sigma}(F_\sigma,f)\bigr)
\end{equation}
obeys $E_\sigma R^{[1]}_\sigma f=P^{[1]}_\sigma f+O(\h^2)$
and is natural under the action of $\Gamma$.  The actual operators
\[
 \mathcal B_{\sigma,k}(f)
       =T^{(k)}_{\sigma,f+k^{-1}P_{1,\sigma}f}
\]
are exactly pointwise natural and satisfy
$\widehat\nabla^{e,k}\mathcal B_{\sigma,k}(f)=O(k^{-2})$
on compact parameter sets.
\end{proposition}
\begin{proof}
In the convention of \eqref{s4:rigid-structural-formula}, the first
coefficient of $D-d$ is
\[
 A_1(V)f=-\tfrac14\Delta_{\widetilde G(V)}f
       +\tfrac12\nabla_{\widetilde G(V)dF}f
       +C_1(V[F],f).
\]
The shifted formal parameter in that formula equals
$\h+O(\h^2)$ and therefore has the same first coefficient.
Write $\operatorname{div}$ for divergence with respect to the fixed
symplectic volume.  Since
$\Delta_\sigma f=-\operatorname{div}(g_\sigma^{-1}df)$ and
$V[g_\sigma^{-1}]=-\widetilde G(V)$, one has
\[
 V[\Delta]f=\Delta_{\widetilde G(V)}f.
\]
For clarity, the Toeplitz normalization used here has
\[
 C_1(a,f)+C_1(f,a)=-g^{-1}(da,df).
\]
Its antisymmetric part is a fixed multiple of the Poisson bracket
and is independent of $\sigma$.  Differentiating the symmetric part
therefore gives, for fixed inputs,
\[
 (V[C_1])(a,f)=\tfrac12\widetilde G(V)(da,df).
\]
For fixed $f$ the product rule now proves
\begin{align*}
 V[P_1f]
 &=\tfrac14\Delta_{\widetilde G(V)}f
     -\tfrac12\nabla_{\widetilde G(V)dF}f-C_1(V[F],f)\\
 &=-A_1(V)f.
\end{align*}
This proves the formal horizontal equation.  The metric and the
Toeplitz product are natural.  The zero-mean normalization makes the
Ricci potential natural as well: the transformed potential solves
the same Ricci-potential equation with the same integral, and such
potentials on connected compact $M$ differ only by a constant.
Thus every term in $P_1$ transforms naturally.  Also $P_11=0$.
Since $E_\sigma=\id+\h\Delta_\sigma/2+O(\h^2)$,
the expression for $R^{[1]}$ follows by multiplication.
Exact pointwise covariance of $\mathcal B$ follows from
Theorem~\ref{s4v16:actual-naturality}.  The induced Toeplitz
expansion and $V[P_1f]+A_1(V)f=0$ give its stated defect estimate.
\end{proof}

\begin{corollary}[Exact parallelism with covariance through first order]
\label{s4v3:first-order-exact-completion}
In the compact rigid setting above, assume the Hitchin connection
is projectively flat on the contractible parameter domain in use.
Fix $o$ and put
\[
 \mathcal A^{(o)}_{\sigma,k}(f)
     =\mathcal T^{(k)}_{\sigma,o}\mathcal B_{o,k}(f).
\]
This family is exactly parallel, and
\[
 \mathcal A^{(o)}_{\sigma,k}(f)
       =\mathcal B_{\sigma,k}(f)+O_{K,f}(k^{-2}).
\]
For every fixed $g\in\Gamma$, it therefore satisfies
\[
 \operatorname{Ad}_{\rho_g(\sigma)}
           \mathcal A^{(o)}_{\sigma,k}(f)
      -\mathcal A^{(o)}_{g\sigma,k}(\alpha_gf)
                  =O_{K,f,g}(k^{-2}).
\]
These estimates are uniform for $\sigma$ in a fixed compact set
$K$, with paths contained in a compact set containing the required
initial and final parameters.
\end{corollary}
\begin{proof}
Apply variation of constants to the $O(k^{-2})$ parallel defect of
$\mathcal B$, using Proposition~\ref{s4p:rigid-bound}.  This gives
the first estimate.  Subtract the exact naturality identity for
$\mathcal B$ from the desired covariance identity.  Both remaining
differences have the first estimate, and the geometric lift is
unitary, proving the second one.
\end{proof}

The first-order formula improves the equivariance estimate
for each fixed group element by one order.
Propositions~\ref{s4v3:formal-intertwining}
and~\ref{s4v3:filtered-obstruction} give the higher-order equations.
For the rank-two curve operators, Theorem~\ref{probe:first}
identifies the first correction in their complete Toeplitz symbols
with the formula of this subsection.

\subsection{A restriction on bounded linear quantization maps}
\label{s4v3:bounded-intertwiners}
The Bohr--Sommerfeld construction in
Subsections~\ref{probe:section}--\ref{real:transfer} assigns an
operator to each pointed curve and colour.  Weak mixing
restricts the possibility of extending such an assignment to a
bounded linear map on \(L^2\) while retaining exact parallelism
and equivariance.

\begin{proposition}[Weak mixing and bounded exact quantization]
\label{s4v3:bounded-obstruction}
Let \((M,\nu)\) be a probability space with a measure-preserving
\(\Gamma\)-action.  Suppose the only finite-dimensional invariant
subspaces of \(L^2(M,\nu)\) are contained in the constants.  Let
\(W\) be a finite-dimensional complex representation of \(\Gamma\).
Every bounded linear intertwiner
\[
 q:L^2(M,\nu)\longrightarrow W
\]
has the form
\begin{equation}\label{s4v3:eq-bounded-mean}
 q(f)=\left(\int_M f\,d\nu\right)q(1),\qquad q(1)\in W^\Gamma.
\end{equation}
The same conclusion holds for an intertwiner on a dense invariant
subspace if it extends boundedly to \(L^2(M,\nu)\).

In particular, suppose a finite-rank quantum bundle over a simply
connected parameter space has a \(\Gamma\)-invariant flat
endomorphism connection.  If a linear assignment
\(f\mapsto A_k(f)\) is exactly horizontal and equivariant, and its
evaluation at one parameter extends boundedly from a dense invariant
observable space to \(L^2(M,\nu)\), then
\[
 A_k(f)=\left(\int_M f\,d\nu\right)A_k(1).
\]
If it is unital, it is just the scalar mean.  Such a sequence cannot
have principal Toeplitz symbol \(f\) for every nonconstant smooth
observable in a setting where the Toeplitz norm limit holds.
\end{proposition}
\begin{proof}
Choose any Hermitian inner product on \(W\), and write \(U_g\)
for the unitary action on \(L^2(M,\nu)\) and \(R_g\) for the
action on \(W\).  The identity \(qU_g=R_gq\) implies
\[
 U_gq^*=q^*(R_{g^{-1}})^*.
\]
Thus \(\operatorname{im}q^*\) is a finite-dimensional invariant
subspace of \(L^2(M,\nu)\), hence consists of constants.
Consequently \(q\) annihilates the orthogonal complement of the
constants, which proves \eqref{s4v3:eq-bounded-mean}.  Applying
equivariance to \(1\) gives \(q(1)\in W^\Gamma\).
Continuity proves the version with a dense domain.  No invariant
Hermitian inner product on \(W\) is required.

Evaluation at a parameter identifies the finite-dimensional space of
horizontal endomorphisms with its fiber.  Invariance of the flat
connection equips this space with a \(\Gamma\)-representation.
Apply the first assertion to the evaluated assignment and extend the
identity horizontally.  For a nonzero mean-zero smooth function
\(f\), the conclusion is \(A_k(f)=0\), whereas a principal-symbol
assertion \(A_k(f)=T^{(k)}_f+O(k^{-1})\) would imply
\(\|T^{(k)}_f\|=O(k^{-1})\).  This contradicts
\(\lim_{k\to\infty}\|T^{(k)}_f\|=\|f\|_\infty>0\).
\end{proof}

The dynamical hypothesis is the usual weak-mixing condition on the
Koopman representation.  For the full mapping-class group acting on
the ordinary closed-surface \(\mathrm{SU}(n)\)
character variety of a surface of genus at least two, equipped with
normalized symplectic measure on its full-measure smooth locus, it
follows from the ergodicity theorem of Pickrell--Xia applied to
\(\mathrm{SU}(n)\times\mathrm{SU}(n)\): the product character
variety and its measure are the products of those for
\(\mathrm{SU}(n)\), so the diagonal action is ergodic
\cite{PickrellXiaClosed2002}.  Goldman states the equivalent absence
of nonconstant finite-dimensional subrepresentations explicitly in
\cite{GoldmanReducible2006}.  For a different relative, twisted, or
parabolic moduli problem, Proposition~\ref{s4v3:bounded-obstruction}
is applied only after its measure and dynamical hypotheses have been
checked.  This measure-theoretic statement makes no assertion that
the singular character variety is a smooth compact K\"ahler manifold.
For observables invariant under central twists the relevant space
may instead be \(L^2(M,\nu)^H\), identified with the \(L^2\) space of
the measured quotient.  In that case one must check weak mixing for
the quotient action and density in this invariant space.

On a smooth compact K\"ahler manifold, the fixed-level map
\(f\mapsto T^{(k)}_{Rf}\), with \(R\) any finite-order smooth
differential operator, is bounded from \(L^2(M)\) to
\(\operatorname{End}H^{(k)}\).  Indeed, in a finite holomorphic
basis each matrix coefficient is the integral of \(Rf\) against a
smooth function; integration by parts transfers \(R\) to that
function and gives an \(L^2\) bound.  A finite-dimensional transport
after this operation preserves boundedness.  Hence, whenever the
weak-mixing hypothesis also holds, a universal correction of this
finite differential form cannot make the transported assignment
exactly equivariant while retaining all classical principal symbols.
The bound need not be uniform in \(k\) for this conclusion.

The proposition concerns a bounded linear map at each numerical
level.  A formal expansion alone gives no such map.  For a family
indexed by curves, an extension would first have to respect every
linear relation among the classical characters and then satisfy an
\(L^2\) bound on their span.  The operator norm estimates below
concern each fixed curve and colour separately.

\subsection{Projective descent from irreducible observable representations}
\label{s4v19:irreducible-descent}

There is a useful reduction of the analytic transfer problem which does
not require a fixed invariant star product, an initial complex structure,
or equivariance of chosen polarization transforms.  In this reduction the
input is a family of representations of one topological observable
algebra.  Its local unitary equivalence is a substantive analytic
hypothesis; it is not implied by agreement of principal symbols.

For a closed densely defined operator \(A\), write
\[
 z(A)=A(1+A^*A)^{-1/2}.
\]
This bounded transform determines \(A\), including its domain:
\[
 A=z(A)(1-z(A)^*z(A))^{-1/2},\qquad
 \operatorname{Dom}(A)
   =\operatorname{Ran}(1-z(A)^*z(A))^{1/2}.
\]
Consequently unitary intertwining of bounded transforms is equivalent to
unitary intertwining of the corresponding closed operators.  Working
with bounded transforms avoids interpreting commutation on an arbitrary
common domain as strong operator commutation.

\begin{theorem}[Intrinsic projective transport from local intertwiners]
\label{s4v19:schur-descent}
Let \(B\) be a connected smooth manifold, and let
\(\mathcal H\to B\) be a Hilbert bundle with a dense smooth Fr\'echet
subbundle \(\mathcal D\to B\).  Fix a unital \(C^*\)-algebra
\(\mathfrak A\) and representations
\(\pi_b:\mathfrak A\to\mathcal B(\mathcal H_b)\).  Assume:
\begin{enumerate}
\item Every \(\pi_b\) is irreducible, equivalently
\(\pi_b(\mathfrak A)'=\Cbb\id\).
\item Locally on \(B\), there are a fixed representation
\(\pi_\alpha\) on a Hilbert space \(\mathcal K_\alpha\) and
unitaries \(U_{\alpha,b}:\mathcal K_\alpha\to\mathcal H_b\)
satisfying
\[
 \pi_b(a)U_{\alpha,b}=U_{\alpha,b}\pi_\alpha(a)
       \quad(a\in\mathfrak A).
\]
These unitaries are strongly continuous and identify a fixed dense
Fr\'echet domain \(\mathcal D_\alpha\) smoothly with
\(\mathcal D|_{B_\alpha}\).
\end{enumerate}
Then there is a canonical smooth flat projective connection on
\(\mathbb P\mathcal D\).  Its transport extends to complete, strongly
continuous projective unitary transport on \(\mathbb P\mathcal H\).
For any \(b,c\in B\),
its transport is the unique projective class of unitary intertwiners
from \(\pi_b\) to \(\pi_c\).  In particular it has trivial
projective holonomy and uses no preferred point of \(B\).

Suppose \(a_\gamma\in\mathfrak A\) are elements such that
\(\pi_b(a_\gamma)=z(A_{\gamma,b})\) for closed densely defined
operators \(A_{\gamma,b}\), and suppose \(\mathcal D_b\) is a
common invariant core on which each \(A_{\gamma,b}\) acts
continuously.  Then the projective transport exactly intertwines
these closed operators and their domains.  Each local unitary lift
of the projective connection makes them parallel on the regular
core.  Global unitary connection lifts on \(\mathcal D\) exist and
have scalar curvature.  Their transport extends to the full Hilbert
fibres with the same closed-operator intertwining property.
Smoothness on the entire Hilbert bundle would require additional
regularity, for example local smoothness of the trivializing
unitaries in operator norm.

Finally, suppose a discrete group \(\Gamma\) acts on \(B\), on
\(\mathfrak A\) by \(*\)-automorphisms \(\theta_g\), and
geometrically by smooth unitary lifts
\(\rho_g(b):\mathcal H_b\to\mathcal H_{gb}\) preserving the
regular domains, with
\begin{equation}\label{s4v19:eq-representation-covariance}
 \rho_g(b)\pi_b(a)\rho_g(b)^{-1}
       =\pi_{gb}(\theta_g a).
\end{equation}
The canonical projective connection is then \(\Gamma\)-invariant.
If \(\theta_g a_\gamma=a_{g\gamma}\), its curve operators obey
exact \(\Gamma\)-covariance, including their closed domains.
No equivariance of the local intertwiners \(U_{\alpha,b}\) needs
to be imposed.
\end{theorem}
\begin{proof}
Local equivalence and connectedness imply that any two \(\pi_b\)
and \(\pi_c\) are unitarily equivalent: join the two parameters by
a path and use a finite chain of local trivializations.  If \(S,T\)
are two unitary intertwiners with the same source and target, then
\(T^{-1}S\in\pi_b(\mathfrak A)'\).  Irreducibility gives
\(S=\lambda T\) with \(|\lambda|=1\).  There is therefore a
unique projective intertwiner \([T_{c,b}]\), and uniqueness gives
\[
 [T_{d,c}][T_{c,b}]=[T_{d,b}],\qquad
 [T_{b,b}]=[\id].
\]
Locally it is represented by
\(U_{\alpha,c}U_{\alpha,b}^{-1}\).  These formulas prove
smoothness on the regular domains, strong continuity on the Hilbert
fibres, flatness, and complete projective transport.

To construct global unitary lifts on the regular domain, set
\(\nabla_\alpha=U_\alpha dU_\alpha^{-1}\) on regular sections.
On an overlap choose a constant unitary intertwiner
\(J_{\alpha\beta}:\mathcal K_\beta\to\mathcal K_\alpha\).
Such an intertwiner can be obtained by evaluating
\(U_{\alpha,b}^{-1}U_{\beta,b}\) at any point of the overlap.
In particular \(J_{\alpha\beta}\) identifies the two model regular
domains smoothly.
Schur's lemma gives
\[
 U_{\beta,b}
  =\lambda_{\alpha\beta}(b)U_{\alpha,b}J_{\alpha\beta},
 \qquad
 \nabla_\beta-\nabla_\alpha
  =-\lambda_{\alpha\beta}^{-1}d\lambda_{\alpha\beta}\,\id.
\]
The scalar is smooth, as follows by taking a matrix coefficient of
the smooth maps on a nonzero regular vector.  A smooth partition of
unity patches the \(\nabla_\alpha\) to a connection on \(\mathcal D\)
compatible with the Hilbert metric.
On each chart the result differs from \(\nabla_\alpha\) by an
imaginary scalar one-form, so its curvature is scalar.  Its transport
along each path segment is a scalar phase times
\(U_{\alpha,c}U_{\alpha,b}^{-1}\).  Finitely many such segments
cover a compact path interval.  These formulas extend each transport
to a strongly continuous family of unitaries on the Hilbert fibres,
proving completeness.  All scalar lifts induce the same projective
connection on the regular domain.

Intertwining \(\pi_b(a_\gamma)\) intertwines the bounded transforms.
The recovery formula above therefore intertwines \(A_{\gamma,b}\)
and its domain.  Conjugation by the local unitaries also identifies
the cores.  Continuity of the operators on these Fr\'echet cores
permits differentiation of the intertwining identity, yielding
\([\nabla_V,A_\gamma]=0\) there.  Scalar changes of connection
do not affect this identity.

For the group action, the operator
\[
 \rho_g(c)T_{c,b}\rho_g(b)^{-1}
\]
intertwines \(\pi_{gb}\) and \(\pi_{gc}\): insert
\(\theta_g^{-1}a\) into
\eqref{s4v19:eq-representation-covariance}.  By uniqueness its
projective class is \([T_{gc,gb}]\).  This proves projective
invariance of the connection.  Applying
\eqref{s4v19:eq-representation-covariance} to \(a_\gamma\)
and recovering the closed operator proves exact curve covariance.
Scalar anomalies of the geometric lifts cancel in these conjugation
identities.  The local models and points used to compare them occur
only in the proof; the unique projective intertwiners characterize the
result independently of all those choices.
\end{proof}

\begin{corollary}[Parallel curves force projective flatness at a fixed level]
\label{s4v19:exact-schur-flatness}
Suppose a unitary connection on a Hilbert bundle as in
Theorem~\ref{s4v19:schur-descent} has complete transport, and that transport exactly intertwines a family
of closed curve operators.  If the bounded transforms of those
operators and their adjoints generate an irreducible operator
algebra on each fibre, then its projective transport is path
independent.  In particular its curvature is scalar wherever the
connection is smooth on its regular domain.  If the curve operators
are geometrically \(\Gamma\)-covariant, the connection is
\(\Gamma\)-invariant projectively.
\end{corollary}
\begin{proof}
Transports along two paths with the same endpoints have a quotient
which commutes with every bounded transform and its adjoint.
Irreducibility makes the quotient scalar.  Conjugating transport by
a geometric group lift gives another intertwiner with the
transformed endpoints, so the same uniqueness argument gives
projective equivariance.  Local projective flatness implies that
the curvature of a lift is scalar on its smooth regular domain.
\end{proof}

This is an exact fixed-level statement.  It does not infer
irreducibility from a formal commutant calculation, nor exact
parallelism from a formal expansion.  Unlike an infinitesimal
commutator identity on an arbitrary dense domain, the closed-operator
transport assumption controls all domains.

\begin{proposition}[Irreducibility of the full local Toeplitz algebra]
\label{s4v19:toeplitz-irreducible}
Let \(X\) be a connected complex manifold, \(\mathcal{L}\to X\) a
Hermitian holomorphic line bundle, and \(d\nu\) a smooth positive
volume measure.  Suppose
\(\mathcal H=H^0_{(2)}(X,\mathcal{L})\ne0\), and let \(\Pi\) be its
orthogonal Bergman projection.  The unital \(C^*\)-algebra generated
by
\[
 T_f=\Pi M_f\Pi|_{\mathcal H},
       \qquad f\in C_c^\infty(X),
\]
has scalar bounded commutant.  No compactness of \(X\) is required.
\end{proposition}
\begin{proof}
The operators are bounded, and \(T_f^*=T_{\bar f}\).
If \(E\) is an orthogonal projection commuting with all of them,
take \(s\in E\mathcal H\) and
\(t\in(1-E)\mathcal H\).  For every compactly supported smooth
\(f\),
\[
 0=\langle T_fs,t\rangle
   =\int_X f(x)\langle s(x),t(x)\rangle_{\mathcal{L}}\,d\nu(x).
\]
The smooth function \(\langle s,t\rangle_{\mathcal{L}}\) therefore vanishes
identically.  If \(s\ne0\), it is nonzero on a nonempty open set.
Because \(\mathcal{L}\) is a line bundle, \(t\) vanishes on that open set.
Holomorphic unique continuation and connectedness give \(t=0\).
Thus a nonzero reducing subspace has zero orthogonal complement,
and the representation is irreducible.  A nonscalar bounded
commutant would have a nonscalar self-adjoint element and hence a
nontrivial spectral projection in the commutant, contradicting this
conclusion.
\end{proof}

The proposition supplies irreducibility for the full local Toeplitz
algebra.  To apply Theorem~\ref{s4v19:schur-descent} to a prescribed
curve algebra, its irreducibility and local smooth unitary equivalence
must be established for that algebra.  Classical generation of trace
functions does not by itself prove these fixed-level hypotheses.

For example, in the compact fixed-determinant setting suppose a
central twist \(h\in H\) acts nontrivially on the classical space
and has the geometric lifts assumed above.  Choose a smooth \(f\)
with \(\alpha_h f\ne f\).  By naturality and the Toeplitz norm limit,
at a fixed parameter,
\[
 \|\rho_h T_f^{(k)}\rho_h^{-1}-T_f^{(k)}\|
   =\|T^{(k)}_{\alpha_h f-f}\|\longrightarrow
       \|\alpha_h f-f\|_\infty>0 .
\]
Thus \(\rho_h\) is nonscalar for all sufficiently large levels.
The transported operators of twist-invariant projective characters
commute with it, as do their adjoints.  At these levels that family
alone cannot act irreducibly on the full quantum fibre.

\subsection{Singular character varieties and the role of Hartogs extension}
An ordinary closed-surface nonabelian character variety can be compact
and singular, with a noncompact irreducible smooth locus \(U\).
Compactness of the ambient character variety does not make \(U\)
eligible for the compact conclusion of
Theorem~\ref{prop:holonomy-analytic}.  The formal construction
and the analytic estimates on relatively compact subsets of \(U\)
still apply.  Even though compact-group holonomy functions are
bounded, their covariant derivatives and the coefficients
\(E_p f_{\gamma,\tau}\) require control near the excluded strata.

Subsection~\ref{subsec:singular-extension} extends holomorphic
finite-order operators and quantum sections across a suitable
codimension-two locus.  The projected coefficients here are generally
not holomorphic in the K\"ahler polarization, and an infinite formal
series is not a finite-order holomorphic operator.  Thus Hartogs
extension alone supplies neither their uniform analytic estimates
nor the global \(L^2\) domains and projection estimates required
for \eqref{eq:Wilson-truncation} on a singular compactification.
Those additional analytic assertions must be established in the
chosen singular quantization model.  If the extension results give a
finite-rank quantum bundle with an actual projectively flat connection,
the induced endomorphism connection is flat.  On a connected base a
chosen initial endomorphism extends to a global parallel family if
and only if it is fixed by the endomorphism holonomy.  Indeed, two
paths with the same endpoints differ by a loop after reversing one
of them.  The condition holds automatically over a simply connected
base, as in Theorem~\ref{s4p:exact-completion}.  Complete-symbol and
exponential estimates near the singular strata still require the
additional analytic input.

\subsection{Bohr--Sommerfeld quantization of curve operators}
\label{probe:section}

We now construct the operators of Theorem~\ref{intro:au-comparison}.
Andersen~\cite[Section~2]{AndersenHS} relates the decomposition
of the TQFT space obtained by cutting along a curve to the
Bohr--Sommerfeld leaves of the limiting polarization.
For a simple closed curve the angle of its holonomy is constant
on each torus of an adapted real polarization.  Multiplication
by this angle determines the operator on the corrected
Bohr--Sommerfeld lines.  To solve the stabilizer equation
\eqref{s4v3:eq-stabilizer-seed} in the holomorphic quantum space,
we must identify the images of those lines and show that the angle
operator depends only on the pointed curve.

We return to the smooth space \(\mathcal N\) of
Subsection~\ref{subsec:moduli} with \(\ell=2\), \(g\ge3\) and
determinant of degree one.  Fix an essential simple closed curve
\(\gamma\) away from the marked point in the twisted presentation.
We retain its pointed isotopy class, so that we have both a lifted
holonomy and a lift of its Dehn twist \(t_\gamma\) supported in an
annulus.  We use the pointed action described in the
\hyperref[sec:central-twists]{discussion of central twists} and the
invariant endomorphism connection of
Proposition~\ref{s4v16:parallel-naturality}.

Fix \(o\in\Tcal\) and \(k\ge1\).  With \(\mathcal L\) the ample
generator, the corresponding level in the twisted convention of
\cite[Section~1]{AM} is \(K=2k\).  Put \(\kappa=K+2\) and write
\[
 H=H_o^{(k)}=H^0(\mathcal N_o,\mathcal L^k),\qquad
 T_f=T^{(k)}_{o,f}.
\]
Write \(e^{\pm i\theta}\), \(0\le\theta\le\pi\), for the eigenvalues
of the lifted holonomy.  The colour \(j\) corresponds to
\(\Sym^j\Cbb^2\).  For \(0\le j\le K\) set
\[
 \chi_j(\theta)=\frac{\sin((j+1)\theta)}{\sin\theta}
\]
with the continuous values at the endpoints.

The construction proceeds in two steps.  The product of the
prequantum and half-form holonomies determines the angle spectrum.
Degenerating the surface along one cuff at a time then determines
the corresponding subspaces of \(H\) by testing transported theta
sections.  The geometric definition is complete in \eqref{probe:all}.
We use the modular functor to identify these subspaces under the
Andersen--Ueno isomorphism.  The identification gives the action
of the mapping class group and the twist formula.  The operator
norm estimates require a further argument, beginning in
\S\ref{real:estimate}.  We first prove a smooth expansion, then
return to the unprojected equation to prove convergence and
identify the sum at the actual quantum levels.

Write \(p\) for the marked point and put
\(M=\mathcal N\), \(n=3g-3\).  Complete \(\gamma\) to a pants
decomposition \(P\) of the closed surface with cuff set \(E\).
Keep the actual representative of \(\gamma\) in the pointed
surface.  Arrange that \(p\) lies between it and a parallel copy
on one side.  Thus for the pointed decomposition we insert a
pair of pants with the marked point into the edge \(\gamma\).
All other pants avoid \(p\).  The angle coordinates are
\[
 x_e=\pi^{-1}\arccos\big(\tfrac12\tr\operatorname{Hol}_e\big),
       \qquad e\in E .
\]
At the far end of the inserted pair of pants the angle coordinate
is \(1-x_\gamma\), because the peripheral holonomy is \(-\id\).
This is the only reflected incidence.  At each vertex of the
closed trivalent graph write \(y_1,y_2,y_3\) for its three
incident coordinates with this convention, counting repetitions.

We may take the graph loopless except for one loop if \(\gamma\)
cuts off a one-holed torus.  Indeed in the nonseparating case take
a connected loopless trivalent graph of genus \(g\) and a
nonbridge edge.  For a separating curve, on each side of genus
\(h\ge2\) subdivide one edge of a loopless trivalent graph of
genus \(h\) to attach the bridge.  Such graphs are obtained from
the two vertices joined by three edges by replacing a vertex
by a triangle.  A side of genus one has a single loop.  The
classification of surfaces realizes these choices with the
specified curve, and \(g\ge3\) allows at most one such side.

Let \(\mathcal P^\circ\) be the open polytope with \(0<x_e<1\)
on which the four affine functions
\begin{equation}\label{real:walls}
 \frac{y_1+y_2-y_3}{2},\quad
 \frac{y_1-y_2+y_3}{2},\quad
 \frac{-y_1+y_2+y_3}{2},\quad
 1-\frac{y_1+y_2+y_3}{2}
\end{equation}
are positive at every vertex.  The fibres \(\mathbb T_x\) over
this polytope are Lagrangian tori.  With \(\mathbf e_i\) the
coordinate vectors in \(\Rbb^E\), their gluing group is
\begin{equation}\label{real:lattice}
 \Rbb^E/(2\pi\Lambda),\qquad
 \Lambda=\sum_{i\in E}\mathbb Z\mathbf e_i+
            \sum_v\mathbb Z h_v,\qquad
 h_v=\tfrac12\sum_{i\text{ incident to }v}\mathbf e_i .
\end{equation}
We recall the argument, including the normalization needed here.
For the ordinary pants system see
\cite[Sections~6.1--6.2 and~7.3.3]{MarcheReal}.
Two \(SU(2)\) elements with angles \(\pi y_1,\pi y_2\) have
product with half-trace
\(\cos(\pi y_1)\cos(\pi y_2)-u\sin(\pi y_1)\sin(\pi y_2)\),
where \(u\) is the scalar product of their axes.  The strict
inequalities are precisely \(-1<u<1\) for the prescribed third
angle.  There is one conjugacy class of triples at each vertex,
with stabilizer the centre.  Gluings on a cuff differ by its
circle centralizer, with parameter of period \(2\pi\) for
\(\operatorname{diag}(e^{it},e^{-it})\).  Vertex signs give
exactly the additional periods in \eqref{real:lattice}.  The
inserted pair of pants merely composes two gluings, with the
central sign on the holonomy.  These descriptions also give
smooth local coordinates over the strict locus.

By the collar description of the Goldman flows \cite{Goldman},
with the signs of the circle parameters chosen appropriately,
their generators \(X_w\) satisfy
\[
 \iota_{X_w}\omega=-c\,d\langle w,x\rangle,\qquad c>0 .
\]
Indeed the infinitesimal gluing is represented on a collar by
\(H\,d\varphi\), with \(H=\operatorname{diag}(i,-i)\) in an
adapted frame and \(\varphi\) increasing by one across it.
Pairing with a variation by the Atiyah--Bott form integrates
its \(H\)-component along the cuff, a fixed multiple of the
angle differential.  The constant is the same on every collar,
also in the twisted model since the calculation avoids \(p\).
The commuting orbits have dimension \(n\), proving the
Lagrangian assertion.

\emph{The scale and the half-form.}
We determine the scale and the metalinear signs on \(M\) itself.
This avoids inferring a half-form holonomy on the odd determinant
space from the untwisted calculation.  Use
\(K_M^{-1}\simeq\mathcal L^2\) from Subsection~\ref{subsec:moduli},
in any one complex polarization, with Hermitian metric and connection of curvature
\(-2i\omega\) transferred from \(\mathcal L^2\).
On the regular locus the determinant of the \((1,0)\)-parts
of the ordered Hamiltonian frame, normalized to length one,
trivializes \(K_M^{-1}\).  Denote its connection form by \(i\eta\),
so \(d\eta=-2\omega\).

At a vertex with three distinct edges, each wall \(d_w(x)=0\)
of \eqref{real:walls}, with \(w=\nabla_x d_w\), occurs with
all other inequalities strict and all cuffs noncentral.
Take the incident \(y\)'s to be a permutation of
\((1/3,1/3,2/3)\) or the triple \((2/3,2/3,2/3)\) as appropriate,
and put the remaining \(x\)'s equal to \(1/2\).  A different
vertex shares at most two edges with this one, since the graph
is connected and has more than two vertices.  The indicated
triples there are strict.  On the wall the one abelian triple
has a circle stabilizer in place of the centre.  The axes of
its boundary elements agree up to the signs in the wall relation.
Its simultaneous conjugation therefore collapses the circle
of \(w\), primitive since a coordinate is \(\pm1/2\) and
\(\Lambda\subset\tfrac12\mathbb Z^E\).

The torus action extends near this orbit since the cuff
holonomies are noncentral.  The orbit has dimension \(n-1\).
Its tangent space and a dual space in the fixed tangent
representation account for \(2(n-1)\) dimensions.  The stabilizer
rotates the remaining symplectic plane once, positively for the
inward normal with our Hamiltonian sign.  Indeed a larger weight
or zero weight would give a nonidentity element fixing the point
with identity derivative, hence fixing a neighbourhood by an
invariant exponential chart, contrary to freeness on nearby
regular tori.  In this chart the Hamiltonian frame determinant
winds once relative to a frame extending over the normal disc.
One sees this by retaining \(n-1\) independent orbit vectors
at the centre and using the rotating tangent to the circle for
the last vector.  The winding is unchanged on varying the
compatible complex structure to the invariant linear model.

For \(w\in\Lambda\) let \(\oint_w\) mean integration round the
period \(2\pi w\).  Sweeping this circle from the wall to \(x\)
gives area \(2\pi c\,d_w(x)\) by the moment equation.  Thus
Stokes' theorem, starting on a shrinking circle, gives
\[
 \frac1{2\pi}\oint_w\eta=1-2c\,d_w(x).
\]
The identity extends along the convex interior by the same
cylinder calculation.  On a torus the periods on the left are
linear in \(w\), since \(d\eta\) restricts to zero.  The four
normals at a distinct-edge vertex sum to zero and their four
affine functions sum to one.  Adding gives \(0=4-2c\), so
\(c=2\).

Use the prequantum power \(\mathcal L^{k+1}\) and the real
half-form \(\delta_P\) induced by the square root
\(K_M^{1/2}=\mathcal L^{-1}\).  The corresponding complex
half-form quantization has underlying holomorphic line
\(\mathcal L^k\).  On a torus the parallel density is given by
the invariant frame.  Its half-form has the sign of the lift of
that frame to the metalinear double cover, equivalently the sign
of a square root of the dual determinant frame.  The winding
just computed gives sign \(-1\) on each collapsing circle.
The prequantum holonomy on this circle starts at one at the
wall and is \(\exp(2\pi i\kappa d_w(x))\) by its swept area.
As \(d_w-\langle w,x\rangle\in\tfrac12\mathbb Z\) and
\(\kappa=2(k+1)\), the affine constant drops out.

Pairwise sums of the three triangle normals give the signed
coordinate vectors.  Each vertex half-sum differs from a wall
normal by an integral vector.  In the possible loop vertex
with loop \(a\) and bridge \(b\), the clean wall
\(2x_a-y_b=0\) is realized at \(x_a=1/4,\ x_b=1/2\) with all
other coordinates \(1/2\).  Its primitive normal is
\(\mathbf e_a\pm\mathbf e_b/2\).  The preceding winding and
area argument applies here too.  Moreover \(\mathbf e_b/2\)
is the sum of the \(h_v\)'s on the other side less the full
vectors for the edges internal to that side.  There are
\(2g-3\) such vertices, an odd number, so this half-period has
sign \(-1\).  This gives sign \(+1\) on \(\mathbf e_a\) and
\(-1\) on the loop vertex half-sum.  We have proved on the
entire lattice
\begin{equation}\label{real:holonomies}
 \operatorname{Hol}_{\mathcal L^{k+1}}(w)
    =e^{2\pi i\kappa\langle w,x\rangle},\qquad
 \operatorname{Hol}_{\delta_P}(\mathbf e_i)=1,\qquad
 \operatorname{Hol}_{\delta_P}(h_v)=-1 .
\end{equation}

We take the real quantization on the regular locus to be
\begin{equation}\label{real:space}
 \mathcal H^{\rm real}_{P,k}
   =\bigoplus_{x\in{\rm BS}_{P,k}}\mathcal R_x,\qquad
 \mathcal R_x=
 H^0_{\rm flat}\big(\mathbb T_x,
       \mathcal L^{k+1}|_{\mathbb T_x}\otimes\delta_P\big),
\end{equation}
where \({\rm BS}_{P,k}\) consists of the interior fibres on which
the product holonomy is trivial.  Each summand is one dimensional.
We will verify completeness by identifying these lines with a
decomposition of \(H\).  This definition requires no convention
about distributional sections supported on singular fibres.

By \eqref{real:holonomies}, \(n_e=\kappa x_e\) is integral and
the three incident integers at each vertex have odd sum.  Reflection
replaces \(n_\gamma\) by \(\kappa-n_\gamma\) and preserves parity.
Set \(m_e=n_e-1\).  Thus \(0\le m_e\le K\) and the reflected
label is \(K-m_\gamma\).  At each ordinary pair of pants the
three resulting labels \(a,b,c\) satisfy exactly
\begin{equation}\label{real:triangles}
 |a-b|\le c\le a+b,\qquad a+b+c\le2K,\qquad
                     a+b+c\equiv0\pmod 2 .
\end{equation}
Indeed the three triangle differences of the incident \(n\)'s
and \(2\kappa\) minus their sum must be positive odd integers.
Conversely \eqref{real:triangles} gives all four strict
inequalities and the required signs.  On the inserted pants
the triple is \((K,m_\gamma,K-m_\gamma)\).

On this real space the angle is simply multiplication by its
classical value on the supporting leaf.  For any cuff \(e\) put
\begin{equation}\label{real:multiplication}
 \Theta^{P}_{e,k}|_{\mathcal R_x}=\pi x_e\,\id,\qquad
 Q^P_{e,j,k}=
 \frac{\sin((j+1)\Theta^P_{e,k})}{\sin\Theta^P_{e,k}} .
\end{equation}
The denominator is invertible.  The shift of the lattice and
the shift of the level in the eigenvalues
\((m_e+1)\pi/(K+2)\) have both been obtained before choosing the
colour of the observable.

\subsection{A change of polarization by degeneration of theta sections}
\label{real:transfer}
To transfer multiplication to \(H\) it suffices to specify the
image of each line, since rescaling any one of the line maps
commutes with every multiplication operator.  We specify these
images by a limit of derivatives of theta sections.  It uses
the ordinary Hitchin connection over smooth curves and local
changes of bundle trivialization.  We do not assume convergence
of a pairing between complex polarized sections and distributions
on the real leaves.

Write \(C=C_o\), \(C^\circ=C\setminus\{p\}\), and use
determinant \(\mathcal O_C(p)\).  A different determinant \(\xi\)
of degree one is treated by tensoring with a square root of
\(\mathcal O_C(p)\otimes\xi^{-1}\), keeping track of this choice
as in Subsection~\ref{s4v16:naturality}.
Choose a parameter \(z_p\) at \(p\), and uniformize by changing
the gluing of the bundle on the punctured disc at \(p\).
Put \(A=\mathcal O_{\rm alg}(C^\circ)\),
\(\mathfrak g=\mathfrak{sl}_2\), \(V=\Cbb^2\), and
\[
 \mathrm{Gr}=\mathrm{SL}_2(\Cbb((z_p)))/
                     \mathrm{SL}_2(\Cbb[[z_p]]),\qquad
 \mathcal S=H^0(\mathrm{Gr},\mathcal D^{K}),
\]
where \(\mathcal D\) is the positive basic determinant line.
By the degree-one uniformization of Beauville--Laszlo
\cite[Sections~7--9]{BLtheta}, the pullback of \(\mathcal L^k\)
is \(\mathcal D^{K}\).  The change of trivialization on the outside
acts through conjugation by \(t_p^{-1}\), \(t_p=\operatorname{diag}(1,z_p)\).
More precisely, the reference transition from disc to outside
for \(\mathcal O_C(p)\) as determinant is \(z_p^{-1}t_p\).
Its scalar factor drops out of conjugation and the central
term on traceless currents.  We retain it when converting
vectors in the moving fibre.
For a Laurent current \(a\) write \(\mathsf J(a)\) for its
infinitesimal action on sections of the line, using this conjugation
with its central term.  Explicitly one uses the lift
\[
 (a,0)\longmapsto
 \left(t_p^{-1}at_p,\operatorname{Res}_p\tr(t_p\,d(t_p^{-1})a)\right)
\]
of \cite[(9.3)]{BLtheta}.  A scalar multiple of \(t_p\) gives the
same lift on traceless currents.  These are first-order operators.
With the action on sections dual to the positive-level action one has
\begin{equation}\label{probe:bracket}
 [\mathsf J(a),\mathsf J(b)]=\mathsf J([a,b])
             -K\operatorname{Res}_p\tr(b\,da)\id .
\end{equation}

Here and below \(\mathcal L^k\) is extended to the
fixed-determinant stack by its determinant of cohomology
description.  This does not change the sections.  The stratum
with a destabilizing line of degree \(d\ge1\) has codimension
\(g-1+(2d-1)\ge2\), so sections extend by Hartogs on smooth
charts.

Fix a cuff \(e\) and pinch only that cuff, retaining the marked
point and the chosen lift of the cuff.  On the normalization
\(\widetilde C\) denote the two branches by \(z_+=0,z_-=0\).
Use a marked plumbing \(z_+z_-=t\), \(0<t\ll1\), with smooth
fibres \(C_t\), and a path in pointed Teichm\"uller space from \(o\) to the
plumbing ray.  Keep the determinant \(\mathcal O_{C_t}(p)\)
along the ray and continue any chosen determinant identification
along the path.
Choose one test point on each component of \(\widetilde C\),
using \(p\) on its component.  Thus one extra ordinary point is
needed precisely for a separating cuff.  Let \(B\) be this set of test points.  Choose coordinate
discs there disjoint from the plumbing discs, keeping them
fixed as \(t\) varies.

For \(s\in H\) take its Hitchin transport to \(C_t\) and pull
back to the product of the uniformizing Grassmannians at \(B\).
Use the degree-one convention at \(p\) and ordinary gluing at
the extra point.  The pullback line is the exterior product of
the basic lines to power \(K\), up to a single line from the
parameter space.  Indeed, relative to the reference lattices,
the determinants of the finite quotients by common smaller
lattices multiply over disjoint supports.  We allow the resulting
common scalar ambiguity throughout.

On each homogeneous line take evaluation at the reference lattice
and its iterated derivatives under the lifted currents.  Write
\(\mathcal D_B\) for the algebraic tensor product of these spaces
of tests.  A choice of frame of the reference line fixes the
evaluation.  On tests the current \(J_b(a)\) at \(b\in B\)
acts by the negative transpose of \(\mathsf J_b(a)\) in
\eqref{probe:bracket}, with \(t_p\) replaced by the identity
away from \(p\).  This convention includes the action on the line
in taking derivatives.  Each test involves only finite jets and
sufficiently high modes annihilate it.  Denote the resulting
evaluation by
\[
 \mathcal E_{e,t}(s)(u),\qquad u\in\mathcal D_B .
\]
For fixed \(t\) this is linear in \(s\) and \(u\) after one common
choice of scalar for the transport and pullback.

The numbers specifying the rescaling below come from the
corrected action lattice.  Write \(n_e=l+1\) for an integer
\(1\le n_e<\kappa\).  With the trace pairing, the quadratic
Casimir on \(\Sym^l\Cbb^2\) has value
\(\mathfrak c_l=(n_e^2-1)/2=l(l+2)/2\).  Indeed for the standard
triple \(H_0,E_+,E_-\) its expression is
\(H_0^2/2+E_+E_-+E_-E_+\).  Put
\(\Delta_l=\mathfrak c_l/(2\kappa)\).  Take an integer \(D>\Delta_K\).
By Riemann--Roch choose a meromorphic function \(b\) on
\(\widetilde C\) with poles allowed only at \(B\) and
\[
 b=1+O(z_+^{D+1}),\qquad b=O(z_-^{D+1})
\]
at the respective branches.  If the normalization is disconnected
we can take the two constants.  Use the expansions at the test
points, with a trace-orthonormal basis \(X_a\) of
\(\mathfrak{sl}_2\), to define on tests
\begin{equation}\label{real:filter}
 L_X=\sum_{v\in B}J_v(bX),\qquad
 C_b=\sum_a L_{X_a}^2,\qquad
 l_r(z)=\prod_{\substack{0\le l\le K\\l\ne r}}
                       \frac{z-\mathfrak c_l}{\mathfrak c_r-\mathfrak c_l}.
\end{equation}
The function \(b\) lives on the normalization.  Only its Laurent
series at the fixed test discs are used on \(C_t\).
No assertion that \(X\mapsto L_X\) is a Lie algebra action
on the whole test space is needed.

Let \(B_t\) be the polynomial of degree at most \(K\)
interpolating \(z\mapsto t^{-z/(2\kappa)}\) at the Casimir
values \(\mathfrak c_0,\ldots,\mathfrak c_K\).  Thus
\(B_t=\sum_{r=0}^K t^{-\Delta_r}l_r\).
We apply one rescaling to the entire space of sections.  Define
\begin{equation}\label{real:jet}
 [R_e]=\lim_{t\downarrow0}
 \left[s\longmapsto\big(u\longmapsto
     \mathcal E_{e,t}(s)(B_t(C_b)u)\big)\right],
 \qquad R_e:H\longrightarrow\mathcal D_B^* .
\end{equation}
This is a projective limit with a single scalar for all
sections and tests.  More precisely, take the limit after
restriction to each sufficiently large finite-dimensional test
space in an increasing exhaustion.  The limits will agree upon
restriction.  One can fix a representative by setting one
nonzero matrix entry equal to one.

Write \(C_b^{\mathsf t}\) for the transpose on the space of
linear forms on the tests.  Define
\begin{equation}\label{real:lines}
 H_e(m)=\ker\big((C_b^{\mathsf t}-\mathfrak c_m\id)R_e\big),
 \qquad H_{P,x}=\bigcap_{e\in E}H_e(\kappa x_e-1).
\end{equation}
We prove below that \(R_e\) is injective with invariant image
and that the \(H_{P,x}\) give a decomposition of \(H\) into
lines.  In particular the prescription uses only the action of
\(C_b^{\mathsf t}\) on a finite-dimensional space.

Let \(\Phi_{P,o}\) be the direct sum of any nonzero maps
\(\mathcal R_x\to H_{P,x}\).  Define
\begin{equation}\label{real:angle}
 \widehat\Theta_{\gamma,k}(o)=
       \Phi_{P,o}\Theta^P_{\gamma,k}\Phi_{P,o}^{-1},\qquad
 F_\gamma=2\cos\widehat\Theta_{\gamma,k}(o).
\end{equation}
Equivalently one can compute the angle using only the cuff
\(\gamma\).  On \(\operatorname{im}R_\gamma\) take the square
root with positive eigenvalues.  Since
\(2\mathfrak c_m+1=(m+1)^2\), the definition reads
\begin{equation}\label{real:one-cuff}
 \widehat\Theta_{\gamma,k}(o)=
   \frac{\pi}{\kappa}\,
   R_\gamma^{-1}\sqrt{\,2C_b^{\mathsf t}+\id\,}\,R_\gamma .
\end{equation}
The inverse is taken on the image.  At \(\sigma\) use
endomorphism transport from \(o\).
With \(p_0(X)=1,\ p_1(X)=X,\ p_{j+1}(X)=Xp_j(X)-p_{j-1}(X)\),
the operators and their differences from ordinary Toeplitz
quantization are
\begin{equation}\label{probe:all}
 \begin{aligned}
 Q_j^{\mathrm{geom}}
   &=\Phi_{P,o}Q^P_{\gamma,j,k}\Phi_{P,o}^{-1}=p_j(F_\gamma),\\
 \delta_j^{\mathrm{geom}}&=Q_j^{\mathrm{geom}}-T_{\chi_j},\qquad
 \mathcal Q^{\mathrm{geom}}_{\gamma,j,k}(\sigma)
   =\mathcal T^{(k)}_{\sigma,o}Q_j^{\mathrm{geom}},
                    \qquad 0\le j\le K .
 \end{aligned}
\end{equation}
The choices in \(\Phi_{P,o}\) cancel already in
\eqref{real:angle}.  The differences \(\delta_j^{\mathrm{geom}}\)
are used to study the asymptotics.  None is required in the
construction.

\subsection{The Andersen--Ueno comparison for pointed surfaces}
\label{real:comparison}
We now introduce the modular functor for the proof of the comparison.
Let \(\mathbb V_K\) be the Witten--Reshetikhin--Turaev space for
the marked surface with colour \(K\) at \(p\).
By \cite[Theorem~9.4]{BLtheta} we have the uniformization map
\[
 b_o:H_o^{(k)}\longrightarrow
      \mathbb V^\dagger_{K\omega_1}(C,p,\mathfrak{sl}_2,K)
\]
to the space of conformal blocks.  Indeed in that theorem
\(r=2\), \(d=1\) and \(r/\gcd(r,d)=2\), giving both level \(2k\)
and highest weight \(2k\omega_1\).  Write \(I_{2,K}\) for the
isomorphism of Andersen and Ueno \cite[Theorem~1.1]{AU4}.
Evaluate flat sections at \(o\), choosing a trivialization of
the one-dimensional anomaly factor there, and put
\begin{equation}\label{probe:iso}
 J_o=b_o^{-1}\operatorname{ev}_o I_{2,K}:
                         \mathbb V_K\longrightarrow H_o^{(k)} .
\end{equation}
Only conjugation by this map will occur.

\begin{lemma}\label{probe:horizontal}
The family \(J_o\) is projectively horizontal for the Hitchin
connection over pointed Teichm\"uller space.  In particular for
the pointed action and any compatible extended lift,
\[
 [P^{(k)}_{o,\varphi o}\rho_\varphi(o)]
       =[J_o Z(\varphi)J_o^{-1}].
\]
\end{lemma}
\begin{proof}
We include the argument for degree one since
\cite[Theorem~1.3]{AU4} treats trivial determinant and the
weight \(K\omega_1\) lies on the affine wall.  We use the construction
of the Sugawara heat operator \cite[Section~8]{LaszloWZW},
\cite[Sections~3 and~6.2]{BMWGeometrization} on the uniformization
above.  Work over a small contractible polydisc \(B\) in pointed
Teichm\"uller space, with marked family \(\mathcal C\to B\),
section \(p\) and a local coordinate \(z_p\) vanishing along
\(D=p(B)\).  We use its formal expansion for uniformization.

\emph{The relative holomorphic line.}
Let \(\pi:\mathfrak N\to B\) be the relative moduli space with
determinant \(\Ocal_{\mathcal C}(D)\) on the curves.  We first
identify it holomorphically with \(B\times\mathcal N\) carrying
the total complex structure of
Subsection~\ref{subsec:holomorphic-families}.  The fiberwise
Narasimhan--Seshadri identification gives the prescribed complex
structure in the vertical directions.  Indeed, for a twisted
representation \(\varrho\), the adjoint system extends over the
marking, and the complex structure on
\(H^1(\Sigma,\operatorname{Ad}\varrho)\) is determined by the
Hodge star of the closed curve \cite[Section~2]{Faithfulness}.
In particular it is pulled back under the map forgetting the
marking.

For the horizontal directions fix \(\varrho\).  The marking and
contractibility of \(B\) identify the fundamental group of
\(\mathcal C\setminus D\) with that of a punctured fiber.
The associated flat bundle on this complement has locally
constant transition functions and is therefore holomorphic.
Near \(D\) take a multivalued parallel frame \(e\) of determinant
one.  Its monodromy is \(-\id\).  Declare \(z_p^{-1/2}e\) to be
a regular frame across \(D\).  The signs cancel, and its determinant
relative to the flat determinant frame is \(z_p^{-1}\), giving
\(\Ocal_{\mathcal C}(D)\).  A change of defining coordinate
multiplies the frame locally by a holomorphic unit.  The projective
connection extends over the disc.  On each fiber it combines with
a constant-curvature determinant metric to give the irreducible
projectively unitary connection corresponding to \(\varrho\).
We have therefore constructed a holomorphic section of
\(\mathfrak N\).  In particular, when only \(p\) moves on a fixed
curve \(C\), the projectivization stays fixed.  The vector bundles
differ by tensoring with the local square root of
\(\Ocal_C(p-p_0)\) starting at the trivial line at \(p_0\), as is
seen by taking determinants.

The transition matrices before quotienting depend holomorphically
on the representation matrices, allowing complex matrices with the
same determinant and peripheral relation near a stable point.
The classifying map on the stable locus thus restricts smoothly to
local slices of the unitary representation space.  The resulting
smooth fiberwise identification has complex-linear differential on
both summands of the total tangent bundle, hence is biholomorphic.

Write \(\mathcal A\) for the relative determinant line at level
\(K=2k\) used in uniformization, and \(\mathcal F\) for the
holomorphic prequantum power on \(B\times\mathcal N\) of
Subsection~\ref{subsec:holomorphic-families}.  Both restrict to
\(\mathcal L^k\) by the degree-one normalization above.
For \(\mathcal R=\mathcal A\otimes\mathcal F^{-1}\) we have
\(h^0(\mathfrak N_b,\mathcal R_b)=1\) on every connected compact
fiber.  Since \(\pi\) is proper and smooth, Grauert's theorem
and base change give a line
\(\pi_*\mathcal R\) on \(B\).  The evaluation map
\[
 \pi^*\pi_*\mathcal R\longrightarrow\mathcal R
\]
is an isomorphism since it is so on each fiber.  After a local
trivialization of this base line the two lifts can thus be compared
on the same holomorphic line.  Changing that trivialization adds
only a scalar one-form.

\emph{Descent and comparison.}
The uniformizing Grassmannian and the homogeneous line are fixed
up to a line from the base.  The embedding of the outside algebra
varies with the curve.  By
\cite[Lemma~9.3]{BLtheta} the lifted conjugation used in
\eqref{probe:bracket} realizes the dual action for the module
of weight \(K\omega_1\).

Lift a holomorphic base field \(V_0\) to a meromorphic field \(X\)
regular off the section, written \(V_0+v_0(z_p)\partial_{z_p}\)
there in formal coordinates.  Such lifts exist locally by allowing
sufficiently high pole order.  In the convention of
\cite[(3.8)]{BMWGeometrization} the dual TUY operator, up to a
scalar, is \(D_X=V_0+T[v_0]^{\mathsf t}\), with \(T[v_0]\) the
Sugawara operator.  The transpose of the normally ordered quadratic
expression acts on local sections of the homogeneous line.  To
check this, bound the lattices by
\(z_p^N\mathcal O^2\subset\Lambda\subset z_p^{-N}\mathcal O^2\),
where \(\mathcal O=\Cbb[[z_p]]\).  A mode of index at least
\(2N\) acts trivially on the quotient by \(z_p^N\mathcal O^2\)
of both the lattice and the reference lattice.  It therefore
acts trivially on their relative determinant, also in families.  Conjugation by
\(t_p\) shifts the indices by at most one.  In a transposed product
with one large positive and one negative mode the positive mode
acts last and vanishes on evaluation.  Two nonnegative modes of
the same basis element commute, so the larger may again act last.
Since \(v_0\) has finite pole order only finitely many terms remain
on each bounded piece.  For each fixed finite-type family of jets,
the map from the corresponding infinitesimal thickening to
\(\mathrm{Gr}\) factors through a bounded piece.  The same argument
therefore applies after enlarging \(N\) for that family.

For a varying outside current the Sugawara commutator gives
\[
 [D_X,\mathsf J(a)]=\mathsf J(V_0a+v_0\partial_{z_p}a).
\]
Indeed \(\mathsf J(a)=-J(a)^{\mathsf t}\) for the positive-level
current \(J(a)\), and
\([L_n,J_b(m)]=-mJ_b(n+m)\) for the Virasoro modes \(L_n\).
The right hand side is again an outside current.  Thus \(D_X\)
takes invariant local sections to invariant local sections.
The orbit argument of \cite[Proposition~7.4]{BLtheta} applies on
the inverse image of each open of the stable moduli space, since
the entire outside orbit lies in that inverse image.  To descend
in the family take \'etale local lifts to the uniformization, as
in \cite[Section~8]{LaszloWZW}, and restrict the output along each
lift.  On overlaps these sections agree at every geometric point
by the orbit argument and hence agree on the smooth reduced overlaps.
The central stabilizer acts trivially on the descended line.

Iterated commutators with pulled-back functions show that the
vertical order downstairs is at most two.  Stability equals
semistability here.  Thus the descended operator \(D^{\rm TUY}_{V_0}\)
is defined over the whole smooth fiber and induces TUY on global
sections.  Let \(D^{\rm H}_{V_0}=\nabla^t_{V_0}+u(V_0)\) be the
pulled-back Hitchin lift of \eqref{eq:moduli-connection}.  On the
common line both operators satisfy
\[
 [D^{\rm TUY}_{V_0},\pi^*a]=[D^{\rm H}_{V_0},\pi^*a]
                       =\pi^*(V_0a)\id
 \qquad(a\in\Ocal_B).
\]
Their difference on holomorphic germs is therefore vertical
of order at most two.  To see that its coefficients are holomorphic
on each fiber, extend any fiber germ locally to a holomorphic germ
on the total space in relative holomorphic coordinates and a
holomorphic frame.  The TUY output is holomorphic by descent.
The Hitchin output is holomorphic along the fiber by the local
preservation equation of Corollary~\ref{cor:moduli-connections}.
The difference restricted to the fiber is independent of the
extension by verticality.  Applying it to the coordinate monomials
of degrees zero, one and two recovers its coefficients successively
as holomorphic functions on the fiber.

We have thus obtained a global holomorphic differential operator
on each \(\mathcal L^k\), hence a scalar by
Corollary~\ref{cor:moduli-connections}.  For a base field of type
\((0,1)\) the Hitchin correction vanishes by
\eqref{eq:moduli-connection}, so both \((0,1)\) parts are the
Dolbeault operator of the common direct image.  This proves
projective horizontality of \(b_o\) over pointed Teichm\"uller
space, including directions tangent to the fibers of the
forgetful map.

Uniformization is natural for pointed isomorphisms.  Changes of
formal parameter intertwine the reparametrized currents, leaving
only scalar ambiguity by irreducibility.  The isomorphism \(I_{2,K}\)
intertwines the extended actions.  Evaluating flat sections at the
base point gives precisely the change of marking followed by the
return transport in the assertion.
\end{proof}

Denote by \(\mathbb V_K(\gamma;m)\subset\mathbb V_K\) the
image of the gluing summand with cut label \(m\) at \(\gamma\).

\begin{theorem}[Real polarization and the Andersen--Ueno isomorphism]
\label{probe:exact}
The limits \eqref{real:jet} give the decomposition
\(H=\bigoplus_{x\in{\rm BS}_{P,k}}H_{P,x}\) into lines.
Under \(J_o\) these are the summands obtained by cutting along
\(P\) with labels \(m_e=\kappa x_e-1\).  For every \(\sigma\),
\begin{equation}\label{real:identified-angle}
 J_\sigma^{-1}\widehat\Theta_{\gamma,k}(\sigma)J_\sigma
     =\bigoplus_{m=0}^K \frac{(m+1)\pi}{\kappa}\,
                        \id_{\mathbb V_K(\gamma;m)} .
\end{equation}
For every \(0\le j\le K\),
\begin{equation}\label{probe:comparison}
 \boxed{\displaystyle
 \frac{\sin((j+1)\widehat\Theta_{\gamma,k}(\sigma))}
      {\sin\widehat\Theta_{\gamma,k}(\sigma)}
 =\mathcal Q^{\mathrm{geom}}_{\gamma,j,k}(\sigma)
 =J_\sigma Z(\gamma,j)J_\sigma^{-1}.}
\end{equation}
The angle and character operators are independent of the
completion to \(P\) and the choices in the degeneration.
They are parallel and equivariant for the pointed action.
\end{theorem}

\begin{proof}
\emph{Testing a transported section.}
We now use factorization to prove the assertions about the
geometric limit.  Under the affine Borel--Weil identification
of \cite[Sections~7--9]{BLtheta} the geometric test factors are the
integrable modules of level \(K\), with highest weights
\(K\omega_1\) at \(p\) and zero at the ordinary point, if present.
Indeed, in the restricted dual the reference evaluation is a
nonzero degree-zero vacuum vector for the untwisted action and
is cyclic by irreducibility.  The affine automorphism of
\cite[Lemma~9.3]{BLtheta} at \(p\) preserves cyclicity since it
is onto.
The dual of the pullback to the product of Grassmannians gives
exactly the evaluation of the corresponding block on these
tests, up to the common scalar above.  To see this with the
extra point, infinitesimal descent gives the Ward identity
for the algebra regular off \(B\).  The sum of local central
cocycles is zero by residues, and the splitting is unique
since this algebra is perfect.  Restricting the ordinary factor
to the reference evaluation recovers the original one-point
pullback.  Propagation of the vacuum
\cite[Proposition~2.3 and Corollary~2.4]{BeauvilleFusion}
then determines the extension.

Fix the cuff \(e\).  Use the gluing isomorphism of
\cite[Theorem~12.1, Proposition~12.2 and Section~14.4]{AU2}
and its compatibility with the isomorphism of modular functors
\cite[Theorem~1.1 and Section~7]{AU4}.  It suffices to compute
\eqref{real:jet} on the summand with cut label \(m\).
By Lemma~\ref{probe:horizontal} and the sewing formula
\cite[(80) and Theorem~14.6]{AU2}, up to a common scalar
the unfiltered evaluation is
\begin{equation}\label{real:sewn-test}
 \sum_{a\ge0}t^{\Delta_m+a}
           \Psi_m(u\otimes\Gamma_{m,a}).
\end{equation}
Here \(\Psi_m\) is the block on the normalization and
\(\Gamma_{m,a}\) is the inverse pairing tensor of the two
degree \(a\) pieces at the branches.  In particular
\(\Gamma_{m,0}\in V_m\otimes V_m^*\) is nondegenerate, with
\(V_m=\Sym^m\Cbb^2\).  For a disconnected normalization
use the tensor product of the component spaces.  All summands
use the same abelian factor and the same lift of projective
Hitchin transport.  Thus removing this common scalar in
\eqref{real:sewn-test} is legitimate in the projective
limit.  Changes of normalization of the individual pairings
are constant in \(t\) and do not affect the kernels.

\emph{Convergence in the plumbing coordinates.}
For this sewing and the one in Lemma~\ref{real:test} we use
\cite[Theorem~13.1]{GuiSewing} at each fixed level \(K\).
The affine current blocks are the blocks of the simple affine
vertex algebra \(L_K(\mathfrak{sl}_2)\).  Indeed the current
invariance description for the universal affine algebra is
\cite[Remark~9.3.10 and Example~10.2.2]{FBZ}.  The integrable
modules factor through the simple quotient.  The propagated
vacuum insertion therefore annihilates the defining ideal near
the markings and hence on each component by analytic continuation.

The modules are generated by their finite ground spaces.
For \(C_2\)-cofiniteness, the commutative \(C_2\)-quotient is
generated by the current classes, since modes of index at most
\(-2\) give zero there.  The vacuum relation
\(E_+[-1]^{K+1}\mathbf1=0\) and its \(\mathrm{SL}_2\)-translates
make the classes of three linearly independent nilpotents in
\(\mathfrak{sl}_2\) nilpotent.  They generate the quotient, so it
is finite dimensional.

Take disjoint sewing discs away from the remaining markings and
retain a vacuum marking on any component otherwise left unmarked.
The contragredient pairing is the invariant pairing in
\eqref{real:sewn-test} up to a constant, and \(L_0\) acts in
degree \(a\) by \(\Delta_m+a\).  Thus Gui's reduced sewing series
is precisely the series after removing \(t^{\Delta_m}\).
It converges absolutely and locally uniformly near zero on every
finite input.  This also applies to a finite list of current
derivatives.  No estimate uniform in the level is used here.

\emph{Separation of the exponents.}
For \(a\le D\) the Ward identity for \(bX\) on the normalization
moves \(L_X\) from \(u\) to \(-X[0]\) at the plus branch.
Indeed the positive modes of index greater than \(D\) annihilate
the states of degree \(a\) and the constant term at the minus
branch is zero.  Moving a word reverses its order, but the zero
modes preserve the degree and the quadratic Casimir is unchanged.
Expand \(B_t(C_b)\) as the sum of the
\(t^{-\Delta_r}l_r(C_b)\).  Each \(l_r(C_b)\) acts in this
coefficient as the polynomial \(l_r\) of the ordinary
\(\mathfrak{sl}_2\) Casimir at the plus branch.

Every highest weight \(l\) in degree \(a\) there satisfies
\(l\le m+2a\).  Indeed negative modes applied to \(V_m\)
span that degree, at most \(a\) such modes occur and each
transforms in the adjoint representation \(V_2\).  The polynomial
\(l_r\) eliminates every type \(l\le K\) except \(r\).
A surviving type is therefore \(r\) or greater than \(K\).
If \(r>m\) this requires \(a\ge(r-m)/2\), whereas
\begin{equation}\label{real:gap}
 0<\Delta_r-\Delta_m
   =\frac{(r-m)(r+m+2)}{4\kappa}<\frac{r-m}{2}.
\end{equation}
For \(r<m\) the exponent \(\Delta_m\) itself exceeds
\(\Delta_r\).  All terms with \(a>D\) have exponent greater
than \(\Delta_K\), even before filtering.  They form a
convergent tail for each \(r\) since \(l_r(C_b)\) simply
replaces the test by another fixed one.  Thus the \(r\)-th term
of the interpolation sum on the \(m\)-summand has limit
\[
 \begin{cases}
   u\longmapsto\Psi_m(u\otimes\Gamma_{m,0}),&r=m,\\
   0,&r\ne m.
 \end{cases}
\]
Summing gives the limiting form
\(u\mapsto\Psi_m(u\otimes\Gamma_{m,0})\).  The same Ward
identity with \(a=0\) shows that this form is an eigenvector
of \(C_b^{\mathsf t}\) of eigenvalue \(\mathfrak c_m\) whenever
it is nonzero.  Thus even integral differences of exponents
and coincident twist phases cause no ambiguity.

\emph{Detection of the whole summand.}
Suppose this limiting form vanishes for all tests.  Replacing
\(u\) by words in the \(L_X\)'s shows that the block also
vanishes on \(u\otimes(T\otimes\id)\Gamma_{m,0}\) for every
\(T\in\End V_m\).  Indeed the zero modes generate the full
matrix algebra on \(V_m\) by irreducibility.  By nondegeneracy
these tensors span \(V_m\otimes V_m^*\).  Restriction to the
two ground spaces with arbitrary tests at \(B\) is injective
by \cite[Proposition~2.3]{BeauvilleFusion}, applied on each
component, which is why a test point was retained on each one.
It follows that \(\Psi_m=0\).

The distinct \(\mathfrak c_m\)'s separate the images of
different summands.  Hence \(R_e\) is injective, its image is
invariant under \(C_b^{\mathsf t}\), and \(H_e(m)\) is precisely
the image under \(J_o\) of the summand with cut label \(m\),
with zero space for an absent label.  This also proves convergence
in the sense of \eqref{real:jet}.  Indeed \(H\) is finite
dimensional, so finitely many tests suffice for injectivity.
On every larger test space the convergent matrix after the
common scalar removal has nonzero limit.  To determine
\eqref{real:lines} one need only include also the images of
the finitely many tests under \(C_b\).

\emph{All cuffs and all colours.}
By compatibility with successive gluings
\cite[Theorem~12.4]{AU2}, these single-cuff
decompositions have the common refinement given by the full
pointed pants decomposition.  Its trinion spaces have dimension
one for \eqref{real:triangles} and zero otherwise by the
rank-two fusion rule \cite[Sections~4 and~9]{BeauvilleFusion}.
At the inserted pants, one weight is \(K\), forcing the other
two to sum to \(K\).  This agrees with the reflected incidence
and leaves just the one free label \(m_\gamma\).  Hence the
nonzero intersections in \eqref{real:lines} are exactly the
stated lines, each occurring once.  On their sum for a fixed
\(m_\gamma=m\), multiplication in \eqref{real:multiplication}
has value \((m+1)\pi/\kappa\).  This proves
\eqref{real:identified-angle} at \(o\), and hence at every
\(\sigma\) by Lemma~\ref{probe:horizontal}.

On the \(m_\gamma=m\) summand the curve operator has eigenvalue
\[
 \frac{S_{mj}}{S_{m0}}
   =\frac{\sin((j+1)(m+1)\pi/\kappa)}
          {\sin((m+1)\pi/\kappa)}
\]
by \cite[Sections~5 and~7]{AU3} and \cite[Section~1]{BEK}.
This is the value of the unchanged character in
\eqref{real:multiplication} on every one of the corresponding
real leaves.  Applying the character to
\eqref{real:identified-angle} proves \eqref{probe:comparison}.
In colour one the values \(2\cos((m+1)\pi/\kappa)\) are
distinct, so the angle in \((0,\pi)\) is determined by this
operator.  Independence and pointed covariance follow as well.
\end{proof}

The construction determines the angle and its spectral subspaces
without fixing a phase or a norm on the individual line maps.
It makes no assertion that the map \(\Phi_{P,o}\) with arbitrary
such choices is unitary.

\subsection{Mapping class equivariance and the choice of lift}
\label{real:equivariance}
We spell out the group acting in Theorem~\ref{probe:exact}.
The angle uses the pointed isotopy class of the cuff and the
lift of the holonomy fixed above.  Let \(\varphi\) be a pointed
mapping class, transporting the determinant data as in
Subsection~\ref{s4v16:naturality}.

\begin{proposition}\label{real:mcg}
At every level the action satisfies
\begin{equation}\label{real:covariance}
 \begin{aligned}
 \operatorname{Ad}_{\rho_\varphi(\sigma)}
       \widehat\Theta_{\gamma,k}(\sigma)
   &=\widehat\Theta_{\varphi\gamma,k}(\varphi\sigma),\\
 \operatorname{Ad}_{\rho_\varphi(\sigma)}
       \mathcal Q^{\mathrm{geom}}_{\gamma,j,k}(\sigma)
   &=\mathcal Q^{\mathrm{geom}}_{\varphi\gamma,j,k}(\varphi\sigma).
 \end{aligned}
\end{equation}
In particular, for \(U_\varphi=P^{(k)}_{o,\varphi o}\rho_\varphi(o)\)
the action at a fixed base point is
\[
 \operatorname{Ad}_{U_\varphi}\mathcal Q^{\mathrm{geom}}_{\gamma,j,k}(o)
        =\mathcal Q^{\mathrm{geom}}_{\varphi\gamma,j,k}(o)
\]
and likewise for the angle.  A central twist \(h\in H^1(\Sigma,\mathbb Z/2)\)
with \(d=\langle h,[\gamma]\rangle\in\{0,1\}\) acts by
\begin{equation}\label{real:central}
 \widehat\Theta_{\gamma,k}\longmapsto
    (-1)^d\widehat\Theta_{\gamma,k}+d\pi\id,\qquad
 \mathcal Q^{\mathrm{geom}}_{\gamma,j,k}\longmapsto
    (-1)^{jd}\mathcal Q^{\mathrm{geom}}_{\gamma,j,k}.
\end{equation}
For even colours, and for every colour on separating curves,
the conjugation action on the corresponding character operators
factors through \(\operatorname{Mod}(\Sigma)\).
\end{proposition}

\begin{proof}
Transport of the cuff carries its real tori to the tori for
the transported pants decomposition and preserves the indicated
coordinate.  In the holomorphic space one may transport all
the data of \eqref{real:jet}, including the marked plumbing,
test discs and current jets.  Naturality of uniformization and
projective horizontality carry the kernels in \eqref{real:lines}
to the corresponding kernels.  Equivalently, this follows from
\eqref{real:identified-angle} and naturality of cutting.
The scalars on the lines and the scalar in the lift disappear
under conjugation.  The character formula and endomorphism
transport give both assertions in \eqref{real:covariance} and
the fixed-base version.

Consider an isotopy of the cuff on the closed surface transverse
to \(p\).  At a crossing the two nearby cuffs cobound
an annulus containing \(p\).  Use them as the two boundaries
of the inserted pair of pants.  On each joint line
the two labels are \(m\) and \(K-m\), so the two angles add to
\(\pi\).  A point push contributes the intersection number of
its path with the cuff modulo two, which is \(d\) under the
\hyperref[sec:central-twists]{central twist convention}.
The identity \(\chi_j(\pi-\theta)=(-1)^j\chi_j(\theta)\)
gives \eqref{real:central}.  For a separating curve every closed
push path has \(d=0\).  For even \(j\) the sign is trivial for
either value of \(d\).  The factorization follows since point
pushes generate the kernel of forgetting \(p\).
For a nonseparating curve a push with \(d=1\) exists, so a
nonzero odd-colour operator requires the lift.
\end{proof}

For even \(j\) the operator depends only on the unpointed isotopy
class.  For a separating curve the action descends even for odd
\(j\), but the choice of side of the marked point still matters.
Two parallel cuffs bounding an annulus containing \(p\) have
opposite odd-colour operators.  For example, at \(K=2\) in genus
three, with the genus-one side away from \(p\), the cut labels
\(0,2\) have multiplicities \(18,10\) by the fusion rules
(cf.~\eqref{probe:first-cut}).  The fundamental operator has
eigenvalues \(\sqrt2,-\sqrt2\), so its trace changes from
\(8\sqrt2\) to \(-8\sqrt2\) on crossing \(p\).

\subsection{The Dehn twist as a function of the angle}
\label{au:twist}
The character formula in Theorem~\ref{probe:exact} also
determines the geometric twist with vacuum phase one.  In the
rank-two theory the Andersen--Ueno identity
\cite[Propositions~5.1, 5.2 and~7.6]{AU3} reads
\begin{equation}\label{au:modular}
 Z(t_\gamma)=\sum_{j=0}^K c_j Z(\gamma,j),\qquad
 \sum_{j=0}^K c_j\frac{S_{mj}}{S_{m0}}=d_m
 \quad(0\le m\le K).
\end{equation}
Here \(S\) is the modular matrix and \(d_m\) is the twist phase
on the summand with cut label \(m\).  Put \(\alpha=\pi/\kappa\)
and let \(\varepsilon=\pm1\) specify the twist convention.  The
rank-two sine matrix and the vacuum-normalized phases
\cite[Section~1, p.~3 of the preprint]{BEK} give
\begin{equation}\label{au:numbers}
 \sum_{m=1}^{\kappa-1} c_{m-1}
       \frac{\sin(mn\alpha)}{\sin(n\alpha)}
 =d_{n-1}=e^{\varepsilon i\alpha(n^2-1)/2},
 \qquad 1\le n<\kappa .
\end{equation}
Put \(u_m=e^{-\varepsilon i\alpha m^2/2}\) and
\(\mathfrak g=\sum_{m=0}^{2\kappa-1}u_m\).  Then
\begin{equation}\label{au:coeff}
 c_{m-1}=\eta\sqrt{2/\kappa}\,\sin(m\alpha)u_m,\qquad
 \eta=\left(-\varepsilon i\,e^{\varepsilon i\alpha}
                    \mathfrak g/\sqrt{2\kappa}\right)^{-1}.
\end{equation}
Indeed \(u_m\) has period \(2\kappa\).  In
\(|\mathfrak g|^2\) the sum over the second index at fixed difference
\(h\) vanishes unless \(h=0\bmod 2\kappa\), so
\(|\mathfrak g|=\sqrt{2\kappa}\).  Completing the square gives
\[
 \sum_{m\bmod 2\kappa} u_m e^{i l m\alpha}
       =\mathfrak g e^{\varepsilon i l^2\alpha/2}.
\]
Expanding the product of sines into cosines now gives
\[
 \sum_{m=1}^{\kappa-1}u_m\sin(m\alpha)\sin(mn\alpha)
 =\frac{\mathfrak g}{4}
 \left(e^{\varepsilon i(n-1)^2\alpha/2}
       -e^{\varepsilon i(n+1)^2\alpha/2}\right).
\]
Substitution proves \eqref{au:numbers}.  Discrete sine orthogonality
gives uniqueness, and \eqref{au:coeff} gives
\(c_j\ne0\) and \(\sum_{j=0}^K|c_j|^2=1\).

Set \(\Theta=\widehat\Theta_{\gamma,k}(\sigma)\).  On
\(J_\sigma\mathbb V_K(\gamma;m)\), the angle is
\((m+1)\pi/\kappa\) by \eqref{real:identified-angle}.
Substituting this value into \eqref{au:numbers} gives
\begin{equation}\label{real:twist}
 \sum_{j=0}^K c_j\mathcal Q^{\mathrm{geom}}_{\gamma,j,k}(\sigma)
  =\exp\!\left(\frac{\varepsilon i\kappa}{2\pi}
       \left(\Theta^2-\frac{\pi^2}{\kappa^2}\id\right)\right)
  =J_\sigma Z(t_\gamma)J_\sigma^{-1}.
\end{equation}
By Lemma~\ref{probe:horizontal} this fixes the linear
normalization of the projective Hitchin return along \(t_\gamma\).

\subsection{The difference from ordinary Toeplitz quantization}
\label{real:defect-section}
The character recursion in \eqref{probe:all} gives
\((Q_1^{\mathrm{geom}})^2=\id+Q_2^{\mathrm{geom}}\).
For \(f=\chi_1\) the first two differences from ordinary
Toeplitz quantization are therefore
\[
 \delta_1^{\mathrm{geom}}=F_\gamma-T_f,\qquad
 \delta_2^{\mathrm{geom}}=F_\gamma^2-T_{f^2}.
\]
To see the effect of compression, let \(\Pi_k\) be the Bergman
projection.  Since \(\chi_2=f^2-1\) and \(f\) is real, we have
\begin{equation}\label{probe:defect}
 \id+T_{\chi_2}-T_f^2
    =B_f^*B_f,\qquad B_f=(\id-\Pi_k)M_f|_H .
\end{equation}
Here \(M_f\) denotes multiplication by \(f\).  For nonconstant
\(f\) the right side is positive definite.  Otherwise \(fs\) would
be holomorphic for some nonzero holomorphic section \(s\), making
the real function \(f\) holomorphic off the zero set of \(s\) and
hence constant.  For instance, when \(\gamma\) is nonseparating
take its holonomy to be \(A_1\), put \(B_1=\id\),
\(A_2=\mathbf i\), \(B_2=\mathbf j\) in the unit quaternions and
take all other handles trivial.  Then \(A_1\) varies freely.
In the convention of Subsection~\ref{s4v3:first-order-natural}
the defect in \eqref{probe:defect} is
\((2k)^{-1}T_{|df|^2}+O(k^{-2})\).

\subsection{The sewing test on the Bohr--Sommerfeld lines}
\label{real:estimate}
The eigenvalues in \eqref{real:multiplication} by themselves give
no control of the holomorphic operator norm.  We will estimate
multiplication on all the lines at once.  The key is to test
a section on a path starting at the original marked point \(p\).
We split the weight \(K\) at \(p\) into weight \(K-1\) at
that same marking and a single weight one at the variable \(x\).
Sewing gives the initial value and an exact identity on each
angle space.  A first-order equation along the path will then
give the operator norm estimates on the fixed smooth moduli
space.  In particular we require no estimate uniform in \(k\)
on the degeneration in \eqref{real:jet}.

Write \(\mathcal E\) for the universal bundle on the
fixed-determinant stack.  Use determinant-normalized frames
along the path, with a regular determinant frame near \(p\).
In these frames the test is a matrix, or equivalently a
bilinear form by the alternating form on \(\Cbb^2\).  Write
\begin{equation}\label{real:test-space}
 A_x=\mathcal E_x^\vee\otimes\mathcal E_p^\vee,\qquad
 W_x=H^0(M,\mathcal L^k\otimes A_x),\qquad M=\mathcal N_o .
\end{equation}
Here \(A_x\) is the holomorphic bundle, with the determinant
normalizations used only in choosing frames along paths.  Fix a
nonzero determinant tensor at \(p\).  Then
\(A_p\simeq\End(\mathcal E_p)\), and the invariant alternating tensor \(\iota\) corresponds
to the identity.  The centre acts trivially on \(A_x\), so this
is a genuine bundle on \(M\) even at \(x=p\).  For all sufficiently
large \(k\), the \(W_x\) form a holomorphic vector bundle by
relative Serre vanishing and base change.  We henceforth work
at such levels, which suffices for a complete expansion.

Choose a path from \(p\) to a point \(b\) in a collar of \(\gamma\),
approaching from the component containing \(p\) in the separating
case.  It starts radially in the coordinate \(t=z_p(x)\).  Let
the circuit at \(b\) be a parallel copy of \(\gamma\).  Choose
a second parallel representative \(e\) of the same pointed cuff
just inside the circuit, disjoint from the access path.  Orient
the collar so that the circuit goes counterclockwise about the
inner boundary and give \(x\) a tangent frame of winding zero
in this annular coordinate.  Fix a compatible framed access
path with constant frame component initially.

\begin{lemma}\label{real:test}
There is a linear family \(L_x:H\to W_x\) along this path,
regular at \(p\) with \(L_p s=\iota s\).  Let \(L_b^\pm\)
be its continuations around the framed circuit in the two
directions, and \(\zeta=e^{\pi i/\kappa}\).  On the image in
\(H\) of every corrected real line \(\mathcal R_y\) one has
\begin{equation}\label{real:tested-line}
  \zeta L_b^+ +\zeta^{-1}L_b^-
       =2\cos(\pi y_\gamma)L_b .
\end{equation}
Consequently, on the whole space,
\begin{equation}\label{real:tested}
  L_b F_\gamma=\zeta L_b^++\zeta^{-1}L_b^- .
\end{equation}
\end{lemma}

\begin{proof}
\emph{A test at the original marking.}
For clarity we give the construction and the regularity check
at \(p\).  Denote the integrable level \(K\) module of finite
highest weight \(a\) by \(\mathcal H_a\).  Sew the block of a
theta section \(s\) at its existing weight \(K\) to the trinion
with weights \(K-1,1,K\).  Thus the weight at \(p\) becomes
\(K-1\), with a single fundamental insertion at the running
variable \(x\).  The trinion space is one dimensional by
\eqref{real:triangles}.  Use the sewing of
\cite[(80), Theorems~12.1 and~14.6]{AU2}, with convergence
in the chosen coordinates as in the proof of
Theorem~\ref{probe:exact}.  Fix the coordinate components of
the tangent vectors and continue horizontally.  All scalar
choices at the start are common to every \(s\).
We will also need the other channel
to compute the full residue in Lemma~\ref{real:regular}.

Here is the precise translation to \eqref{real:test-space}.
At \(p\) use the affine change of frame of
\eqref{probe:bracket}.  For the standard generators
\(E_+,E_-,H_0=[E_+,E_-]\), the change on modes is
\[
 E_+[n]\mapsto E_+[n+1],\qquad
 E_-[n]\mapsto E_-[n-1],\qquad
 H_0[n]\mapsto H_0[n]+K\delta_{n0}\id .
\]
This follows from \cite[(9.3)]{BLtheta}.  The lowest vector
of the ground space \(V_a\subset\mathcal H_a\) is highest of
weight \(K-a\) for the changed action.  The positive modes
and \(E_+[0]\) kill it and irreducibility is preserved by the
automorphism.

For \(a=0,1,2\) let the original lattice carry the finite
factor \(V_a^\vee\).  On \(\mathrm{Gr}\), sections of
\(\mathcal D^K\) tensored with this homogeneous bundle form
the full linear dual of \(\mathcal H_a\).  To see this, take
the dominant affine weight \(\Lambda=(K-a)\Lambda_0+a\Lambda_1\),
where \(\Lambda_0,\Lambda_1\) are the affine fundamental weights.
Under the projection from the affine flag variety to
\(\mathrm{Gr}\), the line of weight \(\Lambda\) restricts to
\(\mathcal O(a)\) on each fibre \(\mathbb P^1\).  Its fibre
cohomology is \(V_a^\vee\) in degree zero and vanishes in higher
degrees.  Base change and the projection formula on each finite
Schubert stage therefore give the indicated direct image, with
the level factor \(\mathcal D^K\).

Ordinary affine Borel--Weil on the flag variety
\cite[Theorem~4.1]{HongFlag}, with the identity Weyl element,
identifies the continuous dual of the section space with
\(\mathcal H_a\).  If \(S_\nu\) denotes the finite-dimensional
space of sections on a projective Schubert stage, the section
space is \(\varprojlim_\nu S_\nu\) and its continuous dual is
\(\varinjlim_\nu S_\nu^\vee\).  Taking the algebraic dual of
the latter recovers \(\varprojlim_\nu S_\nu^{\vee\vee}
=\varprojlim_\nu S_\nu\).  Evaluation at the reference
flag gives the highest weight line in the dual of the section
space.  Varying the flag in the reference fibre spans its
\(\mathrm{SL}_2\)-module \(V_a\).  Thus evaluation at the reference
lattice tests against the full ground space, and its iterated
current derivatives separate sections by cyclicity.

For \(x\ne p\) take \(a=1\), and use the outside trivialization
at \(x\).  Pullback to the Grassmannian identifies \(W_x\)
with the space of functionals on
\(\mathcal H_{K-1}\otimes V_1\) killed by
\(\mathfrak g\otimes A\), acting by the changed action at
\(p\) and evaluation at \(x\).  In one direction, extend to
the stack by the Hartogs argument of
Subsection~\ref{real:transfer} and use descent.  Conversely
infinitesimal invariance gives descent by
\cite[Propositions~6.4 and~7.4]{BLtheta}.  The orbit proof
there applies to the finite factors by trivializing the
pullback to the group by its action and testing components.
The central stabilizer acts trivially on the tensor product.
By the dual of \cite[Proposition~2.3]{BeauvilleFusion} these
are precisely the restrictions of the two-point blocks of
weights \(K-1,1\) to the ground states at \(x\).
In particular every element of \(W_x\) occurs as the value
of a local horizontal block at an ordinary point of the path.
The identification varies holomorphically in \(x\) in fixed
local coordinates.  Indeed at any \(x\ne p\) a finite set of
the lattice tests just described, with a basis at \(x\), gives
coordinates on \(W_x\).  Their determinant stays nonzero
nearby by base change, and their values on a holomorphic
block vary holomorphically.

\emph{The initial value in a regular frame.}
Use both channels of the splitting.  For \(a=0,2\) the
same flag argument in relative degree \(a\) identifies the
blocks at \(p\) of weight \(K-a\) with the corresponding
summand \(W_p^{(a)}\) of \(W_p\), using the fixed determinant
tensor and \(V_1^\vee\otimes V_1^\vee=V_0^\vee\oplus V_2^\vee\).
Indeed one can go in the reverse direction by extending
sections to the stack and pulling back to the Grassmannian.
In particular \(W_p^{(0)}=\iota H\).  Both trinion spaces
with labels \(K-1,1,K-a\) have dimension one.  Keep an
auxiliary vacuum away from the sewing disc on any component
which would otherwise have no marking.  Its propagation
commutes with gluing by \cite[Proposition~12.2]{AU2}.

Write \(z=z_p\).  In the trinion coordinate \(\xi\) take
the two inputs at \(0,1\) and the output at infinity.
Plumbing by \(z(1/\xi)=t\) gives \(z=t\xi\), so the original
curve has points at \(0,t\).  For \(v\) of degree \(d'\) in
\(\mathcal H_{K-1}\) and \(u\in V_1\), write \(Y^a_t(v,u)\)
for the resulting state in the degree completion of
\(\mathcal H_{K-a}\).  Its component of degree \(n\) has factor
\[
 t^{\Delta_{K-a}+n-\Delta_{K-1}-d'-\Delta_1}.
\]
Indeed the sewing contributes \(t^{\Delta_{K-a}+n}\).
Changing the two input coordinates from \(\xi,\xi-1\)
to \(z,z-t\) acts on each argument by \(t^{-L_0}\)
by \cite[(13)--(15), Theorem~4.5]{AU2}, first on the
positive ray and then by continuation.  This gives the
fixed tangent frames used here.  The anomaly line is pulled
back from the constant unmarked curve and we trivialize it by
parallel transport.

We check the scalar normalization in these coordinates.
Let \(Y^a\) be the trinion map at unit scale, allowing descendants
on both inputs.  The Virasoro Ward identity for
\(\xi\partial_\xi\) on the trinion
\cite[Example~10.2.2]{FBZ} gives
\[
 L_0Y^a(v,u)-Y^a(L_0v,u)-Y^a(v,L_0u)=Y^a(v,L_{-1}u).
\]
Indeed the field is \((1+w)\partial_w\) at \(w=\xi-1\) and
\(-w\partial_w\) at \(w=1/\xi\).  Differentiating
\(Y^a_t(v,u)=t^{L_0}Y^a(t^{-L_0}v,t^{-L_0}u)\) and using
\([L_0,L_{-1}]=L_{-1}\) now gives
\[
 \partial_tY^a_t(v,u)=Y^a_t(v,L_{-1}u).
\]
This holds degree by degree and, by local normal convergence,
after testing the sewn block on any simply connected subdomain
of the punctured disc with a fixed branch.  It gives the translation term of
\eqref{real:ward-ode} with no further \(t\)-dependent scalar.

Write \(A_t=A_{x(t)}\) and \(W_t=W_{x(t)}\).
At a lattice represented by \(l\), the transition from a
regular disc frame to the outside frame for determinant
\(\mathcal O_C(p)\) is \(h_l(z)=z^{-1}t_p l(z)\).  Put
\[
 g_0(z)=z^{-1/2}t_p,\qquad g_0(z)l(z)=z^{1/2}h_l(z),
 \qquad r_a=\Delta_a-2\Delta_1,\quad r=r_0=-3/(2\kappa).
\]
Choose the positive square root on the initial ray.
The common rescaling of a horizontal section in the actual
bundle \(A_t\) is \(t^{1/2-r}\).  Equivalently, convert its
variable input by the determinant-normalized matrix
\(g_0(t)l(t)\) and multiply by \(t^{-r}\).
Only a scalar along the ray is used.

An original vector in \(\mathcal H_a\) of degree \(d\)
and \(H_0[0]\)-weight \(h\) has changed weight \(K+h\)
and changed degree \(d+(a+h)/2\).  Indeed this degree
vanishes on the original lowest ground vector and each
changed mode of index \(n\) lowers it by \(n\).
Take \(v,u\) in the two original copies of \(V_1\), of
weights \(h,j\), respectively.  The changed degree of \(v\)
is \((1+h)/2\) and \(g_0(t)u=t^{-j/2}u\).
By weight conservation the original output has weight
\(h+j\).  Its component of original degree \(d\) thus has
changed degree \(n=d+(a+h+j)/2\).  The exponent in
\(Y^a_t(v,g_0(t)u)\) is exactly
\[
 \Delta_{K-a}-\Delta_{K-1}-\Delta_1
       +d+\frac{a+h+j}{2}-\frac{1+h}{2}-\frac j2
       =r_a+d ,
\]
since \(\Delta_{K-a}=K/4-a/2+\Delta_a\).
In particular the coefficient at \(r_a\) lies in \(V_a\).

For a Laurent polynomial \(c\) the trinion Ward identity is
\[
 J^{K-a}(c)Y^a_t(v,u)
    =Y^a_t(J^{K-1}(c)v,u)+Y^a_t(v,c(t)u).
\]
Here \(J^b\) denotes the action on \(\mathcal H_b\) and
\(X[n]\) denotes the Laurent current of mode \(n\).
To check the powers of \(t\), first take the trinion at
\(0,1,\infty\).  The current \(X\xi^n\) acts at infinity by
the mode of index \(-n\) in \(1/\xi\).  Transferring it across
the inverse pairing changes its sign and its index by
\cite[Lemma~4.1]{AU2}.  Thus the identity at \(t=1\) has
\(J^{K-a}(X[n])\) on the left and \(J^{K-1}(X[n])\) and
\(X\) on the two inputs.  This is a statement about the
trinion tensor itself at unit scale.  Inserting the output
factor \(t^{L_0}\) and the two input factors \(t^{-L_0}\)
gives the formula for \(c=Xz^n\), since
\(J(X[n])t^{L_0}=t^n t^{L_0}J(X[n])\).  The two mode factors
cancel on the first input and \(t^n X\) remains on the
second.  All statements here are degree by degree.
Put \(c=g_0 b g_0^{-1}\) and undo
the affine change.  In either changed representation the lift
of \(c\) is the original action of \(b\) plus
\(K\operatorname{Res}_p\tr(t_p\,d(t_p^{-1})c)\id\).
The two scalar terms cancel and
\begin{equation}\label{real:local-ward}
 J^a(b)Y^a_t(v,g_0(t)u)
   =Y^a_t(J^1(b)v,g_0(t)u)+Y^a_t(v,g_0(t)b(t)u).
\end{equation}
For constant \(b\) this proves that the leading map
\(V_1\otimes V_1\to V_a\) is equivariant.  The trinion block is detected
on its three ground spaces by
\cite[Proposition~4.1]{BeauvilleFusion}.  Thus its restriction
is a nonzero multiple of the unique finite-dimensional
projection.  Write \(e_\pm\) for the standard weight basis.
The original lowest vector \(e_-\) in the first
\(V_1\) is the changed highest vector.  Pair it with \(e_+\)
for \(a=0\), or \(e_-\) for \(a=2\).  In each case
\(d=n=0\) gives a nonzero value of the corresponding
ground projection \(V_{K-1}\otimes V_1\to V_{K-a}\).
For the second projection this is the contraction of one
highest weight factor with \(e_-\).  Normalize the trinions
so that these two leading maps are the alternating and
symmetric projections, with the dual of the former equal to
\(\iota\).

Take finite jets of lattices \(l\) given by products of
exponentials of Laurent-polynomial modes over nilpotent
parameter rings.  For compatible central lifts \(\widehat l_b\)
on the original modules, iteration of \eqref{real:local-ward}
gives
\[
 Y^a_t(\widehat l_1 v,g_0(t)l(t)u)
       =\widehat l_aY^a_t(v,g_0(t)u).
\]
This is coefficientwise, since each word shifts degrees by
bounded amounts.  These are actual tests of the section in
the regular frame.  Changing the lattice lifts the argument at
\(p\) by \(\widehat l_1\), while conversion of the second
argument multiplies it by \(g_0(t)l(t)\) after taking out
the scalar described above.  Only nilpotent families of
Laurent polynomials are evaluated at \(t\).  In particular no
convergence of a general formal loop at \(t\) is being used.
For each jet coefficient only finitely many words and Laurent
powers occur.  On each word the scalar sewing series converges
locally normally by \cite[Theorem~13.1]{GuiSewing}, as above.
The right side identifies the leading coefficient on every jet with the
same jet of the original section in \(W_p^{(a)}\).

The jets separate \(W_p\) by the two flag descriptions above
and cyclicity of the ground spaces under the modes.  Choose
finitely many jet coefficients giving a basis of \(W_p^*\).  In the regular
disc trivializations they are holomorphic tests on \(W_t\)
through \(t=0\).  Use an algebraic local frame of the direct image on the
curve.  Extend its sections on the product of the stack
and the parameter neighbourhood by Hartogs, whose codimension
bound is unchanged on this product.  Then pull back to the
finite jets with their regular disc trivializations.  This
order of operations also covers jets at unstable lattices.
The determinant of the tests stays nonzero near zero.
Consequently the two channels of the commonly rescaled
map of horizontal blocks \(W_p\to W_t\) have the form
\[
 F(t)\big(P+t^{2/\kappa}(\id-P)\big),\qquad
 F(0)=\id ,
\]
where \(F(t):W_p\to W_t\) is a holomorphic frame isomorphism near \(0\)
and \(P\) is the alternating projection on \(W_p\).
Indeed \(r_2=1/(2\kappa)\) and \(r_2-r_0=2/\kappa\).
After removing \(t^{r_a-r_0}\) from each rescaled channel,
the matrix of test values
is holomorphic with invertible constant term, and inverting
the holomorphic test matrix gives \(F(t)\).  In particular
the first channel on \(\iota H\) is regular and gives \(L_p s=\iota s\).
Continue along the ray to a fixed small positive \(t_0\)
independent of \(k\) by multiplying the horizontal continuation
in the actual bundle by \(t^{1/2-r}\), and freeze that scalar
at \(t_0^{1/2-r}\) thereafter.  Convergence near zero is
needed separately at each level.

\emph{The framed circuit.}
The access path and the trinion are disjoint from the inner
cuff \(e\).  By \eqref{real:lines} and \eqref{real:sewn-test},
a section on the line indexed by \(y\) has cut weight
\(m=\kappa y_\gamma-1\).  Sewing at \(p\) and transport to
\(b\) preserve that label.  Indeed the two gluings commute,
and the motion of the insertion is supported off \(e\).
The isotopy pushing the point around the circuit can be
supported in a thin annulus disjoint from \(e\).  It fixes
the tangent rays at the capped branches.  Use the Lagrangian
induced by gluing and apply horizontality, naturality and
commutation of gluing
\cite[Theorem~12.1, Proposition~12.3 and Theorems~12.3--12.4]{AU2}.
Thus after cutting at \(e\) we may compute on the normalization
with the point moving
once about the capped branch of weight \(m\).  Equivalently
one first uses a small plumbing, then shrinks the circuit on
the side of the access path.  Conjugation by the transport to
this local configuration does not affect a polynomial identity
for its monodromy.

Here it matters that the monodromy is linear.  Use a collar
coordinate extending as a positive local coordinate about the
capped branch, with constant tangent component for the moving
point up to homotopy.  The framed point push becomes isotopic
to the identity on forgetting the moving point.  Its action
on homology is trivial, so the lift with integer zero has
inverse the corresponding reverse push with integer zero.
This holds on both surfaces, and the signature correction
vanishes on the preserved Lagrangian
\cite[Definitions~2.5 and~2.8]{AU2}.  A change from the gluing
Lagrangian to the original one intertwines these lifts by
the same composition law.  The anomaly line is
pulled back from the fixed underlying curve
\cite[Theorems~11.2 and~11.3]{AU2}, hence has trivial transport
for this motion.  The determinant transition used on the
access path is fixed at both ends of the circuit, on which
we use the single-valued outside trivialization.  There is
no additional scalar from a tangent rotation or a square root.

Fuse the weight one with \(m\).  Exactly the labels
\(m+1,m-1\) in \(0,\ldots,K\) occur, with zero summands
omitted.  In channel \(a\) the fixed-coordinate power on
ground inputs is \(\Delta_a-\Delta_m-\Delta_1\) modulo
integers, by the dilation calculation above.  Descendants
only shift it by integers.  The convergent sewing maps span
the cut space, so the counterclockwise monodromy \(U\) acts
on each channel by the corresponding scalar.  The two
possible values are
\[
 e^{2\pi i(\Delta_{m+1}-\Delta_m-\Delta_1)}=\zeta^m,\qquad
 e^{2\pi i(\Delta_{m-1}-\Delta_m-\Delta_1)}=\zeta^{-m-2}.
\]
In either case \(\zeta U+\zeta^{-1}U^{-1}\) acts by
\(2\cos((m+1)\pi/\kappa)\).  Applying this identity to
\(L_b\) on the \(m\)-summand gives \eqref{real:tested-line},
including \(m=0,K\).  Summing gives \eqref{real:tested}.
\end{proof}

\subsection{The determinant line contribution}
\label{real:determinant-section}
We calculate the term proportional to the level in the equation
for the test.  We use the geometric \(L^2\) metric on
\(M=\mathcal N_o\), with the Atiyah--Bott form \(\omega\) normalized
as in Subsection~\ref{subsec:moduli}.  On \(C^\circ\) give each
stable bundle \(E\) its projectively unitary metric with the
canonical section of \(\det E\) of norm one.  In an
algebraic outside frame of determinant one write the resulting
flat connection as \(d+B_E\).  It lifts the Narasimhan--Seshadri
connection on \(\mathbb P(E)\) with the prescribed determinant
connection.  The canonical determinant section has a simple zero
at \(p\).  Consequently a regular lift on the disc of a parallel
projective frame requires a square root of the disc coordinate
to normalize its determinant on the punctured disc.  The sign
changes around \(p\), giving peripheral holonomy \(-\id\).
We use the same determinant data for this lift and for \(\chi_j\).

Let \(q:\mathrm{Gr}^{s}\to M\) denote uniformization over the stable
locus and let \(a^\#\) be the infinitesimal change of gluing by left
multiplication by \(\exp(sa)\) in the outside frame.  Thus the
symbol of \(\mathsf J(a)\) on sections is \(-a^\#\).

In a local point coordinate \(z\) about \(x\ne p\), choose a
meromorphic function \(f_x\) regular off \(p,x\) with principal
part \(1/(z-z(x))\) at \(x\).  Allowing a high enough pole at
\(p\), Riemann--Roch gives such choices locally in \(x\).

\begin{lemma}\label{probe:current}
At a point over \(E\), on the pullback of the determinant line,
\begin{equation}\label{probe:current-formula}
 \mathsf J(f_xX)+(q^*\nabla^{\mathcal L^k})_{(f_xX)^\#}
    =K\tr\!\left(X B_E(\partial_{z(x)})\right)\id ,
       \qquad X\in\mathfrak g .
\end{equation}
Here the current uses the expansion at \(p\) and the connection
form on the right is evaluated at \(x\).
\end{lemma}
\begin{proof}
First let \(\xi\) be an arbitrary splitting at \(E\) of the
Atiyah sequence of \(\mathcal L^k\).  The symbols cancel in
\[
 b_\xi(a)\id=\mathsf J(a)+(q^*\xi)_{a^\#}.
\]
This scalar vanishes on \(\mathfrak g\otimes A\) by descent of
the line.  It also vanishes on \(z_p^N\mathfrak g[[z_p]]\) for
\(N\) large, since these currents fix the lattice and act
trivially on its determinant line.  Hence there is a unique
traceless meromorphic differential \(B_\xi\), regular on
\(C^\circ\), such that
\begin{equation}\label{probe:residue}
 b_\xi(a)=-K\operatorname{Res}_p\tr(aB_\xi).
\end{equation}
Indeed, continuity first gives a formal Laurent differential.
Its residue vanishes by testing against constants, so its principal
part is realized by a global meromorphic differential with no other
poles.  The remaining regular series annihilates \(A\) and hence
is the expansion of a holomorphic differential by Serre duality
for \(\Cbb((z_p))/(A+\Cbb[[z_p]])\).

Write \(v_{\rm out}=h v_{\rm in}\), with
\(h=z_p^{-1}t_p l\) for a representative \(l\) of the lattice.
Here \(\det h=z_p^{-1}\), as required for \(\mathcal O_C(p)\).
The scalar multiple of \(t_p\) has no effect on the lifted
conjugation of traceless currents.  For \(b\in\mathfrak g[[z_p]]\)
the lifted stabilizer
\[
 \left(hbh^{-1},\operatorname{Res}_p\tr(h^{-1}dh\,b)\right)
\]
acts trivially on the line at this point.  Indeed the change of
action in \eqref{probe:bracket} carries this pair to the conjugate
by \(l\) of \((b,0)\), by \cite[(9.3)]{BLtheta}.  The central
action on sections is \(-K\), so
\[
 b_\xi(hbh^{-1})=K\operatorname{Res}_p\tr(h^{-1}dh\,b).
\]
Together with \eqref{probe:residue} this means that
\((h^{-1}B_\xi h+h^{-1}dh)_0\) is regular at \(p\), where the
subscript denotes the traceless part.  Under \(h\mapsto R h\),
\(R\in\mathrm{SL}_2(A)\), the same adjoint formula gives
\[
 b_{\xi,Rh}(RaR^{-1})=b_{\xi,h}(a)
                 +K\operatorname{Res}_p\tr(R^{-1}dR\,a).
\]
Thus \(B_\xi\) becomes \(RB_\xi R^{-1}-dR\,R^{-1}\).
It follows that \(d+B_\xi\) defines a holomorphic connection
on \(\mathbb P(E)\).

This construction depends holomorphically on \(E\) and on a
local holomorphic splitting \(\xi\).  To choose algebraic
outside frames on bundle charts, first make an elementary
modification by a line quotient at \(p\).  Its kernel has
trivial determinant and the same restriction to \(C^\circ\),
so \cite[Lemma~3.5]{BLtheta} applies.  The coefficients of
\(B_\xi\) at a moving \(x\) are then recovered holomorphically
by testing \eqref{probe:residue} with \(f_xX\) and using
residues.  These tests involve only finite jets locally, since
the pole orders of the gluing matrices and their inverses are
locally bounded.  In the disc frame the regular traceless form
extends holomorphically in the parameters by the Cauchy formula.
Translation of \(\xi\) by \(\theta\in T_E^*M\) adds
\(\theta(dq(a^\#))\) to \(b_\xi(a)\).  The deformation
\((1+sa)h\) represents the \v{C}ech class of \(a\) in the outside
frame.  Thus, identifying \(\theta\) with a traceless Higgs field,
the trace pairing in Serre duality gives
\(\theta(dq(a^\#))\) as a fixed nonzero multiple of
\(\operatorname{Res}_p\tr(a\theta)\).  This proves that the map
between the two affine bundles of connections has constant scalar
linear part.

Let \(\beta_k\) be the section of the bundle of projective
connections obtained from \(\nabla^{\mathcal L^k}\), and
\(\beta\) the projectively unitary section.  In holomorphic
affine coordinates the \(\dbar\) of the Chern splitting is given
by its curvature.  Hence \(\dbar\beta_k\) is a constant multiple
of \(\omega\).  The same holds for \(\dbar\beta\) by
\cite[(3.2), (3.3), (4.11) and (4.16)]{BiswasHurtubise},
whose Atiyah--Bott form differs from ours by a constant factor.
The difference \(\beta_k-\beta\) is a global \((1,0)\)-form on
\(M\).  Wedging its \(\dbar\) with \(\omega^{\dim_\Cbb M-1}\)
and integrating shows that the two constants agree.  The difference
is therefore holomorphic, hence zero by Hodge symmetry and
\(H^{0,1}(M)=0\) from Subsection~\ref{subsec:moduli}.
In the determinant trivialization this gives
\(B_{\nabla^{\mathcal L^k}}=B_E\).  Finally \(f_x\) has principal
part \(1/(z-z(x))\) at \(x\), so the residue theorem applied to
\eqref{probe:residue} gives \eqref{probe:current-formula}.
\end{proof}

\subsection{The Ward equation in a regular determinant frame}
\label{real:equation}
Write \(\lambda=\kappa^{-1}\).  On the arcs after the initial
ray let \(\nabla^A\) be the connection induced by the dual flat
lift on the varying factor, keeping the factor at \(p\) fixed.
On the initial ray take for \(\nabla^A\) the dual of the traceless connection
in the regular disc frame.  In fact for \(g=z^{1/2}h=g_0 l\),
\[
 \begin{aligned}
 B^{\rm in}&=g^{-1}B_Eg+g^{-1}dg,\\
 h^{-1}B_Eh+h^{-1}dh&=B^{\rm in}-\frac{dz}{2z}\id .
 \end{aligned}
\]
Holomorphicity of the projective connection makes \(B^{\rm in}\) regular at \(p\).
Consequently the actual dual flat connection on the punctured
ray is \(\nabla^A+dt/(2t)\).  We use these connections separately
on the closed arcs and match values in the actual fibre \(A_x\)
at each join.

Choose the spatial Chern connection of \(A_x\) using the regular
Hermitian--Einstein metrics with a fixed smooth determinant metric
on the disc and the chosen normalization on the outside.
Changing the determinant metric by a factor depending only on
the curve does not change this spatial connection.
These metrics and connections are smooth on local families of
stable bundles.  The linearization of the Hermitian--Einstein
equation on traceless Hermitian endomorphisms is a nonzero
multiple of the connection Laplacian with zero kernel by
stability.  The implicit function theorem gives smooth dependence.

Use \(u(X)=-X^{\mathsf t}\) on the variable dual argument and
\(v(X)=-X^{\mathsf t}\) on the fixed one.  For a trace-orthonormal
basis \(X_a\) let \(u_a=u(X_a)\), \(v_a=v(X_a)\) and
\(\Omega=\sum_a u_a v_a\) at \(p\).  Its eigenvalues on the
alternating and symmetric parts are \(-3/2\) and \(1/2\),
by the Casimir formula.  In particular
\((\Omega+\tfrac32\id)\iota=0\).

\begin{lemma}\label{real:regular}
Use a real parameter \(s\) on each smooth arc, with \(t=s\)
on the initial ray.  For every input in \(H\), write \(w_s\) for its
image by \(L_x\) or by either continuation.  Then
\begin{equation}\label{probe:before-projection}
 0=\nabla^A_s w_s+
 \lambda\left(e_s+\sum_\nu e_{\nu,s}
   \nabla^{\mathcal L^k\otimes A_s}_{X_{\nu,s}}\right)w_s
       -\frac{\lambda}{s}D_s w_s .
\end{equation}
The last term occurs only on the initial ray.  There
\(D_0=\Omega+\tfrac32\id\).  The fields \(X_{\nu,s}\) on \(M\)
are of type \((1,0)\).  All coefficients other than
\(\lambda\) and the connection on \(\mathcal L^k\) are smooth
through the endpoints of each arc and independent of \(k\).
\end{lemma}

\begin{proof}
\emph{The Ward equation.}
Write \(\mathsf J^{[1]}\) for the action on the determinant line
with the dual lattice fibre at \(p\), using the affine change
above.  Take a trace-orthonormal basis \(X_a\) in the outside
frame and write \(f_x=(z-t)^{-1}+c_x+O(z-t)\) at \(t=z(x)\).
For a horizontal section \(w^o\) before the scalar rescaling,
the equation in translating coordinates with constant tangent
component is
\begin{equation}\label{real:ward-ode}
 \kappa\partial_t w^o+
 \sum_a u(X_a)\big(\mathsf J^{[1]}(f_xX_a)+u(c_x X_a)\big)w^o=0.
\end{equation}
Indeed, differentiating the block inserts \(L_{-1}\) at the
moving point.  On a ground input \(u_0\) the Sugawara formula
gives \(\kappa L_{-1}u_0=\sum_a J_{X_a}(-1)X_a u_0\).
For a block \(\Phi\) and input \(v_0\) at \(p\), the Ward
identity therefore gives
\[
 \kappa\partial_t\Phi(v_0,u_0)=
 -\sum_a\bigl(
 \Phi(J_p(f_xX_a)v_0,X_a u_0)
       +\Phi(v_0,c_x X_a X_a u_0)\bigr).
\]
Here \(J_p\) acts on the input at \(p\).  Each term contains
two actions, so their negative transposes give precisely the
displayed order and sign in \eqref{real:ward-ode}.
A varying tangent component \(\eta\) adds
\(-\tfrac34(d\log\eta)\id\) to the connection form before
division by \(\kappa\), by the dilation weight \(3/(4\kappa)\).
Compare \cite[Theorem~5.2]{FelderKZB}.  The scalar correction of
\cite[(3.9)]{BMWGeometrization} vanishes since the translating
and dilating fields are regular at the marking.  Explicitly,
in the parameter \(\xi=(z-t)/\eta\) the fixed-curve lift has
vertical field
\(-\big(dt/\eta+\xi\,d\log\eta\big)\partial_\xi\).
The projective-connection differential is regular there, so
its product with this field has zero residue.  This also
explains the use of \(dt\) in the Ward term, since the
principal part \(1/\xi=\eta/(z-t)\) cancels the factor
\(1/\eta\) in the translation.  One can check the tangent
term under a change of coordinates.
For \(\widetilde z=\phi(z)\), take
\(\widetilde f_x=f_x/\phi'(t)\).  Then
\[
 \widetilde c_x\,d\widetilde t
     =c_x\,dt+\tfrac12 d\log\phi'(t),\qquad
 \widetilde\eta=\phi'(t)\eta .
\]
Since \(\sum_a u(X_a)^2=\tfrac32\id\), the two changes
cancel.  Replacing \(f_x\) by \(f_x+b\) for \(b\in A\)
adds a sum of outside Ward operators
\(\mathsf J^{[1]}(bX_a)+u(b(x)X_a)\), which annihilate the
block before contraction with \(u(X_a)\).

\emph{Separation of the level on the punctured arcs.}
On a local section of uniformization put
\(T_a=dq((f_xX_a)^\#)\).  By Lemma~\ref{probe:current},
in the outside frame we have
\[
 \mathsf J^{[1]}(f_xX_a)w^o=
 -\nabla^{\mathcal L^k\otimes A_x}_{T_a}w^o
 +K\tr(X_a B_E(\partial_t))w^o+R_a w^o ,
\]
where the endomorphism \(R_a\) is independent of \(k\).
To see this, subtract the tangent to the local section over
\(T_a\) from the gluing variation.  The difference is an
infinitesimal change of outside frame, by uniformization.
It contributes nothing to the covariant derivative of the
descended line.  On the two finite factors there remain the
changes of frames at \(p,x\) and the difference between component
derivatives and the spatial covariant derivative.  All are
smooth matrices away from the collision.  Concretely, for a
local gluing matrix \(h\) the principal part of
\[
 h^{-1}(f_xX_a)h-h^{-1}\partial_{T_a}h
\]
at \(p\) has zero class in \(H^1(C,\End_0 E)\).
It is therefore the principal part of a unique meromorphic
traceless endomorphism with no other poles, by stability.
This gives the outside change, and the regular difference gives
the disc change.  Both vary smoothly by the exact sequence of
principal parts and base change, using a locally fixed pole
bound \(N\) with \(H^1(C,\End_0 E(Np))=0\).

Contraction with \(u(X_a)\) gives \(K u(B_E(\partial_t))\)
for the entire term proportional to \(K\).
Since \(K/\kappa=1-2\lambda\), its leading part combines with
\(\partial_t\) to give the dual flat derivative.  All the
remaining terms have the common factor \(\lambda\), with
coefficients independent of \(k\) when written using the
spatial covariant derivative.  On the punctured initial ray, multiplying the
underlying section by \(t^{1/2-r}\)
replaces the dual flat derivative in the disc frame by
\[
 \nabla^A_t+\frac{1}{2t}\id-\frac{1/2-r}{t}\id
      =\nabla^A_t-\frac{3\lambda}{2t}\id.
\]
This scalar is independent of \(M\), so it leaves the
spatial operator unchanged.  It is constant on the subsequent
arcs.  To use a
real path parameter we multiply the \(t\)-component of the
equation by \(dt/ds\), since the block is holomorphic in \(t\)
for a fixed tangent component, and include the tangent variation
above.

Thus on every arc away from \(p\), with the prescribed rescaling,
every horizontal block of weights \(K-1,1\) satisfies
\begin{equation*}
 0=\nabla^A_s w_s+\lambda\bigl(
      P_s\mathbin{\lrcorner}\nabla^{1,0}+e_s^\circ\bigr)w_s,
 \qquad P_s=\sum_\nu X_{\nu,s}\otimes e_{\nu,s}.
\end{equation*}
The contraction uses \(\nabla^{\mathcal L^k\otimes A_s}\)
and applies the endomorphism after differentiation.  The tensors
\(P_s,e_s^\circ\) are smooth there and independent of \(k\).
We must still check their agreement on overlaps and determine
their behaviour at \(s=0\).

\emph{Recovery of the pole from sewing.}
We now use one fixed level.  Choose \(k_0\) so large that
\(W_x\) generates the holomorphic first jets of
\(\mathcal L^{k_0}\otimes A_x\) at every point of \(M\),
simultaneously for all \(x\), including \(p\).  Indeed on
\(M\times M\times C\) tensor the family from the first and
third factors by the square of the ideal of the diagonal in
the first two factors.  The first infinitesimal neighbourhood
of that diagonal is finite flat over the second factor.
Relative Serre vanishing, base change and the restriction
sequence for projection to the last two factors give the
assertion.  Take \(k_0\) also in the range of
\eqref{real:test-space}, and put \(\lambda_0=(2k_0+2)^{-1}\).

On the punctured path the coefficients are intrinsic.
Indeed the Ward equation holds for every local horizontal
block, and at this level their values exhaust \(W_x\) by
Lemma~\ref{real:test}.  The difference of two expressions
for \(P_s\mathbin{\lrcorner}\nabla^{1,0}+e_s^\circ\) in the
same connections therefore kills arbitrary holomorphic first
jets.  Its symbol and then its zeroth-order coefficient vanish.
Since these tensors are independent of the level, the
agreement holds at all the other levels as well.

Use the two sewing maps of Lemma~\ref{real:test} at \(k_0\).
Write \(P_{\rm alt}\) for the alternating projector on \(A_p\)
and \(D=2(\id-P_{\rm alt})\).  Denote by \(D_W\) the induced
endomorphism of \(W_p\).  The fundamental matrix with the
common scalar rescaling used for \(L_s\) is
\[
               F(s)s^{\lambda_0D_W},\qquad F(0)=\id_{W_p}.
\]
Here \(F(s):W_p\to W_{x(s)}\) is holomorphic and invertible
near zero.  The power of \(s\) acts on the \emph{source}.  The first
channel is \(F(s)|_{\iota H}\), while the second is
\(s^{2\lambda_0}F(s)|_{W_p^{(2)}}\).
Substituting in the punctured equation and multiplying
on the right by \(s^{-\lambda_0D_W}\) gives
\begin{equation*}
 (sP_s)\mathbin{\lrcorner}\nabla^{1,0}F(s)
       +(s e_s^\circ)F(s)
     =-\lambda_0^{-1}s\nabla_s^A F(s)-F(s)D_W .
\end{equation*}
At every point of \(M\) the columns of \((F,\nabla^{1,0}F)\)
span the value and covariant derivative space, also at \(s=0\).
A nonsingular minor therefore recovers the two coefficients
on the left smoothly through zero.  There the right hand side
is \(-D F(0)\) pointwise.  Uniqueness on first jets forces
\[
              (sP_s)|_0=0,\qquad (s e_s^\circ)|_0=-D .
\]
In particular the pole has no derivative part.  The second
channel is needed here since the image of \(L_p\) alone
only sees the alternating summand.

Extend \(D\) along the ray by \(\nabla^A\)-parallel transport
as \(D_s\).  Both \(P_s\) and \(e_s=e_s^\circ+D_s/s\)
extend smoothly by division of smooth numerators vanishing
at zero.  On regular arcs take \(D_s=0\) and \(e_s=e_s^\circ\).
A local decomposition of \(P_s\) into vector fields and
endomorphisms, patched by a fixed partition of unity, gives
\eqref{probe:before-projection}.  The Casimir calculation above
identifies \(D\) with \(\Omega+\tfrac32\id\).  This recovers
the same coefficients at all levels without any uniformity
assumption on the radii of the sewing series.
\end{proof}

\subsection{The complete Toeplitz expansion from the angle spaces}
\label{real:toeplitz-section}
\begin{theorem}[Fixed-colour Toeplitz expansion]\label{probe:expansion}
For each essential simple closed curve \(\gamma\) as above and
fixed integer \(j\ge0\) there is a unique series
\(a_{\gamma,j}=\sum_{r\ge1}\h^r a_{\gamma,j,r}\)
in \(\h C^\infty(M)[[\h]]\) such that, for every \(N\ge0\),
\begin{equation}\label{probe:expansion-norm}
 \left\|\delta_j^{\mathrm{geom}}-
       \sum_{r=1}^{N}k^{-r}T^{(k)}_{o,a_{\gamma,j,r}}\right\|_{\op}
     =O_{\gamma,j,o,N}(k^{-N-1}).
\end{equation}
Put \(q_{\gamma,j}=\chi_j+a_{\gamma,j}\).  With the formal
parallel transport of \eqref{s4p:eq-exact-symbol} one has, locally
uniformly in \(\sigma\),
\begin{equation}\label{probe:expansion-transport}
 \mathcal Q^{\mathrm{geom}}_{\gamma,j,k}(\sigma)
       -T^{(k)}_{\sigma,\chi_j}
   \sim T^{(k)}_{\sigma,\,U_{\sigma,o}q_{\gamma,j}-\chi_j}.
\end{equation}
\end{theorem}

\begin{proof}
\emph{A fixed space of sections.}
On the curve choose bundle injections
\[
 i_x:A_x\longrightarrow\mathcal V=(\mathcal L^d)^{\oplus m}
\]
holomorphic on \(M\) and smooth in \(x\), with \(d,m\) fixed.
For large \(d\) the bundles \(A_x^*\otimes\mathcal L^d\)
are generated by their sections and have vanishing higher
cohomology by relative Serre vanishing and generation, including
at \(p\).  By base change take local frames of the spaces of
sections.  Multiply them by smooth cutoffs in \(x\) and take
their union over a finite cover, with at least one cutoff equal
to one at every point.  Dualizing the surjection and twisting
gives the injections.  We use compatible determinant frames on
the paths and the same endpoint identifications at \(b\).
Along a path write \(i_s\) for the injection and put
\(\ell_s=(i_s^*i_s)^{-1}i_s^*\), so \(\ell_s i_s=\id\).
These maps are uniformly bounded and the same choices apply at
common endpoints.

Write \(\mathbf H_k=H^0(M,\mathcal L^k\otimes\mathcal V)\),
with projection \(\mathbf P_k\) and Toeplitz operators
\(\mathbf T_k(b)\).  We use the product \(\star\) for the fixed
auxiliary bundle \(\mathcal O_M\oplus\mathcal V\), so the same
calculus applies to the blocks between \(H\) and \(\mathbf H_k\).
By \cite[Theorem~0.3]{MM}, the product has leading term ordinary
composition and bidifferential coefficients at all integer powers
of \(\h=k^{-1}\), with operator norm error \(O(k^{-N-1})\)
through degree \(N\).  The estimates are uniform for bounded
smooth families of symbols.  Indeed, the remainders multiplied by
\(k^{N+1}\), paired with arbitrary unit vectors, form a pointwise
bounded family of continuous bilinear forms on the two smooth
symbol spaces.  The uniform boundedness principle, first with one
argument fixed and then with the other ranging over a bounded set,
gives the assertion.

\emph{The embedded equation.}
Put \(u_s=i_s w_s\) for a solution of \eqref{probe:before-projection}.
Both \(u_s\) and its derivative belong to the fixed space
\(\mathbf H_k\).  To use \eqref{probe:before-projection},
differentiate \(i_s w_s\) using \(\nabla^A_s\) on the source and
the constant connection on the target.  In the spatial derivatives
substitute \(w_s=\ell_s u_s\) and use the product rule.  This adds
only derivatives of the fixed bundle maps, since the line factors
cancel in the induced connection on homomorphisms.  Project the
result onto \(\mathbf H_k\).  For any smooth endomorphism \(a\)
and field \(X\) of type \((1,0)\) there is the exact identity
\[
 \mathbf P_k a\nabla_X^{\mathcal L^k\otimes\mathcal V}|_{\mathbf H_k}
     =-\mathbf T_k\big(\nabla_X^{\End\mathcal V}a+
                              (\operatorname{div}X)a\big).
\]
Indeed, in the integral of the derivative of the pairing against
a holomorphic test section the derivative of that section in the
\(\bar X\) direction vanishes.  The divergence is taken with
respect to the fixed volume form.

For each of the three paths let \(U_s:H\to\mathbf H_k\) be
the embedded test \(i_s L_{x(s)}\), continued as appropriate.
On the initial ray the resulting equation is
\begin{equation}\label{real:embedded}
 U_s'=\mathbf T_k(b_0(s)+\lambda b_1(s))U_s
          +\frac{\lambda}{s}\mathbf T_k(c)U_s,\qquad
 U_0=i_0\iota,\qquad c=i_0D_0\ell_0 .
\end{equation}
Writing \(\nabla_s i_s\) with the source connection \(\nabla^A\),
the product rule and the preceding integration by parts give
\[
\begin{aligned}
 b_0(s)&=(\nabla_s i_s)\ell_s,\\
 b_1(s)&=\left[-i_s e_s+\sum_\nu\left(
       \nabla_{X_{\nu,s}}(i_s e_{\nu,s})+
        (\operatorname{div}X_{\nu,s})i_s e_{\nu,s}\right)\right]\ell_s
        +\frac{i_s D_s\ell_s-c}{s}.
\end{aligned}
\]
The terms differentiating \(\ell_s\) cancel.  The quotient is
smooth at zero.  On all regular arcs omit the quotient and the
pole in \eqref{real:embedded}.  We need this equation only on
the test images.  In particular we never project onto an angle
space or estimate the inverse of the degenerating change of
polarization.

\emph{The expansion of a column.}
A column means a symbol from the trivial line to \(\mathcal V\).
Starting at \(w_*=i_0\iota\), solve formally
\begin{equation}\label{real:formal-column}
 w'=(b_0+\lambda b_1)\star w+\frac{\lambda}{s}c\star w,
 \qquad w(0)=w_*,\qquad
 \lambda=\frac{\h}{2+2\h}.
\end{equation}
Here \(c w_*=0\) by \(D_0\iota=0\).  In fact
\(c\star w_*=0\) to every order.  The map \(w_*\) is holomorphic
on \(M\), so its Toeplitz operator is multiplication and the
product with \(\mathbf T_k(c)\) is exactly zero.  This argument
uses the actual initial tensor, with no approximation at the
singular endpoint.

Write \(w=\sum_{r\ge0}\h^r w_r\).  The leading equation is
\(w_0'=b_0 w_0\), \(w_0(0)=w_*\).
For \(r>0\), take the coefficient \(f_r\) of \(\h^r\) on the
right of \eqref{real:formal-column} with \(w\) replaced by its
partial sum through degree \(r-1\).  Since \(\lambda\) starts in
degree one, the only new term is \(b_0w_r\).  The numerator of
the pole vanishes coefficientwise at zero by the preceding
identity.  Thus \(f_r\) is smooth and, with \(B_0'=b_0B_0\),
\(B_0(0)=\id\), we have
\[
 w_r(s)=B_0(s)\int_0^s B_0(v)^{-1}f_r(v)\,dv .
\]
On the regular arcs solve the ordinary recursion without the
pole, taking the endpoint series of the preceding arc as initial
condition.

Let \(X_{N,k}(s)=\sum_{r=0}^N k^{-r}\mathbf T_k(w_r(s))\)
in the column block.  Its initial value is exactly \(U_0\).
Its error in the differential equation \eqref{real:embedded}
is \(O_N(k^{-N-1})\) in operator norm all the way to zero.
For the singular term apply the product estimate to
\[
 \mathbf T_k(c)\,\frac{X_{N,k}(s)-X_{N,k}(0)}s .
\]
The subtracted product vanishes identically and the divided
difference has smooth bounded symbol coefficients.  This proves
the asserted uniformity.  The homogeneous propagator on the
ambient space from \(v\) to \(s\), \(0<v\le s\), has norm at most
\(e^{C(s-v)}(s/v)^{C\lambda}\) by the elementary bound on
Toeplitz norms.  For large \(k\), \(C\lambda\le1/2\).  At each
such level the error at \(v\) is \(O_k(v)\) by regularity in
Lemma~\ref{real:test}, so its propagated contribution tends
to zero as \(v\downarrow0\).  Variation of constants gives
\[
 \|U_s-X_{N,k}(s)\|_{\op}
       \le C_N k^{-N-1}\int_0^s (s/v)^{1/2}\,dv
       =2C_N s k^{-N-1}
\]
on the initial ray.  On the remaining fixed arcs the generators
are bounded uniformly, so the estimate through degree \(N\)
continues with error \(O_N(k^{-N-1})\) at every endpoint.

\emph{Recovering the scalar symbol.}
Denote the three endpoint columns by \(w,w^+,w^-\) and the
actual maps by \(U=i_bL_b,\ U^\pm=i_bL_b^\pm\), respectively.
The leading column along the path is \(i_s\) applied to the
pointwise parallel translate of \(\iota\) by \(\nabla^A\).
Indeed this solves \(w_0'=b_0w_0\) with the correct initial
condition.  Thus \(w_0\) is nowhere zero.  On the circuit the
dual flat holonomy \(D(E)\) on the variable factor has determinant
one and trace \(\chi_1(E)\), by the chosen lift of the cuff.
Cayley--Hamilton gives \(D(E)+D(E)^{-1}=\chi_1(E)\id\), so
\[
 w_0^++w_0^-=\chi_1 w_0,\qquad
 \min_M w_0^* w_0>0 .
\]

Multiplying \eqref{real:tested} by the embedding and then by
\(U^*\) gives the exact equation
\begin{equation}\label{real:gram}
 (U^*U)F_\gamma=U^*(\zeta U^++\zeta^{-1}U^-).
\end{equation}
Since \(U^*U=T_{w_0^*w_0}+O(k^{-1})\), it has a uniformly
bounded inverse for large \(k\).  In particular no bound on
the norms of the angle projectors is needed.  Taking adjoints,
composing the expansions, and inverting in the scalar block gives
\begin{equation}\label{probe:fundamental-symbol}
 q_{\gamma,1}
    =(w^*\star w)^{\star-1}\star w^*
        \star\big(e^{\pi i\lambda}w^+
                      +e^{-\pi i\lambda}w^-\big).
\end{equation}
Indeed the truncation of the formal inverse through degree \(N\)
multiplied by \(U^*U\) differs from the identity by
\(O_N(k^{-N-1})\).  Multiplication by the bounded true inverse
proves the same estimate for the inverse itself.  This proves
the expansion of the multiplication operator \(F_\gamma\) in
operator norm, with leading term \(\chi_1\).  The norm limit
\eqref{eq:Toeplitznormlimit} gives uniqueness at each order.
In particular the scalar symbol is independent of the path
to the collar, the choice of embedding and the regular frames.
The real polarization enters through \eqref{real:tested-line}.
The differential equation controls the image of a whole section
under the test, so the estimate remains valid at the singular
values of the classical angle map.

Finally \eqref{probe:all} and the product formula on the scalar
block give
\begin{equation}\label{probe:colour-symbol}
 q_{\gamma,0}=1,\qquad
 q_{\gamma,j+1}=q_{\gamma,1}\star q_{\gamma,j}-q_{\gamma,j-1},
 \qquad a_{\gamma,j}=q_{\gamma,j}-\chi_j .
\end{equation}
For fixed \(j\) this requires only finitely many products and the
constant term of \(q_{\gamma,j}\) is \(p_j(\chi_1)=\chi_j\).
This proves \eqref{probe:expansion-norm}.  Apply
Theorem~\ref{s4p:exact-completion} with initial operator
\(Q_j^{\mathrm{geom}}\), using the compact rigid hypotheses
verified in Corollary~\ref{s4p:parallel-holonomy}, and subtract
\(T^{(k)}_{\sigma,\chi_j}\).  This gives
\eqref{probe:expansion-transport}.
\end{proof}

The expansion \eqref{probe:expansion-norm} is in operator norm
for fixed \(j\).  Its remainder bounds may depend on \(j\).

\begin{corollary}[Fixed-colour estimate]\label{probe:rate}
For a fixed simple closed curve \(\gamma\) as above and a fixed
integer \(j\ge0\), the difference in \eqref{probe:all} satisfies
\begin{equation}\label{probe:fixed}
 \boxed{\displaystyle
 \|\delta_j^{\mathrm{geom}}\|_{\op}
    =\|p_j(F_\gamma)-T^{(k)}_{o,\chi_j}\|_{\op}
    \le \frac{C_{\gamma,j,o}}{k}}
\end{equation}
for all sufficiently large \(k\).  For every compact parameter
set \(S\) one also has
\[
 \sup_{\sigma\in S}
 \big\|\mathcal Q^{\mathrm{geom}}_{\gamma,j,k}(\sigma)
              -T^{(k)}_{\sigma,\chi_j}\big\|_{\op}
       =O_{\gamma,j,o,S}(k^{-1}).
\]
\end{corollary}
\begin{proof}
Take \(N=0\) in \eqref{probe:expansion-norm}.  The degree-zero
term of \(U_{\sigma,o}q_{\gamma,j}\) is \(\chi_j\), so the
compact-set assertion follows from
\eqref{probe:expansion-transport}.
\end{proof}

To record covariance order by order put
\[
 q_{\gamma,j,\sigma}=U_{\sigma,o}q_{\gamma,j}
     =\sum_{r\ge0}\h^r q_{\gamma,j,r}(\sigma)
\]
as in Theorem~\ref{intro:au-comparison}.
Then
\begin{equation}\label{real:symbol-covariance}
 q_{\varphi\gamma,j,\varphi\sigma}=\alpha_\varphi q_{\gamma,j,\sigma},
 \qquad
 \alpha_\xi q_{\gamma,j,\sigma}
       =(-1)^{j\langle \xi,[\gamma]\rangle}q_{\gamma,j,\sigma}.
\end{equation}
Here \(\xi\in H^1(\Sigma,\mathbb Z/2)\) denotes a central twist.
Indeed, conjugate the operator expansion by the geometric lift
and apply Proposition~\ref{real:mcg} and
\eqref{s4v16:eq-Toeplitz-naturality}.  Uniqueness of the
coefficients proves the identities.  They concern the scalar
coefficients of the curve operators and require no equivariant
normalization of \(\Phi_{P,o}\).

\subsection{The first Toeplitz coefficient of the curve operators}
\label{probe:first-section}

We compare the first coefficient in \eqref{probe:expansion-norm}
with the correction of Subsection~\ref{s4v3:first-order-natural}.
The horizontal equation determines its variation with the
polarization.  To determine its value at \(o\) we use the
stabilizer of the curve and the traces of the individual
operators identified in Theorem~\ref{probe:exact}.

Write \(f=\chi_1\).  The recursion defining the polynomials in
\eqref{probe:all} gives
\[
 \chi_j=p_j(f),\qquad
 p_j(X)=\sum_{\ell=0}^{\lfloor j/2\rfloor}
          (-1)^\ell\binom{j-\ell}{\ell}X^{j-2\ell}.
\]
In particular the formulas below apply also at \(f=\pm2\).
As in \eqref{s4v3:eq-first-order-P}, \(F_\sigma\) is the mean-zero
Ricci potential and \(C_{1,\sigma}\) denotes the first Toeplitz
product coefficient.  In our curvature normalization
\cite[Theorem~0.3]{MM} gives
\[
 C_{1,\sigma}(u,v)=-g_\sigma^{a\bar b}
                    (\partial_a u)(\partial_{\bar b}v),
 \qquad C_{1,\sigma}(f,f)=-\tfrac12|df|_{g_\sigma}^2 .
\]

\begin{theorem}[First coefficient of the curve operators]
\label{probe:first}
For every fixed colour \(j\ge0\) the coefficient at \(o\) is
\begin{equation}\label{probe:first-formula}
 \begin{aligned}
 a_{\gamma,j,1}
  &=P_{1,o}\chi_j
    =\tfrac14\Delta_o\chi_j-C_{1,o}(F_o,\chi_j)\\
  &=p_j'(f)\left(\tfrac14\Delta_o f+
          g_o^{a\bar b}(\partial_a F_o)(\partial_{\bar b}f)\right)
       -\tfrac14p_j''(f)|df|_{g_o}^2 .
 \end{aligned}
\end{equation}
At every polarization one has, locally uniformly in operator norm,
\begin{equation}\label{probe:first-operator}
 \mathcal Q^{\mathrm{geom}}_{\gamma,j,k}(\sigma)
   =\mathcal B_{\sigma,k}(\chi_j)+O(k^{-2})
   =T^{(k)}_{\sigma,\chi_j}
        +k^{-1}T^{(k)}_{\sigma,P_{1,\sigma}\chi_j}+O(k^{-2}).
\end{equation}
\end{theorem}
\begin{proof}
\emph{Reduction to the fundamental colour.}
Let \(u_j(\sigma)\) be the coefficient of \(\h\) in
\(U_{\sigma,o}q_{\gamma,j}\), so \(u_j(o)=a_{\gamma,j,1}\).
By \eqref{probe:expansion-transport} and the formal transport
equation,
\[
 V[u_j]=-A_1(V)\chi_j=V[P_{1,\sigma}\chi_j],
\]
where the second equality is
Proposition~\ref{s4v3:canonical-first-order}.  Thus
\(u_j(\sigma)-P_{1,\sigma}\chi_j\) is independent of \(\sigma\).
In particular put
\[
 d_\gamma=a_{\gamma,1,1}-P_{1,o}f .
\]
This smooth function is invariant under the pointed stabilizer
of \(\gamma\).  Indeed, by Theorem~\ref{probe:exact} and
\eqref{s4v16:eq-Toeplitz-naturality}, uniqueness of the Toeplitz
coefficients gives covariance of \(u_1\).  Subtract the natural
coefficient \(P_{1,\sigma}f\) and use independence of \(\sigma\).

By \eqref{probe:colour-symbol}, to first order the symbol in
colour \(j\) is the polynomial \(p_j\) evaluated with the
Toeplitz product on \(f+\h a_{\gamma,1,1}\).  In a power of
degree \(m\) there are \(m\) possible insertions of
\(a_{\gamma,1,1}\) and \(\binom m2\) pairs on which \(C_{1,o}\)
acts, by its derivation rule in both entries.  Hence
\[
 a_{\gamma,j,1}=p_j'(f)a_{\gamma,1,1}
                      -\tfrac14p_j''(f)|df|_{g_o}^2 .
\]
The chain rule
\(\Delta_o p_j(f)=p_j'(f)\Delta_o f-p_j''(f)|df|_{g_o}^2\)
gives the same second derivative term for \(P_{1,o}\).  We obtain
\begin{equation}\label{probe:first-difference}
 u_j(\sigma)-P_{1,\sigma}\chi_j=p_j'(f)d_\gamma .
\end{equation}

\emph{The geometric trace.}
Let \(n=3g-3\), \(D_k=\dim H\), and denote symplectic volume
averages by \(\langle\,\cdot\,\rangle\).  The diagonal of the
Bergman projection with respect to \(d\mu=\omega^n/n!\) is
\[
 \Pi_k(x,x)=\left(\frac{k}{2\pi}\right)^n
  \left(1+\frac{1}{k}
                 \left(n-\tfrac12\Delta_o F_o(x)\right)
                         +O(k^{-2})\right).
\]
Indeed the first coefficient in
\cite[Theorem~0.1]{MM}, rescaled to our curvature, is
\(\tfrac12\Lambda_\omega\rho_o\), and
\(\rho_o=2\omega+2i\partial\dbar F_o\).
The integral of the antisymmetric part of \(C_{1,o}\) vanishes
since it is a multiple of a Poisson bracket.  Thus
\[
 \langle P_{1,o}v\rangle
   =\tfrac12\langle g_o^{-1}(dF_o,dv)\rangle
   =\tfrac12\langle v\Delta_o F_o\rangle .
\]
In the normalized trace this cancels the nonconstant term of
the Bergman density.  Since \(|\tr B|/D_k\le\|B\|_{\op}\),
\eqref{probe:expansion-norm} and \eqref{probe:first-difference}
give
\begin{equation}\label{probe:first-trace}
 \frac{\tr Q_j^{\mathrm{geom}}}{D_k}
   =\langle\chi_j\rangle+
        k^{-1}\langle p_j'(f)d_\gamma\rangle+O_j(k^{-2}).
\end{equation}

\emph{The trace after cutting along the curve.}
We show independently that the left side of
\eqref{probe:first-trace} has zero coefficient at \(k^{-1}\).
For \(0\le\ell,m,r\le K\) write
\[
 S_{\ell m}=\sqrt{2/\kappa}\,
      \sin\big((\ell+1)(m+1)\pi/\kappa\big),\qquad
 s_\ell=S_{0\ell},\qquad
 N_{j\ell}^{r}=\sum_{m=0}^K
      \frac{S_{jm}}{s_m}S_{\ell m}S_{rm}.
\]
By Theorem~\ref{probe:exact} the trace is that of \(Z(\gamma,j)\).
On the summand with cut label \(m\) its eigenvalue is
\(S_{jm}/s_m\).  The Verlinde dimension for genus \(h\) with
labels \(m_1,\ldots,m_q\) is
\(\sum_\ell s_\ell^{2-2h-q}\prod_i S_{m_i\ell}\)
by \cite[Corollary~9.8]{BeauvilleFusion}.
For a nonseparating curve the cut surface has genus \(g-1\)
and labels \(K,m,m\).  For a separating curve let the genera
be \(a,b\ge1\), with labels \(m\) on the first component and
\(m,K\) on the second.  Using \(S_{K\ell}=(-1)^\ell s_\ell\)
and summing over \(m\) gives
\begin{equation}\label{probe:first-cut}
 \tr Q_j^{\mathrm{geom}}=
 \begin{cases}
 \displaystyle\sum_{\ell=0}^K (-1)^\ell s_\ell^{2-2g}N_{j\ell}^\ell,
       &\gamma\ \text{nonseparating},\\[5pt]
 \displaystyle\sum_{\ell,r=0}^K (-1)^r
    s_\ell^{1-2a}s_r^{1-2b}N_{j\ell}^r,
       &\gamma\ \text{separating}.
 \end{cases}
\end{equation}

Reflection \((\ell,r)\mapsto(K-\ell,K-r)\) preserves the summands
since \(K\) is even and \(S_{K-\ell,m}=(-1)^mS_{\ell m}\).
For \(\ell\le K/2\) and \(k\ge j\), one has
\[
 N_{j\ell}^r=
 \begin{cases}
  1,&r=|j-\ell|,\ |j-\ell|+2,\ldots,j+\ell,\\
  0,&\text{otherwise}.
 \end{cases}
\]
Indeed \(j+\ell\le K\), so the ordinary character product
\(p_jp_\ell=\sum_r p_r\) over these indices and orthogonality
of \(S\) give the claim.  Thus the lower half of the sum uses
a rule independent of \(k\), with \(|r-\ell|\le j\).

Divide \eqref{probe:first-cut} by \(\kappa^n\).
For \(u=\ell+1\) on this half, replace \(s_\ell\) by
\(\sqrt2\,\pi u\,\kappa^{-3/2}\) and similarly for \(s_r\).
The total exponent of the \(s\)'s is \(2-2g\), so the resulting
terms are independent of \(\kappa\).  Their absolute sum in row
\(\ell\) is \(O_j(u^{2-2g})\) since \(r+1\) is comparable to
\(u\) for fixed \(j\).  The relative error in each nonzero term
is \(O_j(u^2/\kappa^2)\), by the Taylor estimate for
\(\sin x/x\) and its positive lower bound on \([0,3\pi/4]\)
for the indices in use at large \(k\).
The accumulated error is \(O_j(\kappa^{-2})\) because
\(\sum_{u\ge1}u^{4-2g}<\infty\) for \(g\ge3\).
Doubling the lower half and extending it to infinity changes
the estimate by at most the middle row \(O_j(\kappa^{2-2g})\)
and a tail \(O_j(\kappa^{3-2g})\).  Consequently
\[
 \kappa^{-n}\tr Q_j^{\mathrm{geom}}=L_j+O_j(\kappa^{-2})
\]
for a constant \(L_j\).  At \(j=0\) the trace is \(D_k\) and
\(L_0>0\) by the leading Bergman density.  Taking the quotient
gives \(L_j/L_0+O_j(k^{-2})\).  Comparing with
\eqref{probe:first-trace} proves
\[
 \langle p_j'(f)d_\gamma\rangle=0\qquad(j\ge1).
\]
Since \(p_j\) is monic of degree \(j\), the functions
\(p_j'\), \(j\ge1\), span the polynomials.  Uniform approximation
therefore gives
\begin{equation}\label{probe:first-moments}
 \langle v(f)d_\gamma\rangle=0
        \qquad\text{for all }v\in C([-2,2]).
\end{equation}

\emph{The stabilizer determines the remaining function.}
Fix \(0<\theta<\pi\) with \(\theta/\pi\) irrational.  On
\(f^{-1}(2\cos\theta)\) restrict the representations to the
surface cut along \(\gamma\), treating \(p\) as a boundary
with holonomy \(-\id\).  The two new boundary traces are
\(2\cos\theta\).  The restriction maps onto the corresponding
relative \(SU(2)\) character variety, or the product of the two
varieties in the separating case.  Indeed, the two boundary
holonomies can be identified as inverses.  The choices of
identification differ by their circle centralizer.  Each fibre is
therefore an orbit of this circle, and \(t_\gamma\) acts on the
gluing by the boundary holonomy or its inverse
\cite[Sections~4.2--4.4]{GoldmanXia}.  Its powers are dense in
the circle.  The continuous invariant \(d_\gamma\) is constant
on every such orbit and descends to a continuous function on the
relative space by compactness.

Every representation of each cut component at these boundary
values is irreducible.  In a reducible representation all handle
commutators are trivial.  The boundary relation would then require
\(e^{\pm i\theta}=\pm1\) on a separating side, or
\(e^{i(\pm\theta\pm\theta)}=-1\) on the connected cut surface.
Both are impossible.  The boundary-fixing mapping class group
of each component extends by the identity to the pointed
stabilizer of \(\gamma\).  By the relative ergodicity theorem and
connectedness in \cite[Section~1 and Proposition~3.3]{GoldmanXia},
the descended function is constant in each factor.  Here the
symplectic measure has full support on the irreducible space,
so continuity gives pointwise constancy.  Thus \(d_\gamma\)
is constant on the whole level \(f^{-1}(2\cos\theta)\).

If this constant were nonzero, multiplication by a phase would
make its real part positive.  By compactness the real part would
remain positive on the inverse image of a small interval about
\(2\cos\theta\).  Taking a nonnegative continuous \(v\) supported
there and positive at \(2\cos\theta\) contradicts
\eqref{probe:first-moments}.  These irrational-angle levels have
dense union.  Indeed, \(f\) is real analytic on the connected
smooth twisted character variety and is nonconstant.  For a
nonseparating curve this follows from the example following
\eqref{probe:defect}.  In the separating case one can prescribe
the boundary holonomy freely since each side has positive genus
and every \(SU(2)\) element is a commutator.  For the latter
assertion, diagonalize the element and take the commutator of
a diagonal square root with a representative of the Weyl
reflection.  Hence \(d_\gamma=0\) everywhere.
Equation~\eqref{probe:first-difference} now proves
\eqref{probe:first-formula}, and \eqref{probe:expansion-transport}
gives \eqref{probe:first-operator}.
\end{proof}

The formula also extends to loops bounding a disc with or
without the marked point by assigning the scalar angle
\((K+1)\pi/\kappa\) or \(\pi/\kappa\), respectively.
The corresponding fundamental operator is
\(-2\cos(\pi/\kappa)\id\) or \(2\cos(\pi/\kappa)\id\).
The first coefficient vanishes in every fixed colour, as does
\(P_{1,o}\) on the corresponding constant characters.

In the first three colours, \(a_{\gamma,0,1}=0\),
\(a_{\gamma,1,1}=P_{1,o}f\)
and
\[
 a_{\gamma,2,1}=2fP_{1,o}f-\tfrac12|df|_{g_o}^2 .
\]
The last term accounts for the defect in \eqref{probe:defect}.
The coefficient in \eqref{probe:first-formula} is that of the
contravariant Toeplitz symbol.  Passing to the normalized scalar
input by \(E_o^{-1}\) subtracts \(\tfrac12\Delta_o\chi_j\)
from this coefficient, giving precisely
\(-\tfrac14\Delta_o\chi_j-C_{1,o}(F_o,\chi_j)\) as in
\eqref{s4v3:eq-first-order-R}.

\subsection{Uniform analytic bounds for the Ward equation}
\label{real:uniform-ward}

The estimate \eqref{probe:expansion-norm} controls each fixed
order.  By itself it cannot distinguish the geometric operator
from one differing by \(e^{-k}\id\).  To recover the operator
exactly we return to the equation \emph{before} projection.
We apply integration by parts to a variable complex-linear
form on \(A_x\).
The differential equation for this linear form contains \(k\)
only through \(\lambda=(2k+2)^{-1}\).  It will give an identity
for \(T_f Q_j^{\rm geom}\) for arbitrary analytic \(f\).  The
freedom to vary \(f\) will also determine the individual
differential tensors of the normalized observable.

We shall also use the construction with the initial polarization
varying.  Fix a compact set \(\mathcal K\subset\Tcal(\Sigma)\)
and keep the pointed curve and its lift fixed.  On a finite
cover of \(\mathcal K\) use relative holomorphic charts on
\(M_\sigma=\mathcal N_\sigma\).  The norm \(\|\cdot\|_{\rho,\sigma}\)
is the maximum of the chart norms of Section~\ref{sec:analytic}
on spatial complexifications of width \(\rho\).  We write
\[
 \|v\|_{\rho,\mathcal K}
     =\sup_{\sigma\in\mathcal K}\|v_\sigma\|_{\rho,\sigma},
 \qquad
 \|v\|_{\rho,t,\mathcal K}
     =\sup_{\sigma\in\mathcal K}
          \sum_{r\ge0}r!\,t^r\|v_{\sigma,r}\|_{\rho,\sigma}.
\]
Take the maximum over the available charts on overlaps.
Operator norms will always be taken in the individual fibres
before taking the supremum.  This convention requires no
trivialization of the quantum spaces as the level varies.

\begin{lemma}[Uniform analyticity of the Ward coefficients]
\label{real:analytic-frames}
With the spatial Chern connection of
Subsection~\ref{real:equation}, put \(\eta=s\) on the initial
ray and \(\eta=1\), \(D_s=0\) on regular arcs.  The paths and
frames can be chosen locally in \(\sigma\) so that
\[
 P_s=\sum_\nu X_{\nu,s}\otimes e_{\nu,s},
 \qquad B_s=\eta e_s-D_s
\]
in \eqref{probe:before-projection} have bounded holomorphic
extensions in the complexified real coordinates of \(M_\sigma\)
on a common positive width for \(\sigma\in\mathcal K\), up to
the endpoints of every arc.  The same holds for the path
connection, the spatial connection on \(A_s\), the K\"ahler
data and the local metric of \(\mathcal L\).  One may include
any fixed finite number of path derivatives after shrinking
the width.
\end{lemma}

\begin{proof}
\emph{Relative charts and one auxiliary level.}
Work over a small polydisc \(U\) about a given polarization
and take estimates over a smaller closed polydisc.  Choose
a local pointed lift of the marked family of curves, with
section \(p\) and relative coordinate \(\tau\) vanishing
there.  This is possible by the local submersion theorem for
the universal curve, keeping the given marking at the centre.
Use determinant \(\mathcal O(p)\) as in
Subsection~\ref{real:transfer}.  A square root used to identify
a different determinant can be continued locally since doubling
on the relative Jacobian is \'etale.  We transport the lift
with these choices as in \eqref{real:central}.  Changes by
central twists are implemented by unitary conjugation and
the indicated sign, and leave the norm estimates unchanged.
Trivialize the family of pointed curves smoothly, keeping
\(\tau\) fixed on a smaller disc.  For instance choose lifts
of base vector fields with this property on that disc and
extend them by a partition of unity.  Carry the access path,
the collar and the framed circuits in this trivialization.
The first arc is \(\tau=s\) on a common interval, and the
other arcs stay uniformly away from \(p\).  Their subdivisions
and parameter intervals can be fixed, with uniformly bounded
speeds and frame derivatives.  The prescribed winding is
unchanged by this deformation.

Write \(\mathcal C_U\to U\) and \(\mathcal N_U\to U\) for
the curves and their relative fixed-determinant moduli spaces.
We use the proper coprime family and its relatively ample
determinant line as in Subsection~\ref{subsec:moduli} and
\cite[Sections~2.3 and~4.1]{Ouaras}.  One may work over an
algebraic parameter space before pulling back to \(U\), by
choosing a frame of the relative tricanonical system and using
the family of smooth embedded curves with a marked point.
Stability and \(H^2(C_\sigma,\End_0 E)=0\) give smooth
relative bundle charts with local universal bundles.
The stabilizer \(\{\pm\id\}\) acts trivially on the tensor
product of the two dual factors in \eqref{real:test-space}.
Thus \(A_x\) defines a
bundle on \(\mathcal N_U\times_U\mathcal C_U\), including
the section \(x=p\).

Relative Serre vanishing and base change for the projection
to \(\mathcal C_U\) give a common lower bound on \(k\) for
the bundles \(W_x\) of \eqref{real:test-space} to be locally
free with the stated fibres.  Apply the same argument on
\(\mathcal N_U\times_U\mathcal N_U\times_U\mathcal C_U\)
to the square of the relative diagonal ideal in the first
two factors, tensored with the family from the first and
third factors.  The first neighbourhood of the diagonal is
finite flat over the second factor, so the ideal square is
flat over the base of this projection.  The restriction
sequence gives simultaneous generation of first jets as in
Lemma~\ref{real:regular}
\cite[Tags~0D2S, 0B5S and~0D4E]{Stacks}.
Fix one such \(k_0\) and put \(\lambda_0=(2k_0+2)^{-1}\).

\emph{Spatial geometry.}
In a relative bundle chart write \(y\) for the holomorphic
moduli coordinates.  Over the smoothly trivialized curve
identify the underlying differentiable bundles by gluing
local identifications from holomorphic frames with a fixed
partition of unity on the curve.  Near the central bundle
the result is invertible and can be determinant normalized.
It is smooth in \(\sigma\) and real analytic in \(y\).
Fix the solution \(h_0\) at the centre of the chart.  In these
identifications write \(h=h_0e^u\) with \(u\) trace-free and
\(h_0\)-Hermitian, keeping the determinant fixed.  For the
trace-free curvature contraction \(A(h)=i\Lambda F_h^\circ\)
use the equation
\[
 e^{u/2} A(h_0 e^u)e^{-u/2}=0 .
\]
Since \(e^{u/2}\) is an isometry from \(h\) to \(h_0\), source
and target now consist of sections of the same fixed real
bundle of trace-free \(h_0\)-Hermitian endomorphisms, of
H\"older orders \(l+2+\alpha\) and \(l+\alpha\), respectively,
with \(0<\alpha<1\).  The conjugation leaves the linearization
at the central solution unchanged since \(A(h_0)=0\) there.
The map is real analytic in \(y\) and \(u\), with
\(\sigma\) a smooth parameter.  In fact after complexifying
\(y,\bar y\) independently, the local coefficients extend on
a common small polydisc by the relative holomorphic charts
and compactness of the curve.  The metric operations extend
there by multiplication, exponentiation and inversion in
these spaces.  The determinant-fixed linearization is
invertible by the Laplacian argument preceding
Lemma~\ref{real:regular}.  The implicit function theorem
with parameters, applied to the complexified equation, gives
a common smaller spatial width with bounds for nearby
\(\sigma\).  Take \(l\) large enough for all the path
derivatives in use.

This controls the regular metric on \(A_x\), both of its
connections and the Atiyah--Bott form, the latter by its
integral formula on variations of the connections.  For the
line metric take a smooth family of local weights with the
prescribed curvature.  Such metrics can also be obtained from
a smooth reference metric by solving the scalar Laplace
equation for the weight difference with mean zero on each
compact fibre.  The scalar normalization cancels in the
operator norms.  To see that the widths for these weights
are uniform, integrate their complexified mixed second
derivatives along the two coordinate radii in \(y,\widetilde y\)
on a polydisc centred at zero.  Explicitly, for the weight
\(\phi\) and the extension \(H_{ab}\) of
\(\partial_{y_a}\partial_{\bar y_b}\phi\), use
\[
 \sum_{a,b}y_a\widetilde y_b
       \int_0^1\!\!\int_0^1 H_{ab}(u y,v\widetilde y)\,du\,dv .
\]
The mixed derivatives agree by closedness in each set of
variables.  The remaining function on the real locus is
pluriharmonic and uniformly bounded.  The interior Poisson
formula on a smaller ball gives its bounded analytic extension
with a common radius.  Shrinking once more also bounds the
inverse metrics, the volume density and its inverse.

\emph{The Ward matrix off the collision.}
At level \(k_0\) choose a holomorphic frame \(G(\sigma,\tau)\)
of the relative bundle \(W_x\) near \(p\), on
\(U\times\{|\tau|<R\}\) after shrinking \(U\).  For the
moment take \(0<|\tau|<R\).  In this frame write the equation
of the rescaled horizontal blocks as
\[
 w=G c,\qquad \partial_\tau c+\Gamma_\sigma(\tau)c=0 .
\]
The matrix is single valued.  Indeed a fundamental matrix
on continuation changes on the right by a constant invertible
matrix, and the scalar rescaling has single-valued logarithmic
derivative.  We check the dependence on \(\sigma\) away from
the puncture before taking any limit.

Take an invertible matrix \(T\) of finite lattice tests on
\(G\) at an ordinary point as in Lemma~\ref{real:test}, in
the outside frame at \(x\).  In this matrix the columns correspond to the sections of
\(G\) and the rows to the tests.  The same tests work nearby
and give holomorphic entries in the family.  To see this, first
extend the sections of \(G\) to the relative stack by
Hartogs on smooth charts.  The unstable strata have the same
codimension bound in every fibre.  Then pull back to the
finite lattice jets in the relative coordinate at \(p\).
These are families obtained by gluing Laurent polynomials
over finite parameter rings.  On any such bounded family the
determinant is computed by the two finite lattice quotients
by a common smaller lattice, up to a line from \(U\) which
we trivialize.  Thus the evaluations, including the chosen
jet coefficients, are holomorphic.

Let \(V\) be the matrix obtained by applying these tests to
the current sum in \eqref{real:ward-ode} on \(G\).  The
principal-part sequence with \(H^1(C_\sigma,\mathcal O(Np))=0\)
for \(N>2g-2\) gives \(f_x\) holomorphically locally off \(p\).
Only finitely many modes enter \(V\), since sufficiently high
positive modes kill the finite words in the tests and the
negative indices have a common lower bound.  Thus \(V\)
is holomorphic as well.  With constant tangent component and
\(\alpha=\tfrac12+3\lambda_0/2\), the scalar rescaling in
Lemma~\ref{real:test} is \(\tau^\alpha\).  Testing the
equation on the unscaled block \(\tau^{-\alpha}G c\) gives
\[
 \Gamma_\sigma(\tau)
   =T^{-1}\bigl(\partial_\tau T+\lambda_0 V\bigr)
        -\frac{\alpha}{\tau}\id .
\]
The tests use a fixed input in the outside trivialization,
so \(\partial_\tau\) differentiates the tested section.
All local formulas agree by the spanning assertion of
Lemma~\ref{real:test}.  This proves holomorphic dependence
off the collision.  On the subsequent arcs use local frames
of \(W_x\) in the same calculation, omit the scalar term,
pull the connection back to the path and include the tangent
term of Lemma~\ref{real:regular}.  This gives uniform smooth
bounds there.

\emph{A fixed circle at the collision.}
For each \(\sigma\) separately, the two-channel formula in
Lemma~\ref{real:test} gives a fundamental matrix in the frame
\(G\) of the form \(Y=F_\sigma(\tau)\tau^{\lambda_0 D_{W,\sigma}}\),
where the source basis is \(G(\sigma,0)\),
\(F_\sigma(0)=\id\), and \(D_{W,\sigma}\) is induced on
\(W_p\) by \(D=2(\id-P_{\rm alt})\).  It follows that
\[
 \tau\Gamma_\sigma
 =-\tau F_\sigma' F_\sigma^{-1}
   -\lambda_0 F_\sigma D_{W,\sigma}F_\sigma^{-1}
\]
extends through zero with value \(-\lambda_0 D_{W,\sigma}\).
The disc on which this factorization was obtained may depend
on \(\sigma\).  The matrix on the left is already defined
on the entire punctured disc.  For any fixed \(0<b<R\) its
extension is therefore
\begin{equation*}
 \Xi_\sigma(\tau)=\frac{1}{2\pi i}
       \int_{|v|=b}\frac{v\Gamma_\sigma(v)}{v-\tau}\,dv,
          \qquad |\tau|<b .
\end{equation*}
On the circle the preceding ordinary-point estimates apply.
Consequently \(\Xi_\sigma\) and each fixed number of its
derivatives are uniformly bounded on \(|\tau|\le b/2\).

On the real ray substitute \(w=G c\) in the punctured
equation of Lemma~\ref{real:regular}.  The column \(c\)
is independent of the spatial variables.  Since its value
is arbitrary at every \(s>0\), we get
\[
 (sP_s)\mathbin{\lrcorner}\nabla^{1,0}G+B_s G
    =\lambda_0^{-1}\bigl(G \Xi_\sigma(s)-s\nabla_s^A G\bigr).
\]
In local holomorphic frames the sections of \(G\) are
jointly holomorphic in the moduli coordinates and the disc
variable by base change.  They extend independently of the
conjugate moduli coordinates.  Thus all entries on the right
have the required common spatial extensions.  The columns of \((G,\nabla^{1,0}G)\) span the
first jets also at zero.  On a finite cover by smaller
charts we may invert minors bounded away from zero, first
on the compact real locus and then on a smaller common
complexification.  This gives uniform bounds on \(sP_s,B_s\)
and their path derivatives.  At zero the right side is
\(-D G(\sigma,0)\), so \((sP_s)|_0=0\) and \(B_0=-D\).
These identities persist on the spatial complexification.
Division by \(s\) preserves a uniform bound for \(P_s\)
by writing \(P_s=\int_0^1[\partial_v(vP_v)]_{v=us}\,du\).
In a parallel frame the same argument applies to
\((B_s-B_0)/s\), since parallel frame changes and their
inverses are bounded on a smaller common width by the
ordinary matrix equation along the paths.

On any remaining arc separated from zero write
\(c'+\Gamma_s c=0\) in a local frame \(G\).  Recover
\(P_s,e_s^\circ\) from
\[
 P_s\mathbin{\lrcorner}\nabla^{1,0}G+e_s^\circ G
  =\lambda_0^{-1}\bigl(G\Gamma_s-\nabla_s^A G\bigr)
\]
by the same minors.  Here \(B_s=\eta e_s^\circ\).
A finite cover of these arcs and finally of \(\mathcal K\)
proves the lemma.  The argument requires no common sewing radius
even at the auxiliary level.
\end{proof}

\subsection{Exact right multiplication by a curve operator}
\label{v26:dual}

Write \(\Pi_k\) for the orthogonal projection onto \(H\).
A row \(r_s\) is a section of \(A_{x(s)}^*\).  Define, for \(s>0\),
\[
 \mathcal J_s r
    =r e_s-\sum_\nu\left(
      \nabla_{X_{\nu,s}}(r e_{\nu,s})
          +(\operatorname{div}X_{\nu,s})r e_{\nu,s}\right).
\]
The derivative and divergence terms together depend only on
\(P_s\).  With \(z\) a free complex parameter consider
\begin{equation}\label{v26:adjoint}
 \nabla_s^{A^*}r_s=z\left(\mathcal J_s r_s-r_sD_s/s\right),
\end{equation}
omitting the pole on regular arcs.  At \(z=\lambda\), for any
solution \(w_s\) of \eqref{probe:before-projection},
\begin{equation}\label{v26:pairing}
 \frac{d}{ds}\Pi_k(r_s w_s)=0 .
\end{equation}
Indeed, pair against a fixed holomorphic section of
\(\mathcal L^k\).  As in Lemma~\ref{lem:ibp}, moving the
\((1,0)\) derivative off \(w_s\) gives the negative covariant
divergence of the row times the vector field.  The derivative
on the conjugate test vanishes by holomorphicity.  The two
connection terms along the path cancel in the pairing.  This
proves \eqref{v26:pairing} in the original bundles, before any
change to parallel frames.

Let \(\ell:A_p\to\mathcal O_M\) be the normalized alternating
projection, so that \(\ell\iota=1\).  Thus
\(P_{\rm alt}=\iota\ell\) in the notation of Lemma~\ref{real:regular}.  Use \(\nabla^A_s\)-parallel
identification along the access path, starting at \(p\).  Put
\(P=\iota\ell\) and \(D=D_0=2(\id-P)\).  In this identification
the equation on \(0<s\le T\) on the initial ray takes the form
\begin{equation}\label{v26:ray}
 r'(s)=z\,\mathcal G_s r(s)-\frac{z}{s}r(s)D .
\end{equation}
In this frame \(\mathcal G_s r\) consists of the negative
covariant divergence of \(rP_s\), together with
\(r(B_s-B_0)/s\).  The spatial connection here includes
the derivatives of the change of frame.  Since \(B_0=-D\), the divided difference is regular by
Lemma~\ref{real:analytic-frames}.  Parallel identification
is analytic in the spatial variables by the convergent iterated
integrals for an ordinary matrix equation.  On other arcs the
equation in parallel frames is \(r'=z\mathcal G_s r\).
All endpoint identifications below use the fixed determinant
and tangent conventions of Lemma~\ref{real:test}.

\begin{lemma}[Transport of analytic rows]\label{v26:rows}
For any two sufficiently small analytic widths
\(0<\rho'<\rho\), the following maps between the corresponding
spaces of analytic sections are bounded and holomorphic for
\(|z|<z_0(\rho,\rho')\).
\begin{enumerate}[label=\textup{(\roman*)}]
\item Transport from \(p\) to \(b\) with initial row \(f\ell\),
using the solution \(r(s)=f\ell+O(s)\).
\item Transport in either direction on the framed circuits.
\item Backward transport from \(b\) to \(p\) with arbitrary
terminal row, followed by the limit \(\lim_{s\downarrow0}r(s)\iota\)
in the parallel identification.
\end{enumerate}
In (i) the \(O(s)\) condition is in an analytic norm of
positive width.  In (iii) we assert convergence of the
contracted row only.  The coefficient of \(z^n\) in each map has differential order
at most \(n\) in the \((1,0)\) directions on \(M\).
Its operator norm between nested widths is bounded by \(C A^n\),
also on smaller coordinate charts.
\end{lemma}

\begin{proof}
Use the analytic spaces of Section~\ref{sec:analytic} in
fixed frames.  For \(0<d\) smaller than the available width,
Cauchy's estimate gives
\[
 \|\mathcal G_s r\|_{\rho-d}\le C d^{-1}\|r\|_\rho
\]
uniformly on each arc.  Use a fixed finite number of arcs and
reserve a positive width loss for each.  In \eqref{v26:ray}
the homogeneous propagator from \(v\) to \(s\) is right
multiplication by
\[
 E_z(s,v)=P+(v/s)^{2z}(\id-P).
\]
For \(|z|\le z_*<1/2\) put \(\beta=2z_*<1\).  Its norm is
bounded by \(C(\max(s,v)/\min(s,v))^\beta\).
The forward integral equation is
\[
 r(s)=f\ell+z\int_0^s(\mathcal G_v r(v))E_z(s,v)\,dv .
\]
This initial term is allowed since \(\ell D=0\).  For backward
transport replace \(f\ell\) by \(r(T)E_z(s,T)\) and the lower
integration endpoint by \(T\).

In an \(n\)-fold integral allot \(d/n\) of width to each
first-order operator.  The \(n\) losses contribute at most
\((Cn/d)^n\).  Each \(E_z\) acts by analytic multiplication with the
displayed norm bound on the current width.  In estimating
\(\mathcal G_v(rE_z)\) one applies the Cauchy estimate to
the whole product, so derivatives of the projector are
included in this cost.  In the forward ordering
\(0<v_1<\cdots<v_n<s\) the ratios telescope to
\((s/v_1)^\beta\).  Its integral is
\[
 \int_{0<v_1<\cdots<v_n<s}(s/v_1)^\beta\,dv_1\cdots dv_n
 =\frac{s^n}{(1-\beta)\cdots(n-\beta)}
 \le\frac{s^n}{(1-\beta)^n n!}.
\]
In backward order the ratios telescope to \((T/s)^\beta\)
and the simplex has volume at most \(T^n/n!\).  The same
estimate with \(\beta=0\) applies on regular arcs.  Since
\(n^n/n!\le e^n\), the factors \(z^n\) make the series converge
normally on a sufficiently small disc for \(s>0\), uniformly
on compact subintervals.  For example, the \(n\)-th forward
term for \(n\ge1\) is bounded on the smaller width by
\[
 C\|f\|_\rho
 \left(\frac{C e |z|s}{d(1-\beta)}\right)^n .
\]
These are bounds in operator norm.  The individual iterates
are holomorphic in \(z\) by integration with the indicated
majorants, locally uniformly for \(|z|<z_*\).  On a slightly
smaller width one can apply \(\mathcal G_s\) to the sum and
substitute into the integral equation.  Differentiation on
compact subintervals gives the differential equation.
The forward correction is \(O(s)\), and the backward row is
\(O(s^{-\beta})\).
For uniqueness subtract two forward solutions on a common
positive width.  The initial contribution vanishes since
\(O(v)(s/v)^\beta\) tends to zero.  Iterating the homogeneous
integral equation \(n\) times bounds the difference on a
smaller width by its supremum on the original width times
\(C(Ce|z|s/(d(1-\beta)))^n\).  This forces equality first
on a short interval.  Equality on the smaller width implies
equality on the common domain by analytic continuation.
The same argument away from zero on successive short intervals
gives uniqueness on the arc and agreement across changes of
chart.

For the backward trace the last factor obeys
\(E_z(s,v)\iota=\iota\).  In the ordered integral
\(s<v_1<\cdots<v_n<T\), the remaining weight is at most
\(C^{n+1}(T/v_1)^\beta\), which is integrable with the same
factorial denominator as above.  The term with no insertion is
\(r(T)\iota\).  For \(n\ge1\) the integral of the remaining
weight is bounded by
\(C^{n+1}T^n/\big((1-\beta)^n n!\big)\), independently of the
lower cutoff.  Dominated convergence term by term followed
by the geometric majorant gives the holomorphic trace in
operator norm.  In particular the row itself need not have
a limit.  In pairing with the actual test, the difference
\(w_s-\iota u=O_k(s)\) for input \(u\in H\) contributes
\(O_k(s^{1-\beta})\) by Lemma~\ref{real:test}.  This passage
to the endpoint takes place at fixed \(k\).

Each insertion of a first-order operator carries one power of
\(z\).  The homogeneous factors have order zero, so Taylor
coefficients have the asserted order.  Cauchy's estimate in
\(z\) proves the coefficient bounds.  The argument works for
local analytic inputs by restricting all spatial estimates to
nested coordinate polydiscs.
\end{proof}

Denote the forward map by \(A(z)\), the backward trace by
\(B(z)\), and backward transport along the positive and negative
circuits by \(C_\pm(z)\), respectively.  The end of each
circuit uses the same intrinsic row at \(b\), expressed in its
own transported frame.  With \(\lambda(\h)=\h/(2+2\h)\) put
\begin{equation}\label{v26:row-function}
 \begin{aligned}
 \mathfrak R(\h)&=B(z)
       \left(e^{\pi iz}C_+(z)+e^{-\pi iz}C_-(z)\right)A(z),
                   \qquad z=\lambda(\h),\\
 \mathfrak R_j(\h)&=p_j\bigl(\mathfrak R(\h)\bigr).
 \end{aligned}
\end{equation}
Here the products are compositions on analytic functions.
For a fixed \(j\) divide the available width among the finitely
many factors, and restrict to their common disc in \(\h\).
For example, choose successive widths
\(\rho=\rho_0>\rho_1>\cdots>\rho_{\max(1,j)}=\rho'>0\) and
reserve intermediate widths within each gap for \(A,C_\pm,B\).
In every gap use the same parameter disc, shrinking it so
\(\lambda(\h)\) belongs to all the transport discs.
The power \(\mathfrak R^l\), \(l\le j\), uses \(l\) successive
gaps, followed by restriction to the final width \(\rho'\).  This proves the coefficient bounds of
Lemma~\ref{v26:rows} for the polynomial without treating
\(\mathfrak R\) as an endomorphism of a single analytic space.  Composition adds the differential orders, so
the coefficient of \(\h^n\) has order at most \(n\).

\begin{proposition}\label{v26:exact-right}
For each fixed \(j\) and all sufficiently large \(k\),
\begin{equation}\label{v26:right}
 T_f Q_j^{\rm geom}=T_{\mathfrak R_j(1/k)f}
\end{equation}
for every \(f\in\Acal_\rho\), with the threshold independent
of \(f\) on this fixed width.  In particular the complete
symbol \(q_{\gamma,j}\) of Theorem~\ref{probe:expansion} is
the convergent germ \(\mathfrak R_j(\h)1\).
\end{proposition}

\begin{proof}
Take \(k\) large enough for the common disc above, set
\(z=(2k+2)^{-1}\) and \(r_b=A(z)f\).  Here and below
\(\Pi_k(r_b L_b)\) means the map
\(u\mapsto\Pi_k(r_b L_bu)\).  Constancy of
\eqref{v26:pairing} gives
\[
 \Pi_k(r_b L_b)=T_f,\qquad
 \Pi_k(r_b L_b^\pm)=T_{B(z)C_\pm(z)r_b}.
\]
For the second identity first transport the terminal row
back around the appropriate circuit, then down the access
path, using the contracted limit in Lemma~\ref{v26:rows}.
Apply \(\Pi_k r_b\) to \eqref{real:tested}.  We obtain the
exact identity \(T_f F_\gamma=T_{\mathfrak R(1/k)f}\).
Iteration gives \eqref{v26:right} by \eqref{probe:all}.
At \(z=0\) all transports are ordinary parallel transports.
In their sum the two circuit maps act on the moving argument
by a holonomy and its inverse.  Their sum is \(\chi_1\id\)
by Cayley--Hamilton.  The access transports cancel and
\(\ell\iota=1\), so \(\mathfrak R_j(0)f=\chi_j f\).

Taking \(f=1\) gives an exact scalar symbol.  More explicitly,
write \(\mathfrak R_j(\h)=\sum_{n\ge0}\h^n R_n\).
Cauchy's estimate on a fixed smaller circle gives
\(\|R_n f\|_{\rho'}\le C A^n\|f\|_\rho\).
Hence for \(k>A\) in the above range,
\[
 \left\|Q_j^{\rm geom}-\sum_{n=0}^N k^{-n}T_{R_n1}\right\|_{\op}
       \le C\,\frac{(A/k)^{N+1}}{1-A/k}.
\]
This estimate follows from the actual identity
\eqref{v26:right} and \(\|T_g\|_{\op}\le\|g\|_\infty\).
Uniqueness by
\eqref{eq:Toeplitznormlimit} identifies every coefficient with
the corresponding coefficient of
\(q_{\gamma,j}=\chi_j+a_{\gamma,j}\) in
Theorem~\ref{probe:expansion}.  In particular the germ is independent of
the choices made in solving the row equations.
\end{proof}

\subsection{Reconstruction of the normalized differential observable}
\label{real:differential-section}
The freedom to insert \(f\) in \eqref{v26:right} determines the
whole tuple of Theorem~\ref{thm:formal}.  We recover the scalar
input and all derivative terms by transposition.

\begin{theorem}[Borel--Laplace reconstruction before projection]
\label{v26:ambient}
Fix the polarization \(o\), the curve \(\gamma\) and the colour
\(j\).  Set \(q=q_{\gamma,j}=\mathfrak R_j(\h)1\) and let \(S=S_a\)
be the normalized formal observable with scalar input \(a=E_o^{-1}q\).
On a common smaller complex neighbourhood of \(M\), for every
\(t>0\) there is a constant \(A_t\ge1\) such that
\begin{equation}\label{v26:tuple-bound}
 \sum_{r=0}^n r!\,t^r\|S_r^{[n]}\|_\rho\le A_t^{n+1}
 \qquad(n\ge0).
\end{equation}
Thus the tuple converges near \(\h=0\) in each of these norms.
Its Borel transform is entire of exponential type.  For all
sufficiently large \(k\) its positive Laplace sum acts on the
global holomorphic quantum space \(H\) and satisfies
\begin{equation}\label{v26:ambient-equality}
 \mathcal D_k\big((\mathcal L_0 B_S)(1/k)\big)\big|_H
    =T^{(k)}_{o,q(1/k)}=Q_j^{\mathrm{geom}} .
\end{equation}
For fixed \(\epsilon>0\), truncating the differential tuple at
\(N=\lfloor\epsilon k\rfloor\) incurs an error \(O(e^{-ck})\)
in the operator norm from \(H\) to \(L^2\), for some \(c>0\).
\end{theorem}

\begin{proof}
\emph{Identifying the coefficients.}
Write \(\mathfrak R_j(\h)=\sum_{n\ge0}\h^n R_n\).
We claim that, as scalar differential operators,
\begin{equation}\label{v26:transpose}
 R_n f=\sum_{r=0}^n(-1)^r\delta^r(fS_r^{[n]}),
 \qquad
 R_n^{\mathsf t}g=\sum_{r=0}^n\nabla^r_{S_r^{[n]}}g ,
\end{equation}
where the transpose uses the bilinear integral against \(d\mu\).
To prove this, write \(\Pi_k\) for the Bergman projection and put
\(B_{N,k}=\mathcal D_k(\sum_{p=0}^N k^{-p}S^{[p]})|_H\).
By Lemma~\ref{lem:ibp} its projection is
\(T^{(k)}_{o,\sum_{p=0}^Nk^{-p}q_p}\), where
\(q=\sum_{p\ge0}\h^p q_p\).  For fixed \(N\),
\eqref{eq:residual} gives
\[
 \dbar B_{N,k}=k^{-N}\mathcal D_k(\mathsf K S^{[N]})|_H,
 \qquad \mathsf K=\dbar-\Rcal .
\]
Here \(\mathsf K\) denotes the level-independent part of the preservation
equation.  Its output has rank at most \(N\).  The fixed-order
estimate \(\|\nabla^rs\|_2\le C_r k^{r/2}\|s\|_2\) on \(H\),
proved in the course of Proposition~\ref{s4:coherent-factorization},
and the spectral
gap of Lemma~\ref{lem:gapform} give
\[
 \|(\id-\Pi_k)B_{N,k}\|_{H\to L^2}=O_N(k^{-(N+1)/2}).
\]
Consequently for every real-analytic \(f\), \eqref{v26:right}
and the convergence of \(q\) imply
\[
 T^{(k)}_{o,\mathfrak R_j(1/k)f}
    =T^{(k)}_{o,f} Q_j^{\mathrm{geom}}
    =\Pi_k f B_{N,k}+O_{N,f}(k^{-(N+1)/2}).
\]
Indeed the projected error is \(O_N(k^{-N-1})\) by the
geometric tail bound, while the component discarded by
projection is \(O_N(k^{-(N+1)/2})\) before multiplying by
\(f\).  Applying Lemma~\ref{lem:ibp} to \(fS_r^{[p]}\)
gives the identity
\[
 \Pi_k f B_{N,k}
 =\sum_{p=0}^N k^{-p} T^{(k)}_{o,\,\sum_{r=0}^p
                       (-1)^r\delta^r(f S_r^{[p]})}.
\]
Fix \(n\) and then \(N\ge2n+1\), independently of \(k\).
The errors are \(O_{N,f}(k^{-n-1})\) after truncation through
degree \(n\).  If any coefficient through this degree differed,
multiply by \(k\) to the power of the first differing index
and use \eqref{eq:Toeplitznormlimit}.  This would give zero
sup norm for the difference.  Thus the first identity of
\eqref{v26:transpose} holds on global analytic functions.  These functions prescribe arbitrary
finite jets at any one point.  Indeed, compose a projective embedding
given by a very ample power of \(\mathcal L\) with the map to
rank-one orthogonal projectors.  Some real coordinate functions
of the resulting analytic embedding are local coordinates, and
polynomials in them suffice.  The threshold in \eqref{v26:right} can depend on the width of
each test, which suffices since the coefficient comparison is
performed with that test fixed.  The first identity therefore
holds on germs.  Integration by parts gives the second.

\emph{Analytic estimates for the transpose.}
The successive integrations giving \(\mathfrak R_j\) use at most
one spatial derivative of type \((1,0)\) per positive power of
\(\h\).  The estimates for these integrations apply also on nested
coordinate polydiscs, since they use only the coefficients and
Cauchy estimates there.  Thus, in complexified coordinates
\((z,\widetilde z)\) with \(\widetilde z\) independent of \(z\),
\[
 R_n=\sum_{|\alpha|\le n}b_{n,\alpha}\partial_z^\alpha,\qquad
 \|R_n g\|_{U'}\le C^{n+1}\|g\|_U
\]
on fixed nested polydiscs \(U'\Subset U\), by Cauchy's estimate
in \(\h\).  At any \(x\in U'\), test on \((z-z(x))^\alpha\).
This gives \(\|b_{n,\alpha}\|_{U'}\le C_1^{n+1}/\alpha!\).
With \(m\) the nonvanishing analytic volume density, the expression
\[
 R_n^{\mathsf t}g
    =m^{-1}\sum_{|\alpha|\le n}
              (-\partial_z)^\alpha(m b_{n,\alpha}g)
\]
therefore has norm at most \(C_2^{n+1}\|g\|_{U'}\) on one
further smaller polydisc.  The derivative factorial cancels
the denominator.  The same bound holds on translated polydiscs
with fixed radii and centres in a smaller neighbourhood.

To separate the covariant jets, use the exponential map of the
complexified K\"ahler connection in the \(z\) directions with
\(\widetilde z\) fixed.  This map and its local inverse are analytic
on uniform small balls, by the analytic geodesic equation and
compactness.  At a complex centre \(x\), for any unit covector
\(\ell\), test on the function given by
\(g(\exp_x v)=\ell(v)^r\), extended independently of
\(\widetilde z\).  Its norm on a uniform polydisc is at most
\(C_3^r\).  Its symmetrized holomorphic covariant jets at \(x\)
are zero except in order \(r\), where the jet is
\(r!\ell^{\otimes r}\).  Indeed contraction against \(v^{\otimes l}\)
in order \(l\) is the \(l\)-th derivative along the corresponding
geodesic.  The identities \eqref{v26:transpose} extend to these
charts, since the coefficients of the covariant decomposition
are obtained by successively removing the highest order terms
of the analytic operator \(R_n^{\mathsf t}\).  We obtain
\[
 r!\,|S_r^{[n]}(x)(\ell^{\otimes r})|\le C_4^{n+1}.
\]
Polarization and passage to the fixed tensor norms cost at most
a factor exponential in \(r\), since \(r^r/r!\le e^r\) and the
dimension is fixed.  Summing over \(r\le n\) gives
\eqref{v26:tuple-bound}.

\emph{Summation and action.}
In the norm of \eqref{v26:tuple-bound},
\(\|B_S(\zeta)\|_{\rho,t}\le A_t e^{A_t|\zeta|}\).
This verifies Hypothesis~\ref{hyp:continuation} in every
direction.  For \(k>A_t\), Theorem~\ref{thm:Borel} and
termwise integration in \eqref{eq:Laplace}
therefore give
\((\mathcal L_0 B_S)(1/k)=\sum_{n\ge0}k^{-n}S^{[n]}\).
To act on sections we use an estimate that also controls
variation of the level.  The constants in the following
inequality can be taken uniformly as \(o\) ranges over
\(\mathcal K\).
\begin{equation}\label{v26:uniform-jet}
 \|\nabla^r v\|_2
 \le C_0 C_1^r(k+r)^r\|v\|_2
 \le C_0 e^k B^r r!\,\|v\|_2
 \qquad(v\in H,\ r\ge0).
\end{equation}
For \(r=0\) this is immediate.  For \(r\ge1\) work in the
nested charts of Lemma~\ref{real:analytic-frames}.  At a real
point \(x\) normalize a holomorphic frame of \(\mathcal L\)
by a constant so its norm at \(x\) is one.  Put
\[
 m=\dim_\Cbb M,\qquad R=\delta\,\frac{r}{k+r},
\]
where \(\delta>0\) is fixed small enough for the chart
margins.  On the coordinate ball of radius \(R\) the norm
of the induced frame of \(\mathcal L^k\) and its reciprocal
are at most \(e^{CkR}\), by the uniform bound on the first
derivatives of the weight.  By the holomorphic mean-value
inequality the coefficient of \(v\) on the half ball is
bounded by
\[
 C R^{-m}e^{CkR}
       \left(\int_{B(x,R)}|v|^2\,d\mu\right)^{1/2}.
\]
Here \(B(x,R)\) denotes the coordinate ball.  The coefficient
extends independently of the conjugate coordinates.  Divide
a further width loss proportional to \(R\) into \(r\) equal
parts inside this complexified chart.  At step \(l<r\)
the Cauchy estimate and the line and tensor connections
cost at most \(C(r/R+k+l)\le C_\delta(k+r)\).  Conversion
of tensor norms at the centre costs at most \(C^r\).
Since \(kR\le\delta r\), this gives
\[
 |\nabla^r v(x)|
 \le C_0 C_1^r(k+r)^r R^{-m}
       \left(\int_{B(x,R)}|v|^2\,d\mu\right)^{1/2}.
\]
Square and integrate in \(x\) on each smaller chart.
For each integration point \(y\), the set of centres with
\(y\in B(x,R)\) has volume at most \(C R^{2m}\).
Fubini thus cancels the factor \(R^{-2m}\), proving the
first inequality of \eqref{v26:uniform-jet}.  The second
uses \((1+k/r)^r\le e^k\) and \(r^r\le e^r r!\).
Since \(R^{-m}\le C(1+k)^m\), the pointwise estimate
also gives \(C e^{Ck} B^r r!\|v\|_2\) uniformly on \(M\).

We verify the remaining continuity and domain requirements
of Theorem~\ref{intro:resummation}.  Choose \(t>t'>B\) with
\(t>2A_R\) as in \eqref{eq:analyticR}, and shrink the analytic
width by a fixed \(d>0\).  Enlarge \(t\) further so that
\(t>C/d\) in the divergence estimate following
\eqref{eq:projectedrealization}.  Then \(\mathcal P\) is bounded
into the smaller analytic space.  In particular
\(\mathcal P B_S=B_q\), by coefficientwise equality and
continuation.  The map \(\Omega\) is bounded in the rank norm
since the contraction contributes just the factor \(r\) at
rank \(r\).  For \(\mathsf K\), the derivative part costs
at most \(C(d^{-1}+r)(t'/t)^r\) in the ratio of output to
input weights.  By \eqref{eq:Bmajorant} and \eqref{eq:analyticR}
the curvature term lowering the rank by \(l\) costs at most
\[
 C\,\frac{r-l}{l(l+1)t}
     \left(\frac{t'}t\right)^{r-l}
     \left(\frac{A_R}t\right)^{l-1},\qquad 1\le l<r .
\]
This is summable in \(l\) uniformly in \(r\).  Thus
\(\mathsf K B_S\) and \(\Omega\partial_\zeta B_S\) have the
required exponential bounds.  They satisfy
\eqref{eq:Borelequation} with zero source on the entire
Borel plane.

With \(t'>B\), the preceding
estimates therefore give absolute locally uniform convergence
also for the commuted series, including the double sum of
curvature terms, on every global holomorphic input.  This is
admissibility on \(H\).  Theorem~\ref{intro:resummation}
identifies the differential and projected actions there.
Here the order of choices matters.  First fix the chart loss
and \(B\), then \(t',t\), and finally take \(k\) larger
than the resulting growth constants and in the range of
\eqref{v26:right}.  In particular the bound on the Borel
integrand before projection is of the form
\[
 k e^{-k\zeta}
 \|\mathcal D_k(B_S(\zeta))|_H\|_{H\to L^2}
 \le C k e^{Ck} A_t\, e^{-(k-A_t)\zeta},\qquad \zeta\ge0 .
\]
For each such \(k\) this majorizes even the sum of the
individual norm bounds over formal degrees and tensor ranks.
It justifies interchanging the integral, the evaluation on \(H\)
and both sums.  No bound on all local holomorphic germs is
claimed.

Equations \eqref{v26:tuple-bound}
and \eqref{v26:uniform-jet} bound the norm of the tail after
degree \(N\) by
\[
 C e^{Ck} A_t\,\frac{(A_t/k)^{N+1}}{1-A_t/k}.
\]
For \(N=\lfloor\epsilon k\rfloor\) its logarithm is at most
\(-\epsilon k\log k+O_{\epsilon,t}(k)\), which absorbs the
factor \(e^{Ck}\).  For fixed large \(k\) the tail tends to zero
as \(N\to\infty\).  The full series has holomorphic image by
the preservation equation and admissibility just proved.  The projection is
\(T^{(k)}_{o,q(1/k)}\) by continuity, and \eqref{v26:right}
with \(f=1\) proves \eqref{v26:ambient-equality}.

\emph{A direct check at a single level.}
There is also a way to see why no remainder can survive before
projection.  Let \(D_k^\infty=\lim_{N\to\infty}B_{N,k}\)
and use all polynomials in the real coordinates of the
projector embedding above.  These polynomials extend to a
single sufficiently small width, since the generators do.
The threshold in \eqref{v26:right} is common to all of them,
since the transport radius in Proposition~\ref{v26:exact-right}
depends on the widths and the colour, while \(\|f\|_\rho\)
enters only as a multiplicative bound.  For every such polynomial \(f\),
finite integration by parts and \eqref{v26:transpose} give
\[
 \Pi_k f D_k^\infty
 =\lim_{N\to\infty}\sum_{n=0}^N k^{-n}T_{R_n f}
 =T_{\mathfrak R_j(1/k)f}
 =\Pi_k f Q_j^{\rm geom}.
\]
Pair with \(v\in H\) on input \(u\in H\).  The continuous
function given by the pointwise pairing of
\((D_k^\infty-Q_j^{\rm geom})u\) with \(v\) integrates to zero
against every such polynomial.  Continuity follows from the
pointwise tail bound.  The polynomials contain the constants,
are closed under complex conjugation and separate points.
Stone--Weierstrass therefore forces the pairing to
vanish everywhere.  For large \(k\), \(\mathcal L^k\) is
generated by global sections.  At each point choose \(v\)
nonzero there.  This gives the equality on sections directly
from the exact Ward pairing.
\end{proof}

\subsection{Uniform convergence and exact Borel--Laplace reconstruction}
\label{real:uniform-reconstruction}

We now let the polarization vary.  The bounds of
Lemma~\ref{real:analytic-frames} allow us to choose a common
level threshold in Theorem~\ref{v26:ambient} on each compact
subset of Teichm\"uller space.

\begin{corollary}[Uniform reconstruction on compact subsets of Teichm\"uller space]
\label{v26:reconstruction}
Fix the lifted curve \(\gamma\), a colour \(j\ge0\) and
a compact set \(\mathcal K\subset\Tcal(\Sigma)\).
For \(\sigma\in\mathcal K\) put \(q=q_{\gamma,j,\sigma}\)
as in \eqref{real:symbol-covariance}, \(a=E_\sigma^{-1}q\)
and \(S=S_a\).  There is a common width \(\rho>0\) such
that for every \(t>0\) there are \(C_t,A_t\ge1\) with
\begin{equation}\label{v26:geometric}
 \|q_n\|_{\rho,\mathcal K}+\|a_n\|_{\rho,\mathcal K}
      +\|S^{[n]}\|_{\rho,t,\mathcal K}\le C_t A_t^n
                 \qquad(n\ge0).
\end{equation}
In particular the series converge uniformly for
\(\sigma\in\mathcal K\) on every closed subdisc of
\(|\h|<A_t^{-1}\).  Their Borel transforms are entire
with the common bound \(C_t e^{A_t|\zeta|}\) in the
corresponding norms.

There exists \(k_*\) such that for every \(k\ge k_*\)
and every \(\sigma\in\mathcal K\),
\begin{equation}\label{v26:reconstructed}
\begin{aligned}
 \mathcal Q^{\mathrm{geom}}_{\gamma,j,k}(\sigma)
 &=k\int_0^\infty e^{-k\zeta}
                   T^{(k)}_{\sigma,B_q(\zeta)}\,d\zeta\\
 &=k\int_0^\infty e^{-k\zeta}
       \mathcal D_k(B_S(\zeta))|_{H^{(k)}_\sigma}\,d\zeta
   =T^{(k)}_{\sigma,q(1/k)} .
\end{aligned}
\end{equation}
Both integrals converge absolutely and uniformly in \(\sigma\)
in the fibrewise operator norms, with target \(L^2\) before
projection.  The two operator series at \(\h=1/k\) converge
absolutely and uniformly for \(\sigma\in\mathcal K,\ k\ge k_*\).
For fixed \(\epsilon>0\) truncation through
\(N=\lfloor\epsilon k\rfloor\) gives an error at most
\(C_\epsilon e^{-c_\epsilon k}\) in either norm, with
\(c_\epsilon>0\) independent of \(\sigma\).
\end{corollary}

\begin{proof}
\emph{A common parameter disc.}
Keep \(o\) as the original base point and repeat the local
construction with base point \(o'=\sigma\).  By
\eqref{real:identified-angle} and \eqref{probe:comparison}
this gives precisely the operator transported from \(o\).
Uniqueness in \eqref{probe:expansion-transport} identifies
the resulting formal symbol with \(U_{\sigma,o}q_{\gamma,j}\).
In this way we estimate an operator in its own fibre, without
estimating conjugation by the quantum parallel transport.

Use Lemma~\ref{real:analytic-frames} and fix the nested
widths of \eqref{v26:row-function} for the finitely many
factors required by \(p_j\).  The norm of \(\mathcal G_s\)
for a width loss \(d\) is bounded by \(C/d\) uniformly.
Indeed its coefficients use the divergence of the combined
tensor \(P_s\), the path frame and, on the ray, the divided
difference of \(B_s\).  Reserve one fixed loss for the
spatial derivatives of these coefficients.  The norms of
the alternating projectors are uniformly bounded, and the
two residue eigenvalues are always \(0,2\).  Thus a single
\(\beta<1\) and the same simplex bounds in
Lemma~\ref{v26:rows} apply throughout the finite cover.
The widths, lengths and number of arcs now give one disc
in \(z\), hence a common disc in \(\h\) under
\(z=\h/(2+2\h)\).  On a smaller disc the maps
\(\mathfrak R_{j,\sigma}(\h)\) are uniformly bounded between
the chosen widths, including on the nested local polydiscs.

Choose the level large enough for the relative direct images,
for \(j\le2k\) and for \(1/k\) to lie in that smaller disc.
These conditions give one threshold for \eqref{v26:right}.
The endpoint limit in its proof is taken at each fixed
\((\sigma,k)\) before making the estimate.  Its value is
the exact pairing, so no uniform constant in the
\(O_k(s)\) sewing remainder is needed.  Cauchy's estimate
gives the asserted bound on \(q_n=R_{n,\sigma}1\).

\emph{Uniform control of the differential lift.}
The identities \eqref{v26:transpose} have already been
proved fibrewise.  The fixed-order spectral gap argument
identifying those coefficients need not estimate their
growth with the order.  Apply instead the local bounds just
obtained to the monomial tests in Theorem~\ref{v26:ambient}.
The polydisc margins and the bounds on the volume density
and its inverse are uniform by Lemma~\ref{real:analytic-frames}.
Thus the estimates on \(b_{n,\alpha}\) and on
\(R_{n,\sigma}^{\mathsf t}\) have the same constants on the
finite cover.  The complexified geodesic equations have
uniformly bounded coefficients and first derivatives on
smaller charts.  Their exponential maps have derivative
\(\id\) at zero, so the inverse maps used to separate
covariant jets exist on balls of a common positive radius,
by the inverse function theorem with parameters.
The resulting \(r!\)-weighted tensor bounds give
\eqref{v26:tuple-bound} uniformly, on a width chosen before
\(t\).  Multiplication by \(t^r\) costs at most
\(\max(1,t)^n\) since \(r\le n\).

The scalar input \(a_n=S_0^{[n]}\) is included in that
estimate.  Explicitly, for
\(E_\sigma=\id+\sum_{m\ge1}\h^m E_{\sigma,m}\) one has
\[
 a_0=q_0=\chi_j,\qquad
 a_n=q_n-\sum_{m=1}^n E_{\sigma,m}a_{n-m}\quad(n\ge1).
\]
The earlier coefficients \(a_{\gamma,j,n}\) in
\eqref{probe:expansion-norm} refer to the projected difference
at \(o\).  This proves \eqref{v26:geometric}.  Summing the
geometric majorant, or dividing by \(n!\) before summing,
gives the asserted common disc and Borel bounds.

\emph{Uniform summation at the quantum levels.}
In the proof of Theorem~\ref{v26:ambient} the jet constant
\(B\) in \eqref{v26:uniform-jet}, the curvature constants
in \eqref{eq:analyticR}, and the divergence bound after
\eqref{eq:projectedrealization} are now uniform.  Choose
the spatial loss and the weights \(t>t'>B\) once as there.
Increase the threshold to exceed the resulting exponential
types.  For these fixed weights the continuity estimates for
\(\Omega,\mathsf K\) and \(\mathcal P\) and the admissibility
proof then apply in every fibre.  The choice of \(k_*\) for
the operator identity uses this one pair of weights.  Theorems~\ref{thm:Borel} and~\ref{v26:ambient}
give \eqref{v26:reconstructed} with this one threshold.

For the uniformity of the series and integrals, let
\(d_{n,k}(\sigma)\) denote the sum of the operator norms
of the individual rank terms of
\(k^{-n}\mathcal D_k(S^{[n]})|_{H^{(k)}_\sigma}\).
For \(n\ge1\) the first inequality of
\eqref{v26:uniform-jet} gives, after enlarging constants,
\[
 \begin{aligned}
 d_{n,k}(\sigma)
 &\le C_t(A_t/k)^n\max_{0\le r\le n}
                  \frac{[C_1(k+n)/t]^r}{r!}\\
 &\le C_t(A_t/k)^n\max(1,C_1/t)^n\frac{(k+n)^n}{n!}\\
 &\le C_t\left[L_t\left(\frac1n+\frac1k\right)\right]^n .
 \end{aligned}
\]
Here \((k+n)^r/r!\) increases up to \(r=n\) and
\(n!\ge(n/e)^n\), so we may take
\(L_t=e A_t\max(1,C_1/t)\).
The projected term \(k^{-n}T^{(k)}_{\sigma,q_n}\) satisfies
the same bound by \eqref{v26:geometric}, and both degree-zero
terms are uniformly bounded.  Increase \(k_*\) so that
\(2L_t/k_*<1/4\).  For large \(n\) even the majorant
multiplied by \(2^n\) is bounded by \(C_t 2^{-n}\) for all
\(k\ge k_*\).  This proves uniform absolute convergence.

Denote the common degree bound by \(M_{n,k}\), including
the bound for \(n=0\).  In either Laplace integral the
supremum over \(\sigma\) of the norm of the degree \(n\)
integrand is bounded by
\[
 M_{n,k}\, k e^{-k\zeta}\frac{(k\zeta)^n}{n!}.
\]
Its integral over the positive ray is at most \(M_{n,k}\).
On \(\zeta\ge R\) extract \(e^{-kR/2}\) and integrate the
remaining exponential with rate \(k/2\).  This gives
\(2^{n+1}M_{n,k}e^{-kR/2}\).  The sum of the tails is
therefore at most \(C e^{-kR/2}\), uniformly on \(\mathcal K\)
and for all \(k\ge k_*\).  This also justifies termwise
integration in the two operator norms.

Finally \(n>\lfloor\epsilon k\rfloor\) implies
\(1/n\le1/(\epsilon k)\).  Summing the resulting geometric
tail bounds either error, for large \(k\), by
\[
 2C_t\left(\frac{L_t(1+\epsilon^{-1})}{k}\right)^{
                    \lfloor\epsilon k\rfloor+1}.
\]
This gives the claimed uniform exponential estimate, after
enlarging \(C_\epsilon\) for the finitely many smaller
levels above the threshold.
\end{proof}

Exactness rests on \eqref{real:tested} and \eqref{v26:pairing}
at integer levels.  A formal expansion alone would leave an
exponentially small ambiguity.  Here the series converge near
zero, so their Borel--Laplace sums agree with their ordinary
sums.  The disc may shrink with the colour, and the twist
identity \eqref{real:twist} uses the exact spectral formula.

\end{document}